\documentclass[12pt,letterpaper]{amsart}
\usepackage[margin=1in]{geometry}
\usepackage{amsmath,amssymb,amsthm,mathtools,mathrsfs}
\usepackage{microtype,booktabs,tabularx,array,enumitem}
\usepackage[numbers,sort&compress]{natbib}
\usepackage{xcolor,graphicx,placeins,needspace}
\usepackage[colorlinks=true,linkcolor=blue!45!black,citecolor=blue!45!black,urlcolor=blue!45!black]{hyperref}
\usepackage{doi}
\hypersetup{bookmarksdepth=3}
\newtheorem{theorem}{Theorem}[section]
\newtheorem{proposition}[theorem]{Proposition}
\newtheorem{lemma}[theorem]{Lemma}
\newtheorem{corollary}[theorem]{Corollary}
\theoremstyle{definition}

\theoremstyle{remark}
\newtheorem{remark}[theorem]{Remark}
\numberwithin{equation}{section}

\allowdisplaybreaks[2]
\newcommand{\lead}[1]{\par\smallskip\noindent\textit{#1}\enspace}
\newcommand{\dx}{\partial_x}
\newcommand{\B}{\mathfrak b}
\newcommand{\br}[1]{\langle #1\rangle}
\newcommand{\R}{\mathbb R}
\newcommand{\sech}{\operatorname{sech}}
\newcommand{\im}{\operatorname{Im}}
\newcommand{\re}{\operatorname{Re}}

\newcommand{\s}{\sigma}
\newcommand{\sg}{\operatorname{sgn}}
\newcommand{\Ai}{\operatorname{Ai}}
\newcommand{\A}{\mathcal A}

\title[Modified scattering and stability of dark solitons]{Modified scattering and asymptotic stability\\of dark solitons for the Gross--Pitaevskii equation}
\author{Justin Holmer}
\address{Brown University}
\author{Katherine Zhiyuan Zhang}
\address{Northeastern University}
\date{}
\hypersetup{pdfauthor={Justin Holmer and Katherine Zhiyuan Zhang},pdftitle={Modified scattering and asymptotic stability of dark solitons for the Gross--Pitaevskii equation}}

\begin{document}
\begin{abstract}
We prove asymptotic stability of black and grey solitons for the
one-dimensional cubic Gross--Pitaevskii equation and give a
quantitative description of the phase shelf generated by small,
localized radiation satisfying two threshold conditions. On every
strict subsonic cone containing the soliton, the solution converges
in $H^1$ to a travelling wave with a finite position shift. On the
scale $x/t$, the limiting phase offset is constant between the sound
rays $x=\pm2t$ and beyond them is determined by cumulative integrals
of the outgoing radiation densities. The same densities determine
the net soliton displacement. For nontrivial radiation, the phase
shelf produces a whole-line $L^2$ discrepancy of order $\sqrt t$
from the profile tracking the final trajectory and matching the
prescribed endstates. Near each sound ray, Painlev\'e II profiles
describe the transition on the spatial scale $t^{1/3}$ from the
interior plateau to the exterior oscillations. Matching these
profiles to the modified scattering asymptotics determines the
leading scattering error and yields a sharper global approximation.
\end{abstract}
\maketitle

\tableofcontents
\clearpage
\section{Introduction and main results}\label{sec:intro}

Consider the defocusing cubic Gross--Pitaevskii equation
\begin{equation}\label{gp}
 iu_t+u_{xx}+2(1-|u|^2)u=0,\qquad (t,x)\in\R\times\R .
\end{equation}
For $|\beta|<\pi/2$ write $a=\cos\beta$, $s=\sin\beta$. Then
\[
 q_\beta(x)=a\tanh(ax)+is,\qquad
 u(t,x)=e^{i\gamma}q_\beta(x-2st-b)
\]
is a travelling wave \cite{Tsu,ZS}. Its speed $2s$ lies between the
two sound speeds $-2$ and $2$. The black soliton ($\beta=0$) vanishes
at its center. The grey solitons ($\beta\ne0$) have positive minimum
modulus. We use the same real coordinates for both.

\subsection{The question and the scope of the result}
Suppose that a dark soliton sheds radiation. What determines its
final position and phase? A velocity limit alone leaves open the
possibility of an unbounded drift. Even if the core settles down,
the field must return to its two prescribed values at spatial
infinity. To see how this happens one must follow the radiation
out to the sound rays $x=\pm2t$ and beyond.

Theorems~\ref{th:core} and~\ref{th:physical} answer these questions
on two spatial scales. Near the soliton we follow its center to
within $o(1)$. On the scale $x=ct$ we follow the phase all the way
to the prescribed endstates. Theorems~\ref{th:scattering}--\ref{th:transition}
describe the radiation that connects these two limits.

For the prepared data of Section~\ref{sec:prepared}, let $\beta_0$
specify the spatial limits $u(t,\pm\infty)=\pm\cos\beta_0+i\sin\beta_0$.
The soliton that emerges has angle $\beta$, which can differ from
$\beta_0$. With $s=\sin\beta$, we prove that, uniformly in $x$ as
$t\to+\infty$,
\[
 u(t,x)=e^{i\Gamma(x/t)}q_\beta(x-2st-b_{\rm out})
         +O(\varepsilon t^{-1/3}).
\]
The phase $\Gamma(c)$ is continuous in $c=x/t$ and constant on
$[-2,2]$. Outside this interval it is a cumulative integral of the
outgoing radiation densities, which we compute from the initial
radiation by a linear system of ordinary differential equations.
These densities determine the difference $b_{\rm out}-b_{\rm in}$
between the outgoing and incoming trajectory intercepts.
To recover $b_{\rm out}$ itself we also use a spatial intercept
computed from the initial field.

\begin{figure}[!htb]
\centering
\includegraphics[width=\linewidth]{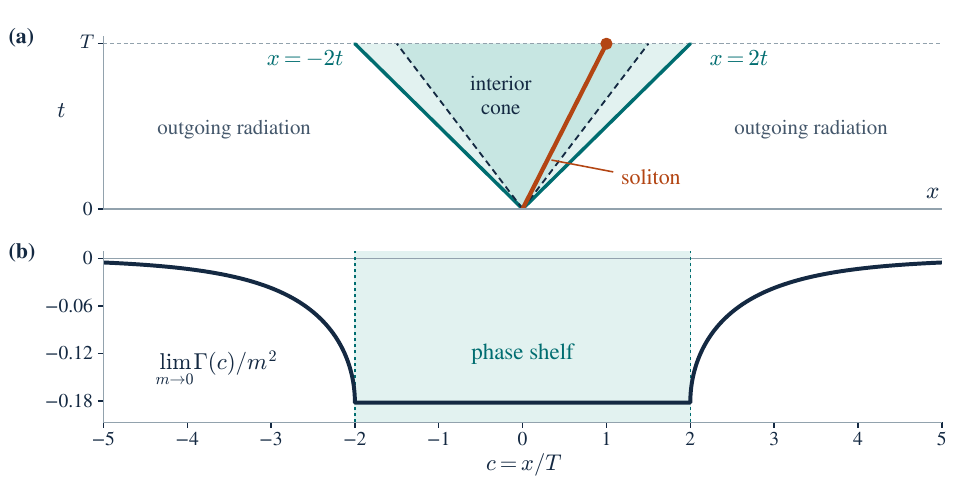}
\caption{\small The core and the phase shelf
(Theorems~\ref{th:core} and~\ref{th:physical}). (a) For $s=1/2$
the limiting ray $x=t$ lies inside $|x|\le 3t/2$ (dashed).
(b) The limiting phase $\lim_{m\to0}\Gamma(c)/m^2$ for
$g_{\pm,0}=(2m/\pi)\sech(2x)$, aligned with the slice $t=T$ in (a).
The phase rises from the plateau at both sound speeds and tends
to zero at both ends. See Figure~\ref{fig:shift} for the displacement.}
\label{fig:shelf}
\end{figure}

We call this phase offset on the scale $x\sim t$ the \emph{phase shelf}.
Its height is quadratic in the size of the radiation. As
Figure~\ref{fig:shelf} illustrates, a strict subsonic cone sees
only the constant part of the shelf. On every such cone containing
the core we have $H^1$ convergence to the travelling wave with
angle $\beta$ and phase $\Gamma(0)$.

On the whole line we must match the prescribed spatial limits.
We therefore compare with $q_{\beta_0}$ centered on the final
trajectory. When $\beta\ne\beta_0$, this profile moves at speed
$2s$ although its travelling-wave speed is $2\sin\beta_0$.
With $H_{\rm sh}$ as in
Theorem~\ref{th:physical}, the change of variables $x=tc$ and
\eqref{phys:shelf} give
\[
 \frac{\|u(t)-q_{\beta_0}(\cdot-2st-b_{\rm out})\|_2}{\sqrt t}
 =\|u(t,tc)-q_{\beta_0}(tc-2st-b_{\rm out})\|_{L^2(dc)}
 \longrightarrow \|H_{\rm sh}\|_{L^2(dc)} .
\]
By \eqref{phys:shelf-norm} this limit is positive for every nontrivial
radiation datum.

\FloatBarrier
\lead{Removing the soliton.}
The model for our change of variables is the Miura transformation
\cite{MiuraI} for the defocusing mKdV kink $T_\beta(x)=a\tanh(ax)$.
For every $b\in\R$,
\[
 \mathcal M_a(v):=v_x+v^2-a^2,\qquad
 \mathcal M_a\big(T_\beta(\cdot-b)\big)=0 .
\]
This allows one to study perturbations of the kink through a small
KdV solution and a separate position variable \cite{BuckmasterKoch}.
For the dark soliton we want to retain the cancellation
$T_\beta'+T_\beta^2=a^2$ and to measure changes in phase even
where $u$ vanishes. We absorb the deviation of the imaginary
part from $s$ into the phase derivative by writing
\[
 u=e^{i\phi}\big(R+i(s-P/2)\big),\qquad P=\phi_x,\qquad
 W=R_x+|u|^2-1=\mathcal M_a(R)-sP+P^2/4 .
\]
The phase $\phi$ is determined by a differential equation and
remains regular at a black soliton zero. For the travelling wave
above, $\phi=\gamma$ and $(W,P)=(0,0)$ for every $b$. For a
perturbed wave, $(W,P)$ evolves by the good Kaup--Broer--Kupershmidt
system \eqref{KB}, which contains neither $s$ nor the center $z(t)$.

\lead{The eigenvalue and the center.}
Both parameters can be read from one bound state of the initial
field. For the data of our theorems let $\lambda_*$ be the unique
eigenvalue in $(-1,1)$ of the Zakharov--Shabat problem
\eqref{sonic:ZS} and let $Y_*(0,\cdot)$ be an $L^2$-normalized
eigenfunction. Then
\[
 \beta=\arcsin\lambda_*,\qquad
 \int_{-\infty}^{z_0}|Y_*(0,x)|^2\,dx=\frac12,\qquad z_0=z(0).
\]
The eigenvalue stays fixed and determines the limiting speed
$2\lambda_*$. The center $z(t)$ is the median of the bound-state
density and satisfies $z'(t)=2\lambda_*+P(t,z(t))$. Integrating
$P$ in space recovers the phase from its value at one end. Sections~\ref{sec:chart}
and~\ref{sec:sonic} derive the median formula and its transport law.

For the two real radiation factors to exist, the spatial scattering
problem must have a nonzero bounded solution at each edge of the spectral
gap. Near the soliton these conditions define a submanifold of
real codimension two in the weighted space of Lemma~\ref{lem:codim}.
We also impose smallness and localization on the factors.
Even a small change in the width of a black soliton can violate
both threshold conditions.

\lead{Two frequency scales.}
Let $p=|\xi|$ and denote the signed mass of the initial factor
on branch $\s=\pm1$ by $m_\s=\int_\R g_{\s,0}\,dx$.
At $p\sim t^{-1/3}$ we compare the exterior approximation with the Fourier
profile of a Painlev\'e II solution. For $m_\s\ne0$ the two moduli
differ on this scale. Even an optimal choice of phase leaves a
whole-line error of order $t^{-1/6}$, the square root of the
frequency width. We compute the leading coefficient for both
the prescribed phase and the optimal phase. For the prescribed
phase we also give an explicit complex correction.

Differentiating the rescaled Fourier profile reveals a second scale.
The quintic term in the dispersion changes the third harmonic's
phase by order one when $tp^5\sim1$, or $p\sim t^{-1/5}$. This
phase difference produces the $t^{-1/15}$ law below.

\medskip
\noindent\begin{minipage}{\linewidth}
\small
\renewcommand{\arraystretch}{1.26}
\setlength{\tabcolsep}{7pt}
\begin{tabularx}{\linewidth}{@{}>{\raggedright\arraybackslash}Xlll@{}}
\toprule
Error and norm & Signed masses & Time bound & Theorem\\
\midrule
Core in $H^1$ on an interior cone & Any & $t^{-1+\nu}$ & \ref{th:core}\\
Radiation in $H^1(\R)$ & $m_\s\ne0$ & $t^{-1/6}$ & \ref{th:scattering}, \ref{th:transition}\\
 & $m_\s=0$ & $t^{-1/4+\nu}$ & \ref{th:transition}\\
Rescaled Fourier derivative in $L^2(\R)$ & $m_\s\ne0$ & $t^{-1/15}$ & \ref{th:sound}\\
 & $m_\s=0$ & $t^{-1/6+\nu}$ & \ref{th:sound}\\
Corrected radiation in $H^1(\R)$ & Any & $t^{-1/4+\nu}$ & \ref{th:transition}\\
Phase and position coordinates in $L^\infty$ & Some $m_\s\ne0$ & $t^{-1/3}$ & \ref{th:physical}\\
 & $m_+=m_-=0$ & $t^{-1/2+\nu}$ & \ref{th:physical}\\
\bottomrule
\end{tabularx}
\smallskip

Here $\nu=C\varepsilon^2$. A condition on a single branch leaves the
other mass unrestricted within the hypotheses. The powers $1/6$
and $1/15$ for nonzero branch mass and $1/3$ for the two coordinates
are sharp. The corrected rate in \eqref{intro:corrected} is an upper
bound. Its optimality is open.
\end{minipage}
\par
\FloatBarrier

\subsection{Earlier results and the comparison of regimes}
\lead{Stability of the core.}
For orbital stability see Lin \cite{Lin} for grey waves and
B\'ethuel, Gravejat, Saut and Smets \cite{BGSS} and G\'erard
and Zhang \cite{GZ} for the black wave. Gallay and Pelinovsky
\cite{GallayPelinovsky} gave a variational proof for the black
wave using a higher conserved quantity. B\'ethuel, Gravejat and
Smets \cite{BGS} proved asymptotic stability at nonzero speed in
the energy space. Gravejat and Smets \cite{GS} treated the black
soliton, allowing zeros in the field. Kowalczyk and Martel
\cite{KM} gave a new proof of the Liouville theorem at both zero
and nonzero speeds. The first-order factors in their proof appear
when one differentiates our change of variables in
Section~\ref{sec:chart}. Holmer and Malik \cite{HM} obtained
direct virial estimates for grey solitons and bounds on the
modulation parameters. For more general nonlinearities,
Berthoumieu studied asymptotic stability near the sound speed for
one wave \cite{Ber} and for initially separated, ordered chains
\cite{BerChain}. These results address perturbations beyond our
two threshold constraints. Our stronger localization and preparation
allow us to track a specific center with a finite intercept and to
describe the outgoing radiation globally.

\lead{Finite-density scattering.}
The inverse scattering description goes back to Zakharov and
Shabat \cite{ZS}. See Demontis, Prinari, van der Mee and Vitale
\cite{DPMV} for the nonzero boundary problem and Koch and Liao
\cite{Koch,KochLow} for conserved energies of the GP flow.
Vartanian \cite{VartI,VartII} obtained asymptotics in the
solitonless sector and along dark solitons under scattering
hypotheses. In particular, he computed the displacement between
the incoming and outgoing trajectories \cite{VartII}. In
Section~\ref{rad:volterra} we \hyperref[rad:vartanian]{identify
the continuous-spectrum term} in his negative-speed formula
with $(J_+-J_-)/4$ in \eqref{intro:shift}.
Cuccagna and Jenkins \cite[Theorem~1.1]{CJ} proved
uniform soliton resolution with pointwise error $O(t^{-1})$ on
closed subsectors of $|x|<2t$. Their shifts also contain a
contribution from continuous radiation. Liu and Xu
\cite{Liu} studied partial mass under weaker spatial decay
assumptions. In our setting the global field, the two energy
variables and the displacement between past and future are
recovered together from the two modified scattering profiles.
We distinguish the two temporal intercepts from the spatial
constants used in prescribing the initial field.

Vartanian \cite{Vart0,VartI} identified the connection to
Painlev\'e II at the double stationary points $x/t=\pm2$.
Wang and Fan obtained the radiative asymptotics on exterior rays
\cite{WFext} and Painlev\'e II expansions near both sound rays
\cite{WFfront}. Their data in $\tanh+H^{4,4}$ have limits
$-1,1$. Our data have those limits when $\beta_0=0$, with the
additional threshold conditions. Their transition variable
coincides with $y$ below, and their leading correction already
contains a Painlev\'e function and the integral of its square.
Theorem~1.1 of \cite{WFfront} states a field expansion with
$O(t^{-1/2})$ remainder in punctured transition regions.
The formulas in the published article, (1.7) and (1.13), and
in \href{https://arxiv.org/pdf/2211.03914v3\#page=5}{arXiv:2211.03914v3},
just after (1.5) and in (1.9), assign opposite signs to the two
integrated squares relative to the leading values at the two fronts.
The signs are reversed between the two versions.
Our phase identity gives a positive sign on both sides.
Section~\ref{rad:volterra} gives the
\hyperref[rad:parity]{comparison in a common normalization}
and an independent test on odd solutions.

We identify the one-sided complex traces of each outgoing profile, the leading
error in a whole-line norm and the obstruction to eliminating this
error by a change of phase. Equation~\eqref{rad:reflection-law}
relates our density and threshold parameter to reflection data.
For a different transition regime, Fan, Li, Yang and Zhang
\cite{FLYZ} consider compactly supported perturbations of a
finite-genus background. They assume unit reflection modulus at
the band edges and obtain a Painlev\'e XXXIV correction. Here the
two edge moduli are $|\tanh m_\s|<1$.

\lead{Shelves under forcing and under free evolution.}
For the unforced equation, Walczak and Anglin \cite[Section~IV]{WA} studied
a broad Bogoliubov wave packet crossing a grey soliton. Their
second-order calculation distinguishes the lasting phase offset
behind the packet, present even in the absence of a soliton,
from the displacement of the soliton induced by the packet.

Burtsev and Camassa \cite{BC} accounted for a moving shelf in
the perturbed conservation laws. Ablowitz, Nixon, Horikis and
Frantzeskakis \cite{ANHF} derived its magnitude and phase by a
multiple-scale analysis.
Ossi, Prinari and Yang \cite{OPY} derive a closure relation for
squared eigenfunctions that accounts for the branch points.
They study an equation with right side $\varepsilon F[u]$ on
the slow time $T=\varepsilon t$. A pole in the first variation
leads to predictions for the shelf height, phase gradient and
soliton parameters. In their notation, take $q_0=1$, $k_1=-s$,
$\Lambda_1=a$ and $\sigma_1=-\pi/2$ in their (1.3). This gives
our travelling wave up to translation. At frozen parameters their
coordinate is $\xi=a(x-2st-x_1)$, so the front locations
$\xi\sim2a(-s\pm1)t$ in their Section~6 have laboratory speeds
$\pm2$. See in particular their (5.1), (6.11), (6.13) and (6.16).

For a slowly varying field coupled to the momentum density,
Holmer and Malik \cite[Theorem~8.1]{HMAcoustic} start with an
exact grey soliton and identify two emitted acoustic fields in
a weak macroscopic limit.

Here the equation is unforced and the radiation is present at
time zero. The limiting phase is flat throughout the subsonic
region and the limiting modulus away from the core is one.
The offset between that phase and either end is given by
\eqref{phys:intercepts}. We express it and the radiative
contribution to the shift in the spectral conventions of
\cite{OPY} after \eqref{rad:reflection-law}. In particular a shelf can persist even
when both signed masses vanish. Setting $F=0$ in the first-order
forced calculation suppresses its source and does not compute
this quadratic effect of the initial data.

\lead{Method and contribution.}
Collot and Germain \cite{CG} combine convergence of soliton
parameters with global scattering of radiation for spatially
decaying solitary waves, including modified scattering for a
cubic nonlinearity at zero. Their assumptions exclude threshold
resonances of the linearized operator. Our two threshold tests
refer to the spatial scattering system for the initial field.
Here the radiation has two branches and a degenerate velocity
at each sound speed.

The algebra behind the reduction to the water-wave system
\eqref{KB} \cite{Kaup1975,KS} is classical. Jaulent and Miodek
\cite{JM1977} related the Zakharov--Shabat problem to an
energy-dependent Schr\"odinger equation. For the
correspondence between the Ablowitz--Kaup--Newell--Segur (AKNS)
and classical Boussinesq hierarchies see \cite{Sachs1988,GesztesyHolden}.
Mart\'inez Alonso and Guil Guerrero \cite{AlonsoGuil} describe
maps from a common modified hierarchy to both hierarchies.
Ma\~nas \cite[Section~VI.4, pp.~80--81]{Manas} gives the two
spatial maps explicitly in the defocusing case. The role of the
parameter $s$ is particularly clear in the gauge transformation
of Yordanov \cite[p.~44]{Yordanov}.

Our use of this correspondence starts with the perturbed field
on the line. We select $s$ by fitting the phase at both ends,
recover the missing position by a transport equation and identify
the two additional conditions at the sound speeds
(Sections~\ref{sec:chart}--\ref{sec:sonic}). The resulting small
system admits ordinary Fourier analysis. We use integrable
identities, including a commuting flow, without solving an inverse
scattering problem for the initial GP field.

The role of Painlev\'e II in self-similar mKdV asymptotics
is classical \cite{AS,SegurAblowitz,DZ}. For direct PDE methods
see Hayashi and Naumkin \cite{HN}, Harrop-Griffiths \cite{HG}
and Germain, Pusateri and Rousset \cite{GPR}. The extraction of
a logarithmic phase from a cubic Fourier integral has a precedent
in Kato and Pusateri \cite{KP}. Correia, C\^ote and Vega
\cite{CCVFourier,CCVDynamics} describe self-similar dynamics and
the oscillatory third harmonic in Fourier space. After
\eqref{trans:finite-tail} we \hyperref[trans:ccv]{compare the coefficients}
in a common normalization. The curvature at the equal-frequency
stationary point accounts for a factor of $\sqrt{3/2}$ in the
amplitude relative to the formulas in arXiv:1807.02302v1 and
C\^ote's seminar article \cite{CoteSeminar}. Stewart uses
comparison with a self-similar solution of matching mean for
complex mKdV \cite{StewartC} and analyzes coalescing stationary
points for Ablowitz--Ladik \cite{Stewart}.

There are close precedents for the dispersive estimates.
Hayashi and Naumkin \cite{HNBo} use factorization to study the
modified Boussinesq equation
$w_{tt}=c^2 w_{xx}-w_{xxxx}+(w^3)_{xx}$. For $c=2$
the two linear branches have precisely our frequencies
$\pm\xi\sqrt{4+\xi^2}$.
Hayashi, Naumkin and S\'anchez-Su\'arez \cite{HNSS} study the
corresponding scalar dispersion with a cubic derivative nonlinearity.
For a different Whitham dispersion, Cui, Wang and Xin
\cite[Theorem~1.1]{CWX} obtain the $t^{1/6}$ bound for the first
spatial moment of the profile in $L^2$ and modified scattering for
$|\xi|\ge t^{-1/3+\alpha}$, $0<\alpha\le10^{-3}$.
This region satisfies $t|\xi|^3\ge t^{3\alpha}$.
For GP we compare the exterior scattering profile with the
Painlev\'e II profile throughout $t|\xi|^3\sim1$.

For mKdV with fifth- and higher-order dispersion see
\cite{HN5,NP}. In the present problem
the exact dispersion differs from the cubic one by a quintic
term at low frequency. The resulting discrepancy of the two
third harmonics determines the sharp $t^{-1/15}$ derivative error.
The weighted bounds we use to reach the transition come from
a localized commuting variation.

\subsection{Prepared data}\label{sec:prepared}
For $|\beta_0|<\pi/2$ we prescribe the two spatial limits
\[
 u_0(-\infty)=-\cos\beta_0+i\sin\beta_0,\qquad
 u_0(+\infty)= \cos\beta_0+i\sin\beta_0 .
\]
To build a datum with these limits we first prescribe the two
radiation factors and then insert a soliton at an arbitrary center.
The difference of the two Riccati equations
\eqref{intro:sonic} gives $P_0$. Their sum then determines $W_0$. We
therefore choose real Schwartz functions $g_{+,0},g_{-,0}$ and set
\[
 h_0=g_{+,0}-g_{-,0},\qquad k_0=g_{+,0}+g_{-,0},\qquad
 m_\sigma=\int_\R g_{\sigma,0}\,dx,\quad \sigma=\pm1 ,
\]
and suppose
\begin{equation}
 \|h_0\|_{H^{21}}+\|k_0\|_{H^{20}}
       +\|x h_0\|_{H^2}+\|x k_0\|_{H^1}\le\varepsilon .
 \label{di:data}
\end{equation}
Cauchy--Schwarz with $\br{x}^{-1}$ gives $|m_\s|\lesssim\varepsilon$.
No other Schwartz seminorm is required to be small.

The two endstates fix the total change of phase. By
\eqref{eq:fixedends} and \eqref{eq:hkfields} we must have
\[
 2(\beta_0-\beta)=\phi_0(+\infty)-\phi_0(-\infty)
 =\int_\R P_0\,dx=\tfrac12\int_\R h_0k_0\,dx .
\]
Thus the radiation determines the angle to use in the core. Set
\begin{align*}
 \beta&=\beta_0-\tfrac14\int h_0 k_0\,dx,\qquad (a,s)=(\cos\beta,\sin\beta),\\
 2P_0&=h_0'+h_0k_0,\qquad
 2W_0=k_0'+(h_0^2+k_0^2+P_0^2)/2 .
\end{align*}
Choose $\phi_0$ by $\phi_0'=P_0$ and $\phi_0(-\infty)=\beta-\beta_0$,
so that its limits are $\phi_\s=\s(\beta_0-\beta)$.
To insert the core, first find the two small perturbations
$r_{\pm,0}$ of $\pm a$ solving
\[
 r'+r^2=a^2+W_0+sP_0-P_0^2/4.
\]
Pick $z_0\in\R$ and solve the same equation for $R_0$ with
\[
 R_0(z_0)=\tfrac12\big(r_{+,0}(z_0)+r_{-,0}(z_0)\big).
\]
The datum is
\begin{equation}\label{initial}
 u_0=e^{i\phi_0}\big(R_0+i(s-P_0/2)\big).
\end{equation}
Sections~\ref{sec:chart} and \ref{sec:sonic} prove that this
prescription is well-defined. A common phase and a translation
may be restored by symmetry. The threshold for $\varepsilon$
can depend on $\beta_0$ and need not be uniform as
$|\beta_0|\uparrow\pi/2$. The center $z_0$ is arbitrary. In particular
the radiation and core can be far apart. By \eqref{eq:chartdatasize},
\[
 \|u_0-q_{\beta_0}(\cdot-z_0)\|_{H^2}
 \lesssim_{\beta_0}\varepsilon+\varepsilon^2\sqrt{|z_0|}.
\]
The dependence on the separation is necessary, as the example
after \eqref{eq:chartdatasize} shows.

The inverse test is local in the field topology. Given
$u_0=q_{\beta_0}+f$ with $f$ Schwartz and small in
$H^2$, first use Lemma~\ref{lem:initialchart} to find the angle
$\beta$ and the phase $\phi_0$ by matching the two limits at infinity.
With $R_0=\re(e^{-i\phi_0}u_0)$, the density whose median gives
$z_0$ is proportional to $\exp(-2\int_0^x R_0(y)\,dy)$.
This procedure selects the bound state near $\sin\beta_0$ even
before either threshold test. The additional preparation is the
existence of real Schwartz solutions of
\begin{equation}\label{intro:sonic}
 g_{\sigma,0}'+g_{\sigma,0}^2=W_0+\sigma P_0-P_0^2/4
\end{equation}
satisfying \eqref{di:data}. Lemma~\ref{lem:thresholdtest} reduces each factorization to the
existence of a bounded, strictly positive solution of a zero-energy
equation. Lemma~\ref{lem:codim} proves that the two threshold
conditions are independent near the soliton. The size assumption
\eqref{di:data} is separate.

\subsection{The core and the two radiation fields}
In the representation \eqref{chart}, $\phi$ generally differs
from the argument of $u$. The core $R$ and the two branches
$r_\pm$ solve \eqref{pair} at the same interior value $\lambda=s$.
By \eqref{eq:coremass} and \eqref{sonic:boundstate} the median
$z(t)$ is the unique point where $R=(r_++r_-)/2$, even when
$u$ has no zero. The two radiation fields $g_\s$ solve the same
pair at the two different values $\lambda=\s=\pm1$, as in
\eqref{eq:sonicpair}. We write $h=g_+-g_-$ and $k=g_++g_-$.
The signed masses $m_\s=\int g_\s(t,x)\,dx$ are conserved by
\eqref{eq:sonicpair}. They may vanish even for nonzero radiation.

\begin{theorem}[The core]\label{th:core}
For sufficiently small $\varepsilon$ the data \eqref{initial} generate a unique global smooth solution in the class $u-q_{\beta_0}\in C_{\rm loc}(\R;H^l)$ for every integer $l\ge0$. For the center $z(t)$ there are real constants $b_\infty,\gamma$ such that, with $\nu=C\varepsilon^2<1/1000$,
\begin{equation}\label{center:claim}
 |z(t)-2st-b_\infty|+|z'(t)-2s|+|\phi(t,z(t))-\gamma|
 \lesssim_a \varepsilon t^{-1+\nu}
\end{equation}
as $t\to+\infty$. Put $S=e^{i\gamma}q_\beta(x-2st-b_\infty)$.
For each $2|s|<d<2$ and $I_d(t)=[-dt,dt]$,
\[
 \|u(t)-S(t)\|_{H^1(I_d(t))}\lesssim_{a,d}\varepsilon t^{-1+\nu}.
\]
In particular the field converges uniformly there, and the derivative
and the squared modulus converge in $L^2(I_d(t))$. The starting time
may depend on $z_0$.
\end{theorem}

\lead{Separating the two directions of propagation.}
In \eqref{eq:hkfields} the flux in the equation for $h$ contains
a quadratic derivative. Factoring this flux suggests a new momentum,
\[
 2k+Ph=(2+h^2/2)k+hh_x/2=(2+h^2/2)v,\qquad
 v=k+\frac{h h_x}{4+h^2}.
\]
In $(h,v)$ the nonlinearities start at cubic order. The linear part
of \eqref{ham:eq} is
\[
 h_t=-2v_x,\qquad v_t=-2(1-\dx^2/4)h_x .
\]
We use $\widehat f(\xi)=(2\pi)^{-1/2}\int e^{-ix\xi}f(x)\,dx$,
$D_x=-i\dx$ and $\br{\xi}=(1+\xi^2)^{1/2}$. Taking the positive
square root of $1-\dx^2/4$ diagonalizes the system,
\[
 j(\xi)=\sqrt{1+\xi^2/4},\qquad J=j(D_x),\qquad
 F_\s=\tfrac12(v+\s Jh),\qquad \omega_\s(\xi)=2\s\xi j(\xi).
\]
For the linear evolution $a_\s(t,\xi)=e^{it\omega_\s(\xi)}
\widehat F_\s(t,\xi)$ is constant in $t$. In the nonlinear
evolution the resonant term in \eqref{di:ode} is
$-i\s\sg(\xi)|a_\s|^2a_\s/t$. It changes the phase at a logarithmic
rate. With outgoing amplitudes $\A_\s$ we thus compare $F_\s$
to the real waves $B_\s$ given by
\begin{equation}\label{def:B}
 \widehat B_\s(t,\xi)=
 \A_\s(\xi)\exp\!\left[-it\omega_\s(\xi)
 -i\s\sg(\xi)|\A_\s(\xi)|^2\log(6t|\xi|^3)\right]\quad(\xi\ne0).
\end{equation}
The factor $6$ fixes the convention for the trace at zero in
Theorem~\ref{th:sound}. The value assigned to $\widehat B_\s(t,0)$
plays no role in Fourier inversion.

Write $p=|\xi|$, $\lambda=\min(p,1)$ and $\Lambda=t\lambda^3$.
We measure the error after removing the linear oscillation. To
pass from a pointwise estimate to $H^1$ we need a weight whose
reciprocal belongs to $L^2(\br p^2\,dp)$. We use
\begin{equation}\label{def:error}
 E_\s(t,\xi)=e^{it\omega_\s(\xi)}(\widehat F_\s-\widehat B_\s)(t,\xi),
 \qquad
 \mathfrak w(t,p)=\br p^{8/5}+\min(p^{10},t^{1/20}).
\end{equation}
Then $\|F_\s-B_\s\|_{H^1}=\|\br{\xi}E_\s\|_2$. For
$p\le t^{1/200}$ the weight is comparable to $\br p^{10}$.
For larger $p$ the first term suffices since
$\int_1^\infty p^{2-16/5}\,dp<\infty$.

\begin{theorem}[Global modified scattering]\label{th:scattering}
Under the hypotheses of Theorem~\ref{th:core} there are unique outgoing
profiles on $\R\setminus\{0\}$, locally H\"older on each open half-axis,
with $\A_\s(-\xi)=\overline{\A_\s(\xi)}$ and
\[
 \|\br{\xi}^{10}\A_\s\|_\infty+\|\br{\xi}^{20}\A_\s\|_2\lesssim\varepsilon .
\]
For $t\ge1$,
\begin{equation}\label{di:target}
 \sum_{\s=\pm1}\|F_\s(t)-B_\s(t)\|_{H^1}
 \lesssim\varepsilon^3 t^{-1/6}.
\end{equation}
More precisely, for $\alpha=1/4-\nu$ with $\nu=C\varepsilon^2<1/1000$
and for all $t\ge1$, $p>0$,
\begin{equation}\label{intro:uniform}
 \mathfrak w(t,p)|E_\s(t,\xi)|\lesssim\varepsilon^3
 \begin{cases}
  1+|\log(tp^3)|,&0<tp^3<1,\\
  \Lambda^{-\alpha},&tp^3\ge1 .
 \end{cases}
\end{equation}
\end{theorem}

The width of the transition determines the power in \eqref{di:target}.
Indeed, with $r=t^{1/3}p$, \eqref{intro:uniform} gives
\[
 \int_{|\xi|\le1}|E_\s(t,\xi)|^2\,d\xi
 \lesssim\varepsilon^6 t^{-1/3}
 \left(\int_0^1(1+|\log r|)^2\,dr+\int_1^\infty r^{-6\alpha}\,dr\right).
\]
Here $6\alpha>1$. For $|\xi|>1$ the squared $H^1$ error is
$O(\varepsilon^6t^{-2\alpha})$. Taking square roots gives
$t^{-1/6}$. Theorem~\ref{th:transition} identifies its coefficient.

The exterior power in \eqref{intro:uniform} has a sharp limiting
exponent as $\varepsilon\to0$. For any fixed $0<p\le1/4$,
Proposition~\ref{prop:exterior-sharp} constructs prepared solutions
with $m_+=m_-=0$ and $\varepsilon\asymp T^{-2}$ for which
\[
 \big|\,|a_+(T,p)|-|\A_+(p)|\,\big|
     \gtrsim_p \varepsilon^3(Tp^3)^{-1/4}\qquad(T\to\infty).
\]
Thus no fixed exponent larger than $1/4$ is possible with the
uniform cubic prefactor, even allowing a free comparison phase.
The data depend on $T$. Removing the loss $\nu$ in the upper
bound remains open.

\subsection{Sound rays and the scattering error}
\begin{figure}[!htb]
\centering
\includegraphics[width=\linewidth]{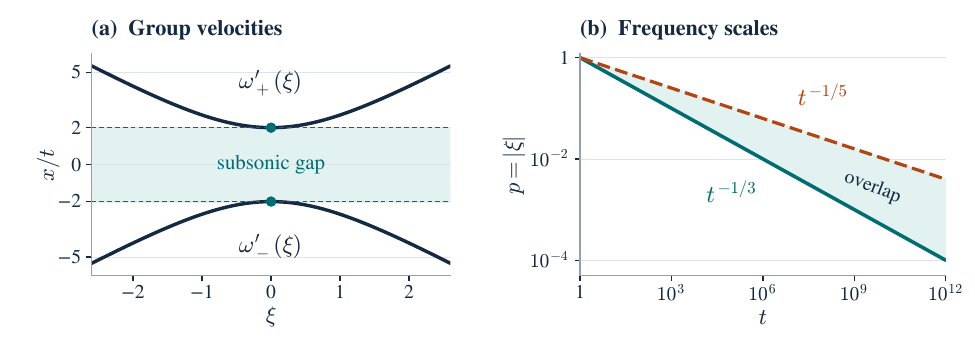}
\caption{\small The two scales in Theorems~\ref{th:scattering}
and~\ref{th:sound}. (a) The velocity gap accounts for the
plateau in Figure~\ref{fig:shelf}. (b) The two boundaries are
$tp^3=1$ and $tp^5=1$. Matching in \eqref{c:overlap} takes place
between them, with $tp^3\to\infty$ and $tp^5\to0$. At the upper
boundary the quintic term changes the third harmonic's phase
by order one.}
\label{fig:scales}
\end{figure}

Why does the approximation change at $tp^3=1$?
The group velocities miss the open interval $(-2,2)$ and reach
its endpoints at $\xi=0$ (Figure~\ref{fig:scales}). Near zero,
\[
 \omega_+(p)=2p+\tfrac14p^3-\tfrac1{64}p^5+O(p^7).
\]
At $x=2t$ the linear term cancels in $xp-t\omega_+(p)$.
To normalize the cubic term at either ray, put
\[
 L_0=(3t/4)^{1/3},\qquad x_\s(y)=\s(2t-L_0 y),\qquad
 \xi=\s K/L_0 .
\]
Then $y>0$ points into the cone and, for $|K|/L_0$ small,
\[
 x_\s(y)\xi-t\omega_\s(\xi)
 =-yK-K^3/3+O(t^{-2/3}|K|^5).
\]
The remainder becomes of order one at $p\sim t^{-1/5}$.
Between these two scales we can match the oscillatory tail of
the sound profile to the exterior wave.

The cubic nonlinearity survives on the sound scale. The limiting
equation \eqref{c:weight-ode} is the Fourier form of Painlev\'e II.
The conserved mass fixes the total integral of the profile. For small real $m$ let $Q_m$
be the real solution of
\[
 Q_m''=yQ_m+2Q_m^3,\qquad Q_m(y)/\Ai(y)\longrightarrow\tanh m
       \quad(y\to+\infty).
\]
We use $Q_0=0$. To state the one-sided trace of the exterior
amplitude we also need the modulus and phase from the
Painlev\'e connection formula. Put
\[
 n_m=\pi^{-1}\log\cosh m,\qquad
 C_m=\sg(m)\sqrt{n_m}\frac{\Gamma(1+in_m)}{|\Gamma(1+in_m)|}
\]
with $C_m=0$ for $m=0$. Here and in the coefficient below, $\Gamma$ denotes
Euler's gamma function. We write $\Gamma(c)$ for the phase shelf
in the velocity variable $c=x/t$.

Since $e^{-ix_\s(y)\xi}=e^{-2itK/L_0}e^{iyK}$,
the Fourier transform in $y$ is evaluated at $-K$.
Removing the cubic oscillation leads us to compare
\[
 A_{\s,t}(K)=a_\s(t,\s K/L_0),\qquad
 R_m(K)=e^{iK^3/3}\widehat Q_m(-K).
\]
The transform of $Q_m$ is initially distributional.
Equation \eqref{c:weight-ode} gives $R_m$ a locally absolutely
continuous representative. Its value at zero is $m/\sqrt{2\pi}$.

\lead{Notation for the profiles.}
The two operations on $a_\s$ in the following table take different
limits. The outgoing profile keeps $\xi\ne0$ fixed and removes a
logarithmic phase. The sound profile keeps $K=\s L_0\xi$ fixed.
\begin{center}
\begin{tabularx}{\linewidth}{@{}lX@{}}
\toprule
Symbol & Meaning\\
\midrule
$a,\ R(t,x)$ & $\cos\beta$ and the real core in \eqref{chart}\\
$a_\s(t,\xi)$ & Fourier profile $e^{it\omega_\s(\xi)}\widehat F_\s(t,\xi)$\\
$\A_\s(\xi)$ & Outgoing amplitude in \eqref{def:B}, including its constant phase\\
$A_{\s,t}(K)$ & The same time-dependent profile $a_\s$ at $\xi=\s K/L_0$\\
$R_m(K)$ & Rescaled limiting profile for signed mass $m$\\
\bottomrule
\end{tabularx}
\end{center}

\begin{theorem}[The two sound rays]\label{th:sound}
Under the hypotheses of Theorem~\ref{th:core}, let $\nu$ be as
in Theorem~\ref{th:scattering}. For each branch $\s$ and $t\ge1$,
\[
 \|\partial_K A_{\s,t}-R_{m_\s}'\|_{L^2(\R_K)}
 \lesssim \varepsilon t^{-1/6+\nu}+\varepsilon^3t^{-1/15}.
\]
The coefficient of the derivative error is given by
\[
 \lim_{t\to\infty}t^{1/15}\|\partial_K A_{\s,t}-R_{m_\s}'\|_2
 = (4/3)^{1/15}
   \big[12 n_{m_\s}^3(5/243)^{1/5}
               \Gamma(4/5)\cos(\pi/10)\big]^{1/2}.
\]
Moreover $A_{\s,t}\to R_{m_\s}$ locally uniformly in $K$ and
\[
 \lim_{t\to\infty}t^{-1/6}\|\partial_\xi a_\s(t)\|_2
     =2(3/4)^{1/6}\|Q_{m_\s}^3\|_2 .
\]
There is an absolute $c>0$ such that for
$f\in\{F_\s,k,\s h,v\}$, uniformly on $-cL_0^2\le y\le 2t/L_0$,
\[
 L_0 f(t,x_\s(y))=Q_{m_\s}(y)+O(\varepsilon t^{-1/15}).
\]
On $|y|\le L_0^{2/3}$ within this range, the error is
$O(\varepsilon t^{-1/6+\nu})$ for every mass. On bounded $y$
intervals the real phase satisfies
\[
 \phi(t,x_\s(y))=\gamma+
 \frac1{2L_0}\left(\s Q_{m_\s}(y)+\int_y^\infty Q_{m_\s}(r)^2\,dr\right)
 +O(\varepsilon t^{-1/2+\nu}).
\]
The exterior profile satisfies
\[
 \A_\s(\s p)=C_{m_\s}
   +O\!\left(\varepsilon p^{1/2-5\nu}
                      (1+\varepsilon^2|\log p|)\right)
\]
as $p\downarrow0$. On rays $x=\s t\omega_+'(p)$ the oscillatory
formula \eqref{c:stationary} agrees with the sound profile in the
overlap $tp^3\to\infty$, $tp^5\to0$, in the sense of \eqref{c:overlap}.

If $m_\s=0$, even when $m_{-\s}\ne0$, one has
\begin{align*}
 \|\partial_\xi a_\s(t)\|_2+t^{1/2}\|F_\s(t)\|_\infty
          &\lesssim\varepsilon t^\nu,\\
 |\A_\s(\pm p)|&\lesssim\varepsilon\sqrt p\quad(0<p\le1).
\end{align*}
Here $R_{m_\s}=0$ and the first bound yields
$\|\partial_K A_{\s,t}\|_2=L_0^{-1/2}\|\partial_\xi a_\s(t)\|_2
\lesssim\varepsilon t^{-1/6+\nu}$. The same rate for the
rescaled fields holds on the full interval
$-cL_0^2\le y\le2t/L_0$.
\end{theorem}

\begin{figure}[!htb]
\centering
\includegraphics[width=\linewidth]{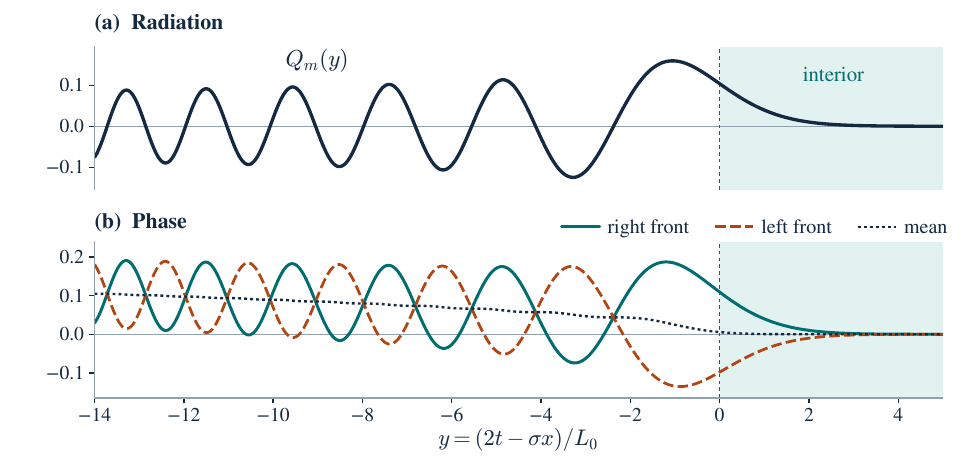}
\caption{\small The two sound rays (Theorem~\ref{th:sound}).
(a) The numerical Painlev\'e II profile $Q_m$ for $m=0.30$.
(b) With the same mass at both rays the leading profiles of
$2L_0(\phi(t,x_\s(y))-\gamma)$ have mean
$\int_y^\infty Q_m^2$ (dotted) and half-difference $Q_m$.
The shading marks the subsonic side of each ray.}
\label{fig:fronts}
\end{figure}

For equal masses, Figure~\ref{fig:fronts} separates the
two terms of the phase expansion. Their different symmetries
come from the local term $h/2$ and the primitive of $hk/2$
in \eqref{globalphase}.

The $t^{1/6}$ growth of the Fourier derivative occurs precisely
on branches with nonzero mass. The two traces of the outgoing
profile at zero need not agree. Removing only $\log t$ in
\eqref{def:B} generally precludes even a one-sided complex trace
when the branch mass is nonzero.

\lead{What remains after the logarithmic phase correction?}
Keep $K\ne0$ fixed, set $\xi=\s K/L_0$ and write $m=m_\s$,
$C_m^+=C_m$, $C_m^-=\overline{C_m}$. Since
$\s\sg(\xi)=\sg K$ and $6t|\xi|^3=8|K|^3$, Theorem~\ref{th:sound}
and \eqref{def:B} give
\begin{align*}
 e^{it\omega_\s(\xi)}\widehat F_\s(t,\xi)&\longrightarrow R_m(K),\\
 e^{it\omega_\s(\xi)}\widehat B_\s(t,\xi)&\longrightarrow
 C_m^{\sg K}\exp\!\big(-i\sg(K)n_m\log(8|K|^3)\big).
\end{align*}
Thus the limiting Fourier error on this scale is
\begin{equation}\label{def:defect}
 \mathcal D_m(K)=R_m(K)-
 C_m^{\sg K}\exp\!\big(-i\sg(K)n_m\log(8|K|^3)\big).
\end{equation}
The tail bound $\mathcal D_m(K)=O(|m|^3|K|^{-3})$ for $|K|\ge1$
allows us to add this correction on the entire frequency line,
\begin{equation}\label{def:corrected}
 \widehat B_\s^{\,\mathrm{tr}}(t,\xi)=\widehat B_\s(t,\xi)
   +e^{-it\omega_\s(\xi)}\mathcal D_{m_\s}(\s L_0\xi),\qquad \xi\ne0 .
\end{equation}

\Needspace{12\baselineskip}
\begin{theorem}[Leading error and transition correction]\label{th:transition}
Under the hypotheses of Theorem~\ref{th:core}, for each sign $\s$,
\begin{equation}\label{intro:exact}
 \lim_{t\to\infty}t^{1/6}\|F_\s(t)-B_\s(t)\|_{H^1}
     =(4/3)^{1/6}\|\mathcal D_{m_\s}\|_{L^2(\R)} .
\end{equation}
For small $|m|$ one has $\|\mathcal D_m\|_2\asymp |m|^3$.
The derivative part of the norm in \eqref{intro:exact} has zero limit
after multiplication by $t^{1/6}$. For $t\ge1$ and $\nu$ as in
Theorem~\ref{th:scattering},
\begin{equation}\label{intro:corrected}
 \sum_{\s=\pm1}\|F_\s(t)-B_\s^{\,\mathrm{tr}}(t)\|_{H^1}
   \lesssim \varepsilon^3 t^{-1/4+\nu}.
\end{equation}
If $m_\s=0$, even for $m_{-\s}\ne0$, then
\[
 \|F_\s(t)-B_\s(t)\|_{H^1}\lesssim \varepsilon^3 t^{-1/4+\nu}.
\]
\end{theorem}

In particular \eqref{di:target} has the optimal time power if at least
one mass is nonzero. The correction vanishes on a zero-mass branch.
The optimal power in the corrected bound \eqref{intro:corrected}
remains open. The lower bound of Proposition~\ref{prop:exterior-sharp}
applies on an interval of width comparable to $T^{-1/2}$ at fixed
$p$. Its $L^2$ contribution gains another factor $T^{-1/4}$ over
the pointwise bound. The quantitative limit \eqref{c:strong-error} gives an error
$O(\varepsilon^3 t^{-1/12+\nu})$ in the rescaled norm in
\eqref{intro:exact}.

\begin{figure}[!htb]
\centering
\includegraphics[width=\linewidth]{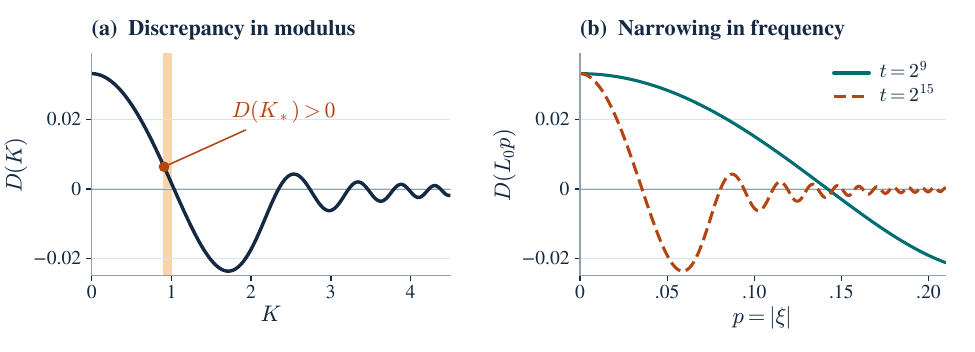}
\caption{\small The signed modulus difference
(Proposition~\ref{prop:best-phase}).
(a) The cubic coefficient $D(K)=\lim_{m\to0}M_m(K)/|m|^3$
in \eqref{d} is positive on the shaded band $K_*\le K\le1$,
$K_*=(3/4)^{1/3}$. (b) Increasing $t$ by a factor of $64$
divides the width by $4$ and the $L^2(0,\infty;dp)$ norm by $2$.}
\label{fig:modulus}
\end{figure}

\lead{Accuracy at the transition.}
For $K=\s L_0\xi\ne0$, $p=|\xi|$ and $m=m_\s$,
Proposition~\ref{prop:point-transition} gives the additional bound
\[
 |E_\s(t,\xi)-\mathcal D_m(K)|
 \lesssim \varepsilon^3
    \min\big(p^{3/8-3\nu/2},t^{-1/12+\nu/3}\big).
\]
In particular the error is $O_{K_0}(\varepsilon^3t^{-1/8+\nu/2})$
uniformly on $0<|K|\le K_0$. A free phase removes exactly the
angular discrepancy, since
\[
 \inf_{\vartheta\in\R}|z-e^{i\vartheta}w|
 =\big|\,|z|-|w|\,\big|,\qquad z,w\in\mathbb C .
\]
On the sound scale the signed difference of the moduli tends to
$M_m(K)=|R_m(K)|-\sqrt{n_m}$ (Figure~\ref{fig:modulus}).
The optimal pointwise error thus tends to $|M_m(K)|$.
For real measurable phases depending on frequency and time,
Proposition~\ref{prop:best-phase} gives
\[
 \lim_{t\to\infty} t^{1/6}\inf_\vartheta
 \big\|\br{\xi}\big(a_\s(t,\xi)-e^{i\vartheta(\xi)}\A_\s(\xi)\big)\big\|_2
   =(4/3)^{1/6}\|M_m\|_2\asymp |m|^3 .
\]
The factor on the right comes directly from dilation,
\[
 \|M_m(\s L_0\,\cdot)\|_{L^2(d\xi)}
 =L_0^{-1/2}\|M_m\|_{L^2(dK)}
 =(4/3)^{1/6}t^{-1/6}\|M_m\|_{L^2(dK)} .
\]
Figure~\ref{fig:modulus} shows this dilation for the cubic
coefficient of $M_m$.

For small nonzero $m$, the signed difference is positive throughout
$1\le tp^3\le4/3$ in the limit at fixed $K$. Further out it
changes sign infinitely often. The fixed-mass asymptotic
\eqref{trans:finite-modulus} contains a logarithmic phase which is
lost on first taking the cubic coefficient at $m=0$.
Corollary~\ref{cor:moving} transfers these sign changes and the
mean square discrepancy to moving intervals of the evolution.
For the joint limit $t\to\infty$, $m\to0$ in \eqref{trans:simult}
we assume $0<\varepsilon\le C|m|$. Otherwise division by $|m|^3$
leaves the factor $(\varepsilon/|m|)^3$ in the time error.
\FloatBarrier
\subsection{Physical reconstruction}
The velocity bound in \eqref{center:claim}
is not integrable in time. To locate the center directly we use
\[
 D(t,x)=\log\frac{R(t,x)-r_-(t,x)}{r_+(t,x)-R(t,x)} .
\]
It vanishes at $x=z(t)$ and equals $2a(x-z(t))$ for a pure soliton.
We take the spatial limits at time zero and the temporal limits
along the trajectory,
\begin{align*}
 b_\pm&=\lim_{x\to\pm\infty}\left(x-\frac{D(0,x)}{2a}\right),\\
 b_{\rm in}&=\lim_{t\to-\infty}(z(t)-2st),\qquad
 b_{\rm out}=\lim_{t\to+\infty}(z(t)-2st)=b_\infty .
\end{align*}
\phantomsection\label{intro:J}To see why the radiation densities
enter, recall from \eqref{globalphase} that
\[
 2\dx(\phi-h/2)=hk,\qquad h=J^{-1}(F_+-F_-),\qquad
 k=F_++F_--\frac{hh_x}{4+h^2}.
\]
The two branches separate in velocity. By Lemma~\ref{lem:measure},
the same-branch products contribute $\s|\A_\s|^2/j$ to the
primitive of $hk$ at velocities $\omega_\s'(\xi)\le x/t$.
For the position, \eqref{phys:shift} replaces
the signed weight $\s/j$ by $1/[j(j-\s s)]$. Integrating over
all velocities gives the two quantities
\[
 J_\s=\int_\R\frac{|\A_\s(\xi)|^2}{j(\xi)(j(\xi)-\s s)}\,d\xi .
\]
The densities follow from real conserved integrals or from the
linear system of Section~\ref{rad:volterra}. For $p>0$ set
\[
 l=ip/2,\quad \lambda=\s j(p),\quad
 H_\lambda=(k_0+\lambda h_0)/2,\quad d=lh_0^2/8 .
\]
With $(U,V)(-\infty)=(1,0)$ solve
\[
 U'=dU-(H_\lambda+d)V,\qquad V'=(-H_\lambda+d)U-(2l+d)V .
\]
Here the prime denotes differentiation in $x$. Write
$U_{\s,\infty}(l)=\lim_{x\to+\infty}U(x)$.

\begin{theorem}[Radiation densities, displacement and phase shelf]\label{th:physical}
Under the hypotheses of Theorem~\ref{th:core}, the limits defining
$b_\pm$ and $U_{\s,\infty}$ exist. The outgoing densities satisfy
\[
 |\A_\s(\pm p)|^2=\pi^{-1}\log|U_{\s,\infty}(ip/2)|,\qquad p>0 .
\]
They extend smoothly and evenly through zero with value $n_{m_\s}$.
The limits of $z(t)-2st$ at $t\to-\infty$ and $t\to+\infty$ are
$b_{\rm in}$ and $b_{\rm out}=b_\infty$, respectively, with
\begin{equation}\label{intro:shift}
 \begin{aligned}
 b_{\rm out}&=b_- -J_-/4=b_++J_+/4,\\
 b_{\rm in}&=b_- -J_+/4=b_++J_-/4,\\
 b_{\rm out}-b_{\rm in}&=(J_+-J_-)/4 .
 \end{aligned}
\end{equation}
The limiting phase and position coordinates are
\begin{align*}
 \Gamma(c)&=\phi_-+\tfrac12\sum_{\s=\pm1}\s
 \int_{\omega_\s'(\xi)\le c} \frac{|\A_\s(\xi)|^2}{j(\xi)}\,d\xi ,\\
 \B(c)&=b_--\tfrac14\sum_{\s=\pm1}
 \int_{\omega_\s'(\xi)\le c}
 \frac{|\A_\s(\xi)|^2}{j(\xi)(j(\xi)-\s s)}\,d\xi .
\end{align*}
Both functions are continuous on $\R$ and constant on $[-2,2]$, where
$\Gamma(c)=\gamma$ and $\B(c)=b_{\rm out}$. In particular,
$\gamma-\phi_\s=-\tfrac12\int_\R|\A_\s(\xi)|^2/j(\xi)\,d\xi$.
Uniformly in $x$ for $t\ge1$,
\[
 |\phi(t,x)-\Gamma(x/t)|+
 \left|D(t,x)/(2a)-x+2st+\B(x/t)\right|
 \lesssim_a\varepsilon t^{-1/3}.
\]
The exponent is sharp for each coordinate if at least one $m_\s$ is
nonzero. If both vanish, the uniform rate improves to
$O_a(\varepsilon t^{-1/2+\nu})$ by Corollary~\ref{rate:zero}.
As $t\to+\infty$,
\[
 u(t,x)=e^{i\Gamma(x/t)}q_\beta(x-2st-b_\infty)+O_{L^\infty_x}(\varepsilon t^{-1/3}) .
\]
The same improvement holds here when both masses vanish.
The whole-line $L^2$ expansions \eqref{phys:ux} and \eqref{phys:density}
recover the derivative and squared modulus. With the original waves
$B_\s$ the sum of their $L^2_x$ errors is bounded by
\[
 C_a\left[\varepsilon t^{-1+\nu}
 +\varepsilon^2 t^{-1/2}\big(t^\nu+\sqrt{\log(2t)}\big)\right]
\]
for all sufficiently large $t$, as proved in \eqref{rate:energy}.
The field difference on the velocity line satisfies
\[
 u(t,tc)-q_{\beta_0}(tc-2st-b_\infty)
 \longrightarrow H_{\rm sh}(c)\qquad\text{in } L^2(dc),
\]
where, for $\ell=\sg(c-2s)$ and $c\ne2s$,
\[
 H_{\rm sh}(c)=(\ell a+is)
         \big(e^{i\Gamma(c)}-e^{i\phi_\ell}\big).
\]
The convergence rate is given in \eqref{rate:L2field}.
The limiting norm is positive whenever at least one initial
factor is nonzero.
\end{theorem}

The spatial intercepts give $J_++J_-=4(b_--b_+)$, whereas the
net shift depends on $J_+-J_-$. The shift $b_{\rm out}-z_0$ also
has a linear term in general (Section~\ref{phys:initial-center}).

\begin{figure}[!htb]
\centering
\includegraphics[width=\linewidth]{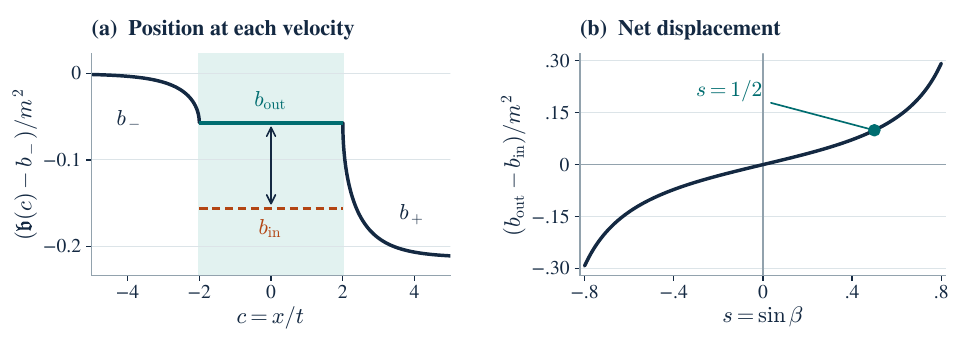}
\caption{\small Equal densities and the net displacement
(Theorem~\ref{th:physical}). Both panels show limits as $m\to0$.
(a) At $s=1/2$ each intercept is measured from $b_-$ in units
of $m^2$. The plateau gives $b_{\rm out}$, and the arrow measures
the shift from $b_{\rm in}$. (b) The scaled shift as a function
of $s$. The dot corresponds to (a).}
\label{fig:shift}
\end{figure}

\lead{Equal radiation densities.}
Return to the example in Figure~\ref{fig:shelf}. For
$g_{+,0}=g_{-,0}=(2m/\pi)\sech(2x)$ we have $\beta=\beta_0$ and
$\phi_\pm=0$. The \hyperref[rad:sech]{explicit calculation}
in Section~\ref{rad:volterra} gives
\[
 |\A_\pm(p)|^2=\frac{1}{2\pi}
 \log\!\left(1+\sinh^2(m)\sech^2(\pi p/4)\right).
\]
Thus $\Gamma$ is even. By \eqref{intro:shift} and dominated convergence,
\[
 \lim_{m\to0}\frac{b_{\rm out}-b_{\rm in}}{m^2}
 =\frac{s}{4\pi}\int_\R\frac{\sech^2(\pi p/4)}
                              {j(p)(j(p)^2-s^2)}\,dp .
\]
The shift vanishes for a black soliton and has the sign of $s$
for a grey soliton (Figure~\ref{fig:shift}).
\phantomsection\label{intro:edge}
\lead{The edge of the phase shelf.}
Why must we differentiate $u$ before replacing its phase?
For $\delta>0$ small, $\omega_+'(p)=2+\delta$, $p>0$, gives
$p=2\sqrt{\delta/3}+O(\delta^{3/2})$. At the right edge we add
$[-p,p]$ and at the left edge we remove it from the negatively
signed integral. For both signs,
\[
 \Gamma\big(\s(2+\delta)\big)-\gamma
 =\int_0^p\frac{|\A_\s(\xi)|^2}{j(\xi)}\,d\xi
 =2n_{m_\s}\sqrt{\delta/3}+O_{\rm data}(\delta^{3/2}).
\]
We used smoothness and evenness of the density. Differentiating
the exact integral with $\omega_+''(p)=3p/2+O(p^3)$ gives
\[
 \Gamma'\big(\s(2+\delta)\big)
 =\frac{\s n_{m_\s}}{\sqrt{3\delta}}+O_{\rm data}(\sqrt\delta).
\]
Its square fails to be locally integrable if $m_\s\ne0$. In
\eqref{phys:ux} we differentiate the actual field before replacing
the phase. Equations \eqref{rate:front0}--\eqref{rate:front1}
resolve the two edges on bounded sound coordinates with errors
$O_{a,Y}(\varepsilon^2t^{-1/6+\nu})$ and
$O_{a,Y}(\varepsilon t^{-1/6+\nu})$, respectively, after scaling by $L_0$.
At a front with $m_\s=0$ the first error improves to
$O_{a,Y}(\varepsilon^2t^{-1/3+2\nu})$ regardless of the other mass.

\FloatBarrier
\subsection{Roadmap of the proof}
The proof divides after Theorem~\ref{th:scattering}. For the
core, the limiting shelf and the net displacement, one can go
directly from Section~\ref{sec:scattering} to Section~\ref{sec:physical}.
By Lemma~\ref{lem:measure} the limiting quadratic integrals depend
only on the squared moduli of the outgoing profiles.
For the leading scattering error we need the complex traces at
zero. Sections~\ref{sec:inner} and~\ref{sec:match} determine them
and also supply the profiles needed for sharp rates at the sound
rays in Section~\ref{sec:physical}.

\begin{center}
\small
\renewcommand{\arraystretch}{1.16}
\setlength{\tabcolsep}{6pt}
\begin{tabularx}{\linewidth}{@{}l>{\raggedright\arraybackslash}X>{\raggedright\arraybackslash}X@{}}
\toprule
Theorem & Main inputs & Where the estimates are combined\\
\midrule
\hyperref[th:core]{\ref*{th:core} Core} &
Reconstruction~\eqref{eq:coreformula},\newline scattering~\eqref{di:target} &
\hyperref[phys:cone]{Convergence in the cone}, p.~\pageref{phys:cone}\\[2pt]
\hyperref[th:scattering]{\ref*{th:scattering} Scattering} &
Weighted bound~\eqref{ma:two-result},\newline localization~\eqref{di:band} &
\hyperref[di:cauchy]{Cauchy estimate} and
\hyperref[di:matching]{outgoing profile}, pp.~\pageref{di:cauchy}--\pageref{di:matching}\\[2pt]
\hyperref[th:sound]{\ref*{th:sound} Sound rays} &
Profile comparison~\eqref{c:weight-limit},\newline third harmonic~\eqref{harm:pair} &
\hyperref[proof:sound]{Matching and phase}, p.~\pageref{proof:sound}.
Zero mass also uses~\eqref{rad:root}\\[2pt]
\hyperref[th:transition]{\ref*{th:transition} Leading error} &
Averaging~\eqref{di:average},\newline strong convergence~\eqref{c:strong-error} &
\hyperref[proof:transition]{Rescaling the error}, p.~\pageref{proof:transition}\\[2pt]
\hyperref[th:physical]{\ref*{th:physical} Reconstruction} &
Transport~\eqref{phys:measure},\newline density formula~\eqref{rad:log} &
\hyperref[rate:uniform]{Uniform rates}, p.~\pageref{rate:uniform}, and
\hyperref[rad:inout]{displacement}, p.~\pageref{rad:inout}\\
\bottomrule
\end{tabularx}
\end{center}

\lead{Removing the soliton and preparing the radiation.}
Section~\ref{sec:chart} derives the autonomous system \eqref{KB}
from \eqref{gp} and recovers the soliton position by transport.
The integrating factor that proves constancy of the angle also
determines the center through its median. Section~\ref{sec:sonic}
identifies the normalized integrating factor with the bound-state
density, gives a Volterra test at each spectral edge and derives
conservation laws for the factors $g_\pm$. The tests explain the
restriction on the data. If a positive zero-energy solution $b$ grows
linearly at one end, then $b'/b\sim 1/x$ there, which rules out
the weighted bound in \eqref{di:data}.

Proposition~\ref{prop:reg} uses the conserved integrals to
obtain uniform Sobolev bounds and persistence of Schwartz
regularity at each finite time. This completes the construction
for positive times in Theorem~\ref{th:core}. The exact momentum
change in Section~\ref{sec:reg} gives the cubic system \eqref{ham:eq}
used in the scattering argument.
For negative times we apply the same construction to $\bar u_0$
and conjugate the solution at time $-t$. Conjugating the data
changes the signs of $\beta_0,s,P_0$, interchanges $g_{+,0}$
and $g_{-,0}$ and leaves $W_0$ unchanged. We use this symmetry
again in \eqref{intro:shift}. For uniqueness take two solutions
$u_1,u_2$ in the stated class with the same data. On $[-T,T]$
their $L^\infty$ norms are bounded and $u_1-u_2$ belongs to $L^2$.
Unitarity and the pointwise Lipschitz bound for the cubic give
\[
 \|u_1(t)-u_2(t)\|_2
 \le C_T\left|\int_0^t\|u_1(r)-u_2(r)\|_2\,dr\right|.
\]
Gronwall's inequality gives uniqueness in both time directions.

\lead{One Fourier derivative and modified scattering.}
Section~\ref{sec:variation} constructs a commuting variation whose
primitives solve a homogeneous linear system. Each term controlling
the growth of their energy contains a product of two fields with
at least one derivative. For $X_\s=x-t\omega_\s'(D_x)$,
Proposition~\ref{prop:variation} and its refinement
\eqref{ma:two-result} in Proposition~\ref{prop:variation-low} give,
under the bootstrap bounds,
\[
 \left\|X_\s F_\s-\frac{\s t}{4}v(v+\s h)(v+2\s h)\right\|_{H^1}
 \lesssim \varepsilon(1+t)^{C\varepsilon^2}.
\]
Under the dispersive bounds the cubic term costs
$O(\varepsilon^3 t^{1/6})$ in $L^2$ for $t\ge1$, but its spatial
derivative costs $O(\varepsilon^3)$. This explains the different
growth allowed for $\partial_\xi a_\s$ and $\xi\partial_\xi a_\s$
in the Fourier bootstrap of Section~\ref{sec:disp}.

The two bounds determine where to start the evolution of each
frequency in Section~\ref{sec:disp}. At low frequencies,
\[
 |a_\s(t,\xi)-a_\s(t,0)|
 \le \sqrt p\,\|\partial_\xi a_\s(t)\|_2
 \lesssim \varepsilon (tp^3)^{1/6}
 \quad (t\ge1,\ p\le t^{-1/3}).
\]
At $p\ge t^{1/200}$ the improved estimate for $\xi\partial_\xi a_\s$
and the uniform Sobolev bound control the tail. Hence we propagate
the full supremum weight only for $t\ge\max(p^{-3},p^{200})$.
The weaker weight in \eqref{def:error} allows us to start at
$t=\max(1,p^{-3})$ for the global error.

The main difficulty in Section~\ref{sec:scattering} is that the four
stationary points on each common input branch approach one another
as $p\to0$. Their separation is of order $p$. After scaling by
$p$, the stationary width is $(tp^3)^{-1/2}$. Cauchy--Schwarz
gains the square root of this width. The resulting powers with
the global and localized derivative bounds are, respectively,
\[
 (tp^3)^{-1/4}(tp^3)^{1/6}=(tp^3)^{-1/12},\qquad
 (tp^3)^{-1/4}(tp^3)^\nu=(tp^3)^{-\alpha}.
\]
Only the latter gives $6\alpha>1$ as needed after
\eqref{intro:uniform}. To obtain it we split the cubic correction
in physical space at distance $tp^2$ from the sound rays. The
outer part is small in $L^2$. On the inner part we estimate one
spatial derivative before restricting to frequencies of size $p$.
The equal triple samples the profile at $\xi/3$. Before this input
enters the exterior we have $1\le tp^3<27$, so integrating
$C\varepsilon^3/t$ costs at most $C\varepsilon^3\log 27$.
The Cauchy estimate \eqref{di:cauchy} closes the bootstrap and
gives \eqref{intro:uniform}. Integrating this pointwise bound proves
\eqref{di:target} before any use of the Painlev\'e profile.

\lead{The sound rays and the transition correction.}
In Section~\ref{sec:inner}, Proposition~\ref{prop:front-weight}
compares the rescaled profile with $R_{m_\s}$ at $\xi=\s K/L_0$.
The limiting equation for $i\partial_K A_{\s,t}$ is the Fourier
form \eqref{c:weight-ode} of Painlev\'e II. The common zero mode
$A_{\s,t}(0)=R_{m_\s}(0)=m_\s/\sqrt{2\pi}$ fixes the comparison.
Appendix~\ref{sec:airy-integral} proves the total integral formula
of Baik, Buckingham, DiFranco and Its \cite{BBDI} used in this
selection, by the Airy resolvent method of Tracy and Widom \cite{TW}.
Integration from the common zero mode controls the difference in
physical space on dyadic intervals. The cubic error then contains
two small factors times the derivative error and can be absorbed.
On the opposite sound ray the factor $v+\s h$ vanishes to leading
order.

The mismatch of the exact and cubic dispersions has size
\[
 t^{-2/3}|K|^5\sim1\quad\Longleftrightarrow\quad
 |K|\sim t^{2/15}\quad\Longleftrightarrow\quad p\sim t^{-1/5}.
\]
To find the coefficient of the $t^{-1/15}$ derivative error in
Corollary~\ref{harm:sharp}, we apply stationary phase twice.
We reconstruct the outgoing field with the exact dispersion and
the limiting Fourier amplitude, then transform its cube back to
frequency space. The fundamental phases cancel, leaving a
discrepancy in the third harmonic. Its primitive is small, which
gives a stronger estimate at lower frequencies. On a zero-mass
branch the comparison profile vanishes and this discrepancy is absent.

After proving existence of the traces in \eqref{c:trace-exists},
we identify their complex values in Proposition~\ref{prop:front-trace}
by matching the oscillatory tail of the Painlev\'e profile to
the exterior wave, using the connection formula in \cite{DaiHu}.
Proposition~\ref{prop:front-phase} recovers the phase on the
sound rays in Theorem~\ref{th:sound}.

For Theorem~\ref{th:transition} we need convergence to the defect
in a weighted $L^2$ norm. We follow each frequency to a later time
and compare the changes of the two profiles. Averaging over output
frequencies in Lemma~\ref{le:average} exploits the motion of the
stationary points. The resulting bound \eqref{di:average} enters
Proposition~\ref{prop:corrected}. Changing variables from $\xi$ to
$K=\s L_0\xi$ in \eqref{c:strong-error} gives
\[
 \|F_\s-B_\s^{\,\mathrm{tr}}\|_{H^1}
 \lesssim L_0^{-1/2}\varepsilon^3t^{-1/12+\nu}
 \lesssim \varepsilon^3 t^{-1/4+\nu}.
\]
The stronger estimate for the complex error in
Section~\ref{tr:moduli} enters the energy reconstruction and
the sharpness argument on fixed frequency intervals.

\lead{Returning to the physical field.}
Proposition~\ref{prop:two} gives the limiting phase and position
coordinates. Proposition~\ref{phys:cone} then completes
Theorem~\ref{th:core}. Inside the sound cone the corrected weight
is coercive after spatial localization.
The velocity error in \eqref{center:claim} need not be absolutely
integrable on the strength of that estimate. Averaging the two
primitives along rays gives both the position estimate and the
decay needed for convergence in $H^1$ on a growing interval.
For the uniform estimates in Theorem~\ref{th:physical} we
transport the quadratic densities of both corrected coordinates
to the velocity line.
At either sound speed an interval of velocities of width $t^{-2/3}$
can carry mass of order $t^{-1/3}$. We compare the spatial and
frequency projections at this scale. The leading corrections there
use the central and inward estimates from Section~\ref{sec:inner}
and the uniform density estimate \eqref{rad:root}. For the energy
variables one spatial derivative on the Fourier error suppresses
the leading transition term. We change the phase on the actual
radiation using \eqref{rate:L2phase} before substituting the
linear waves.

The conserved masses at a continuum of real parameters give all
the moments of one measure on $[-1,1]$. Reflection of this measure
under time reversal exchanges the two outgoing densities and gives
the past intercept. In Section~\ref{rad:volterra} we recover both
densities directly from the initial data by analytic continuation
of a linear system in the spectral parameter. This argument
also gives the sharp square-root bound \eqref{rad:root} at zero
mass, completing Theorem~\ref{th:sound}.

\lead{Sharpness.}
Section~\ref{sec:transition} distinguishes the sharpness of a
stationary phase estimate on one annulus from that of an estimate
for solutions. A family of solutions depending on the observation
time rules out a uniform exterior power above $1/4$ with the cubic
prefactor. For a fixed solution with nonzero branch mass,
Proposition~\ref{prop:obstruction} gives a discrepancy in modulus
at entry. Proposition~\ref{prop:best-phase} computes the coefficient
of $t^{-1/6}$ after optimization over measurable phases.

\enlargethispage{.8\baselineskip}\begingroup\linespread{1}\small
\medskip
\noindent\textbf{Statement on the use of artificial intelligence.}
Over many years, the authors have investigated the formation of shelves
under perturbations of solitons in several dispersive Hamiltonian PDEs,
including the one-dimensional cubic Gross--Pitaevskii equation studied
here, through numerical simulations and stationary phase calculations
for simplified models. The second author has previously employed
distorted Fourier analysis in the study of one-dimensional Klein--Gordon
equations, and the authors jointly produced unpublished notes on a
direct scattering theory for Schr\"odinger operators with ``shelf
potentials,'' with the intention of applying this framework to the
linearization about dark solitons. In the course of the present
investigation, ChatGPT-6.3 Astra suggested the remarkable change of
variables~\eqref{chart} for this problem. This transformation removes
the soliton from the evolution equations for the radiation and thereby
permits the use of ordinary Fourier analysis. ChatGPT also assisted
in developing the technical arguments underlying the proofs of the
main theorems, revising the exposition, and preparing the figures.

\smallskip
\noindent\textbf{Acknowledgments.}
J.~Holmer was partially supported by NSF Grant DMS-2452781.
K.~Z.~Zhang acknowledges support from the Simons Foundation through
its Travel Support for Mathematicians (TSM) grant \mbox{SFI-MPS-TSM-00012207}.
\par\endgroup

\section{A nonlinear transformation removing the soliton}\label{sec:chart}

The first step in Theorem~\ref{th:core} is to separate the motion of
the soliton from the evolution of the radiation. At fixed angle our
transformation sends every translate of the soliton to $W=P=0$.
We must therefore retain one scalar, the center $z(t)$. We derive
its equation \eqref{eq:center} and the reconstruction formula
\eqref{eq:coreformula} from the same scalar Riccati equation.

\paragraph{The mKdV kink.}
Write $a=\cos\beta$, $s=\sin\beta$ and $T_\beta(x)=a\tanh(ax)$.
For $w=\mathcal M_a(v)=v_x+v^2-a^2$, Miura's identity
\cite{MiuraI} reads
\[
 w_t+w_{xxx}-6(w+a^2)w_x
 =(\partial_x+2v)(v_t+v_{xxx}-6v^2v_x).
\]
Thus for an mKdV solution $v$, the function $w(t,x-6a^2t)$
solves KdV. In particular $v(t,x)=T_\beta(x+2a^2t-b)$ solves
mKdV and maps to $w=0$ by $T_\beta'+T_\beta^2=a^2$.
Changing the sign of $v_x$ gives
$-T_\beta'+T_\beta^2-a^2=-2a^2\sech^2(ax)$.
This is the kink-to-soliton transformation used by Merle and Vega
\cite{MerleVega}, expressed in our normalization.
With our sign, differentiation in the translation
parameter gives
\[
 D\mathcal M_a(T_\beta)T_\beta'=(\partial_x+2T_\beta)T_\beta'=0 .
\]
Buckmaster and Koch \cite[Lemma~8 and Theorem~9]{BuckmasterKoch}
augment the Miura map near the kink by a scalar projection onto
this translation mode.

Related uses of B\"acklund transformations include the soliton
addition and removal maps of Koch and Tataru \cite{KochTataru}
for focusing NLS and mKdV, and the reduction of sine-Gordon kink
stability to decay near zero by Koch and Yu \cite{KochYu}.
For GP, the \href{https://www.waves.kit.edu/A12.php}{description of
Project A12 at KIT} proposes transferring stability of the constant
solution to dark solitons by a B\"acklund transformation.

Our map takes the GP field to two real fields evolving by
\eqref{KB}. The spatial analogue of Miura's map is
\[
 \mathcal M_a(R)=W+sP-P^2/4 .
\]
For $P=0$ this reduces to the kink transformation, but
\eqref{KB} then gives $P_t=-2W_x$, which need not vanish.

\subsection{Selecting the angle from the initial field}
Recall $q_\beta=T_\beta+i\sin\beta$. We fix $|\beta_0|<\pi/2$ and require
$u_0(\s\infty)=\s\cos\beta_0+i\sin\beta_0$ for $\s=\pm1$. A constant phase and a translation may
be restored afterwards. To change the angle from $\beta_0$ to
$\beta$ while preserving these endstates, the phase must approach
$\sigma(\beta_0-\beta)$ at $\sigma\infty$ on the branch near zero.
We subtract a smooth interpolation of these two limits so that
the remaining unknown lies in a Sobolev space. For this purpose
choose a smooth odd $\tau$ equal to $\operatorname{sgn}x$ outside
$[-1,1]$.

\begin{lemma}\label{lem:initialchart}
If $u_0=q_{\beta_0}+f$ with $\|f\|_{H^2}$ sufficiently small, there
is a locally unique pair $(\beta,\psi)$ near $(\beta_0,0)$ in
$\mathbb R\times H^3(\mathbb R;\mathbb R)$ such that
\begin{equation}\label{eq:phasefit}
 \phi_0=(\beta_0-\beta)\tau+\psi,\qquad
 \phi_0'+2\im(e^{-i\phi_0}u_0)-2\sin\beta=0 .
\end{equation}
Define
\[
 R_0=\re(e^{-i\phi_0}u_0),\qquad
 P_0=\phi_0',\qquad W_0=R_0'+|u_0|^2-1 .
\]
Then
\[
 |\beta-\beta_0|+\|\psi\|_{H^3}+\|R_0-T_\beta\|_{H^2}
   +\|P_0\|_{H^2}+\|W_0\|_{H^1}
 \lesssim_{\beta_0}\|f\|_{H^2}.
\]
If $f$ is Schwartz, then $\psi,R_0-T_\beta,P_0,W_0$ are Schwartz.
\end{lemma}

\begin{proof}
For $\phi_\sigma=\sigma(\beta_0-\beta)$ and $\sigma=\pm1$ we have
\begin{equation}\label{eq:fixedends}
 e^{i\phi_\sigma}(\sigma a+is)=\sigma\cos\beta_0+i\sin\beta_0 .
\end{equation}
Consequently the left side of the differential equation in
\eqref{eq:phasefit} defines a smooth map to real $H^2$. Indeed, with
$\psi=f=0$ the constant terms cancel on the two tails and all
$\beta$ derivatives decay exponentially there. The remaining terms
are smooth by the Sobolev algebra property.

Put $\rho=T_{\beta_0}'$. The derivative in $\psi$ at
the unperturbed data is $L=\partial_x-2T_{\beta_0}$. Since
$\rho'=-2T_{\beta_0}\rho$, the equation $L\psi=g$ becomes
$(\rho\psi)'=\rho g$. The kernel in $H^3$ is trivial, and the range
consists exactly of the $g\in H^2$ with $\int\rho g=0$. In fact
\[
 \psi(x)=
 \begin{cases}
  \rho(x)^{-1}\displaystyle\int_{-\infty}^x\rho(y)g(y)\,dy,&x\le0,\\[4pt]
  -\rho(x)^{-1}\displaystyle\int_x^\infty\rho(y)g(y)\,dy,&x\ge0 .
 \end{cases}
\]
The two expressions agree at zero under the range condition. The
ratios $\rho(y)/\rho(x)$ are bounded by
$4e^{-2\cos\beta_0|y-x|}$ on the respective integration regions.
This proves the $L^2$ bound, and the equation gives three derivatives.
The angle derivative is $-L\tau-2\cos\beta_0$. Its pairing with
$\rho$ equals $-2\cos\beta_0\int\rho\ne0$. The implicit function
theorem now applies. The stated bound follows by smooth dependence,
using $T_\beta'+T_\beta^2=a^2$. In particular
\[
 \beta-\beta_0=\frac{1}{2\cos^2\beta_0}
                 \int T_{\beta_0}'(x)\im f(x)\,dx+O_{\beta_0}(\|f\|_{H^2}^2).
\]

For Schwartz $f$, write the equation as $\psi'-c(x)\psi=G(x)$,
where $G$ is the negative residual at $\psi=0$ for the selected
$\beta$, and
\[
 c(x)=2\int_0^1\re\big(e^{-i((\beta_0-\beta)\tau(x)+r\psi(x))}
                          u_0(x)\big)\,dr .
\]
Here $G$ is Schwartz and $c(x)\to\pm2a$ as $x\to\pm\infty$.
Integrating from the corresponding infinity gives an
exponentially bounded kernel on each tail, so $\psi$ decays faster
than any power. Differentiation of the equation gives the same
decay for all derivatives. The remaining assertions follow by
\eqref{eq:fixedends}.
\end{proof}

At a fixed angle, the linearization about $q_\beta$ with field
variation $p+ir$ and phase variation $\varphi$ reads
\[
 r=\tfrac12(-\partial_x+2T_\beta)\varphi,\qquad
 \delta W-s\delta P=(\partial_x+2T_\beta)p+2sr.
\]
The operator on $p$ is precisely the linearized Miura map, and
the operator on $\varphi$ is half its adjoint. Thus the two
first-order operators in the factorization of
Kowalczyk and Martel \cite[Lemmas~3 and~5]{KM} appear on opposite
sides of the change of variables. In their spatial variable
$X=\sqrt{2}\,x$ and at speed $c=\sqrt{2}\,s$, their $S_c$ is
$(\partial_x+2T_\beta)/\sqrt{2}$.
Varying the angle supplies the missing range direction in the first
equation.

\lead{Determining the angle by shooting.}
For a trial angle $\beta$ near $\beta_0$, solve the phase equation
in \eqref{eq:phasefit} from the two ends with
\[
 \phi_L(-\infty)=\beta-\beta_0,\qquad
 \phi_R(+\infty)=\beta_0-\beta .
\]
Use the left solution up to $x=0$ and the right solution down to
$x=0$. Each solution depends smoothly on $\beta$ and $u_0$.
Indeed, after subtracting $(\beta_0-\beta)\tau$, the two half-line
integrals in the proof of Lemma~\ref{lem:initialchart} invert $L$
on the respective half-lines without a matching condition. Thus
the same implicit function argument applies with $\beta$ fixed.
We seek the zero of
$F(\beta)=\phi_L(0;\beta)-\phi_R(0;\beta)$.

At a matching angle define
\[
 B_*(0,x)=c_0\exp\left(-\int_0^x R_0(y)\,dy\right),\qquad
 c_0>0,\qquad \int_{\R}B_*(0,x)^2\,dx=1 .
\]
This normalization is possible since $R_0(\pm\infty)=\pm a$.
For $\chi=\partial_\beta\phi_L$ or $\partial_\beta\phi_R$,
differentiation gives $\chi_x-2R_0\chi=2a$. Hence
$(B_*^2\chi)_x=2aB_*^2$ at time zero. The boundary terms at
infinity vanish since $\chi$ is bounded. Integrating on the two
half-lines and subtracting the values of $\chi$ at zero yields
\[
 F'(\beta)=\frac{2a}{B_*(0,0)^2}>0 .
\]
For $u_0=q_{\beta_0}$ we have $B_*(0,0)^2=\tfrac12\cos\beta_0$,
so the derivative is $4$. The same weight $B_*^2$ will determine
the center.

\subsection{Derivation of the Kaup--Broer--Kupershmidt system}
The phase equation \eqref{eq:phasefit} expresses the imaginary
part of $e^{-i\phi_0}u_0$ in terms of $\phi_0'$. To propagate this
relation we combine it with the Miura expression $R_x+R^2$.
The two cancellations below explain the choices
\begin{equation}\label{chart}
 u=e^{i\phi}(R+iI),\qquad P=\phi_x,\qquad
 I=s-P/2,\qquad W=R_x+R^2+I^2-1 .
\end{equation}
We show directly from \eqref{gp} that the angle selected at time
zero stays fixed and that the radiation obeys the good
Kaup--Broer--Kupershmidt system
\begin{equation}\label{KB}
 W_t=\partial_x\big(P_{xx}/2-2(1+W)P\big),\qquad
 P_t=-\partial_x(2W+P^2).
\end{equation}
The phase and the core then evolve by
\begin{equation}\label{eq:charttime}
 \phi_t=-2W-P^2,\qquad R_t=\partial_x\big(P_x/2-(2s+P)R\big).
\end{equation}
For the remainder of this section and in Section~\ref{sec:sonic}
we work on finite intervals of smooth existence with Schwartz
radiation fields. We first
derive the equations on any interval where the decomposition
is available. We then use them in reverse to construct the GP
solution from the initial decomposition.

\lead{The phase equation and constancy of the angle.}
Allow $s=s(t)=\sin\beta(t)$ to vary for now, with
$R(t,\pm\infty)=\pm a(t)$ and $a(t)=\cos\beta(t)>0$.
Put $m=R+iI$ and $C=\phi_t+2W+P^2$. Since
$e^{-i\phi}u_x=m_x+iPm$ and $|m|^2-1=W-R_x$, the GP residual
in the rotated frame is
\begin{align*}
 \mathcal E
 &=e^{-i\phi}\big(iu_t+u_{xx}+2(1-|u|^2)u\big)\\
 &=im_t+m_{xx}+2iPm_x+iP_xm+(2R_x-C)m .
\end{align*}
In the real part use $I_t=s'-P_t/2$, $I_x=-P_x/2$ and
$W_x=R_{xx}+2RR_x-IP_x$. This gives
\begin{align*}
 \re\mathcal E
 &=-I_t+R_{xx}-2PI_x-IP_x+2RR_x-RC\\
 &=-s'+P_t/2+W_x+PP_x-RC
   =-s'+\tfrac12 C_x-RC ,
\end{align*}
where the last step uses $P_t=(\phi_t)_x$. The coefficient $1/2$
in $I=s-P/2$ makes $-I_t$ contribute $P_t/2$ and $-2PI_x$
contribute $PP_x$. Together with $W_x$ these terms give $C_x/2$.
Thus \eqref{gp} yields a first-order equation in $x$ with the
same integrating factor as in the shooting argument,
\begin{equation*}\tag{\theequation a}\label{eq:angleweight}
 \rho_*(t,x)=\exp\left(-2\int_0^x R(t,y)\,dy\right),\qquad
 (\rho_* C)_x=2s'(t)\rho_* .
\end{equation*}
The opposite signs of the two limits of $R$ imply exponential
decay of $\rho_*$ at both ends. The boundary terms vanish since
$W,P$ are bounded and
\[
 |\phi_t(t,x)-\phi_t(t,0)|\le |x|^{1/2}\|P_t(t)\|_2 .
\]
Integrating \eqref{eq:angleweight} over the line gives
$2s'(t)\int_{\R}\rho_*\,dx=0$. Positivity forces $s'=0$,
and hence $\beta'=0$. Now $\rho_* C$ is constant in space and
vanishes at infinity, so $C=0$. This proves
\[
 \phi_t=-2W-P^2,\qquad P_t=(\phi_t)_x=-(2W+P^2)_x .
\]

\lead{Transport of the core.}
In the imaginary part use $2(P+I)=2s+P$. Writing $v_{\rm c}=2s+P$,
we obtain
\begin{align*}
 \im\mathcal E
 &=R_t+I_{xx}+2PR_x+P_xR+2IR_x-IC\\
 &=R_t-P_{xx}/2+(v_{\rm c}R)_x-IC .
\end{align*}
Since $C=0$, this gives the equation for $R$ in
\eqref{eq:charttime}. With the material derivative
$\mathcal D=\partial_t+v_{\rm c}\partial_x$ it reads
\[
 \mathcal D R=P_{xx}/2-P_xR .
\]

\lead{The Miura cancellation.}
We compute the evolution of $R_x+R^2$ before adding $I^2$.
Since $[\mathcal D,\partial_x]=-P_x\partial_x$,
\begin{align*}
 \mathcal D R_x&=(\mathcal D R)_x-P_xR_x
          =P_{xxx}/2-RP_{xx}-2P_xR_x,\\
 \mathcal D(R^2)&=2R\mathcal D R=RP_{xx}-2P_xR^2 .
\end{align*}
This is the reason for combining $R_x$ with $R^2$ in $W$.
The terms $RP_{xx}$ cancel, leaving
\begin{equation*}\tag{\theequation b}\label{eq:miuratransport}
 \mathcal D(R_x+R^2)=P_{xxx}/2-2P_x(R_x+R^2).
\end{equation*}
For the remaining term, constancy of $s$ and the equation for $P$
give
\[
 \mathcal D I=-\tfrac12(P_t+v_{\rm c}P_x)
     =W_x+(P-v_{\rm c}/2)P_x=W_x-IP_x .
\]
Adding $2I\mathcal D I$ to \eqref{eq:miuratransport} and using
$1+W=R_x+R^2+I^2$ yields
\[
 \mathcal D W=P_{xxx}/2-2(1+W)P_x+2IW_x .
\]
Returning to $\partial_t$ removes the soliton speed, since
$2I-v_{\rm c}=(2s-P)-(2s+P)=-2P$. Thus
\[
 W_t=P_{xxx}/2-2(1+W)P_x-2PW_x
     =\partial_x\big(P_{xx}/2-2(1+W)P\big).
\]
This proves \eqref{KB} without dividing by $u$, including at a
black soliton zero.

\lead{Preservation of the spatial constraints.}
Conversely, fix $s$ at its initial value and solve \eqref{KB}
from $(W_0,P_0)$. Integrate \eqref{eq:charttime} from
$(\phi_0,R_0)$. Since $(\phi_x-P)_t=0$, we retain $\phi_x=P$,
and the decay of $\phi_t$ fixes the two phase limits.
It remains to propagate $R_x+R^2=1+W-(s-P/2)^2$.
We do this for a general parameter $\lambda$ so that the same
calculation applies at the two sound thresholds in
Section~\ref{sec:sonic}.

In the normalization of \eqref{KB} the scalar Lax pair of
Kaup \cite{Kaup1975} is
\[
 y_{xx}=\big(1+W-(\lambda-P/2)^2\big)y,\qquad
 y_t=P_x y/2-(2\lambda+P)y_x .
\]
See also \cite[p.~223]{KS}. Taking $r=y_x/y$ on a zero-free
interval gives, for any $\lambda\in[-1,1]$,
\begin{equation}\label{pair}
 \begin{aligned}
  r_x+r^2&=\mathcal V_\lambda
       :=1-\lambda^2+W+\lambda P-P^2/4,\\
  r_t&=\partial_x\big(P_x/2-(2\lambda+P)r\big).
 \end{aligned}
\end{equation}
At $\lambda=s$ the spatial equation is precisely the last identity
in \eqref{chart}. Writing $B=-2\lambda-P$, direct use of \eqref{KB}
gives
\[
 (\mathcal V_\lambda)_t=B(\mathcal V_\lambda)_x+
                 2B_x\mathcal V_\lambda-B_{xxx}/2 .
\]
By \eqref{eq:miuratransport} with $(R,s)$ replaced by $(r,\lambda)$,
the same equation holds for $r_x+r^2$ whenever
$r_t=(Br-B_x/2)_x$. Hence the residual
$L=r_x+r^2-\mathcal V_\lambda$ satisfies
\begin{equation}\label{eq:rictransport}
 L_t+(2\lambda+P)L_x=-2P_xL .
\end{equation}
In particular $L$ stays zero if initially zero. Taking $r=R$ and
$\lambda=s$ proves the remaining constraint in \eqref{chart}.
Both parts of $\mathcal E$ now vanish by \eqref{eq:charttime},
so the reconstructed field solves \eqref{gp}.
The time equations for $r$ are linear
transport equations with smooth bounded coefficients on finite time
intervals. Their characteristic curves move a bounded distance on
each such interval. Thus a Schwartz perturbation of constant end
values stays rapidly decreasing relative to these end values, as
follows also by differentiating along the characteristics.

\lead{The modified Jaulent--Miodek variables.}
To identify the spatial maps in \cite[Section~VI.4, pp.~80--81]{Manas},
write the two modified fields as $m=R+i(s-P/2)$ and $n=\bar m$.
The map to defocusing NLS and the two coefficients of the scalar
spectral problem are respectively
\begin{align*}
 m\exp\left(-2i\int^x\im m\,dy\right)&=e^{-2isx}u,\\
 w_1=m-n&=2is-iP,\\
 w_0=\tfrac12(m+n)_x+\tfrac14(m+n)^2
 &=R_x+R^2=1+W-(s-P/2)^2 .
\end{align*}
The first equality fixes the spatial integration constant. Putting
$\kappa=i(\lambda-s)$ gives $\kappa^2+\kappa w_1+w_0=\mathcal V_\lambda$.
For the NLS time normalization take $x=X+4st$ and
$p(t,X)=e^{-2isX-i(4s^2+2)t}u(t,x)$. Then
$ip_t+p_{XX}-2|p|^2p=0$.\footnote{For the time flow one can
compare with the two-component system on p.~80 of \cite{Manas}.
At $s=0$, \eqref{KB} and \eqref{eq:charttime} give
$i m_t=-\partial_x(m_x+2|m|^2-m^2)$. This agrees with multiplying
the two-component vector field there by $2i$ and taking $n=\bar m$.
The scalar equation printed below that system has an extra factor
of $i$ in the quadratic term relative to the second derivative.}
The boost serves only to compare the formulas, since for $s\ne0$
it changes the behavior at infinity.

The same Riccati constraint appears in Kaup--Boussinesq variables
in Pavlov \cite[(6.1), (6.6)--(6.7)]{Pavlov}. In his polynomial
identities take $z=x-4st$, $y=-2t$, $\upsilon=P-2s$, $\eta=1+W$,
$a_{\rm Pav}=2iR$ and $\varepsilon=i/2$. Then
$\eta=(\upsilon^2-a_{\rm Pav}^2)/4-\varepsilon\partial_z a_{\rm Pav}$
is exactly \eqref{chart}. For the full pair \eqref{pair} with a
free spectral parameter see Tsuchida \cite[(3.8)--(3.12)]{Tsuchida2011}.
In his (3.10) set $(q_{\rm T},r_{\rm T},u_{\rm T})=(-1-W+P^2/4,iP,r)$,
take $\zeta=i\lambda$ and multiply the time vector field by $i/2$.

\subsection{The two branches and the center}
When $W=P=0$, the constant solutions $\pm a$ of the spatial
equation at $\lambda=s$ determine the center of a kink by
\[
 \log\frac{T_\beta(x-b)+a}{a-T_\beta(x-b)}=2a(x-b).
\]
To recover the center in the presence of radiation we first
continue both constant solutions, then form the same ratio.

Fix $s$ with $|s|<1$. Suppose throughout the interval that
$\|W\|_{H^1}+\|P\|_{H^2}$ is small depending on $a$. The spatial
construction also applies at time zero under the Sobolev hypotheses
of Lemma~\ref{lem:initialchart} alone. For each
$\sigma=\pm1$ there is a solution $r_\sigma=\sigma a+w_\sigma$ of
\eqref{pair} at the \emph{same} value $\lambda=s$, with
\begin{equation}\label{eq:fixedbranch}
 w_\sigma=(\partial_x+2\sigma a)^{-1}
                 \big(W+sP-P^2/4-w_\sigma^2\big),\qquad
 \|w_\sigma\|_{H^2}\lesssim_a\|W\|_{H^1}+\|P\|_{H^2}.
\end{equation}
Indeed the inverse is convolution against
$\sigma{\bf1}_{\{\sigma x>0\}}e^{-2a|x|}$. Its bound from $H^1$ to
$H^2$ gives a contraction on a small ball and smooth dependence
on the data. This proves the spatial $H^2$ estimate also under the
Sobolev hypotheses of Lemma~\ref{lem:initialchart}. Decay at infinity
depends on the forcing. Indeed $2\sigma a+w_\sigma$ has sign $\sigma$
and modulus at least $a$, so variation of constants gives
\[
 |w_\sigma(x)|\le
 \int_{\sigma(x-y)>0} e^{-a|x-y|}\,|W+sP-P^2/4|(y)\,dy .
\]
For Schwartz forcing this proves rapid decay of $w_\sigma$.
Differentiating the spatial equation gives rapid decay of every
derivative. For general Sobolev data the decay can be algebraic.
For example, take $u_0(x)=\tanh x+\eta/(1+x^2)$ with $\eta$ small
and real. Then $\beta=\phi_0=0$ and $R_0=u_0$ by local uniqueness.
Since $r_{+,0}$ and $R_0$ solve the same Riccati equation,
\[
 (r_{+,0}-R_0)'=-(r_{+,0}+R_0)(r_{+,0}-R_0).
\]
Their sum tends to two at $+\infty$, so
$w_{+,0}=\eta/(1+x^2)+O(e^{-x})$ there.

For the smooth evolution, differentiate the spatial equation in
time and use the identity for $(\mathcal V_s)_t$ preceding
\eqref{eq:rictransport}. This gives
\[
 (\partial_x+2r_\sigma)
 \big[\partial_t r_\sigma-\partial_x(P_x/2-(2s+P)r_\sigma)\big]=0 .
\]
The bracket belongs to $L^2$ by smooth dependence in
\eqref{eq:fixedbranch}. Since $\sigma r_\sigma\ge a/2$, the
operator has trivial $L^2$ kernel, proving the time equation.

\lead{Eliminating the unknown core.}
Fix $t$. Once $s,W,P$ are given, we know $r_-$ and $r_+$ from
\eqref{eq:fixedbranch}. We call a solution $R$ with
$r_-<R<r_+$ a single core. The key point is that
all three solve the same Riccati equation,
\[
 \partial_x r_-+r_-^2=R_x+R^2=\partial_x r_++r_+^2
 =\mathcal V_s=a^2+W+sP-P^2/4 .
\]
For the initial field in Lemma~\ref{lem:initialchart} we have
$r_-<R<r_+$ at $x=0$ by smallness, hence everywhere by uniqueness
for this spatial equation.

Subtract the spatial equations in pairs. Since both gaps are
positive we may divide by them to obtain
\begin{align*}
 \partial_x\log(R-r_-)&=-\frac{R^2-r_-^2}{R-r_-}=-(R+r_-),\\
 \partial_x\log(r_+-R)&=-\frac{r_+^2-R^2}{r_+-R}=-(r_++R).
\end{align*}
The common term $-R$ drops out of the difference, giving
\[
 \partial_x\log\frac{R-r_-}{r_+-R}
 =-(R+r_-)+(r_++R)=r_+-r_- .
\]

To see how this ratio evolves, recall that $v_{\rm c}=2s+P$. Subtracting the
time equations in \eqref{pair} shows that each difference
$w=R-r_-$ or $w=r_+-R$ satisfies $w_t+\partial_x(v_{\rm c}w)=0$.
Along a characteristic this reads $(\partial_t+v_{\rm c}\partial_x)w=-P_xw$,
so positivity persists. Both logarithms have derivative $-P_x$
along the characteristic, and their difference is constant. Thus
\begin{equation}\label{D}
 D=\log\frac{R-r_-}{r_+-R},\qquad
 \dx D=r_+-r_-,\qquad \partial_t D=-(2s+P)\dx D .
\end{equation}
By \eqref{eq:fixedbranch}, $\dx D\ge a$ for small radiation.
Hence $D$ increases from $-\infty$ to $+\infty$. Its unique zero
$z(t)$ is where $R=(r_++r_-)/2$. Differentiating the zero condition
and using \eqref{D} gives
\begin{equation}\label{eq:center}
 D(t,z(t))=0,\qquad z'(t)=2s+P(t,z(t)).
\end{equation}

\lead{Recovering $R$ from the two branches and the center.}
Conversely, prescribe $z(0)=z_0$ and solve the scalar equation
for $z(t)$ in \eqref{eq:center}. The center fixes the constant of
integration in the spatial equation for $D$. Writing
$\Delta=r_+-r_-$, we obtain
\[
 D(0,x)=\int_{z_0}^x\Delta(0,y)\,dy,\qquad
 D(t,x)=\int_{z(t)}^x\Delta(t,y)\,dy .
\]
Indeed $\Delta_t=-\partial_x(v_{\rm c}\Delta)$ by \eqref{pair}, so the
lower endpoint terms cancel when we differentiate in time,
\[
 \partial_t D(t,x)=-v_{\rm c}(t,x)\Delta(t,x)
    +\big(v_{\rm c}(t,z(t))-z'(t)\big)\Delta(t,z(t))
    =-v_{\rm c}(t,x)\partial_x D(t,x).
\]
We can now solve the defining relation for $D$ algebraically.
Multiplying $e^D=(R-r_-)/(r_+-R)$ by $r_+-R$ and collecting the
terms in $R$ gives
\[
 e^D(r_+-R)=R-r_-,\qquad (1+e^D)R=r_-+e^D r_+ .
\]
Writing $e^D/(1+e^D)=(1+\tanh(D/2))/2$ gives
\begin{equation}\label{eq:coreformula}
 R=\frac{r_-+e^D r_+}{1+e^D}
  =r_-+\frac{e^D}{1+e^D}(r_+-r_-)
  =\frac{r_++r_-}{2}+\frac{r_+-r_-}{2}\tanh(D/2).
\end{equation}
For example, when $W=P=0$ we have $r_\pm=\pm a$ and
$z(t)=z_0+2st$. Thus $D=2a(x-z_0-2st)$ and we recover
$R=a\tanh(a(x-z_0-2st))$.

To verify the converse, put $\ell=e^D/(1+e^D)$, so that
$R=(1-\ell)r_-+\ell r_+$. Then $0<\ell<1$ and \eqref{D} gives
\[
 \ell_x=\ell(1-\ell)\Delta,\qquad \ell_t+v_{\rm c}\ell_x=0 .
\]
Using the two branch equations, we obtain
\begin{align*}
 R_x+R^2
 &= (1-\ell)(\partial_x r_-+r_-^2)+\ell(\partial_x r_++r_+^2)
       +\ell_x\Delta-\ell(1-\ell)\Delta^2=\mathcal V_s,\\
 R_t+\partial_x(v_{\rm c}R)
 &= P_{xx}/2+(\ell_t+v_{\rm c}\ell_x)\Delta=P_{xx}/2 .
\end{align*}
Thus $R$ solves both equations in \eqref{pair} at $\lambda=s$.
As $x$ runs from $-\infty$ to $+\infty$, $\ell$ increases from
zero to one, so $R(t,x)\to-a$ as $x\to-\infty$ and
$R(t,x)\to a$ as $x\to+\infty$.
This completes the reconstruction of a solution of \eqref{gp}
from the radiation and the initial center.

\lead{The center as a median.}
Given the core, we can recover its center directly from $R$.
At each time set
\[
 B_*(t,x)=c(t)\exp\left(-\int_0^x R(t,y)\,dy\right),\qquad
 c(t)>0,\qquad \int_{\R}B_*(t,x)^2\,dx=1 .
\]
We claim that the interpolation coefficient $\ell$ in
\eqref{eq:coreformula} is the cumulative mass of this density.
Indeed, writing $\ell=(R-r_-)/(r_+-r_-)$ gives
\[
 \ell_x=\frac{(R-r_-)(r_+-R)}{r_+-r_-}>0,\qquad
 \partial_x\log\ell_x=-(R+r_-)-(r_++R)+(r_++r_-)=-2R .
\]
Here we used $(v-w)_x=-(v+w)(v-w)$ for each pair of Riccati
solutions at $s$. Since $D$ increases from $-\infty$ to $+\infty$,
$\ell$ increases from zero to one. Thus $\ell_x=B_*^2$ by
normalization, and
\begin{equation*}\tag{\theequation a}\label{eq:coremass}
 \ell(t,x)=\int_{-\infty}^x B_*(t,y)^2\,dy,\qquad
 D=\log\frac{\ell}{1-\ell},\qquad \ell(t,z(t))=\tfrac12 .
\end{equation*}
In particular one can compute $z_0$ from $R_0$ without solving
for either branch. The identities for $\ell$ and $\ell_x$ give
\[
 r_+=R+\frac{B_*^2}{\ell},\qquad
 r_-=R-\frac{B_*^2}{1-\ell}.
\]
For the travelling wave the density is
$(a/2)\sech^2(a(x-2st-b))$, with median $2st+b$.

Differentiating $\ell_t+(2s+P)\ell_x=0$ in space yields
\begin{equation*}\tag{\theequation b}\label{eq:boundtransport}
 \partial_t(B_*^2)+\partial_x\big((2s+P)B_*^2\big)=0,\qquad
 \partial_t B_*=\big((2s+P)R-P_x/2\big)B_* .
\end{equation*}
The second identity uses $\partial_x B_*=-RB_*$. For every
$0<\eta<1$ let $z_\eta(t)$ be the unique point with
$\ell(t,z_\eta(t))=\eta$. Since $\ell_x>0$, differentiation gives
\[
 z_\eta'(t)=-\frac{\ell_t}{\ell_x}(t,z_\eta(t))
          =2s+P(t,z_\eta(t)).
\]
Taking $\eta=1/2$ recovers \eqref{eq:center}. We identify $B_*^2$
with the bound-state density in Section~\ref{sec:sonic}.

\lead{The integration constant and the center.}
Fix one such $D$ and set $H=e^D$. Since $H_x=(r_+-r_-)H$ and
$(r_+-r_-)_x=-(r_++r_-)(r_+-r_-)$, we have
$(\log H_x)_x=-2r_-$. Replacing $D$ by $D-\log C$ in
\eqref{eq:coreformula} gives all single cores for the same
$s,W,P$,
\[
 R_C=r_-+\frac{H}{C+H}(r_+-r_-)
     =r_-+\partial_x\log(C+H),\qquad H(t,z_C(t))=C,\quad C>0 .
\]
Indeed any two choices of $D$ differ by a constant by \eqref{D}.
For $R_C$ the cumulative mass in \eqref{eq:coremass} is
$H/(C+H)$, so $H(t,z_C(t))=C$ is precisely the median condition.
When $W=P=0$ we may take $H=e^{2a(x-2st)}$, and then
$z_C(t)=2st+(\log C)/(2a)$. This is the translation lost by
the Miura map.

The logarithmic derivative is also the scalar binary Darboux
formula \cite[Proposition~2.4, (2.18)--(2.19)]{Tsuchida2013}.
For the comparison set $\theta=\phi-2t$ and $b=(H_x/2)^{1/2}$.
Then $b_x=-r_-b$ and $b_t=((2s+P)r_--P_x/2)b$ by \eqref{D}.
For the seed $e^{i\theta}(r_-+iI)$ take the column and row
\[
 \Psi=b(e^{i\theta/2},-e^{-i\theta/2})^{\mathsf T},\qquad
 \Phi=(\overline{\Psi_1},-\overline{\Psi_2}).
\]
At spectral parameter $-s$ in that convention, $\Phi\Psi=0$,
$F=C+H$ has $F_x=2b^2$ and $F_t=-(2s+P)F_x$, and the correction
$2\Psi_1\Phi_2/F=e^{i\theta}\partial_x\log F$ gives exactly $R_C$
in place of $r_-$.

\subsection{An exact energy identity}
For $E(u)=\int (|u_x|^2+(1-|u|^2)^2)\,dx$, the energy separates
into the soliton energy and a functional of the radiation alone.
In fact, expanding
$|u_x|^2=(R_x-PI)^2+(PR-P_x/2)^2$ gives
\begin{align*}
 |u_x|^2+(1-|u|^2)^2
 &=W^2+(1+W)P^2+P_x^2/4\\
 &\quad+\partial_x\big(2a^2R-2R^3/3-RP^2/2\big).
\end{align*}
Thus for a single core
\begin{equation}\label{eq:energychart}
 E(u)=\tfrac83a^3+E_{\rm rad}(W,P),\qquad
 E_{\rm rad}(W,P)=\int_{\mathbb R}\big(W^2+(1+W)P^2+P_x^2/4\big)\,dx .
\end{equation}
Using $r_+$ or $r_-$ in place of $R$ gives a solution with energy
$E_{\rm rad}$ since the two limits of the real part in the chart
are then equal. For an independent check of conservation,
the variational derivatives of $E_{\rm rad}$ in $W,P$ are
$2W+P^2$ and $2(1+W)P-P_{xx}/2$. System \eqref{KB} takes their
negative spatial derivatives in reverse order, so
$dE_{\rm rad}/dt=0$ by integration by parts.

\section{Sonic factorizations and conservation laws}\label{sec:sonic}

The same Miura map enters a second time, now at the two values
$\lambda=\sigma=\pm1$ where the constant $1-\lambda^2$ in
\eqref{pair} vanishes. Indeed
\[
 \mathcal V_\sigma=W+\sigma P-P^2/4
       =\mathcal M_a(R)+(\sigma-s)P .
\]
At the interior value $s$ we had two branches $r_\pm$ and a
one-parameter family of cores between them. At each edge we seek
a decaying $g_\sigma$ with $\mathcal M_0(g_\sigma)=\mathcal V_\sigma$.
Such a factor is unique in the Schwartz class when it exists.
Lemma~\ref{lem:thresholdtest} tests existence at each edge,
and Lemma~\ref{lem:codim} proves independence of the two tests.
Conversely,
Proposition~\ref{prop:constructchart} constructs the data
\eqref{initial} of Theorem~\ref{th:core} from the two factors and
the center. The same factors give the phase formula
\eqref{globalphase} used to compute the shelf in
Theorem~\ref{th:physical}.

\subsection{A test on the initial field}
For a Schwartz perturbation $f$ as in Lemma~\ref{lem:initialchart}, form the
two potentials $V_\sigma=W_0+\sigma P_0-P_0^2/4$. The first
requirement on the radiation is the existence of real Schwartz
functions $g_{\sigma,0}$ with
\begin{equation}\label{eq:sonicinitial}
 g_{\sigma,0}'+g_{\sigma,0}^2=V_\sigma .
\end{equation}
This is the scalar Miura representation \cite{MiuraI}. For the
classical relation between Riccati representatives, positive solutions
and scattering, see, for instance, \cite{FHMP}. We give the argument for
Schwartz functions using only linear ordinary differential equations. The smallness condition \eqref{di:data} on the
resulting factors is imposed separately.

\begin{lemma}\label{lem:thresholdtest}
For a real Schwartz potential $V$, a real Schwartz factor
$g'+g^2=V$ exists if and only if $-b''+Vb=0$ admits a bounded
strictly positive solution on the line. Such a solution has
strictly positive limits at both ends and is unique up to
multiplication by a positive constant. The factor is unique and
\[
 g=b'/b,\qquad \int_{\mathbb R}g\,dx
        =\log\big(b(+\infty)/b(-\infty)\big).
\]
\end{lemma}

\begin{proof}
Given $g$, take $b(x)=\exp(\int_0^x g)$. Conversely, if $b$ is
bounded and strictly positive, then $b''=Vb$ shows that $b''$ is
integrable with all polynomial weights. The limits of $b'$ must be zero by
boundedness, hence $b'$ decays rapidly at both ends and $b$ has
finite limits. A zero limit at $+\infty$ would give
\[
 b(x)=\int_x^\infty (y-x)V(y)b(y)\,dy .
\]
On a sufficiently far right half-line the integral operator has
supremum norm less than one, forcing $b$ to vanish identically by
uniqueness. The other end follows by reflection. Thus $b$ is
bounded away from zero. Successive differentiation of the
equation gives rapid decay of all derivatives of positive order, proving
the assertion for $g$. The Wronskian of two bounded solutions
vanishes at infinity and is constant, giving uniqueness.
\end{proof}

One can implement the test by normalizing $b(-\infty)=1$ and
$b'(-\infty)=0$. The left Volterra equation
$b(x)=1+\int_{-\infty}^x(x-y)V(y)b(y)\,dy$ is contractive on a
sufficiently far left half-line. Continue $b$ by the differential
equation. Check that $b(x)>0$ for every $x\in\R$ and that $b$
remains bounded as $x\to+\infty$. Nonnegativity of the corresponding Schr\"odinger
operator alone is insufficient.

\begin{lemma}[Independence of the two threshold conditions]\label{lem:codim}
For an integer $j\ge0$ let $X^j$ have norm
$\|f\|_{X^j}=\sum_{l=0}^j\|\langle x\rangle^3\partial_x^l f\|_2$.
Regard complex $X^2$ as a real Banach space and set $u_0=q_{\beta_0}+f$.
Near $f=0$, the set of $f\in X^2$ for which $-b''+V_\sigma b=0$
admits a bounded strictly positive solution for each $\sigma=\pm1$
is a smooth submanifold of real codimension two. This holds for
every $|\beta_0|<\pi/2$, including $\beta_0=0$. The statement
concerns only the two threshold conditions. Schwartz regularity
and the norm bound \eqref{di:data} are separate hypotheses.
\end{lemma}

\begin{proof}
First, the construction in Lemma~\ref{lem:initialchart} is smooth
from $X^2$ into $\mathbb R\times X^3$ for $(\beta,\psi)$. Indeed
the same differential equation maps to $X^2$, with one weighted
factor in each product and the remaining factors controlled by
unweighted Sobolev embedding. The inverse on the range of $L$
has the same mapping properties with weights since
$\langle x\rangle^3/\langle y\rangle^3\le1$ in each of its two
integrals. Differentiating the equation recovers the higher
weighted derivatives. Thus $V_\sigma$ depends smoothly on $f$
in $X^1$, hence also in $L^1_2$ with norm
$\|V\|_{L^1_2}=\int\langle x\rangle^2 |V(x)|\,dx$.

For $V$ small in $L^1_2$, solve the left Volterra equation on
the whole line in the Banach space of continuous functions with
norm $\sup_x|b(x)|/\omega(x)$, where $\omega(x)=1+\max(x,0)$.
The integral operator has norm at most $C\|V\|_{L^1_2}$ since
$(x-y)\omega(y)/\omega(x)\le C\langle y\rangle$ for $y\le x$.
The Neumann series gives a solution $b_V$ smooth in $V$, with
$b_V(-\infty)=1$ and $b_V'(-\infty)=0$. Its outgoing slope
\[
 \mathcal L(V)=b_V'(+\infty)=\int_{\mathbb R} V b_V\,dx
 \qquad\text{satisfies}\qquad
 D\mathcal L(0)[U]=\int_{\mathbb R} U\,dx .
\]
Every bounded positive solution is a positive multiple of $b_V$.
Indeed the proof of Lemma~\ref{lem:thresholdtest} for the limit at
$-\infty$ uses only a finite first moment, and normalization at
that end gives the left Volterra equation. In particular
$\mathcal L(V)=0$ is necessary. Conversely, for zero slope and
$x\ge0$,
\[
 b_V(x)=1-\int_{\mathbb R} yV(y)b_V(y)\,dy
             +\int_x^\infty (y-x)V(y)b_V(y)\,dy .
\]
The last two terms are uniformly $O(\|V\|_{L^1_2})$. On $x\le0$
the Neumann series already gives this bound for $b_V-1$. This
proves boundedness and strict positivity.

Consider the map $f\mapsto(\mathcal L(V_+),\mathcal L(V_-))$.
The half-sum and half-difference of its differentials at zero
are $\int\delta W_0$ and $\int\delta P_0$, respectively. By the
phase end values and Lemma~\ref{lem:initialchart},
\[
 \int\delta P_0=-2\delta\beta
       =-\frac{1}{\cos^2\beta_0}\int T_{\beta_0}'\im f\,dx .
\]
This functional is nonzero on a suitable purely imaginary test
function and vanishes on real variations. On real $f$ the
linearized phase is identically zero, so $\delta R_0=f$ and
$\int\delta W_0=2\int T_{\beta_0} f\,dx$, which is nonzero for a suitable
real test function. Both tests can be taken smooth and compactly
supported. The differential is therefore onto $\mathbb R^2$.
The implicit function theorem proves the assertion.
\end{proof}

\begin{remark}[Changing the width of a black soliton]
Take $u_0(x)=\tanh(\kappa x)$ for $\kappa>0$ close to one and
$\beta_0=0$. The perturbation is Schwartz and tends to zero in
$H^2$ as $\kappa\to1$. Equation \eqref{eq:phasefit} gives
$\beta=0$, $\phi_0=0$, and both potentials equal
$(\kappa-1)\sech^2(\kappa x)$. For $\kappa>1$ the operator is
nonnegative, yet integrating $b''=Vb$ over the line rules out a
bounded positive solution. For $\kappa<1$ even the identity
$\int V=\int g^2$ is impossible. Thus arbitrarily small changes
of width in either direction leave the class considered here.
\end{remark}

\paragraph{The bound state and the two thresholds.}
We now identify the angle and center selected in
Section~\ref{sec:chart} and interpret the two tests in the
Zakharov--Shabat system \cite{ZS}. At any fixed time write
\begin{equation*}\tag{\theequation a}\label{sonic:ZS}
 Y_x=\begin{pmatrix}i\lambda&u\\ \overline u&-i\lambda\end{pmatrix}Y,
 \qquad
 Y=\begin{pmatrix}
 e^{i\phi/2}(A+iB)\\ e^{-i\phi/2}(A-iB)
 \end{pmatrix}.
\end{equation*}
Here $A,B$ may be complex. In the notation of \cite[Section~2]{OPY},
$q_0=1$ and $k=-\lambda$. By \eqref{chart},
\[
 A_x=RA+(s-\lambda)B,\qquad B_x=(s+\lambda-P)A-RB .
\]
Thus $A_{xx}=\mathcal V_\lambda A$, and for $\lambda\ne s$ we recover
$B$ from $A$ by $B=(A_x-RA)/(s-\lambda)$.

\lead{Reading the angle and position from one eigenfunction.}
At $\lambda=s$ the equations for $A,B$ are triangular. Since
$B_*$ decays exponentially at both ends, the only $L^2$ solution
of $A_x=RA$ is zero. Indeed $A B_*$ is constant. It follows that
$B_x=-RB$, so $B$ is a multiple of $B_*$.
Taking $B=-iB_*/\sqrt{2}$ in \eqref{sonic:ZS} gives the
normalized eigenfunction
\begin{equation*}\tag{\theequation b}\label{sonic:boundstate}
 \lambda_*=s,\qquad
 Y_*(t,x)=\frac{B_*(t,x)}{\sqrt{2}}
     \begin{pmatrix}e^{i\phi(t,x)/2}\\-e^{-i\phi(t,x)/2}\end{pmatrix},
 \qquad |Y_*|^2=|Y_{*,1}|^2+|Y_{*,2}|^2=B_*^2 .
\end{equation*}
Consequently \eqref{eq:coremass} gives, for the initial field,
\[
 \beta=\arcsin\lambda_*,\qquad
 \int_{-\infty}^{z_0}|Y_*(0,x)|^2\,dx
 =\int_{z_0}^{\infty}|Y_*(0,x)|^2\,dx=\frac12 .
\]
The integrating factor in \eqref{eq:angleweight} now has a spectral
interpretation. Since $(B_*^2)_x=-2RB_*^2$ and $\int_{\R}B_*^2\,dx=1$,
\[
 |Y_*(t,x)|^2=B_*(t,x)^2
 =\frac{\rho_*(t,x)}{\int_{\R}\rho_*(t,y)\,dy}.
\]
Thus the very density that selects the center also proves
constancy of the eigenvalue. Indeed \eqref{eq:angleweight} gives
$(|Y_*|^2 C)_x=2s'|Y_*|^2$, whose integral forces $s'=0$.
By \eqref{eq:boundtransport} the density $|Y_*|^2$ satisfies
the continuity equation with velocity $2s+P$.
Its median therefore follows \eqref{eq:center}, independently of
the constant phase chosen for the eigenfunction.

For the data of Lemma~\ref{lem:initialchart}, this eigenvalue
can be singled out before testing either threshold. Fix a closed
interval $K\subset(-1,1)$ containing $\sin\beta_0$ in its interior.
For sufficiently small $\|f\|_{H^2}$ we have $s\in K$ and
\[
 \inf_{x\in\R,\,\lambda\in K}\mathcal V_\lambda(0,x)
 \ge \tfrac12\min_{\lambda\in K}(1-\lambda^2)>0
\]
by the bounds for $W_0,P_0$. For any $L^2$ solution at
$\lambda\in K$, $A\in H^2$ by its scalar equation. Testing
$-A_{xx}+\mathcal V_\lambda A=0$ against $A$ gives $A=0$,
which forces $B=0$ unless $\lambda=s$. Thus $\lambda_*$
is the only eigenvalue in $K$.

\lead{The two edges and the rest of the gap.}
Return to time zero and suppress the initial subscripts on $u,R,W,P$.
For the threshold argument assume $V_\sigma\in L^1_2$, as holds
for Schwartz perturbations and in the weighted space of Lemma~\ref{lem:codim}.
At $\lambda=\sigma=\pm1$ a bounded solution of the scalar equation
has derivative tending to zero at both ends. The bounded solutions
on each half-line form a one-dimensional space by the Volterra
construction and the Wronskian argument in
Lemma~\ref{lem:thresholdtest}. A common nonzero bounded solution
therefore means precisely that the two threshold Jost solutions
are proportional, a \emph{virtual level} in the terminology
of \cite{OPY}. For prepared data both edges are virtual levels.
Conversely, near the soliton in the topology of Lemma~\ref{lem:codim}
the left-normalized scalar solution at a virtual level has zero
outgoing slope and is strictly positive by that proof.

Preparation extends the uniqueness of the bound state to the
entire gap.
Writing $L_\sigma=-\partial_x^2+V_\sigma$, we have
\[
 L_\sigma=(\partial_x-g_{\sigma,0})^*(\partial_x-g_{\sigma,0}),
 \qquad
 -\partial_x^2+\mathcal V_\lambda
 =1-\lambda^2+\sum_{\sigma=\pm1}\frac{1+\sigma\lambda}{2}L_\sigma .
\]
For real $|\lambda|<1$ the right side is bounded below by
$1-\lambda^2>0$. The same test against $A$ now excludes every
other eigenvalue in $(-1,1)$. This argument applies at any time
for which the two factorizations persist. The evolution argument
below uses the factors directly.

\lead{The distinguished eigenfunction and the gauge.}
The eigenfunction at $s$ has $\alpha=Y_2/Y_1=-e^{-i\phi}$, even
where $u$ vanishes. Taking the derivative of the ratio in
\eqref{sonic:ZS} gives
\[
 \alpha_x=\bar u-2is\alpha-u\alpha^2 .
\]
Putting $\alpha=-e^{-i\phi}$ gives exactly the phase equation
in \eqref{eq:phasefit}. This identifies the spatial reduction
with the Type~3 example of Yordanov \cite[p.~44]{Yordanov}.
Use $d=-s$, spectral variable $-\lambda$ and potentials $(u,\bar u)$
in the last two lines of that example. Denoting his pencil
coefficients by $u_0^{\rm Y},u_1^{\rm Y}$, we obtain
\[
 i u_1^{\rm Y}=\alpha_x/\alpha=-iP,\quad
 -2\psi=\bar u/\alpha+u\alpha=-2R,\quad
 u_0^{\rm Y}=\psi_x+\psi^2-d u_1^{\rm Y}+d^2=1+W-P^2/4 .
\]

There is a related finite-interval construction in Hryniv and
Pronska \cite[(5.3)--(5.4)]{HrynivPronska}. After a constant phase
rotation fixing $\phi(0)=0$, take $h=-s$, $\theta_{\rm HP}=-\phi/2$,
$q_1=\im u$, $q_2=-\re u$. Their rotation satisfies the phase
equation in \eqref{eq:phasefit} and their matrix entries are $p_{12}=-R$,
$p_{22}=P-2s$. Varying the norming constant of the distinguished
eigenvalue changes $R$ by a logarithmic derivative while preserving
the scalar pencil \cite[Lemma~6.3 and Corollary~6.4]{HrynivPronska}.
On the line we saw in Section~\ref{sec:chart} how this freedom
specifies the center.

\lead{The two steps of the AKNS transformation.}
We can now explain why the classical Boussinesq gauge is regular
here. Restore the time variable, set $Q=e^{-2it}u$,
$\theta=\phi-2t$ and use the spectral convention $\mu=-s$.
The elementary B\"acklund transformation
\cite{Konopelchenko,CalogeroDegasperis}, in the form
\cite[Proposition~2.1, (2.13)]{Tsuchida2013}, uses the ratio
for the rotated eigenfunction $(e^{-it}Y_1,e^{it}Y_2)^{\mathsf T}$.
It gives
\[
 p=-e^{-i\theta},\qquad q=-Q_x-2i\mu Q+Q^2p .
\]
To express these fields in the radiation variables, write
$Q=e^{i\theta}m$ with $m=R+iI$. Since $\theta_x=P$ and
$2s-P=2I$,
\begin{align*}
 J:=e^{-i\theta}q
 &=-m_x+i(2s-P)m-m^2\\
 &=-m_x-|m|^2=-1-W+iP_x/2 .
\end{align*}
Here we used $2iI=m-\bar m$ and $I_x=-P_x/2$.

We can now compare the two unreduced AKNS equations
\[
 iq_t+q_{xx}-2pq^2=0,\qquad ip_t-p_{xx}+2p^2q=0
\]
with the direct derivation of \eqref{KB}. First, $pq=-J$ and
$p_{xx}/p=-iP_x-P^2$, so the second equation gives exactly
the phase equation of Section~\ref{sec:chart},
\[
 \frac{ip_t-p_{xx}+2p^2q}{p}
 =\theta_t+iP_x+P^2-2J
 =\phi_t+2W+P^2=C .
\]
In the first equation, differentiating $q=e^{i\theta}J$ gives
\begin{align*}
 e^{-i\theta}(iq_t+q_{xx}-2pq^2)
 &=iJ_t+J_{xx}+2iPJ_x+(iP_x-\theta_t-P^2+2J)J\\
 &=iJ_t+J_{xx}+2i(PJ)_x-CJ .
\end{align*}
Thus once $C=0$ we are left with
\[
 iJ_t+J_{xx}+2i(PJ)_x
 =-\tfrac12\partial_x\big(P_t+(2W+P^2)_x\big)
   -i\big(W_t-(P_{xx}/2-2(1+W)P)_x\big).
\]
The imaginary part gives the $W$ equation. The real part gives
the spatial derivative of the $P$ equation, which already follows
from $C_x=0$. In particular \eqref{KB} and \eqref{eq:charttime}
verify both AKNS equations directly.

The Jaulent--Miodek gauge in the normalization of Gesztesy and
Holden \cite[(1.1)--(1.3)]{GesztesyHolden} now reads
\[
 V=i p_x/p=P,\qquad U=-pq-iV_x/2=-(1+W),\qquad T=2t .
\]
Their equations $U_T+V_{xxx}/4+(UV)_x=0$ and $V_T+VV_x-U_x=0$
reduce to \eqref{KB}. The first step is essential for this use
of the gauge. It supplies a denominator $p$ of modulus one, so
the second step divides by a nonvanishing field even for a black
soliton.

\subsection{Conservation laws and the global phase}
Propagate the initial factors by the time equation in
\eqref{pair}. Compatibility \eqref{eq:rictransport} gives
\begin{equation}\label{eq:sonicpair}
 g_{\sigma,x}+g_\sigma^2=W+\sigma P-P^2/4,\qquad
 g_{\sigma,t}=\partial_x\big(P_x/2-(2\sigma+P)g_\sigma\big).
\end{equation}
The time equations conserve the signed integrals
$m_\sigma=\int g_\sigma\,dx$, which fix the zero frequencies in
Theorem~\ref{th:sound}. The spatial equations also give
\[
 W+\sigma P=\partial_x g_\sigma+g_\sigma^2+P^2/4 .
\]
Thus each conserved integral $\int(W+\sigma P)\,dx$ from \eqref{KB}
has a nonnegative density up to a spatial derivative. To track how
much of this mass lies to the left of a moving point we need its
flux, which we compute also for the interior branches.

\begin{lemma}\label{lem:branchflux}
Let $r=l+w$ satisfy \eqref{pair} with equal limits $l$ at both
ends, $l^2=1-\lambda^2$, and Schwartz $w$. Then
\begin{equation}\label{flux}
 e=w^2+P^2/4,\qquad
 \mathcal J=(2\lambda+P)e-wP_x+PW,\qquad e_t+\mathcal J_x=0 .
\end{equation}
In particular the quantities
\[
 e_\sigma=g_\sigma^2+P^2/4,\qquad
 M_\sigma=\int e_\sigma\,dx=\int (W+\sigma P)\,dx
\]
define two nonnegative conserved masses.
\end{lemma}

\begin{proof}
Write $c=2\lambda+P$. The equations for $w$ are
\[
 w_x=W+\lambda P-P^2/4-w^2-2lw,\qquad
 w_t=(P_x/2-cw-lP)_x .
\]
Substituting $w_t$ and $P_t$ from above and \eqref{KB}, we get
\begin{align*}
 e_t&=wP_{xx}-2cww_x-2P_xw^2-2lwP_x-PW_x-P^2P_x,\\
 \mathcal J_x&=P_x e+c(2ww_x+PP_x/2)-w_xP_x-wP_{xx}+P_xW+PW_x .
\end{align*}
Adding cancels the $P_{xx},W_x$ and $ww_x$ terms, leaving
\[
 e_t+\mathcal J_x=P_x\big(W+\lambda P-P^2/4-w_x-w^2-2lw\big)=0 .
\]
Integration over space proves conservation. For $l=0$ integrate
the first equation in \eqref{eq:sonicpair} to obtain the second
formula for $M_\sigma$.
\end{proof}

Subtracting the two spatial equations in \eqref{eq:sonicpair}
eliminates $W$ and expresses $P=\phi_x$ in terms of the difference
$h=g_+-g_-$ and the sum $k=g_++g_-$. In these variables
\eqref{eq:sonicpair} becomes
\begin{equation}\label{eq:hkfields}
 \begin{aligned}
 2P&=h_x+hk,& 2W&=k_x+(h^2+k^2+P^2)/2,\\
 h_t&=-(2k+Ph)_x,& k_t&=(P_x-2h-Pk)_x .
 \end{aligned}
\end{equation}
The second line closes on $h,k$. In the first identity, $h_x$
has a local primitive whereas $hk$ is the difference of the two
conserved densities. We therefore subtract $h/2$ from the phase.
For $\Psi=\phi-h/2$ we obtain
\begin{equation}\label{primitive}
 2\Psi_x=hk=e_+-e_-,\qquad
 2\Psi_t=(Ph)_x-h^2-k^2-3P^2 .
\end{equation}
The temporal identity follows by substituting $h_t$ and $2W$ in
$2\phi_t-h_t$. In particular
\begin{equation}\label{globalphase}
 \phi(t,x)=\phi_-+\frac{h(t,x)}2+
               \frac12\int_{-\infty}^x (e_+-e_-)(t,y)\,dy .
\end{equation}
By \eqref{flux} and the initial bounds \eqref{di:data}, this
separates the local term from a uniformly quadratic contribution,
\[
 \sup_x\left|\phi(t,x)-\phi_--\tfrac12 h(t,x)\right|
 \le \tfrac12(M_++M_-)\lesssim\varepsilon^2 .
\]
At $+\infty$, \eqref{eq:fixedends} and \eqref{globalphase} give
the exact angle relation
\begin{equation}\label{eq:anglefrommass}
 4(\beta_0-\beta)=M_+-M_-=\int_{\mathbb R}h(0,x)k(0,x)\,dx .
\end{equation}
Since $\lambda_*=s$ by \eqref{sonic:boundstate}, the angle computed
from the two radiation fields is $\beta=\arcsin\lambda_*$. The prescribed
endstates fix $\beta_0$, while the bound state fixes $\beta$.

\subsection{Constructing data with prescribed endstates}

We finally describe the class from the other direction. This
gives examples where the two threshold tests hold simultaneously,
with independently chosen signed integrals $m_\pm$.

\begin{proposition}\label{prop:constructchart}
Fix $|\beta_0|<\pi/2$. Take real Schwartz $g_{\pm,0}$ with
$h_0=g_{+,0}-g_{-,0}$, $k_0=g_{+,0}+g_{-,0}$ satisfying
\eqref{di:data}. For sufficiently small $\varepsilon$ depending on
$\beta_0$, set
\[
 \beta=\beta_0-\tfrac14\int h_0 k_0\,dx .
\]
For any $z_0\in\mathbb R$ there is a single core with these
factors, angle $\beta$, initial center $z_0$ and the fixed
endstates of $q_{\beta_0}$. Its initial field satisfies
\begin{equation}\label{eq:chartdatasize}
 u_0-q_{\beta_0}(\,\cdot-z_0)\in\mathcal S(\mathbb R),\qquad
 \|u_0-q_{\beta_0}(\,\cdot-z_0)\|_{H^2}
 \lesssim_{\beta_0}\varepsilon+\varepsilon^2 |z_0|^{1/2}.
\end{equation}
\end{proposition}

\begin{proof}
Use the first line of \eqref{eq:hkfields} to define $P_0,W_0$,
in that order. The two equations in \eqref{eq:sonicinitial}
follow by reversing the addition and subtraction. In particular
\[
 \|W_0\|_{H^1}+\|P_0\|_{H^2}\lesssim\varepsilon,\qquad
 |d|\lesssim\varepsilon^2,\qquad d=\beta_0-\beta .
\]
Use \eqref{eq:fixedbranch} for $r_\pm$ and
\eqref{eq:coreformula} with $D(0,x)=\int_{z_0}^x(r_+-r_-)(0,y)\,dy$
for $R_0$. Take
\[
 \phi_0(x)=-d+\tfrac12h_0(x)+\tfrac12\int_{-\infty}^x h_0k_0\,dy,
 \qquad u_0=e^{i\phi_0}(R_0+i(s-P_0/2)).
\]
Then $\phi_0'=P_0$ and $\phi_0(\pm\infty)=\pm d$. The spatial
equation for $R_0$ guarantees $W_0=R_0'+|u_0|^2-1$. All fields
approach their endstates rapidly, by the decay of $w_\pm$ and
the lower bound on $\dx D$. This proves the Schwartz assertion.

For the norm estimate, write $y=x-z_0$. The difference
$D(0,x)-2ay$ is bounded by $C\varepsilon |y|$, and its first
two derivatives by $C\varepsilon$. The intermediate arguments
between $D(0,x)/2$ and $ay$ have magnitude at least $a|y|/2$.
The mean value theorem applied to the hyperbolic tangent and its
first two derivatives, together with \eqref{eq:fixedbranch}, gives
$\|R_0-T_\beta(\cdot-z_0)\|_{H^2}\lesssim_{\beta_0}\varepsilon$.

For the phase, subtract $d\tau(x)$ first. On $x\ge1$ the
primitive in $\phi_0-d\tau-h_0/2$ is
$-\tfrac12\int_x^\infty h_0k_0$, with the corresponding left
tail on $x\le-1$. Its $L^2$ norm on the tails is bounded by
$C\|x h_0 k_0\|_2\lesssim\varepsilon^2$ by the half-line Hardy
inequality $\|\int_x^\infty f(y)\,dy\|_{L^2(0,\infty)}
\le 2\|xf\|_{L^2(0,\infty)}$, obtained by integration by parts
and Cauchy--Schwarz. The compact
interval is controlled by $\|h_0k_0\|_1$. Differentiating uses
$\phi_0'=P_0$, so $\|\phi_0-d\tau\|_{H^3}\lesssim\varepsilon$.
Since $\|\tau-\tau(\cdot-z_0)\|_{H^3}\lesssim 1+|z_0|^{1/2}$,
the bound for $\phi_0-d\tau(\cdot-z_0)$ is the right side of
\eqref{eq:chartdatasize}. The same bound holds for the difference
of the two phase exponentials in $H^2$, by the derivative
formulas and the uniform bounds on $\phi_0',\phi_0''$. Finally
$\|e^{id\tau}q_\beta-q_{\beta_0}\|_{H^2}\lesssim_{\beta_0}|d|$
by \eqref{eq:fixedends} and smooth dependence. Combining these
estimates proves \eqref{eq:chartdatasize}.
\end{proof}

\lead{Dependence on the initial center.}
The factor $|z_0|^{1/2}$ in \eqref{eq:chartdatasize} can occur even
for a black background. Take $\beta_0=0$, $g_{+,0}=\eta\chi$,
$g_{-,0}=0$ with a nonzero real $\chi\in C_c^\infty((-1,1))$,
and let $z_0>2$. Then $d=\eta^2\|\chi\|_2^2/4$, $\beta=-d$,
and $\phi_0=d$, $P_0=0$ on $x>1$. There $r_{-,0}=-a$ by
the terminal condition at $+\infty$. For $1<x<z_0$,
\eqref{eq:coreformula} and $\dx D\ge a$ imply
\[
 u_0(x)=-e^{2id}+O(e^{-a(z_0-x)}),\qquad
 q_0(x-z_0)=-1+O(e^{-2(z_0-x)}).
\]
Thus for fixed small $\eta\ne0$ the $L^2$ distance on this interval
is $2|\sin d|\sqrt{z_0-1}+O(1)$ as $z_0\to\infty$.

For a fixed center, taking
$g_{\sigma,0}=m_\sigma\chi_\sigma$ with fixed real Schwartz
$\chi_\sigma$ of integral one produces small localized
perturbations for all sufficiently small $m_+,m_-$ of either
sign. The change of angle is quadratic in the amplitudes. The
construction also allows a prescribed final angle if the
endstates are chosen according to \eqref{eq:anglefrommass}.
\section{Global regularity and Hamiltonian coordinates}\label{sec:reg}

The equations \eqref{KB} are the good Kaup--Broer--Kupershmidt
system in the variables $(X,T)=(2x,4t)$ and $(\eta,v_{\rm KB})=(W,P)$
of \cite{KS}. Angulo Pava \cite{Angulo} proved local well-posedness
in $H^{r-1}\times H^r$ for $r>3/2$ and used a higher conservation
law for this system. For asymptotic stability of solitary waves of
the KBK system itself, see Zheng, Guo and Xiao \cite{ZGX} and the
extension to a larger speed interval by Maul\'en and Mu\~noz
\cite{MM}. Here the soliton has already been removed.

We need uniform bounds on the radiation for two purposes. At low
orders they keep the branches in \eqref{eq:fixedbranch}, and hence
the reconstruction in \eqref{eq:coreformula}, well defined for all
time in Theorem~\ref{th:core}. At high orders they control
the Fourier tail \eqref{di:tail} in the proof of
Theorem~\ref{th:scattering}. We give the smooth continuation
argument to make clear why only the norms in \eqref{di:data}
must be small. Superscripts in parentheses denote spatial derivatives.

\begin{proposition}[Uniform Sobolev bounds]\label{prop:reg}
For sufficiently small data as in \eqref{di:data}, \eqref{KB} and the compatible sonic equations have a unique global smooth solution with Schwartz radiation at each finite time. In particular, with $n=20$,
\begin{align}
 \sup_{t\ge0}\big(\|W\|_{H^{n-1}}+\|P\|_{H^n}
 +\|k\|_{H^n}+\|h\|_{H^{n+1}}\big)
 &\lesssim_n\varepsilon . \label{di:sob}
\end{align}
Each Schwartz seminorm is bounded on compact time intervals, with bounds allowed to depend on higher initial seminorms.
\end{proposition}

\subsection{A local argument for smooth data}
With $J=(1-\dx^2/4)^{1/2}$ the linear part of \eqref{KB} reads
$W_t=-2J^2P_x$, $P_t=-2W_x$. Thus pairing $W$ with $W_t$ and
$JP$ with $JP_t$ gives zero at every order, since
\[
 \int_\R \big(W^{(l)}J^2P^{(l+1)}
                  +(JP^{(l)})JW^{(l+1)}\big)\,dx=0 .
\]
Set $E_r=\|W\|_{H^r}^2+\|JP\|_{H^r}^2$ with the Fourier multiplier
norms. We claim that for every integer $r\ge2$,
\begin{equation}
 |E_r'|\le C_r(\|P\|_{W^{1,\infty}}+\|W\|_{W^{1,\infty}})E_r .\label{reg:tame}
\end{equation}
Expand the integer Sobolev norms into sums of squares of
derivatives. For $f=W,P$ the leading transport pairing is
$\int f^{(l)}P\dx f^{(l)}\,dx=-\int P_x|f^{(l)}|^2\,dx/2$.
The commutator satisfies
\[
 \|[\dx^l,P]f_x\|_2\lesssim_l
 \|P_x\|_\infty\|f\|_{H^l}+\|f_x\|_\infty\|P\|_{H^l}.
\]
For $l>1$ and $1\le i\le l$ put $\theta=(i-1)/(l-1)$.
H\"older and interpolation give, with $2/0=\infty$ at the endpoints,
\begin{align*}
 \|P^{(i)}f^{(l+1-i)}\|_2
 &\le \|P^{(i)}\|_{2/\theta}\|f^{(l+1-i)}\|_{2/(1-\theta)}\\
 &\lesssim_l
 (\|P\|_{H^l}\|f_x\|_\infty)^\theta
 (\|P_x\|_\infty\|f\|_{H^l})^{1-\theta}.
\end{align*}
Apply the weighted arithmetic-geometric mean inequality. The case
$l=1$ is immediate. Use $l\le r$ for $W$ and $l\le r+1$ for $P$.
The remaining term in $(WP)_x$ satisfies, by the same interpolation,
\[
 \|WP_x\|_{H^r}\lesssim_r \|W\|_\infty\|P\|_{H^{r+1}}
             +\|P_x\|_\infty\|W\|_{H^r} .
\]
This proves \eqref{reg:tame}.

\paragraph{Construction and continuation.}
Let $\Pi_N$ be the orthogonal Fourier projection onto $|\xi|\le N$.
Apply it to the initial data and both right sides of \eqref{KB}.
On its range the vector field is locally Lipschitz by Bernstein's
inequalities. The projections disappear from the energy pairings,
so $|E_2'|\lesssim E_2^{3/2}$ gives a common interval and
\eqref{reg:tame} bounds all higher energies there.

In the unprojected equations the residuals tend to zero in
$C_t(H^r\times H^{r+1})$ for each fixed $r$, since
$\|(1-\Pi_N)f\|_{H^l}\le N^{-2}\|f\|_{H^{l+2}}$.
For two approximations write $\Delta f=f_1-f_2$. The splittings
\begin{align*}
 \Delta(Pf_x)&=P_1\partial_x\Delta f+(\Delta P)\partial_x f_2,
      \qquad f=W,P,\\
 \Delta(WP_x)&=W_1\partial_x\Delta P+(\Delta W)P_{2,x}
\end{align*}
isolate the only terms with a derivative beyond those in $E_r$,
namely $P_1\partial_x\Delta f$. The preceding energy estimate gives
\[
 \frac d{dt} E_r(\Delta W,\Delta P)^{1/2}
 \le C_{r,T} E_r(\Delta W,\Delta P)^{1/2}
 +C_r\|\Delta\mathrm{res}\|_{H^r\times H^{r+1}},
\]
where $C_{r,T}$ can use bounded higher norms of both solutions. At zero use the regularized square root. Gronwall gives convergence in every such space and uniqueness. The equations give time regularity. This proves smooth continuation across any finite endpoint at which $E_2$ stays bounded.

\paragraph{Persistence of moments.}
On a compact smooth interval multiply $W,P$ by $b_R=\langle x\rangle^l\chi(x/R)$ with $l\ge1$, $R\ge1$, $\chi$ smooth, compactly supported and one near zero. Set $(U,V)=(b_RW,b_RP)$. The linear terms keep their form, and the nonlinear terms become $-2(PU)_x$ and $-2PV_x$, plus sources. The two full sources are
\[
 -\tfrac12(3b_R'P_{xx}+3b_R''P_x+b_R'''P)+2b_R'(1+W)P,
 \qquad 2b_R'(W+P^2).
\]
To induct on $l$ observe that
$|\partial_x^j b_R|\lesssim_{j,l}\langle x\rangle^{l-1}$ for every
$j\ge1$. The moments through order $l-1$ in all Sobolev spaces
therefore bound the sources in $H^r\times H^{r+1}$ uniformly
in $R$. Starting with $l=0$ from smooth existence, the linear
energy estimate with smooth coefficient $P$ then gives, at
each step on a compact interval $I$ containing zero,
\[
 \sup_{R\ge1}\sup_{t\in I}E_r(b_RW,b_RP)(t)<\infty .
\]
Fatou gives the moments, and one higher moment controls the tails
for strong continuity.

For $g_\s$ use the characteristics in \eqref{eq:sonicpair}.
On $I$ the flow has bounded displacement, bounded derivatives of
all positive orders and derivative bounded away from zero. Since
the source $P_{xx}/2$ is Schwartz, the factors remain Schwartz
as well. This justifies the unbounded multipliers and integrations
by parts in Section~\ref{sec:variation}.

\subsection{Coercive integrals from the Riccati equation}
The conservation laws belong to the classical hierarchy
\cite{Ito1984,Kupershmidt1985}. See also Sachs \cite{Sachs1988}
on the relation to the AKNS hierarchy and Nabelek, Arlen and
Fromcke \cite{NAF2024} for a recursion for conserved densities of the
periodic good system. The construction of conserved densities
from a Riccati expansion also has the classical KdV precedent
\cite{Miura}. We derive the identities from the scalar
equation \eqref{pair} and check their coercivity at every required
order. The base energy is
\[
 E_{\rm rad}=\int_\R [W^2+(1+W)P^2+P_x^2/4]\,dx .
\]
Its conservation follows from the gradient calculation after
\eqref{eq:energychart}. Since
$|\int WP^2|\lesssim\|W\|_2\|P\|_{H^1}^2$, continuity gives
smallness of $\|W\|_2+\|P\|_{H^1}$.

To obtain the higher integrals we expand \eqref{pair} at
$\lambda=iL$ with $L$ a formal parameter. The identity
\[
 Q_{iL}=1+W+(L+iP/2)^2,\qquad
 Q_\lambda=\mathcal V_\lambda=1-\lambda^2+W+\lambda P-P^2/4
\]
suggests subtracting $L+iP/2$ from $r$. Matching powers in
$r_x+r^2=Q_{iL}$ then gives
\[
 r=L+iP/2+\sum_{j\ge1}c_j(2L)^{-j},\qquad
 c_1=1+W-iP_x/2,\qquad
 c_{j+1}=-(\dx+iP)c_j-\sum_{l=1}^{j-1} c_l c_{j-l}.
\]
With $B=-2\lambda-P$, the compatibility identity
$(Q_\lambda)_t=2B_xQ_\lambda+B(Q_\lambda)_x-B_{xxx}/2$
implies
\[
 (\dx+2r)\{r_t-\dx(Br-B_x/2)\}=0 .
\]
The highest nonzero coefficient of the series in braces, if any, cannot survive multiplication by the leading $2L$. Hence all coefficients vanish. No convergence of a spectral series is used. After subtracting the constant value at $W=P=0$ one can integrate each coefficient since its flux has equal limits. The linear part is separately conserved on integration by \eqref{KB}.

We seek the integral whose quadratic part controls
$W^{(l)}$ and $P^{(l+1)}$. With weights $2,1,1$ for $W,P,\dx$
their squares have weight $2l+4$. Since the recursion gives
$c_j$ maximum weight $j+1$, we take, for $l\ge1$,
\[
 I_l=(-1)^{l+1}\operatorname{Re}\int_\R[c_{2l+3}]_{\ge2}\,dx .
\]
Here $[\,\cdot\,]_{\ge2}$ retains terms of polynomial degree at
least two in the fields and their derivatives. At maximum weight
the linear part of $c_j$ is $(-\dx)^{j-1}q$, $q=W-iP_x/2$.
Indeed a constant from either coefficient of a product lowers the
weight by at least two. On integrating the recursion for $c_{2l+3}$
the pure derivative disappears, leaving the top quadratic terms
\[
 iP\dx^{2l+1}q-\sum_{j=0}^{2l}q^{(j)}q^{(2l-j)}.
\]
Integrating by parts and using $\sum_{j=0}^{2l}(-1)^j=1$ gives
\begin{align*}
 \re\int_\R iP\dx^{2l+1}q\,dx
   &=\tfrac{(-1)^{l+1}}2\|P^{(l+1)}\|_2^2,\\
 \re\sum_{j=0}^{2l}\int_\R q^{(j)}q^{(2l-j)}\,dx
   &=(-1)^l\big(\|W^{(l)}\|_2^2-\tfrac14\|P^{(l+1)}\|_2^2\big).
\end{align*}
Taking the difference with the sign $(-1)^{l+1}$ yields
\begin{equation}
 I_l=\|W^{(l)}\|_2^2+\tfrac14\|P^{(l+1)}\|_2^2+\mathrm{lower}_l .\label{reg:coerc}
\end{equation}

For completeness write $N_l=\|W\|_{H^l}+\|P\|_{H^{l+1}}$. For $N_l\le1$ and any $\eta>0$ we claim
\[
 |\mathrm{lower}_l|\le\eta N_l^2+C_{l,\eta}N_{l-1}^2+C_l N_l^3.
\]
In a monomial of total weight $\le2l+4$, if one factor has weight
$>l+2$ all others together have weight $\le l+1$. Integrating by
parts thus transfers a derivative without creating a new excess.
Repeat until every factor has weight $\le l+2$. In a lower quadratic
term one factor has weight $\le l+1$, giving the first two bounds.
In degree at least three put the two largest factors in $L^2$ and
the remaining ones, of weights $\le l+1$, in $L^\infty$ by
one-dimensional Sobolev embedding. This proves the claim.

The initial bounds \eqref{di:data} and \eqref{eq:hkfields} give
$N_{n-1}(0)\lesssim_n\varepsilon$. Taking $\eta$ small, we absorb the first term of the remainder
bound into \eqref{reg:coerc}. Conservation gives
\[
 N_l(t)^2\lesssim_l |I_l(0)|+N_{l-1}(t)^2+N_l(t)^3,
 \qquad |I_l(0)|\lesssim_l\varepsilon^2 .
\]
Starting with $E_{\rm rad}$ at $l=0$, continuity at each successive
order gives $N_{n-1}\lesssim_n\varepsilon$. In particular $E_2$
stays bounded, which proves global continuation.

It remains to transfer these bounds to $h,k$. By \eqref{flux},
$\|g_\s\|_2\lesssim\varepsilon$. Thus \eqref{eq:sonicpair} gives
\begin{align*}
 \|\dx g_\s\|_2&\le C\varepsilon+\|g_\s^2\|_2\\
 &\le C\varepsilon+C\|g_\s\|_2^{3/2}\|\dx g_\s\|_2^{1/2}
 \le C'\varepsilon+\tfrac12\|\dx g_\s\|_2 .
\end{align*}
For $1\le j\le n-1$ the algebra property of $H^j$ gives
$\|\dx g_\s\|_{H^j}\lesssim_j\varepsilon+\|g_\s\|_{H^j}^2$,
closing the induction. Finally $h_x=2P-hk$ in \eqref{eq:hkfields}
adds one derivative of $h$. This proves \eqref{di:sob} and
completes Proposition~\ref{prop:reg}.

In particular the smallness required in \eqref{eq:fixedbranch}
persists for all times. The phase equation \eqref{eq:charttime} and
the core formula \eqref{eq:coreformula} now reconstruct a smooth
solution of \eqref{gp}. The moment bounds and \eqref{eq:charttime}
give $\phi-\phi_0\in C_{\rm loc}(\R;\mathcal S(\R))$.
Transport in \eqref{pair} gives the same property for $R-R_0$.
Hence $u-q_{\beta_0}$ is continuous
in every Sobolev space of nonnegative integer order by
\eqref{eq:chartdatasize} and the rapid decay of the derivative
of $q_{\beta_0}$.

\subsection{An exact change of momentum}
The flux in the $h$ equation in \eqref{eq:hkfields} is
\[
 2k+Ph=(2+h^2/2)k+hh_x/2 .
\]
We absorb the term $hh_x/2$ into the momentum by writing this
flux as $mv$. Thus we set
\[
 m=2+h^2/2,\qquad \alpha=1/m,\qquad d=h/(2m),\qquad v=k+d h_x .
\]
Here $m$ without a subscript is a function of $h$, distinct from the conserved masses $m_\s$. This change has inverse $k=v-d h_x$. The bound \eqref{di:sob} thus holds for $v$ in $H^n$. Substitution gives $P=\alpha h_x+hv/2$. Consequently
\begin{equation}
 h_t=-\dx(mv),\qquad
 v_t=-\dx(2h+hv^2/2-\alpha h_{xx}-\alpha_h h_x^2/2).
 \label{ham:eq}
\end{equation}
Indeed $v_t=k_t+\dx(dh_t)=\dx[P_x-2h-Pk-d(mv)_x]$ by
\eqref{eq:hkfields}. To see the cancellations, expand
\begin{align*}
 P_x-Pk-d(mv)_x
  &=-hv^2/2+\alpha h_{xx}+(\alpha_h+\alpha d)h_x^2\\
  &\quad +(h/2-dm)v_x+(1/2-\alpha+hd/2-dm_h)vh_x .
\end{align*}
The second line vanishes by $dm=h/2$, $m_h=h$ and
$\alpha+hd/2=1/2$. In the first, $\alpha_h+\alpha d=\alpha_h/2$.
Thus \eqref{ham:eq} takes the form
$(h_t,v_t)=-\dx(\delta_v\mathcal H,\delta_h\mathcal H)$ with
\[
 \mathcal H(h,v)=\int_\R\big(h^2+mv^2/2+\alpha h_x^2/2\big)\,dx .
\]
In particular the fluxes are odd in $(h,v)$. The transformation removes all quadratic and quartic interactions simultaneously.

For the linear part $h_t=-2v_x$, $v_t=-2J^2h_x$ of
\eqref{ham:eq} we have
\[
 (\partial_t+2\s J\dx)(v+\s Jh)=0 .
\]
This explains the two modes of Theorem~\ref{th:scattering}.
To measure their spread about the corresponding group velocities
we use, with $D_x=-i\dx$,
\[
 F_\s=(v+\s Jh)/2,\qquad \omega_\s(\xi)=2\s\xi j(\xi),\qquad
 X_\s=x-t\omega_\s'(D_x).
\]
For the linear flow $X_\s$ commutes with $\partial_t+2\s J\dx$.
\section{A commuting variation and the weighted energy}\label{sec:variation}

Applying $X_\sigma$ directly to the nonlinear fluxes in
\eqref{ham:eq} produces terms with a factor of $t$.
We construct two local corrections together, by varying the Riccati
equation at its two sonic parameters. Their primitives satisfy a
homogeneous system. The difference between the corrected and linear
weights is also relevant at the sound rays, where its cubic part
survives rescaling. The estimate \eqref{ma:two-result} will thus
serve twice, first to control the Fourier derivatives in
\eqref{di:ww} for Theorem~\ref{th:scattering}, then to identify
the nonlinear sound profile in Theorem~\ref{th:sound}.

Write $T_*=1+t$ and set
\[
 Z_j(t)=\sum_{\sigma=\pm1}\|\partial_x^j(X_\sigma F_\sigma)(t)\|_2,
 \qquad j=0,1 .
\]
For $a_\sigma=e^{it\omega_\sigma}\widehat F_\sigma$ we have
$\widehat{X_\sigma F_\sigma}=i e^{-it\omega_\sigma}\partial_\xi a_\sigma$.
By Plancherel, $Z_j=\sum_\sigma\|\xi^j\partial_\xi a_\sigma\|_2$.
Here $\partial_x$ acts after $X_\sigma$, since
$[\partial_x,X_\sigma]=1$. Both norms require just one Fourier
derivative. In the correction to $X_\sigma F_\sigma$ we isolate
the cubic term without spatial derivatives, since \eqref{ma:pt}
alone does not bound it. It has the form $t\mathcal W_\sigma$ with
\[
 \mathcal W_\sigma(h,v)=\frac{\sigma}{4}\,v(v+\sigma h)(v+2\sigma h).
\]

\begin{proposition}[Weighted estimate]\label{prop:variation}
Consider a smooth real solution of \eqref{KB} and
\eqref{eq:sonicpair} on $[0,T]$ with Schwartz radiation, as in
Proposition~\ref{prop:reg}. Suppose
\begin{align}
 \|h\|_{H^3}+\|v\|_{H^2}&\le\delta,\qquad
 \|xh(0)\|_{H^2}+\|xk(0)\|_{H^1}\le\varepsilon\le\delta,\label{ma:small}\\
 \|(\partial_x^p f)(\partial_x^q g)\|_\infty
 &\le\delta^2/T_*
 \quad (f,g\in\{h,v\},\ p,q\ge0,\ 1\le p+q\le3).
 \label{ma:pt}
\end{align}
Here $p,q$ are integers. For sufficiently small $\delta$ there is
$\nu=C\delta^2<1/6$ such that, with constants independent of $T$,
\begin{align}
 Z_1&\lesssim\varepsilon T_*^\nu+\delta^3,\label{ma:der}\\
 Z_0&\lesssim\varepsilon T_*^\nu+\delta^3+
       t(\|h\|_6+\|v\|_6)^3.\label{ma:low}
\end{align}
More precisely, for each $\sigma=\pm1$,
\begin{equation*}
 \|X_\sigma F_\sigma-t\mathcal W_\sigma(h,v)\|_{H^1}
 \lesssim\varepsilon T_*^\nu+\delta^3 .
 \tag{\theequation a}\label{ma:corrected}
\end{equation*}
\end{proposition}

Only the explicit cubic in \eqref{ma:corrected} can contribute at
order $t^{1/6}$ to $Z_0$. We first prove the estimate with the
Hamiltonian energy. At the end of this section we modify one
coefficient to reduce the order in \eqref{ma:pt} to two.
Both proofs recover the weights from \eqref{ma:elliptic} and
\eqref{ma:split}. The operator $J^{-1}$ in the second weight
saves a derivative on $S$. For the first weight the order of
operations matters. In the second proof we estimate $Y_x$ before
dividing the identity for $H$ by the variable coefficient $m$.
Finite-time persistence of rapid decay justifies the spatial
integrations by parts. No uniform bound on a higher moment enters
the argument.

\subsection{A variation which fixes both sonic parameters}

We seek a variation of \eqref{pair} in divergence form so that
we can estimate its primitive. We keep $\lambda$ free to obtain
one variation of $W,P$ valid at both endpoints. Write $Q_\lambda$
for $\mathcal V_\lambda$, $B_\lambda$ for the transport coefficient
in the flux, and $C_\lambda,L_\lambda$ for the coefficients of
$x,-t$ in the variation below. In polynomial form these are
\begin{align*}
 q&=1+W-P^2/4,\qquad \ell=-2+2W+P^2,\\
 Q_\lambda&=-\lambda^2+\lambda P+q,\qquad
 C_\lambda=\lambda+P/2,\qquad B_\lambda=-2C_\lambda,\\
 L_\lambda&=4\lambda^2+2\lambda P+\ell .
\end{align*}
Suppress subscripts temporarily. The Riccati equations are
\[
 r_x+r^2=Q,\qquad r_t=\partial_x(Br-B_x/2).
\]
For a scalar function $A$ the variation
$\mathfrak d r=\partial_x(Ar-A_x/2)$ induces
\begin{equation}
 (\partial_x+2r)\mathfrak d r
 =2QA_x+Q_x A-A_{xxx}/2=:\mathcal D_Q A .
 \label{ma:ric}
\end{equation}
Indeed the $A_{xx}r$ terms cancel, leaving $2(r_x+r^2)A_x$
and $(r_{xx}+2rr_x)A$ besides the third derivative. The radiation
equations give $Q_t=\mathcal D_Q B$, equivalently
$W_t+(\lambda-P/2)P_t=2QB_x+Q_x B-B_{xxx}/2$.

At fixed $\lambda$, varying $W,P$ changes $Q$ by a polynomial
of degree at most one in $\lambda$. The spatial weight $xC$
instead contributes $2QC=-2\lambda^3+P\lambda^2+O(\lambda)$
to $\mathcal D_Q(xC)$. To remove the two leading powers we can
vary $\lambda$ as well, since $\partial_\lambda Q=P-2\lambda$.
The quadratic multiplier of $\partial_\lambda Q$ should also
vanish at both sonic parameters. This gives
\begin{equation}
 \mathfrak d\lambda=\lambda^2-1,\qquad A=xC-tL .
 \label{ma:direction}
\end{equation}
Only a tangent vector is needed. All the identities below are
differential identities in $W,P$ and the endpoint fields.

The choice of $L$ uses the next flow in the good
Kaup--Broer--Kupershmidt hierarchy \cite{Ito1984,Kupershmidt1985,KS}.
To see the normalization, write
$\mathcal D_Q L=W_L+(\lambda-P/2)P_L$. In addition to the formula
for $P_L$ derived below, the constant term gives
\[
 W_L=\partial_x\big[2W+3W^2+3(1+W)P^2
            -W_{xx}-3P_x^2/4-3PP_{xx}/2\big] .
\]
In the spatial variable $X=2x$ the vector field
$-\tfrac18(W_L+4W_x,P_L+4P_x)$ is the third-order flow described
in \cite[(4.5)]{KS}. We choose the translation term and the factor
$xC$ in \eqref{ma:direction} to satisfy the commutation
and endpoint conditions.

\begin{lemma}\label{lem:varcompat}
There are fields $\mathfrak dW,\mathfrak dP$ independent of $\lambda$
such that
\begin{align}
 \mathcal D_Q A&=\mathfrak dW+(\lambda-P/2)\mathfrak dP
               +(\lambda^2-1)(P-2\lambda),\label{ma:affine}\\
 A_t-\mathfrak dB+AB_x-BA_x&=0,\qquad
 \mathfrak dB=-2(\lambda^2-1)-\mathfrak dP .\label{ma:comm}
\end{align}
\end{lemma}

\begin{proof}
Since $\mathcal D_Q C=-Q_t/2$, the product rule gives
\[
 \mathcal D_Q(xC)=-x Q_t/2+2QC-3C_{xx}/2 .
\]
In $2QC-(\lambda^2-1)(P-2\lambda)$ the cubic and quadratic
terms cancel, leaving $(2W+P^2/2)\lambda+P(q+1)$.
In $\mathcal D_Q L$ the coefficient of $\lambda^3$ is
$-4P_x+4P_x$, and the coefficient of $\lambda^2$ is
$6PP_x-2\ell_x+4q_x=0$. The linear coefficient is
\begin{align*}
 P_L&=(4q+\ell)P_x+2P(\ell_x+q_x)-P_{xxx}\\
    &=\partial_x[-P_{xx}+(2+6W)P+P^3].
\end{align*}
Thus the polynomial on subtracting the spectral variation in
\eqref{ma:affine} is affine. Its slope is
\[
 \mathfrak dP=-xP_t/2+2W+P^2/2-tP_L ,
\]
and the constant coefficient plus $P\mathfrak dP/2$ defines
$\mathfrak dW$.

For \eqref{ma:comm}, $CB_x-BC_x=0$ and $-BC=2C^2$. The terms
containing $xP_t$ cancel and the terms independent of $x,t$
as explicit factors sum to
\[
 -L+2(\lambda^2-1)+2W+P^2/2+2C^2=0 .
\]
The coefficient of $-t$ is $L_t+P_L+LB_x-BL_x$. Directly,
\[
 L_t+LB_x-BL_x
 =2\lambda(P_t+\ell_x)+\ell_t-\ell P_x+P\ell_x .
\]
Here $P_t=-\ell_x$. Substituting $W_t=P_{xxx}/2-2((1+W)P)_x$
and $P_t$ in the last three terms gives
$P_{xxx}-(2+6W+3P^2)P_x-6PW_x=-P_L$, as required.
\end{proof}

For the passage to primitives, put $\mathcal U=A_t-\mathfrak dB+AB_x-BA_x$.
Expansion of the time derivative, using the equation for $r_t$, gives
\begin{equation}
 (Ar-A_x/2)_t-B\partial_x(Ar-A_x/2)
 -(\mathfrak dB)r+(\mathfrak dB)_x/2=\mathcal U r-\mathcal U_x/2 .
 \label{ma:primitivecomm}
\end{equation}
The terms in $r_x$ cancel. This identity proves commutation already
at the level of primitives and fixes any possible integration constant.

At $\lambda=\sigma=\pm1$ the primitive $Ag_\sigma-A_x/2$ tends
to $-\sigma/2$ at both ends, since $Ag_\sigma\to0$ and
$A_x\to\sigma$. For the energy estimate we use the decaying
primitive $G_\sigma=(Ag_\sigma-A_x/2)|_{\lambda=\sigma}+\sigma/2$,
that is,
\begin{align}
 G_\sigma={}&x\big[(\sigma+P/2)g_\sigma-P_x/4\big]-P/4 \nonumber\\
 &-t\big[(2+2\sigma P+2W+P^2)g_\sigma-\sigma P_x-W_x-PP_x\big].
 \label{ma:G}
\end{align}
Define
\[
 H=G_+-G_-,\qquad K=G_++G_-.
\]
Then $\mathfrak d h=H_x$, $\mathfrak d k=K_x$.
By \eqref{ma:ric} and \eqref{ma:affine} the difference of the
two spatial variations is
$H_{xx}+kH_x+hK_x=2\mathfrak dP$.
At these same parameters \eqref{ma:primitivecomm} gives
\[
 (G_\sigma)_t=-(2\sigma+P)(G_\sigma)_x+
       (\partial_x/2-g_\sigma)\mathfrak dP .
\]
Consequently
\begin{equation}
 \begin{aligned}
 \mathfrak dP&=(H_{xx}+kH_x+hK_x)/2,\\
 H_t&=-2K_x-PH_x-h\mathfrak dP,\\
 K_t&=-2H_x-PK_x+(\partial_x-k)\mathfrak dP .
 \end{aligned}\label{ma:lin}
\end{equation}
In particular the variation of $P$ obtained from the polynomial
calculation is exactly the one obtained from $2P=h_x+hk$.

\subsection{The symmetrized system at the level of the primitive}

Recall $m=2+h^2/2$, $d=h/(2m)$, $v=k+d h_x$. Write $\alpha=1/m$
and use subscripts $h$ on functions of $h$ for ordinary derivatives.
To use the Hamiltonian in Section~\ref{sec:reg} we need the
primitive of the variation of $v$. Differentiating $k+d h_x$
in the direction $(H_x,K_x)$ gives
\[
 \mathfrak d v=K_x+d_h h_xH_x+dH_{xx}=\partial_x S,\qquad
 S=K+dH_x .
\]
The fluxes in \eqref{ham:eq} are $mv$ and
$2h+hv^2/2-\alpha h_{xx}-\alpha_h h_x^2/2$, with a minus sign
in front of $\partial_x$. Define
\[
 b=hv,\qquad
 c=2+v^2/2-\alpha_h h_{xx}-\alpha_{hh}h_x^2/2.
\]
The variations of these fluxes are respectively
$mS_x+bH_x$ and
$cH_x+bS_x-\partial_x(\alpha H_{xx})$.
In the second calculation the term $-\alpha_h h_x H_{xx}$
combines with $-\alpha H_{xxx}$. To verify that the same variations
give the primitive equations, use \eqref{ma:lin} to write
$H_t=-\mathfrak d(2k+Ph)$ and
$K_t=\mathfrak d(P_x-2h-Pk)$. Moreover
\[
 S_t-K_t=d_t H_x+d\partial_x H_t=\mathfrak d(d h_t).
\]
This follows from $d_t=d_h h_t$ and
$\partial_x H_t=\mathfrak d h_t$ in the first flux equation.
Hence
\begin{equation}
 H_t=-m S_x-bH_x,\qquad
 S_t=\partial_x(H_{xx}/m)-b S_x-cH_x .
 \label{ma:sym}
\end{equation}

The diagonal terms of the Hamiltonian Hessian are
$c-\partial_x\alpha\partial_x$ and $m$. They define the energy
\[
 E=\frac12\int_\R\left(cH^2+m S^2+H_x^2/m\right)\,dx .
\]
By the one-dimensional Sobolev embedding and \eqref{ma:small},
$|m-2|+|b|+|c-2|\lesssim\delta^2$, since $\alpha_h=-h/m^2$.
Consequently $E\asymp\|H\|_{H^1}^2+\|S\|_2^2$.

Let $u_1=H_x$ in this computation. The highest derivatives in
the energy identity occur in the combination
\begin{align*}
 mS(u_{1,x}/m)_x-(u_1/m)(mS_x)_x
 &=S u_{1,xx}-u_1 S_{xx}-(m_x/m)(S u_1)_x\\
 &=\partial_x[S u_{1,x}-u_1 S_x-(m_x/m)S u_1]
    +(m_x/m)_x S u_1 .
\end{align*}
The remaining cross term is $-cm(HS)_x$.
The transport terms in $H$ and $S$ give
$-cb(H^2)_x/2-mb(S^2)_x/2$, while
\[
 -(u_1/m)(b u_1)_x
 =-\partial_x(bu_1^2/(2m))
   -\tfrac12(b_x/m+b m_x/m^2)u_1^2 .
\]
In particular all terms containing $S_x$ or $H_{xx}$ enter through
a total derivative. If $e=(cH^2+mS^2+u_1^2/m)/2$, the full flux
whose derivative occurs in $e_t$ is
\[
 S u_{1,x}-u_1 S_x-(m_x/m)S u_1-cmHS-be .
\]
Integrating and including the time derivatives of the coefficients gives
\begin{align}
 E'={}&\int_\R\big[(m_x/m)_x u_1 S+(cm)_x H S\big]\,dx \nonumber\\
 &+\frac12\int_\R
 \big[(c_t+(cb)_x)H^2+(m_t+(mb)_x)S^2\big]\,dx \nonumber\\
 &-\frac12\int_\R
 \left(\frac{m_t}{m^2}+\frac{b_x}{m}+\frac{b m_x}{m^2}\right)u_1^2\,dx .
 \label{ma:balance}
\end{align}

Every coefficient multiplying a quadratic expression in
\eqref{ma:balance} is $O(\delta^2/T_*)$. To check this, the only
time derivatives needed are $m_t=h h_t$ and
\[
 c_t=v v_t-\alpha_h h_{xxt}
     -\alpha_{hh}(h_t h_{xx}+h_x h_{xt})
     -\tfrac12\alpha_{hhh} h_t h_x^2 .
\]
Insert \eqref{ham:eq}. The terms in $c_t$ with three derivatives
on a single factor are exactly
\[
 \alpha v h_{xxx}+\alpha_h m v_{xxx}+\alpha_h h v h_{xxx}
 =\alpha v h_{xxx}-\alpha h v_{xxx}-\alpha^2 h^2 v h_{xxx}.
\]
In particular $h v_{xxx}$ is controlled as a product in $L^\infty$.
We do not use an $L^2$ bound for $v_{xxx}$. In $c_t$ and in
the spatial coefficient derivatives of \eqref{ma:balance}, each
product has at least two field factors after writing
$\alpha_h=-h/m^2$. Its total spatial differentiation order lies
between one and three. Apply \eqref{ma:pt} to the two factors of
highest differentiation order. All other factors have at most one
derivative and are bounded by \eqref{ma:small}. Thus
\[
 |E'|\lesssim\delta^2 T_*^{-1} E .
\]

At time zero the inequality
$\|h(0)\|_{H^1}+\|k(0)\|_2\lesssim\varepsilon$ follows by applying
\[
 \langle\partial_x^{j+1}(xf),\partial_x^jf\rangle
     =(j+1/2)\|\partial_x^j f\|_2^2
\]
to the real functions $h(0)$ for $j=0,1$ and $k(0)$ for $j=0$.
The identity follows by expanding the derivative and integrating
$x\partial_x|\partial_x^j f|^2/2$. In \eqref{ma:G} the $xP_x$ terms
cancel in $H$. At $t=0$ this gives
\[
 H=xk+P(xh)/2,\qquad K=xh+P(xk)/2-xP_x/2-P/2.
\]
For later use we keep track of the low norms needed here.
We have $\|P\|_2\lesssim\varepsilon$ by $2P=h_x+hk$ and
$\|k\|_\infty+\|P\|_\infty\lesssim\delta$ by \eqref{ma:small}.
Also
\[
 2xP_x=xh_{xx}+(xh_x)k+h(xk_x),\quad
 xh_{xx}=(xh)_{xx}-2h_x,\quad xf_x=(xf)_x-f .
\]
Thus $\|xP_x\|_2\lesssim\varepsilon$. In $H_x$ write $(xh)P_x=h(xP_x)$.
This proves $\|H(0)\|_{H^1}+\|K(0)\|_2\lesssim\varepsilon$ and
hence $\|S(0)\|_2\lesssim\varepsilon$. Gronwall's inequality yields
\begin{equation}
 \|H\|_{H^1}+\|S\|_2\lesssim E^{1/2}
       \lesssim\varepsilon T_*^\nu,\qquad \nu=C\delta^2 .
 \label{ma:energy}
\end{equation}

\subsection{Exact formulas relating the primitives to the linear weights}

To compare $H,S$ with $X_\sigma F_\sigma$ we first identify the
linear terms proportional to $t$. Since
$j(\xi)\omega_\sigma'(\xi)=\sigma(2+\xi^2)$, set
$N=2-\partial_x^2$, so $\omega_\sigma'(D_x)=\sigma NJ^{-1}$.
In \eqref{ma:H}--\eqref{ma:L} below, $R_1,R_2$ collect the
nonlinear terms multiplying $-t$, and $U$ collects the derivative
terms multiplying $xh$. Explicitly,
\begin{align*}
 R_1&=\tfrac h2\left(h^2+\tfrac32 m v^2+\tfrac{3}{2m}h_x^2\right),\\
 R_2&=\tfrac32 h^2v+\tfrac{4+3h^2}{8}v^3
       -3d(h_xv_x+h_{xx}v)-\tfrac32 d_h h_x^2v,\\
 U&=\tfrac14(d h_{xx}+h_x^2/m^2).
\end{align*}

\begin{lemma}\label{lem:varweights}
One has the identities
\begin{align}
 H&=xm v/2-t(Nh+R_1),\label{ma:H}\\
 S&=xJ^2h+(xh)(v^2/4+U)-h_x/(2m)-t(Nv+R_2).\label{ma:L}
\end{align}
\end{lemma}

\begin{proof}
Denote the coefficients of $-t$ in \eqref{ma:G} after subtraction
and addition by $T_H,T_K$, respectively. The remaining terms give
\[
 H=x(k+Ph/2)-tT_H,\qquad
 K=x\big[J^2h+h(k^2-k_x)/4\big]-P/2-tT_K .
\]
Here the second formula uses $2P=h_x+hk$. In the first formula
$k+Ph/2=mv/2$. When $dH_x$ is added to $K$, the constant term
becomes $-P/2+dmv/2=-h_x/(2m)$. The additional coefficient of
$x$ beyond $J^2h$ is
\[
 h(k^2-k_x)/4+d(mv)_x/2
 =\tfrac h4\big[v^2+(d^2+d_h)h_x^2+d h_{xx}\big]
 =h(v^2/4+U),
\]
where $d^2+d_h=1/m^2$. In particular there is no weighted $v_x$.

For the time coefficients, use
$2W=k_x+(h^2+k^2+P^2)/2$ to get
\begin{align*}
 T_H&=(2+2W+P^2)h+2Pk-2P_x\\
    &=Nh+\tfrac h2(h^2+3k^2+3P^2),\\
 T_K&=(2+2W+P^2)k+2Ph-2W_x-2PP_x\\
    &=Nk+\tfrac k2(3h^2+k^2+3P^2)-3PP_x .
\end{align*}
Since $k=v-d h_x$ and $P=\alpha h_x+hv/2$, we have
$k^2+P^2=(mv^2+\alpha h_x^2)/2$. This proves $T_H=Nh+R_1$.

To verify the second time coefficient, put $p=h_x$, $q_2=h_{xx}$.
The commutator $-N(dp)+dNp$ is
$3d_h p q_2+d_{hh}p^3$. Hence
\begin{align*}
 T_K+d(T_H)_x-Nv
 &=3d_h p q_2+d_{hh}p^3
   +\tfrac32 h^2 k+\tfrac k4(mv^2+\alpha p^2)+kP^2\\
 &\quad -3PP_x+d(R_1)_x .
\end{align*}
Here
\begin{align*}
 P_x&=\alpha q_2+\alpha_h p^2+pv/2+h v_x/2,\\
 (R_1)_x&=\tfrac32 h^2p+\tfrac34(m+h^2)pv^2
       +\tfrac32 hm v v_x+\tfrac34(\alpha+h\alpha_h)p^3
       +\tfrac32 h\alpha p q_2 .
\end{align*}
The $h^2 k$ and $dh^2p$ terms give $3h^2v/2$. For clarity the
remaining coefficients are listed before and after simplification,
using $\alpha_h=-h\alpha^2$ and $d=h\alpha/2$.
\[
\renewcommand{\arraystretch}{1.17}
\begin{array}{c|l|c}
 &\text{coefficient}&\text{value}\\ \hline
 v^3 &(m+h^2)/4 &(4+3h^2)/8\\
 pv^2&d(m+h^2)/2+h\alpha-3h/4 &0\\
 p^2v&\alpha/4+\alpha^2-dh\alpha-3(\alpha+h\alpha_h)/2&-3d_h/2\\
 p^3&d_{hh}-d(\alpha/4+\alpha^2)-3\alpha\alpha_h
       +3d(\alpha+h\alpha_h)/4&0\\
 p q_2&3d_h-3\alpha^2+3dh\alpha/2&0\\
 v q_2,\ p v_x&-3h\alpha/2&-3d\\
 v v_x&-3h^2/4+3dhm/2&0
\end{array}
\]
The resulting expression is $R_2$. This proves \eqref{ma:L}.
\end{proof}

\subsection{Recovering one Fourier derivative}

\begin{proof}[Completion of the proof of Proposition~\ref{prop:variation}]
Taking the sum and difference of the two linear weights separates
the terms to be compared with $H$ and $S$. Indeed
$\omega_\sigma'(D_x)=\sigma NJ^{-1}$ gives
\[
 2X_\sigma F_\sigma=Y+\sigma Z,\qquad
 Y=xv-tNh,\qquad Z=xJh-tNJ^{-1}v .
\]
To compare with $S$ we need $JZ$. The commutator
$[J,x]=-\partial_x J^{-1}/4$, with symbol $-ij'(\xi)$, gives
$JZ=xJ^2h-h_x/4-tNv$.
From \eqref{ma:H} and \eqref{ma:L},
\begin{align}
 Y&=2H/m+t[(2/m-1)Nh+2R_1/m],\label{ma:Y}\\
 JZ&=S-hv(xv)/4-(xh)U+(1/(2m)-1/4)h_x+tR_2 .\label{ma:Z}
\end{align}

\phantomsection\label{ma:common}
\lead{Estimates common to the two energies.}
Put $M_0=\|h\|_{H^1}+\|v\|_2$ and $E_*=\|H\|_{H^1}+\|S\|_2$.
For now we use only $M_0+\|v\|_\infty\lesssim\delta$ and the
products of order at most two in \eqref{ma:pt}. First we bound
$xh$ independently of $Y,Z$. Using $J^2(xh)=xJ^2h-h_x/2$
directly in \eqref{ma:L} gives
\begin{equation}
 (J^2+v^2/4+U)(xh)
 = S+\left(\tfrac1{2m}-\tfrac12\right)h_x+t(Nv+R_2).
 \label{ma:elliptic}
\end{equation}
We have $\|Nv\|_{H^{-2}}\lesssim M_0$ and
$\|R_2\|_2\lesssim\delta^2 M_0$. Indeed for the terms with
derivatives in $R_2$ put $h_xv_x,hh_{xx},h_x^2$ in $L^\infty$,
leaving $h$ or $v$ in $L^2$. Likewise
$\|U\|_\infty\lesssim\delta^2/T_*$. Apply $J^{-2}:H^{-2}\to L^2$
and absorb the potential of size $O(\delta^2)$ to get
\[
 \|xh\|_2\lesssim E_*+T_*M_0,\qquad
 \|(xh)U\|_2\lesssim\delta^2(E_*/T_*+M_0).
\]
We will use the product without differentiating it.

For the other weight, substitute
$hv(xv)/4=hv[H+t(Nh+R_1)]/(2m)$ in \eqref{ma:Z}. Define
\begin{align*}
 P_Y&=\tfrac32hv^2,&D_Y&=\tfrac{h^2}{2m}h_{xx}+\tfrac{3h}{2m^2}h_x^2,\\
 P_Z&=h^2v+\tfrac12 v^3,&D_Z&=-3d h_xv_x-2d h_{xx}v-\tfrac{3}{2m^2}h_x^2v .
\end{align*}
We obtain the exact decomposition
\begin{equation}\label{ma:split}
 \begin{aligned}
 Y&=2H/m+t(P_Y+D_Y),\\
 JZ&=S-\tfrac{hv}{2m}H-(xh)U-\tfrac{h^2h_x}{8m}+t(P_Z+D_Z).
 \end{aligned}
\end{equation}
Indeed $(2/m-1)2h$ cancels the pure $h^3$ term in $2R_1/m$.
In the second line write
$Nh+R_1=mh-h_{xx}+3hmv^2/4+3hh_x^2/(4m)$.
Subtracting $hv(Nh+R_1)/(2m)$ from $R_2$ cancels $3h^2v^3/8$,
changes $-3d h_{xx}v$ to $-2d h_{xx}v$, and gives
$-3(d_h+d^2)h_x^2v/2$ with $d_h+d^2=1/m^2$.

The same second-order pairs control $D_Y,D_Z$. For
$\partial_xP_Y,\partial_xP_Z$ use a first-order pair and put
the remaining undifferentiated factor in $L^2$. Thus
\[
 \|D_Y\|_2+\|D_Z\|_2+\|\partial_xP_Y\|_2+
 \|\partial_xP_Z\|_2\lesssim M_0\delta^2/T_* .
\]
To recover $Z_x$ use the first multiplier bound below on $S$,
$(xh)U$, $h^2h_x$ and $tD_Z$, and the second on $tP_Z$,
\[
 \|J^{-1}f\|_{H^1}\le2\|f\|_2,\qquad
 \|(J^{-1}-1)f\|_{H^1}\lesssim\|\partial_x f\|_2 .
\]
Indeed $\langle\xi\rangle|1/j(\xi)-1|\lesssim|\xi|$. Since
$\|h^2h_x\|_2\lesssim M_0\delta^2$, we have proved
\[
 \|Y-2H/m-tP_Y\|_2+
 \left\|Z-J^{-1}\left(S-\tfrac{hv}{2m}H\right)-tP_Z\right\|_{H^1}
 \lesssim\delta^2(M_0+E_*/T_*).
\]

\lead{The remaining derivative.}
Under \eqref{ma:small} and \eqref{ma:energy}, the right side is
$O(\delta^3)$. For $Y$ we still need
$t\|\partial_x D_Y\|_2\lesssim\delta^3$. Up to bounded smooth
coefficients of $h$, $\partial_xD_Y$ consists of
$h^2h_{xxx},hh_xh_{xx},h_x^3$. The first costs
$\|h h_{xxx}\|_\infty\|h\|_2$ by the third-order bound in
\eqref{ma:pt}. The others use the same second-order pairs as
before, leaving $h_x$ in $L^2$. We conclude that
\begin{equation}\label{ma:remainder}
 \left\|X_\sigma F_\sigma-\frac Hm
  -\frac{\sigma}{2}J^{-1}\left(S-\frac{hv}{2m}H\right)
  -\frac t2(P_Y+\sigma P_Z)\right\|_{H^1}\lesssim\delta^3 .
\end{equation}
Use \eqref{ma:energy}, the bounded $W^{1,\infty}$ norm of $1/m$,
and $(P_Y+\sigma P_Z)/2=\mathcal W_\sigma$. This proves
\eqref{ma:corrected} without a bound on $S_x$. Finally,
$\|\mathcal W_\sigma\|_2\lesssim(\|h\|_6+\|v\|_6)^3$ and
$t\|\partial_x\mathcal W_\sigma\|_2\lesssim\delta^3$ prove
\eqref{ma:der} and \eqref{ma:low}.
\end{proof}

\begin{remark}[The coarse moment from the sonic densities]
There is a second way to obtain the $L^2$ bound on $xh$ used above.
With $e_\sigma=g_\sigma^2+P^2/4$ and flux $\mathcal J_\sigma$ from
\eqref{flux}, set $\mathfrak M^2=\sum_\sigma\int x^2 e_\sigma\,dx$.
Then
\begin{align*}
 |(\mathfrak M^2)'|
 &=2\left|\sum_\sigma\int x\big[(2\sigma+P)e_\sigma
                 -g_\sigma P_x+PW\big]\,dx\right|\\
 &\lesssim\mathfrak M
 \left(\sum_\sigma\|g_\sigma\|_2+\|P\|_{H^1}+\|W\|_2\right)
 \lesssim\delta\mathfrak M .
\end{align*}
Here $\|P\|_\infty\lesssim\delta$, and \eqref{eq:hkfields}
and \eqref{ma:small} give the last inequality. Initially
$2xP=xh_x+(xh)k$ gives $\mathfrak M(0)\lesssim\varepsilon$.
Integrating the inequality for $(\mathfrak M^2+\eta^2)^{1/2}$
and taking $\eta\downarrow0$ yields
$\|xh\|_2\lesssim\mathfrak M\lesssim\varepsilon+\delta t$.
\end{remark}

\subsection{A weighted estimate with fewer derivatives}

The two places where three derivatives entered the estimates were
$c_t,(cm)_x$ in the balance law and $\partial_xD_Y$ in the recovery.
We give a variant which avoids both costs. It concerns the weighted
estimate alone. The dispersive argument still uses the high Sobolev
bounds of Section~\ref{sec:reg}.

\begin{proposition}[Second-order product bounds]\label{prop:variation-low}
For a smooth real solution of \eqref{KB} and \eqref{eq:sonicpair}
with radiation in $C^1([0,T];\mathcal S(\R))$, assume only
\begin{equation}\label{ma:two}
 \begin{aligned}
 \|xh(0)\|_{H^2}+\|xk(0)\|_{H^1}&\le\varepsilon\le\delta\ll1,\\
 \|(\partial_x^p f)(\partial_x^q g)\|_\infty
 &\le\delta^2/T_*
 \quad(f,g\in\{h,v\},\ p,q\ge0,\ 1\le p+q\le2).
 \end{aligned}
\end{equation}
Then for $\nu=C\delta^2<1/6$,
\begin{equation}\label{ma:two-result}
 \|H\|_{H^1}+\|S\|_2+
 \sum_{\sigma=\pm1}\|X_\sigma F_\sigma-t\mathcal W_\sigma(h,v)\|_{H^1}
 +Z_1\lesssim\varepsilon T_*^\nu .
\end{equation}
In particular \eqref{ma:der}--\eqref{ma:low} hold. Among the products
with two derivatives on one field only $h h_{xx}$ is needed.
\end{proposition}

\begin{proof}
\lead{Low norms and initial energy.}
Set $r=\delta T_*^{-1/2}$. By \eqref{ma:two},
$|h_x|,|v_x|\le r$. The initial moment calculation preceding
\eqref{ma:energy} gives $\|h(0)\|_{H^1}+\|k(0)\|_2\lesssim\varepsilon$
and hence $\|v(0)\|_2\lesssim\varepsilon$. Recall the Hamiltonian
$\mathcal H$ of Section~\ref{sec:reg}. With
$A=2h+hv^2/2-\alpha h_{xx}-\alpha_h h_x^2/2$ and $B=mv$,
\[
 \frac{d}{dt}\mathcal H=\int(Ah_t+Bv_t)\,dx=-\int(AB)_x\,dx=0 .
\]
While $\|h\|_\infty\le1$, the Hamiltonian controls
$\|h\|_{H^1}^2+\|v\|_2^2$. Thus
$\|h\|_{H^1}+\|v\|_2\lesssim\varepsilon$, closing this condition
by continuity and Sobolev embedding. For $f=h,v$, integration
of $(f^4)_x$ yields
\[
 \|f\|_\infty^4\le2\|f\|_2^2\|(f^2)_x\|_\infty
 \lesssim\varepsilon^2 r^2 .
\]
In particular $\|P\|_\infty+\|k\|_\infty\lesssim\delta$ and
$\|P\|_2\lesssim\varepsilon$. These are precisely the bounds used
at time zero for $H,K,S$. In particular $xk_x$ in $xP_x$ is controlled
by the initial moment of $k$ and its $L^2$ norm.

\lead{Smoothing one energy coefficient.}
Fix a nonnegative $\rho\in C_c^\infty((-1,1))$ with integral one.
Set $w=\rho*v$ and $\widetilde c=2+w^2/2$. Use
\[
 \widetilde E=\frac12\int
 \left(\widetilde c H^2+mS^2+H_x^2/m\right)dx
 \asymp\|H\|_{H^1}^2+\|S\|_2^2 .
\]
Keep $c$ in the evolution \eqref{ma:sym}. Then
$-\widetilde c m H S_x-cmS H_x
 =-\widetilde c m(HS)_x+m(\widetilde c-c)S H_x$.
Thus $\widetilde E'$ is given by \eqref{ma:balance} with
$c$ replaced throughout by $\widetilde c$ and the extra integral
$\int m(\widetilde c-c)S H_x\,dx$. In particular the coefficient
of $S H_x$ becomes
\[
 (m_x/m)_x+m(\widetilde c-c)
 =\frac m2(w^2-v^2)+\frac{h_x^2}{2m},
\]
using $\alpha_h=-h/m^2$ and
$\alpha_{hh}=-1/m^2+2h^2/m^3$.

We have $\|\rho*v^2-v^2\|_\infty\lesssim r^2$ from
$\|(v^2)_x\|_\infty\le2r^2$. For $|x-y|\le1$,
$|v(y)-w(x)|\le2r$ by the bound on $v_x$. Consequently
\[
 (\rho*v^2)(x)-w(x)^2
 =\int\rho(x-y)(v(y)-w(x))^2\,dy\le4r^2 .
\]
On the same set,
$|w(x)|(|h_x(y)|+|v_x(y)|)\lesssim r^2$ by adding and subtracting
$v(y)$ and using \eqref{ma:two}. This bounds $\widetilde c_x=w w_x$.
For $\widetilde c_t=w w_t$ write
\[
 w_t=-\rho*(2h+hv^2/2)_x
       +\rho''*(\alpha h_x)-\rho'*(\alpha_h h_x^2/2).
\]
Indeed $\alpha h_{xx}+\alpha_h h_x^2/2
=(\alpha h_x)_x-\alpha_h h_x^2/2$.
In each convolution one derivative on a field pairs with $w(x)$.
The other factors are bounded and the kernels have fixed $L^1$
norms. Hence $|\widetilde c_t|\lesssim r^2$.
The remaining coefficients involve $m_x,b_x,m_t=-h(mv)_x$
and bounded factors, so $|\widetilde E'|\lesssim r^2\widetilde E$.
Gronwall gives the primitive bounds in \eqref{ma:two-result}.

\lead{Recovering the weights.}
Here $M_0\lesssim\varepsilon$, $\|v\|_\infty\lesssim\delta$
and $E_*\lesssim\varepsilon T_*^\nu$. The
\hyperref[ma:common]{common estimates} from \eqref{ma:elliptic}
and \eqref{ma:split}, together with
$\|H/m\|_2+\|hvH/m\|_2\lesssim E_*$, give
\[
 \|xh\|_2\lesssim\varepsilon T_*,\qquad
 \|Y-tP_Y\|_2+\|Z-tP_Z\|_{H^1}\lesssim\varepsilon T_*^\nu .
\]
It remains to control $Y_x$ without differentiating $D_Y$.
For $Y_x$ use \eqref{ma:H} before dividing by $m$. Then
\[
 Y=H-xh^2v/4+tR_1,\qquad
 \partial_x(xh^2v)=h^2v+(xh)(2h_xv+h v_x).
\]
The last expression costs $O(\varepsilon\delta^2)$ in $L^2$.
Also $\|\partial_x R_1\|_2\lesssim\varepsilon r^2$. In the only
term with two derivatives on one factor write
$h h_xh_{xx}=h_x(h h_{xx})$ and put $h_x$ in $L^2$.
This gives $\|Y_x\|_2\lesssim\varepsilon T_*^\nu$ directly.
Since $t\|\partial_x P_Y\|_2\lesssim\varepsilon\delta^2$, this
also controls $Y-tP_Y$ in $H^1$. Finally
\[
 2(X_\sigma F_\sigma-t\mathcal W_\sigma)
   =(Y-tP_Y)+\sigma(Z-tP_Z).
\]
The bound on the corrected weight follows. Adding back
$t\|\partial_x\mathcal W_\sigma\|_2\lesssim\varepsilon\delta^2$
gives the estimate on $Z_1$.
\end{proof}
\section{Dispersive bounds and the Fourier bootstrap}\label{sec:disp}

For Theorem~\ref{th:scattering} we first improve both derivative
bounds in \eqref{di:boot} and the supremum up to the entry time
of each frequency. The resulting estimates \eqref{di:ww} and
\eqref{di:entry} leave only the supremum after entry to be
controlled by the Fourier equation in Section~\ref{sec:scattering}.

\subsection{Choice of the norms}
We work with the solutions of Proposition~\ref{prop:reg}.
In particular \eqref{di:sob} gives, independently of the bootstrap,
\[
 \|\br{\xi}^{20}a_\s(t)\|_2
 \lesssim\|v(t)\|_{H^{20}}+\|h(t)\|_{H^{21}}\lesssim\varepsilon ,
\]
since $v=k+d(h)h_x$ and $J$ has order one. We will use this bound
both for the Fourier tail and in Lemma~\ref{le:point}.

The two derivative norms allow different growth rates. On a sound
interval of length $t^{1/3}$, fields of size $t^{-1/3}$ give the
cubic correction in \eqref{ma:corrected} an $L^2$ scale
$t(t^{-1/3})^3t^{1/6}=t^{1/6}$. One spatial derivative removes
this growth by \eqref{ma:der}. For the supremum we take ten
powers of frequency, leaving half a power to spare in
\eqref{di:tail}.

Write $p=|\xi|$, $T_*=1+t$, $M=10$, $\nu_*=1/1000$ and
$\delta=C_0\varepsilon$ with $C_0$ a large fixed constant.
On $[0,T]$, $T\ge1$, assume
\begin{equation}
 \mathcal B(t):=\max_\sigma\big(\|\langle\xi\rangle^M a_\sigma\|_\infty+
 T_*^{-1/6}\|\partial_\xi a_\sigma\|_2+
 T_*^{-\nu_*}\|\xi\partial_\xi a_\sigma\|_2\big)\le\delta .
 \label{di:boot}
\end{equation}
All three norms are continuous by the finite-time persistence in Section~\ref{sec:reg}. Estimates below are independent of higher Schwartz seminorms. For $p\ge1$, integrate the derivative of $|a_\s|^2$ towards the appropriate infinity to find
\begin{equation}
 |a_\s(t,\xi)|^2\le 2 p^{-21}\|\langle\eta\rangle^{20} a_\s(t,\eta)\|_2
 \|\eta\partial_\eta a_\s(t,\eta)\|_2
 \lesssim \varepsilon\delta T_*^{\nu_*}p^{-21}.\label{di:tail}
\end{equation}
Indeed $\br{\eta}^{-20}|\eta|^{-1}\le p^{-21}$ on the half-line of
integration. To start on $[0,1]$, use \eqref{di:sob} independently of
\eqref{di:boot}. Sobolev embedding gives \eqref{ma:pt} with
$C\varepsilon$ in place of $\delta$ and $\|h\|_6+\|v\|_6\lesssim\varepsilon$.
Proposition~\ref{prop:variation} therefore gives $Z_0+Z_1\lesssim\varepsilon$.
On $|\xi|\le1$ use $H^1_\xi$ embedding. On $|\xi|\ge1$ use the first
inequality of \eqref{di:tail} with this bound on $Z_1$. This controls
the remaining norm by $C\varepsilon$ as well.

For $t\ge1$ the two terms in the minimum in \eqref{def:error}
agree at $p^{10}=t^{1/20}$. This determines the cutoff
$B=B(t)=t^{1/200}$. For $p\le B$ the scattering weight
$\mathfrak w(t,p)$ is comparable to $\br{\xi}^M$. For $p\ge B$
we use the gain $p^{-1/2}$ left by \eqref{di:tail} after taking
the square root and multiplying by $\br{\xi}^M$, once we have
improved the derivative bounds. The Fourier equation will be
used for all $p\ge t^{-1/3}$.

\subsection{Pointwise estimates on the whole line}
Near zero, $\omega_\s'(\xi)=\s(2+3\xi^2/4+O(\xi^4))$.
Thus at a small stationary frequency, $|x-2\s t|$ is comparable
to $t|\xi|^2$. We measure distance to the nearer sound ray by
$R$ and use the corresponding frequency scale $\mu$, cut off
below at the cubic scale and above at one,
\[
 R=\min_{\s=\pm1}|x-2\s t|,\qquad
 \mu=\min\left(1,\max(t^{-1/3},(R/t)^{1/2})\right).
\]
Use $R_\s=|x-2\s t|$ and $\mu_\s$ for single-branch analogues.
\begin{lemma}\label{le:point}
For solutions of Proposition~\ref{prop:reg} satisfying \eqref{di:boot},
the following estimates hold for $1\le t\le T$ and $u=h,v,k$.
\begin{equation}
 |u|\lesssim\delta(t\mu)^{-1/2},\qquad
 |\partial_x^l u|\lesssim \delta t^{-1/2}\mu^{1/2}\quad(1\le l\le4).
 \label{di:lin}
\end{equation}
The same estimates hold for each $F_\s$, and for $h$ also at order
five. Where $\s x/t\le 2-\eta$ for fixed $\eta>0$, the individual
waves $F_\s$ and $J^{-1}F_\s$ are $O_\eta(\delta t^{-5/6})$
through one derivative.
\end{lemma}

\begin{proof}
We record two one-dimensional estimates. For a phase $\varphi$ with $|\varphi''|\ge L>0$ on a bounded interval and an $H^1$ amplitude $b$ there,
\begin{equation}
 \left|\int e^{i\varphi}b\right|
 \lesssim L^{-1/2}\|b\|_\infty+L^{-3/4}\|b'\|_2.
 \label{di:vdc}
\end{equation}
Indeed, changing variables $w=\varphi'$ gives
\[
 |\{|\varphi'|\le\sqrt L\}|\le 2L^{-1/2},\qquad
 \int_{|\varphi'|>\sqrt L}\frac{dx}{|\varphi'|^2}
 \le \frac1L\int_{|w|>\sqrt L}\frac{dw}{w^2}=2L^{-3/2}.
\]
Use the first bound on the small derivative set. On its complement
integrate by parts once. The boundary terms and the variation of
$1/\varphi'$ cost $O(L^{-1/2})\|b\|_\infty$ by monotonicity.
Cauchy--Schwarz and the second bound give $O(L^{-3/4})\|b'\|_2$.
For a constant on any subinterval only the first term is needed.

If $|\varphi'|\gtrsim H$ on an interval where it is monotone, the same integration yields
\begin{equation}
 \left|\int e^{i\varphi}b\right|\lesssim H^{-1}
 (\|b\|_\infty+\|b'\|_1).
 \label{di:nonst}
\end{equation}
A fixed finite subdivision is harmless. We apply these formulas to
$\varphi=x\xi-t\omega_\s(\xi)$. In particular
\[
 \omega_\s'=\s(2+\xi^2)/j,\qquad
 \omega_\s''=\s\xi(3+\xi^2/2)/(2j^3).
\]
On a half-axis the velocity is strictly monotone. Write
\[
 d_\s=\s x/t-2,\quad
 V(\xi)=\omega_+'(\xi)-2=\frac{\xi^2(3+\xi^2)}{j(2+\xi^2+2j)},
 \quad \varphi'=\s t(d_\s-V).
\]
Thus $V\asymp\xi^2$ for $|\xi|\le2$ and $V\asymp|\xi|$ for $|\xi|\ge1$.
Use a smooth low cutoff equal to one on $|\xi|\le1$ and zero on $|\xi|\ge2$.

\paragraph{Low frequencies.}
Fix the sign and write $\lambda=t^{-1/3}$,
$r=\mu_\s=\min(1,\max(\lambda,|d_\s|^{1/2}))$, $u=tr^3\ge1$.
A derivative of order $l$ contributes $(i\xi)^l$, with an additional
$j^{-1}$ for $h$. On a signed annulus $|\xi|\sim N$ in the low region,
this multiplier times a smooth cutoff has supremum $O_l(N^l)$ and
derivative $O_l(N^{l-1})$. Multiplying by $a_\s$ gives an amplitude $b$ with
\[
 \|b\|_\infty\lesssim\delta N^l,\qquad
 \|b'\|_2\lesssim\delta N^l(t^{1/6}+N^{-1/2}).
\]
The same estimates hold on a block $|\xi|\lesssim N$ containing zero.

Treat $|\xi|\le c r$ as one block, with a smooth cutoff supported on
$|\xi|\le 2cr$ and $c$ fixed small. If $r=\lambda$, the absolute integral
costs $C\delta r^{1+l}=C\delta r^l(tr)^{-1/2}$. Otherwise
$|d_\s|\ge r^2$, including at the upper cap, and $V\le r^2/2$ on this block.
Use \eqref{di:nonst} once on each half with $H\asymp tr^2$ to obtain
\[
 C\delta r^l\frac{1+t^{1/6}\sqrt r}{tr^2}
 =C\delta r^l(tr)^{-1/2}(u^{-1/2}+u^{-1/3}).
\]
Here $\|b'\|_1\lesssim\sqrt r\,\|b'\|_2$. Grouping the block before
integrating avoids a logarithm.

Split the rest into smooth signed dyadic annuli. For the bounded
number of scales $N\sim r$, \eqref{di:vdc} with $L\asymp tN$ gives
\[
 C\delta N^l(tN)^{-1/2}
 \left(1+(tN^3)^{-1/12}+(tN^3)^{-1/4}\right).
\]
The last two factors arise from differentiating the profile and the
cutoff or multiplier, respectively. Both are bounded since $tN^3\gtrsim1$.
The curvature estimate is used only on intervals separated from zero.

On the remaining annuli $N\gg r$, we have $r<1$, $|d_\s|\le r^2$
and $V\gtrsim N^2$, with $V\ge2r^2$ by taking the comparison constant
large. By \eqref{di:nonst}, the sum for $l=0,1$ costs
\[
 C\delta\sum_{N\gg r}\left(t^{-1}N^{l-2}+t^{-5/6}N^{l-3/2}\right)
 \lesssim\delta r^l(tr)^{-1/2}(u^{-1/2}+u^{-1/3}).
\]
Both series are geometric. For $2\le l\le5$ use $N^l\lesssim N$ in
the amplitude estimates before summation. Finally, if $d_\s\le-\eta$,
use \eqref{di:nonst} on each half of the entire low interval with
$H=\eta t$ to get $C_\eta\delta t^{-5/6}$ at all these orders.

\paragraph{High frequencies.}
Let $q=l$ for $F_\s,v$ and $q=\max(0,l-1)$ for $h$. Thus $q\le4$.
Above $P_*=t^{1/20}$, allowing fixed overlap, the absolute integral costs
\[
 C\|\br{\xi}^{20}a_\s\|_2
 \left(\int_{|\xi|\gtrsim P_*}|\xi|^{2q-40}\,d\xi\right)^{1/2}
 \lesssim\varepsilon P_*^{q+1/2-20}.
\]
This uses \eqref{di:sob}. It gives $O(\varepsilon t^{-31/40})$,
improving to $O(\varepsilon t^{-37/40})$ for $q\le1$.

On signed shells $1\lesssim N\lesssim P_*$ divide the multiplier
by $N^q$. The resulting amplitude $b$, including the cutoff, obeys
\[
 \|b\|_\infty\lesssim\delta N^{-M},\qquad
 \|b'\|_2\lesssim\delta(t^{\nu_*}N^{-1}+N^{-M-1/2}),
\]
using the last norm of \eqref{di:boot}. If $\mu\ge c_0>0$, use
\eqref{di:vdc} with $L\gtrsim t$. After restoring $N^q$ the sum costs
\[
 C\delta\sum_N\left(t^{-1/2}N^{q-M}+t^{-3/4+\nu_*}N^{q-1}\right)
 \lesssim\delta(t^{-1/2}+t^{-3/5+\nu_*}).
\]
The term from the differentiated cutoff is absorbed in the first summand.
In the second we used $\sum_N N^{q-1}\lesssim P_*^3$ for $0\le q\le4$.

If $\mu<c_0$, choose the nearer sign $\tau$. Then
$|d_\tau|\le c_0^2$ and $d_{-\tau}=-4-d_\tau$.
Take $c_0^2<V(1)/2$. On both high branches $|\varphi'|\gtrsim tN$.
The same bound holds with an $\eta$-dependent constant whenever
$d_\s\le-\eta$. Using \eqref{di:nonst} and
$\|b'\|_1\lesssim\sqrt N\|b'\|_2$ gives
\[
 C\delta\sum_N\left(t^{-1}N^{q-1-M}+t^{-1+\nu_*}N^{q-3/2}\right)
 \lesssim\delta(t^{-1}+t^{-7/8+\nu_*}).
\]
Here $\sum_N N^{q-3/2}\lesssim P_*^{5/2}$. This suffices down to $\mu=t^{-1/3}$, where the required derivative
bound is $O(\delta t^{-2/3})$. Together with the tail for $q\le1$
it also gives the asserted $O_\eta(\delta t^{-5/6})$ at orders zero and
one on a wholly nonstationary branch.

For $\mu\ge c_0$ the scales $\mu$ and $\mu_\s$ are comparable.
For $\mu<c_0$ the farther sign is wholly nonstationary at low frequency
as well, so its derivatives also satisfy the estimate with the smaller
$\mu$. This proves the bounds for $F_\s,h,v$. Write
$A=\delta(t\mu)^{-1/2}$ and $D=\delta t^{-1/2}\mu^{1/2}$.
In $\partial_x^l(d(h)h_x)$ for $0\le l\le4$, terms without a derivative
on $d(h)$ cost $O(AD)$ since $d(0)=0$, using $\partial_x^5h$ at the top
order. All others contain at least two differentiated factors and cost
$O(D^2)$. Since $D\le A\le\delta$ and $AD=\delta^2/t$,
$\|k-v\|_{W^{4,\infty}}\lesssim\delta^2/t$. This proves the lemma.
\end{proof}

\begin{remark}[The Sobolev input at the top order]
At a fixed time the three norms in \eqref{di:boot} alone allow a loss at $x=2t$.
For $t\ge1$ take $N=t^{2(1-\nu_*)/15}$ and set
\[
 a_+(t,\xi)=c\delta N^{-10}\chi(\xi/N)
                   e^{it(\omega_+(\xi)-2\xi)},\qquad a_-=0,
\]
where $\chi$ is smooth, even, nonnegative, nonzero and supported in
$1<|z|<2$. These profiles have the symmetry of real fields.
The weighted supremum is $O(c\delta)$ and $|\omega_+'-2|\lesssim N$
on the support. Thus
\[
 \|\xi\partial_\xi a_+\|_2
 \lesssim c\delta(N^{-19/2}+tN^{-15/2})\lesssim c\delta t^{\nu_*},
 \qquad \|\partial_\xi a_+\|_2\lesssim c\delta t^{\nu_*}/N .
\]
For small $c$ the bootstrap bounds hold. The phases cancel at the ray, giving
\[
 \partial_x^4 F_+(t,2t)
 =\frac{c\delta N^{-5}}{\sqrt{2\pi}}\int z^4\chi(z)\,dz
 \asymp c\delta t^{-2/3+1/1500}.
\]
The required bound there is $O(\delta t^{-2/3})$. This example tests
only the profile norms. Its Sobolev norm
$\|\br{\xi}^{20}a_+\|_2\asymp c\delta N^{21/2}$ excludes it from
the solution class of Proposition~\ref{prop:reg}.
\end{remark}

\subsection{Improving the two weighted bounds}
Two consequences used later are
\begin{equation}
 \|h\|_6+\|v\|_6\lesssim\delta t^{-5/18},\qquad
 \sum_{u=h,v,F_+,F_-}\sum_{q=0}^2\|\partial_x^q u\|_4
       \lesssim\delta t^{-1/4}\log^{1/4}(2+t).
 \label{di:lp}
\end{equation}
For each term $f$ use the weaker bound in \eqref{di:lin}, since
$\mu\le1$. The map $x\mapsto R$ has multiplicity at most four, so
for $q=4,6$ we obtain
\begin{align*}
 \int_{R\le t}|f|^q\,dx
 &\lesssim \delta^q\left(t^{(1-q)/3}
          +\int_{t^{1/3}}^t (tR)^{-q/4}\,dR\right)\\
 &\lesssim \delta^q
 \begin{cases}
  t^{-1}\log(2+t),&q=4,\\
  t^{-5/3},&q=6 .
 \end{cases}
\end{align*}
On $R>t$, \eqref{di:lin} and \eqref{di:sob} give
$\int_{R>t}|f|^q\,dx\lesssim(\delta t^{-1/2})^{q-2}\varepsilon^2$.
For derivatives $f$ of
positive order in \eqref{di:lp} we can omit the logarithm since
$\|f\|_4^4\le\|f\|_\infty^2\|f\|_2^2\lesssim\delta^2\varepsilon^2/t$.

By \eqref{di:lin}, a product of two fields with at least one derivative
and at most four in total is $O(\delta^2/t)$. Together with the initial
interval bounds this implies \eqref{ma:pt} and \eqref{ma:two} with a
fixed multiple of $\delta$. Take $\delta$ small enough that the
resulting exponent $\nu=C\delta^2$ is less than $\nu_*$. By
Proposition~\ref{prop:variation-low}, specifically \eqref{ma:two-result},
and \eqref{di:lp}, for $t\ge1$,
\[
 Z_0\lesssim\varepsilon T_*^\nu+\delta^3t^{1/6},\qquad
 Z_1\lesssim\varepsilon T_*^\nu .
\]
Indeed $t\|\mathcal W_\s\|_2\lesssim\delta^3 t(t^{-5/18})^3
=\delta^3 t^{1/6}$. Together with the estimates on $[0,1]$ this gives
\begin{equation}
 T_*^{-1/6}Z_0+T_*^{-\nu_*}Z_1\lesssim\varepsilon+\delta^3 .
 \label{di:ww}
\end{equation}
On a band $|\xi|\sim N$ we can also use $Z_1/N$. At low frequencies
the two estimates together still miss the concentration of
$t\mathcal W_\s$. We will use \eqref{ma:two-result} once more to
obtain the stronger band estimate \eqref{di:band}.

\subsection{The supremum at entry}
Stewart \cite{Stewart} controls a neighborhood of each degenerate
frequency of the Ablowitz--Ladik equation by integrating the
profile derivative from that frequency. Here the two branches
have a common degenerate frequency at zero, and conservation
fixes the value of each profile there.
Indeed $d(h)h_x=\tfrac12\partial_x\log(1+h^2/4)$ has zero
integral. Since $j(0)=1$, conservation in \eqref{eq:sonicpair}
therefore gives
\[
 \sqrt{2\pi}\,a_\s(t,0)=\int_\R F_\s\,dx
  =\tfrac12\int_\R(k+\s h)\,dx=\int_\R g_\s\,dx=m_\s .
\]
This is $O(\varepsilon)$ by \eqref{di:data}. Integrating from zero
and applying Cauchy--Schwarz with the bound
$Z_0\lesssim\varepsilon T_*^\nu+\delta^3 t^{1/6}$ just before
\eqref{di:ww} gives, for $t\ge1$ and $s=tp^3$,
\begin{equation}\label{di:zero-entry}
 |a_\s(t,\xi)-a_\s(t,0)|
 \le\sqrt p\,Z_0(t)
 \lesssim s^{1/6}\big(\varepsilon t^{-1/6+\nu}+\delta^3\big).
\end{equation}
The factor $\sqrt p=t^{-1/6}s^{1/6}$ absorbs the entire growth of
the cubic correction for $s\le1$. Since $p\le1$ in this case, the
weighted supremum is $O(\varepsilon+\delta^3)$ through $s=1$.

At the other end, insert the improved $Z_1$ in the first inequality
of \eqref{di:tail}. For $p\ge B(t)$ we get
\[
 \br{\xi}^M|a_\s(t,\xi)|\lesssim\varepsilon T_*^{\nu/2}p^{-1/2}
 \lesssim\varepsilon t^{-1/500},
\]
since $\nu_*/2-1/400=-1/500$. At fixed $p>0$, the two arguments
cover $tp^3\le1$ and $p\ge B(t)$, respectively. Their union for
$t\ge1$ extends up to the entry time
\[
 t_0(p)=\max\{p^{-3},p^{200}\}.
\]
For $p\le1$ this is the time when $tp^3=1$, and for $p\ge1$ it is
the time when $p=B(t)$. Together the estimates give
\begin{equation}\label{di:entry}
 \br{\xi}^M|a_\s(t,\xi)|\lesssim\varepsilon+\delta^3
 \qquad(1\le t\le\min\{T,t_0(p)\}).
\end{equation}
Only the region $t_0(p)<t\le T$ remains for
Section~\ref{sec:scattering}. In particular the bound is available at $t=t_0(p)$ whenever $t_0(p)\le T$.

\paragraph{Size of the error at the sound scale.}
The improved norm bounds alone allow a cubic error in
\eqref{di:zero-entry} at fixed $s$. For instance, take a smooth
real even $\psi$ supported on $1/2<|z|<2$ with $\psi(1)=1$.
The profile $a(t,\xi)=\delta^3\psi(t^{1/3}\xi)$ has
$\|\partial_\xi a\|_2\lesssim\delta^3t^{1/6}$ and
$\|\xi\partial_\xi a\|_2+\|\br{\xi}^{20}a\|_2\lesssim\delta^3t^{-1/6}$
for $t\ge1$, yet $a(t,t^{-1/3})-a(t,0)=\delta^3$.
The obstruction for actual solutions is addressed separately in
Section~\ref{sec:transition}.

\begin{corollary}[Airy approximation at the sound rays]\label{cor:entry-airy}
Let $L_0=(3t/4)^{1/3}$ and $x_\s(y)=\s(2t-L_0y)$.
Under the hypotheses of Lemma~\ref{le:point}, for $1\le t\le T$,
\[
 \sup_{|y|\le t^{1/6}}
 \big|L_0 F_\s(t,x_\s(y))-m_\s\Ai(y)\big|
 \lesssim \varepsilon t^{-1/6+\nu}+\delta^3.
\]
\end{corollary}
\begin{proof}
Write $E=\varepsilon t^{-1/6+\nu}+\delta^3$ and
$b(K)=a_\s(t,\s K/L_0)$. By the improved $Z_0$ estimate,
\[
 \|b'\|_2\le L_0^{-1/2}Z_0\lesssim E,\qquad
 |b(K)-b(0)|\lesssim E\sqrt{|K|},\qquad
 b(0)=m_\s/\sqrt{2\pi}.
\]
Fourier inversion gives
\[
 L_0 F_\s(t,x_\s(y))=\frac1{\sqrt{2\pi}}\int_{\R}
 e^{-i(yK+\Phi_t(K))} b(K)\,dK,\qquad
 \Phi_t(K)=t\big(\omega_+(K/L_0)-2K/L_0\big).
\]
Take $H=A t^{1/12}$ with $A$ fixed sufficiently large.
We may assume $H\le L_0$, since the bounded time range follows from
\eqref{di:sob} and boundedness of $\Ai$. On $|K|\le H$ the expansion
$\omega_+(z)=2z+z^3/4+O(z^5)$ gives
$|\Phi_t(K)-K^3/3|\lesssim t^{-2/3}|K|^5$. Replacing the phase there
costs at most
\[
 C t^{-2/3}H^6(\varepsilon+E\sqrt H)\lesssim E.
\]
On signed shells $|K|\sim N$ outside $H$, the derivatives of
$yK+\Phi_t(K)$ and $yK+K^3/3$ are monotone and bounded below in
modulus by $c\min(N^2,L_0 N)$. Indeed
$\Phi_t'=(t/L_0)V(K/L_0)$ and $|y|\le H^2/A^2$. The supremum and
total variation of the amplitude on each shell cost
$C(\varepsilon+E\sqrt N)$. By \eqref{di:nonst} the two tails sum to
$O(\varepsilon H^{-2}+E H^{-3/2})=O(E)$.

For the cubic phase, it remains to bound the integral with amplitude
$b-b(0)$. Put $r=\max(1,\sqrt{|y|})$. On each of the bounded number
of signed shells $|K|\sim r$, the curvature is comparable to $r$.
The amplitude has supremum $O(E\sqrt r)$ and its derivative has
$L^2$ norm $O(E)$. Thus \eqref{di:vdc} costs $O(E)$. On $|K|\ll r$
use absolute values for $r=1$ and otherwise \eqref{di:nonst} with
derivative of size at least $cr^2$, at cost $O(E r^{-3/2})$.
On shells $N\gg r$ the same argument costs $O(E N^{-3/2})$, which
is summable. The constant amplitude gives $m_\s\Ai(y)$ by
$(2\pi)^{-1}\int_{\R} e^{-i(yK+K^3/3)}\,dK=\Ai(y)$.
\end{proof}

The cubic error here need not tend to zero as $t\to\infty$.
Section~\ref{sec:inner} identifies the nonlinear profile with a decaying
error on the entire interval above and beyond it. The bootstrap itself uses only \eqref{di:ww} and
\eqref{di:entry} for the improved norms.

\section{Modified scattering down to the sound scale}\label{sec:scattering}

To prove Theorem~\ref{th:scattering} we must propagate the Fourier
bound in \eqref{di:boot} beyond the times covered by \eqref{di:entry}.
Proposition~\ref{prop:fourier} separates a phase rotation from terms
whose time integrals we can estimate uniformly down to $t|\xi|^3=1$.
The resulting Cauchy estimate \eqref{di:cauchy} closes the bootstrap
on finite intervals and then gives the outgoing profiles.

For mKdV, Germain, Pusateri and Rousset \cite{GPR} identify three
resonant triples and a fourth triple sampling the profile at
$\xi/3$. Each common input branch here has the same four triples.
The output branch determines which interactions are resonant.
As in the Ablowitz--Ladik analysis of Stewart \cite{Stewart}, the
separation of the stationary points tends to zero at a degenerate
frequency. The key estimate here is \eqref{di:band}. It localizes
the cubic term of the commuting variation and makes the stationary
phase error integrable with the power required for the global norm.

\subsection{The profile equation}
Assume \eqref{di:boot} on $[0,T]$. We use $p=|\xi|>0$,
$\lambda=\min(p,1)$, $\Lambda=t\lambda^3$ and
$\alpha=1/4-\nu$ with $\nu=C\delta^2<1/1000$ from
Section~\ref{sec:disp}. Since $\delta=C_0\varepsilon$ with fixed
$C_0$, this has the form stated in Theorem~\ref{th:scattering}.
The onset of oscillation and the need for the full Fourier weight
give two different starting times at high frequency. We write
\[
 t_{\rm e}(p)=\max(1,p^{-3}),\qquad t_0(p)=\max(p^{-3},p^{200}).
\]
At $t_{\rm e}$ the output enters the region $\Lambda\ge1$.
At $t_0$ we must start propagating the full weight $\br p^{10}$
in view of \eqref{di:entry}. We shall prove one estimate on
$t_{\rm e}\le t\le T$ using the weight $\mathfrak w$ in
\eqref{def:error}. It is nondecreasing in $t$ and satisfies
\[
 \br p^{8/5}\le\mathfrak w(t,p)\lesssim\br p^{10},\qquad
 \mathfrak w(t,p)\lesssim\mathfrak w(u,p/3)\quad(u\ge t).
\]
The second inequality follows term by term, with a factor at most
$3^{10}$ for the minimum. For $t\ge t_0(p)$ we have $p^{10}\le t^{1/20}$
and $\mathfrak w(t,p)\asymp\br p^{10}$.

Only the cubic terms require a stationary phase analysis.
To isolate them, put $L_\sigma=\partial_t+2\sigma J\partial_x$
and write \eqref{ham:eq} as
\begin{align}
 L_\sigma F_\sigma&=-\tfrac14\partial_x(\mathcal C_\sigma+\mathcal P),\nonumber\\
 \mathcal C_\sigma&=hv^2+\sigma J(h^2v)+h\partial_x^2(h^2)/8,\nonumber\\
 \mathcal P&=-h^4h_{xx}/(8m)-h^3(m+2)h_x^2/(8m^2).\label{di:split}
\end{align}
Here $v=F_++F_-$ and $h=J^{-1}(F_+-F_-)$. After we remove the
linear terms from twice the Hamiltonian gradients, the coefficients
of $h_{xx}$ and $h_x^2$ in the flux are $1-2/m$ and $h/m^2$.
Since $m=2+h^2/2$, the remainder is
\begin{align*}
 (1-2/m)h_{xx}+\frac h{m^2}h_x^2-\frac h8\partial_x^2(h^2)
 &=\Big(\frac{h^2}{2m}-\frac{h^2}4\Big)h_{xx}
   +h\Big(\frac1{m^2}-\frac14\Big)h_x^2\\
 &=\mathcal P .
\end{align*}

For the quintic terms put $\ell=\log(2+t)$. We claim
\[
 \|\mathcal P\|_1+\|\dx^3\mathcal P\|_1
       \lesssim\delta^5t^{-3/2}\ell .
\]
Each term is a bounded smooth function of $h$ times at least five
factors with at most five derivatives in total. The factor of highest
order has at least one derivative and the others have at most two.
By \eqref{di:lin} through order five for $h$ and \eqref{di:lp},
the product of the first factor in $L^\infty$ and four others in
$L^4$ costs at most
\[
 C\delta t^{-1/2}\big(\delta t^{-1/4}\ell^{1/4}\big)^4
   =C\delta^5 t^{-3/2}\ell .
\]
Any extra factors are bounded in $L^\infty$.
Since $p\mathfrak w(t,p)\lesssim t^{1/20}\br p^3$, the weighted
contribution to $\partial_t a_\s$ is bounded by
$C\delta^5t^{-3/2+1/20}\ell\lesssim\delta^5 t^{-1-\alpha}$.

\begin{proposition}[Exterior Fourier equation]\label{prop:fourier}
For the solutions of Proposition~\ref{prop:reg} satisfying \eqref{di:boot},
let $t_{\rm e}(p)\le t\le T$, $p>0$, and set
$\lambda=\min(p,1)$, $\Lambda=\Lambda(t,p)=t\lambda^3\ge1$. Then
\begin{align}
 \partial_t a_\sigma(t,\xi)
 &= -\frac{i\sigma\sg(\xi)}{t}|a_\sigma(t,\xi)|^2 a_\sigma(t,\xi)
 \nonumber\\
 &\quad+\frac1t\sum_j \kappa_j(\xi)e^{it\Phi_j(\xi)} C_j(t,\xi)
 +\mathcal R_\sigma(t,\xi),\label{di:ode}\\
 \mathfrak w(t,p)|\mathcal R_\sigma(t,\xi)|
 &\lesssim\frac{\delta^3}{t}\Lambda^{-\alpha}.\label{di:rem}
\end{align}
The finite list of oscillatory terms is
\[
\begin{array}{c|c}
 C_j&\Phi_j\\ \hline
 |a_{-\sigma}(t,\xi)|^2 a_{-\sigma}(t,\xi)
  &\omega_\sigma(\xi)-\omega_{-\sigma}(\xi)\\
 a_\tau(t,\xi/3)^3,\quad \tau=\pm1
  &\omega_\sigma(\xi)-3\omega_\tau(\xi/3).
\end{array}
\]
All $\kappa_j$ are bounded functions and
$|\Phi_j|\gtrsim\min(p^3,1)$ for $p>0$.

\end{proposition}

\subsection{Localizing the commuting variation}
On $I_N=\{cN\le|\xi|\le CN\}$, with $0<c<C$ fixed, stationary
phase at low frequency uses the derivative in the scaled variable,
\[
 \|\partial_\eta[a_\s(t,N\eta)]\|_{L^2(I_1)}
  =N^{1/2}\|\partial_\xi a_\s(t)\|_{L^2(I_N)} .
\]
The global $t^{1/6}$ bound for the cubic contribution would thus
cost $(tN^3)^{1/6}$ once the stationary points separate. We remove
this loss by proving
\begin{equation}\label{di:band}
 \|\partial_\xi a_\s\|_{L^2(I_N)}
 \lesssim
 \begin{cases}
  \varepsilon t^\nu+\delta^3\min(t^{1/6},N^{-1/2}), & 0<N\le1,\\
  \varepsilon t^\nu/N,&N\ge1 .
 \end{cases}
\end{equation}
At $N=1$ both bounds hold. The second follows from $Z_1$.
For the first apply \eqref{ma:two-result} and
$\widehat{X_\s F_\s}=i e^{-it\omega_\s}\partial_\xi a_\s$.
It suffices to prove
\begin{equation}\label{di:band-cubic}
 t\|\widehat{\mathcal W_\s}\|_{L^2(I_N)}
       \lesssim\delta^3\min(t^{1/6},N^{-1/2}),\qquad 0<N\le1.
\end{equation}
The $t^{1/6}$ bound is the global estimate from \eqref{di:lp}.
This suffices if $tN^3\le1$.

Suppose $tN^3\ge1$. A frequency in $I_N$ travels a distance
$t|\omega_\s'(\xi)-2\s|\asymp tN^2$ relative to its sound ray.
This suggests splitting at $L=tN^2\in[t^{1/3},t]$. Write
$U=|h|+|v|$ and $R=\min_\pm |x\pm2t|$. Take a cutoff $\chi$
equal to one on $R\le L/2$, supported on $R\le L$,
with $|\chi'|\lesssim L^{-1}$. One can sum two disjoint smooth
cutoffs centered at $\pm2t$. Recall
$\mathcal W_\s=\s v(v+\s h)(v+2\s h)/4$.
By \eqref{di:lin},
\[
 U\lesssim\delta(tR)^{-1/4}\quad (0<R\le t),\qquad
 t|\dx\mathcal W_\s|\lesssim\delta^2 U.
\]
For the second bound, pair the derivative with one undifferentiated
field so the powers of $\mu$ cancel. On $R>t$ use the supremum
$C\delta t^{-1/2}$ and the global $L^2$ bound $C\varepsilon$ on $U$.
Since the multiplicity of $R$ is at most four,
\begin{align*}
 t^2\int_{R\ge L/2}|\mathcal W_\s|^2\,dx
 &\lesssim\delta^6t^2\int_{L/2}^t(tR)^{-3/2}\,dR
        +\delta^4\|U\|_2^2
 \lesssim\delta^6 N^{-1},\\
 \int_{R\le L} U^2\,dx
 &\lesssim\delta^2\int_0^L(tR)^{-1/2}\,dR
 \lesssim\delta^2 N .
\end{align*}
The first inequality controls the outer part and the derivative of
the cutoff. For the inner part we obtain
\[
 t\|\dx(\chi\mathcal W_\s)\|_2
 \lesssim\delta^3\left(\sqrt N+L^{-1}N^{-1/2}\right)
 =\delta^3\sqrt N\left(1+\frac1{tN^3}\right).
\]
Plancherel on $I_N$ allows division by $cN$.
This proves \eqref{di:band-cubic} and \eqref{di:band}. The physical
split precedes the Fourier restriction, so no commutator with a
frequency projection occurs. In particular
\begin{equation}\label{di:band-scaled}
 \sqrt N\,\|\partial_\xi a_\s\|_{L^2(I_N)}
 \lesssim \delta(tN^3)^\nu,\qquad 0<N\le1,\quad tN^3\gtrsim1,
\end{equation}
since $\sqrt N\,t^\nu=N^{1/2-3\nu}(tN^3)^\nu$.
The same bound holds for $N$ up to any fixed constant by $Z_1$.

\subsection{Geometry of the convolution}\label{sec:geometry}
The unitary cubic convolution carries the factor $(2\pi)^{-1}$.
Its phase, with $\xi_3=\xi-\xi_1-\xi_2$, is
\[
 \Phi=\omega_\sigma(\xi)-\sum_{i=1}^3\omega_{\sigma_i}(\xi_i).
\]
In this subsection and the estimates for the convolution, $m$ denotes the symmetrized cubic symbol including $-i\xi/4$. Thus the cubic part of $\partial_t a_\s$ is
\[
 \frac{1}{2\pi}\sum_{\sigma_1,\sigma_2,\sigma_3}
 \int_{\R^2}e^{it\Phi}m\prod_{i=1}^3a_{\sigma_i}(t,\xi_i)\,d\xi_1d\xi_2 .
\]
In \eqref{di:split} the $i$th input contributes $1$ to $v$ and
$u_i=\sigma_i/j(\xi_i)$ to $h$, where $j(z)=\sqrt{1+z^2/4}$.
Averaging over the three choices of the distinguished factor, with
$-(\xi_i+\xi_j)^2$ for the differentiated pair, gives
\[
 m=-\frac{i\xi}{4}\left[\frac{\sum_i u_i}3+
 \sigma j(\xi)\frac{\sum_{i<j}u_i u_j}3
 -\frac{u_1u_2u_3}{24}\sum_{i<j}(\xi_i+\xi_j)^2\right].
\]
For bounded inputs $m$ and its derivatives tangent to the fixed-output
plane are $O(p)$. To locate the stationary points for $p>0$, observe that
\[
 \partial_{\xi_i}\Phi=\omega_{\sigma_3}'(\xi_3)-\omega_{\sigma_i}'(\xi_i)
 \quad(i=1,2),\qquad \omega_\tau'(u)=\tau\frac{2+u^2}{j(u)} .
\]
Since $\omega_+'$ is strictly increasing in $|u|$, stationarity forces
a common input branch $\tau$ and equal moduli. The sum constraint
leaves the three permutations of $(\xi,\xi,-\xi)$ and the equal triple
$(\xi/3,\xi/3,\xi/3)$. At zero these points coalesce and the outer
derivative kills the entire integral.
Writing $d_i=\omega_\tau''(\xi_i)$ on this branch gives
\[
 \Phi''=-\begin{pmatrix}d_1+d_3&d_3\\d_3&d_2+d_3\end{pmatrix},
 \qquad \det\Phi''=d_1d_2+d_1d_3+d_2d_3 .
\]
At the permutations the Hessian has determinant
$-\omega_\tau''(\xi)^2$ and signature zero. At the equal triple its
determinant is $3\omega_\tau''(\xi/3)^2$ and its signature is
$-2\operatorname{sgn}(\omega_\tau''(\xi/3))$.

For any of these triples the leading term is
\begin{equation}
 \frac{e^{it\Phi+i\pi\operatorname{sig}(\Phi'')/4}}{t}
 \frac{m}{\sqrt{|\det\Phi''|}}\prod_i a_\tau(t,\xi_i)
 \quad\hbox{evaluated at the triple}. \label{di:saddle}
\end{equation}
For a resonant permutation $\tau=\sigma$, direct symmetrization gives
\[
 m=-\frac{i\xi}{4}
 \left(\frac{2\sigma}{j(\xi)}
       -\frac{\sigma\xi^2}{6j(\xi)^3}\right)
   =-\frac i3\omega_\sigma''(\xi),\qquad
 j(\xi)=\sqrt{1+\xi^2/4}.
\]
Each permutation contributes $-i\sigma\operatorname{sgn}(\xi)/3$ after division by the square root of the absolute determinant. Since $a_\sigma(t,-\xi)=\overline{a_\sigma(t,\xi)}$, summation gives the resonant coefficient in \eqref{di:ode}.
For the opposite repeated branch the sum of the coefficients is
$3m/|\omega_{-\s}''(\xi)|$ evaluated there. At the equal triple,
with $q=\xi/3$, the coefficient is
$e^{-i\pi\sg(\omega_\tau''(q))/2}m/(\sqrt3|\omega_\tau''(q)|)$.
Substitution gives respectively
\[
 -i\s\sg(\xi)\frac{\xi^2}{4(3+\xi^2/2)},\qquad
 -\frac{\sqrt3}{2}\frac{1-q^2/4+\s\tau j(\xi)j(q)}{3+q^2/2}.
\]
Both are bounded. The same-branch equal triple has phase $2\s\xi(j(\xi)-j(\xi/3))$, and
\[
 j(\xi)-j(\xi/3)=\frac{2\xi^2}{9(j(\xi)+j(\xi/3))}.
\]
All phases with opposite output and input branches have size at least $4p$.

\subsection{The nonstationary region}\label{sec:nonstat}
\paragraph{Partition down to entry.}
Let $\rho=(\xi_1^2+\xi_2^2+\xi_3^2)^{1/2}$ on the sum plane.
For a common input branch cut out disjoint balls of radius $c\lambda$
about the four triples, with $c$ small and fixed. Use smooth cutoffs
equal to one in the half balls. Mixed branches need no balls.
Cover the complement by smooth dyadic shells $\rho\sim N$.
Since $\rho\ge p/\sqrt3$ and $tp^3\ge1$, each shell has
$N\gtrsim p$ and $tN^3\gtrsim1$. This remains true at entry.

\paragraph{Velocity separation.}
Outside the half balls on a shell $N\lesssim1$ a pair of velocities
differs by at least $c'N^2$. Indeed, opposite branches differ by at least
four. On a common branch $\tau$, the derivative of $\omega_+'(u)$ with
respect to $u^2$ is bounded above and below by positive constants on
compact sets. Thus
\[
 \max_{i,j}|\omega_\tau'(\xi_i)-\omega_\tau'(\xi_j)|<c'N^2
 \quad\Longrightarrow\quad
 \max_{i,j}|\xi_i^2-\xi_j^2|\lesssim c'N^2 .
\]
Since $\max_j|\xi_j|\sim N$, all moduli agree up to $O(c'N)$ and
\[
 \xi=\max_j|\xi_j|\sum_{i=1}^3\sg(\xi_i)+O(c'N),
 \qquad \sum_{i=1}^3\sg(\xi_i)\in\{\pm1,\pm3\}.
\]
Hence $p\sim N$ and the triple is within $O(c'N)$ of a stationary
point, inside a half ball for $c'$ small enough. In particular, a
large pair nearly cancelling against itself with one much smaller
input gives no new saddle.

On shells $N\gtrsim1$ outside the half balls, one gap is bounded below
by a fixed constant. Indeed, if all gaps are smaller than $\gamma\ll1$,
all three inputs belong to the same branch and have moduli bounded
below, since the largest modulus is comparable to $N$. The radial
derivative of the velocity is bounded away from zero in this range.
Thus each modulus differs from the largest by $O(\gamma)$. Taking
the signed sum gives $p\asymp N$ and places the triple within
$O(\gamma)$ of a saddle. Since then $\lambda\gtrsim1$, a sufficiently
small fixed $\gamma$ puts the triple inside a half ball.

The velocity gap allows one integration by parts in the input
frequencies. When the derivative falls on a profile we have only
an $L^2$ estimate for that factor. The following lemma lets us
recover decay from the other factors in physical space.

\begin{lemma}[Multipliers on a sum plane]\label{le:planar}
Write $y=(u,v)$, $(y_1,y_2,y_3)=(u,v,-u-v)$. Let $G_i\in L^2(\R)$ have compact support and let
$\|\widehat B_0\|_{L^1(\R^2)}\le L$. Then for any permutation $(i,j,k)$,
\begin{equation}
 \left|\iint B_0(u,v)G_1(u)G_2(v)G_3(-u-v)\,du\,dv\right|
 \lesssim L\|G_i\|_2\|G_j\|_2\|\check G_k\|_\infty .
 \label{planar}
\end{equation}
The same estimate holds for an arbitrary translate of the plane. In particular $L$ can be taken to be a constant times the $C^2$ norm of the multiplier after moving and rescaling its support into a fixed box.
\end{lemma}
\begin{proof}
For a plane $y_3=d-u-v$, Cauchy--Schwarz on two factors and
the $L^1$ bound on the remaining factor give absolute convergence.
For smooth compactly supported inputs, Fourier inversion gives
the integral on the left before taking absolute values as
\[
 \frac1{\sqrt{2\pi}}\iint\widehat B_0(\alpha,\beta)
 \int e^{-idx}\check G_1(x+\alpha)
 \check G_2(x+\beta)\check G_3(x)\,dx\,d\alpha\,d\beta .
\]
H\"older and Plancherel give \eqref{planar}. More generally the
product of norms there can be replaced by
$\prod_i\|\check G_i\|_{r_i}$ whenever $2\le r_i\le\infty$ and
$\sum_i 1/r_i=1$. Approximation in $L^2$ on fixed compact supports
also gives convergence in $L^1$ and hence uniform convergence of
the inverse transforms. Thus the formula holds for the stated inputs.
The Fourier $L^1$ norm of the multiplier is invariant under linear
rescalings and translations. On a fixed box use Cauchy--Schwarz
against $\br{\eta}^{-2}\in L^2(\R^2)$ and Plancherel.
\end{proof}
Below we insert smooth one-dimensional cutoffs equal to one on the
projections of the multiplier support \emph{after} any integration
by parts. Their inverse transforms have uniformly bounded $L^1$
norms by rescaling. For an undifferentiated input the inverse
transform of the localized $e^{-it\omega_{\sigma_i}}a_{\sigma_i}$
is the corresponding projection of $F_{\sigma_i}$. A profile
derivative always goes in $L^2$ by Plancherel.

\paragraph{Nonstationary low shells.}
For $N\lesssim1$ choose a separated pair by a smooth partition in
the velocity differences divided by $N^2$ on a common branch.
For mixed branches use a fixed opposite pair. Also partition into a
bounded number of pieces specifying a signed input $k$ with
$|\xi_k|\sim N$. On the fixed-output plane let $D_{ij}$ increase
$\xi_i$ and decrease $\xi_j$ at unit speeds, leaving the third fixed.
Then $g=D_{ij}\Phi$ is the signed velocity difference. The cutoffs,
$m/p$ and $N^2/g$ have bounded derivatives in coordinates rescaled
by $N$. Indeed the common-branch velocity is a smooth function of
the square, and shells meeting a saddle cutoff have $N\sim p$
here. Integration by parts via $D_{ij}e^{it\Phi}=itg e^{it\Phi}$
therefore gives multiplier Fourier $L^1$ costs of $Cp/(tN^2)$
when the derivative hits a profile, and $Cp/(tN^3)$ otherwise.
The latter includes differentiation of $1/g$.

Set $u=tN^3\gtrsim1$. For the specified input $k$, its projection
$P_k$ can be supported on a slightly enlarged interval staying on
one half-axis. By \eqref{di:vdc} with curvature $\gtrsim tN$,
\[
 \|P_kF_{\sigma_k}\|_\infty
 \lesssim\delta(tN)^{-1/2}(1+u^{-1/12}+u^{-1/4})
 \lesssim\delta(tN)^{-1/2}.
\]
Here the profile derivative and cutoff cost at most
$C\delta(t^{1/6}+N^{-1/2})$ in $L^2$. For a projection possibly
meeting zero use $C\delta t^{-1/3}$ from \eqref{di:lin}.
An ordinary $L^2$ input costs $C\delta\sqrt N$. If the profile at
$k$ is differentiated use \eqref{di:band-scaled}. Otherwise use $k$
in physical $L^\infty$. The three bounds from \eqref{planar},
omitting $C\delta^3$, are
\begin{align*}
 \text{derivative on }a_{\sigma_k}\quad&
 \frac p{tN^2} N^{-1/2}u^\nu\sqrt N\,t^{-1/3}
   =\frac p{tN}u^{-1/3+\nu},\\
 \text{on another profile}\quad&
 \frac p{tN^2}t^{1/6}\sqrt N\,(tN)^{-1/2}
   =\frac p{tN}u^{-1/3},\\
 \text{on the multiplier}\quad&
 \frac p{tN^3}N(tN)^{-1/2}=\frac p{tN}u^{-1/2}.
\end{align*}
Thus even a derivative at a much smaller frequency is allowed.
The output weight is bounded here. Summing geometrically from
$N\gtrsim p$ costs at most
$C\delta^3t^{-1}\Lambda^{-1/3+\nu}$, as required in \eqref{di:rem}.

\paragraph{Nonstationary high shells.}
For $N\gtrsim1$ use $O(N^2)$ smooth boxes on the plane of a fixed
sufficiently small side. As above specify $k$ with $|\xi_k|\sim N$,
so that the enlarged projection of this box in $\xi_k$ stays away
from zero. On each box $m$ and its fixed-order tangential derivatives
cost at most $CN^2$. In the last term of the symbol, the factor
$j(\xi_k)^{-1}$ costs $O(N^{-1})$ even after differentiation.
The first two terms cost $O(p)$ and $O(p\br p)$.
For integration by parts one can select a separated pair using
smooth functions of each velocity gap vanishing near zero and
equal to one above the separation threshold, normalized by their
sum. The velocities have bounded derivatives of every positive order. The chosen
reciprocal and all cutoffs thus have bounded derivatives on the
box, including any saddle cutoff meeting the shell since then
$p\gtrsim1$. By Lemma~\ref{le:planar} the multiplier cost is
$CN^2$, or $CN^2/t$ after one integration by parts.

On a large input, \eqref{di:vdc} on the projected interval gives
\begin{equation}\label{di:box}
 \|P_k F_{\sigma_k}\|_\infty
 \lesssim\delta\left(t^{-1/2}N^{-10}+t^{-3/4+\nu}N^{-1}\right).
\end{equation}
The curvature is $\gtrsim t$, the profile derivative costs
$CZ_1/N$, and the cutoff derivative costs $C\delta N^{-10}$ in
$L^2$. For any ordinary input we also have
$\|P_iF_{\sigma_i}\|_4\lesssim\delta t^{-1/4}\ell^{1/4}$
by \eqref{di:lp}, where $\ell=\log(2+t)$.

For the large input, the Sobolev bound costs $N^{-20}$,
while integration by parts with the derivative on this input costs
$t^{-1+\nu}N^{-1}$. Balancing $N^{-20}=t^{-1}N^{-1}$ gives the
cutoff $P_*=t^{1/19}$. Put $V_N=N^{8/5}+t^{1/20}$, so that
$\mathfrak w(t,p)\lesssim V_N$ on the shell. The estimates below
include both the weight and the number of boxes.

\lead{For $N>P_*$.}
Here $V_N\lesssim N^{8/5}$. Without integrating by parts, put
$k$ in $L^2$ at cost $C\varepsilon N^{-20}$ by \eqref{di:sob},
and the other two inputs in physical $L^4$. The weighted sum is
bounded by
\[
 C\delta^3t^{-1/2}\ell^{1/2}\sum_{N>P_*}N^{8/5+4-20}
 \lesssim \delta^3t^{-5/4-3/380}\ell^{1/2}.
\]
The saddle holes are part of the smooth multiplier in this estimate.

\lead{For $N\le P_*$ with a derivative on the large input.}
Integrate by parts once. Use $Z_1/N$ in $L^2$ on $k$ and two
physical $L^4$ factors. Since
$\sum_{1\lesssim N\le P_*} V_N N^3
 \lesssim P_*^{23/5}+t^{1/20}P_*^3\lesssim P_*^{23/5}$,
the sum costs
\[
 C\delta^3t^{-3/2+\nu}\ell^{1/2}P_*^{23/5}
 = C\delta^3 t^{-5/4+\nu-3/380}\ell^{1/2}.
\]
Both logarithms are absorbed by the margin $3/380$.

\lead{For $N\le P_*$ with the derivative elsewhere.}
Use \eqref{di:box} on $k$ and $C\delta t^{1/6}$ and $C\delta$
on the two $L^2$ inputs. These bounds also cover a derivative on
the multiplier. Since $\sum_{1\lesssim N\le P_*}V_N N^{-6}
\lesssim t^{1/20}$, we get
\begin{align*}
 &C\delta^3t^{-4/3}
 \sum_{1\lesssim N\le P_*}V_N
   \left(N^{-6}+t^{-1/4+\nu}N^3\right)\\
 &\qquad\lesssim\delta^3t^{-4/3}
   \left(t^{1/20}+t^{-1/4+\nu}P_*^{23/5}\right)
 \lesssim\delta^3t^{-1-\alpha}.
\end{align*}
All three estimates are uniform in the output. When $p\le1$ they
also hold with an extra factor $p$, since the tangential symbol
bounds are then $O(pN^2)$.

\subsection{One frequency derivative on each input}
We prove the estimate used to justify \eqref{di:saddle}. It is helpful to isolate the role of the product on the two-dimensional integration plane. An arbitrary $H^1(\R^2)$ amplitude would not even have bounded point evaluation.

\begin{lemma}[Stationary patch]\label{le:annulus}
Let $y=(u,v)$, $(y_1,y_2,y_3)=(u,v,-u-v)$, and let
$\psi(y)=\sum_i\varphi_i(y_i)$ on a fixed small disk about zero. Assume
\[
 \psi(0)=0,\quad \nabla\psi(0)=0,\quad
 |\det\psi''(0)|\gtrsim1,\quad |\nabla\psi(y)|\gtrsim |y|,
 \quad |\varphi_i''|\gtrsim1 .
\]
Assume uniform bounds on the phase derivatives of order two and higher
on a slightly larger disk, and uniform smooth bounds on $b$ supported
inside the original disk. For $H^1$ profiles on the enlarged projection
intervals, take continuous representatives and put
\[
 A=\max_i\|f_i\|_\infty,\qquad D_*=\max_i\|f_i'\|_2 .
\]
For $s\ge1$, $H=\psi''(0)$, one has
\begin{align}
 \frac1{2\pi}\int_{\R^2} e^{is\psi(y)} b(y)\prod_i f_i(y_i)\,dy
 &=\frac{e^{i\pi\operatorname{sig}(H)/4} b(0)}{s\sqrt{|\det H|}}
       \prod_i f_i(0)+\mathcal E_s,\nonumber\\
 |\mathcal E_s|&\lesssim A^3 s^{-2}
       +A D_*(A+s^{-1/4}D_*)s^{-5/4} .\label{ann:tame}
\end{align}
In particular, under the bounds
\begin{equation}
 A\le\delta/w,\qquad D_*\le\delta s^{1/6},\qquad w\ge1 ,
 \label{ann:data}
\end{equation}
we have
\begin{equation}
 |\mathcal E_s|\lesssim\delta^3 w^{-1}s^{-13/12}.
 \label{ann:main}
\end{equation}
The constants depend only on the indicated phase and symbol bounds
and the disk sizes.
\end{lemma}

\begin{proof}
In this lemma and its application, $s$ denotes the oscillation
parameter. On a projection window of length $O(r)$, $r\ge s^{-1/2}$,
use a smooth cutoff $\chi_r$ with $\|\chi'_r\|_\infty\lesssim r^{-1}$.
Take
\[
 G_i(z)=e^{is\varphi_i(z)}\chi_r(z)g_i(z),\qquad
 g_i=f_i\ \text{or the constant } f_i(0).
\]
For each inverse Fourier variable $x$, apply \eqref{di:vdc} to
$s\varphi_i(z)+xz$. Since $\|\chi_r'g_i\|_2\lesssim r^{-1/2} A$,
\begin{equation}\label{one}
 \|\check G_i\|_\infty
 \lesssim s^{-1/2}A+s^{-3/4}(D_*+r^{-1/2}A)
 \lesssim s^{-1/2}(A+s^{-1/4}D_*).
\end{equation}
At $r=s^{-1/2}$ the cutoff term has size $s^{-1/2}A$.
This estimate will be applied to a factor left undifferentiated
by the planar integration by parts.

Freeze the product at zero. For completeness we derive the smooth stationary phase expansion used for this term. Work first on a smaller disk and write
\[
 \psi(y)=\tfrac12 y^T M(y)y,\qquad
 M(y)=2\int_0^1(1-u)\psi''(uy)\,du,\qquad M(0)=H .
\]
The matrix $H^{-1}M$ is self-adjoint for the bilinear form $H$ and close to the identity. Its square root $S$ given by the convergent power series at the identity satisfies $S^THS=M$. The map $z=S(y)y$ has derivative the identity at zero and uniformly bounded inverse derivatives on a fixed smaller disk. Away from this disk two integrations along $\nabla\psi/|\nabla\psi|^2$ cost $O(s^{-2})$. In the new variables the smooth amplitude $b_1$ includes the Jacobian, with $b_1(0)=b(0)$. Fourier inversion and diagonal Gaussian integration give
\[
 \frac1{2\pi}\int e^{is z^THz/2}b_1(z)\,dz
 =\frac{e^{i\pi\operatorname{sig}(H)/4}}{s\sqrt{|\det H|}}\,
 \frac1{2\pi}\int e^{-i\eta^T H^{-1}\eta/(2s)}\widehat b_1(\eta)\,d\eta .
\]
To justify the Fresnel integrals insert $e^{-\epsilon |z|^2}$ first and use the ordinary Gaussian integral on each eigenvector. The transformed kernel is bounded by $C/s$ uniformly as $\epsilon\downarrow0$. Replacing the last exponential by one costs $O(s^{-1})$ inside the last integral by $\int|\eta|^2|\widehat b_1|<C$. Multiplying by the frozen factors gives the asserted leading coefficient and error $O(A^3s^{-2})$. In one dimension the identical calculation gives the factor $(2\pi/s)^{1/2}$ times the inverse square root of the absolute curvature and the signature phase, with remainder $O(s^{-3/2})$ for a uniformly smooth compactly supported amplitude.

Keep $D(y)=\prod_i f_i(y_i)-\prod_i f_i(0)$ on the entire disk.
By telescoping and $|f_i(z)-f_i(0)|\le D_*\sqrt{|z|}$,
the inner disk $|y|\le 2r_0$, $r_0=s^{-1/2}$, costs at most
$CA^2D_*r_0^{5/2}=CA^2D_*s^{-5/4}$. Bounded $s$ is also covered
by the absolute bound $CA^3$ on the integral and its leading term.

On a dyadic annulus $|y|\sim r\ge r_0$ let $b_r$ include the annular cutoff. Put $V=\nabla\psi/|\nabla\psi|^2$. Planar integration by parts gives
\[
 \frac1{2\pi}\int e^{is\psi}b_rD\,dy
 =-\frac1{2\pi is}\int e^{is\psi}\big[b_r V\cdot\nabla D+
                       \operatorname{div}(b_rV)D\big]\,dy .
\]
After $y=rz$, $rV(rz)$ is uniformly smooth on the fixed annulus since $|\nabla\psi(rz)/r|\simeq1$. Thus the multiplier costs in \eqref{planar} are $O((sr)^{-1})$ and $O((sr^2)^{-1})$. The identity holds by approximation in one-dimensional $H^1$ or by the weak product rule. Only now insert projection cutoffs equal to one on the multiplier supports.

\lead{Derivative on the product.}
For instance $\partial_uD=f_1'f_2f_3-f_1f_2f_3'$.
Put the differentiated factor in $L^2$, a second in $L^2$ by the
length of its support, and use \eqref{one} on the third. The cost is
\[
 C(sr)^{-1}D_*(A\sqrt r)s^{-1/2}(A+s^{-1/4}D_*).
\]

\lead{Derivative on the multiplier.}
Telescope $D$ into three terms, each with a single difference. On
$|z|\le Cr$ its $L^2$ norm costs at most
$D_*(\int_{|z|\le Cr}|z|\,dz)^{1/2}\lesssim D_* r$.
The other two factors can be frozen or unfrozen. The cost is now
\[
 C(sr^2)^{-1}(D_*r)(A\sqrt r)s^{-1/2}(A+s^{-1/4}D_*).
\]
Both bounds equal $CA D_*(A+s^{-1/4}D_*)s^{-3/2}r^{-1/2}$.
Writing $r=2^j s^{-1/2}$ gives
$s^{-3/2}r^{-1/2}=s^{-5/4}2^{-j/2}$. Summing proves
\eqref{ann:tame}. Substituting the bounds \eqref{ann:data} into
the two derivative terms of \eqref{ann:tame} gives
$s^{-5/4+1/6}=s^{-13/12}$ and
$s^{-5/4-1/4+2/6}=s^{-7/6}$, each retaining $w^{-1}$. This proves
\eqref{ann:main}. Dropping the difference in the second term would
give only $O(\delta^3s^{-1})$ on the smallest annulus for $w=1$.
\end{proof}

One derivative here means control of the first derivative on each
profile. Two different inputs can each use one derivative.
To see the need for control on the third input even if the other
two are constant, take $\varphi_i(z)=z^2/2$, $f_1=f_2=1$,
$f_3(z)=e^{-3isz^2/4}$. The remaining exponential is $e^{is(u-v)^2/4}$.
For a smooth nonnegative $b$ positive at zero, stationary phase
across the diagonal gives a nonzero term of order $s^{-1/2}$.

\paragraph{Application to the four triples.}
On a saddle ball put $\xi_i=\xi_i^0+\lambda y_i$, $\sum_i y_i=0$,
$s=t\lambda^3=\Lambda$. Subtract the common linear part and use
\[
 \varphi_i(z)=-\lambda^{-3}\big[
 \omega_\tau(\xi_i^0+\lambda z)-\omega_\tau(\xi_i^0)
          -\lambda z\omega_\tau'(\xi_i^0)\big].
\]
The removed linear terms sum to zero since the velocities agree.
For sufficiently small fixed ball radius in scaled coordinates,
$|\xi_i|\sim p$ even on slightly enlarged projection windows at the
equal triple. Hence $|\varphi_i''|=|\omega_\tau''(\xi_i)|/\lambda
\asymp1$. Higher derivatives are uniformly bounded, since at order
$l\ge3$ the factor is $\lambda^{l-3}$. The Hessian $H=\Phi''/\lambda$
at the center has uniformly bounded inverse by the determinants
computed above. Thus $|\nabla\psi(y)|\asymp|y|$ on the small disk.
The cutoff times $m/\lambda$ is uniformly smooth. At low frequency
this follows from the output factor, and at high frequency each
$u_i$ in the symbol costs $O(1/p)$ also after differentiation.
The Jacobian and symbol supply $\lambda^3$ outside the integral.
In particular the leading coefficient is exactly that of
\eqref{di:saddle}, since
\[
 \frac{\lambda^3}{s}\frac{m/\lambda}{\sqrt{|\det(\Phi''/\lambda)|}}
 =\frac{m}{t\sqrt{|\det\Phi''|}} .
\]

Take $f_i(z)=a_\tau(t,\xi_i^0+\lambda z)$, so
$A\lesssim\delta\br p^{-10}$.
For $p\le1$, choose the fixed constants in $I_p$ to cover all
projections, including those at $\xi/3$. By \eqref{di:band},
\[
 D_*\le\sqrt p\,\|\partial_\xi a_\tau\|_{L^2(I_p)}
 \lesssim\varepsilon p^{1/2-3\nu}s^\nu+\delta^3
 \lesssim\delta s^\nu .
\]
This needs no lower bound of one on $t(p/3)^3$. For $p\ge1$,
$D_*\lesssim\varepsilon t^\nu/p$ by $Z_1$. Thus in both ranges
$s^{-1/4}D_*\lesssim\delta$, and \eqref{ann:tame} gives
\[
 \mathfrak w(t,p)\lambda^3|\mathcal E_s|
 \lesssim\delta^3\lambda^3s^{-5/4+\nu}
 =\frac{\delta^3}{t}\Lambda^{-\alpha}.
\]
For $1\le s\le C$ the patch area $O(\lambda^2)$ and symbol
$O(\lambda)$ also bound the weighted absolute integral by
$O_C(\delta^3/t)$, the same order as the leading term.
Together with the nonstationary estimates and the quintic bound
this proves Proposition~\ref{prop:fourier} uniformly down to entry.

\subsection{Time integration and the bootstrap}\label{sec:time-profile}
The resonant term in \eqref{di:ode} changes only the phase of
$a_\s$. To remove it starting at entry, fix $\xi\ne0$ with
$t_{\rm e}=t_{\rm e}(p)\le T$, write $g=\s\sg(\xi)$ and for
$t_{\rm e}\le t\le T$ set
\[
 \theta(t,\xi)=g\int_{t_{\rm e}}^t|a_\s(u,\xi)|^2\,\frac{du}{u},
 \qquad w_\s(t,\xi)=e^{i\theta(t,\xi)}a_\s(t,\xi).
\]
Differentiation cancels the resonant term in \eqref{di:ode}.
For $t_{\rm e}\le t\le t'\le T$ fix $W_\xi=\mathfrak w(t,p)$
at the left endpoint. In view of monotonicity, the contribution
of the remainder to $W_\xi|w_\s(t',\xi)-w_\s(t,\xi)|$ is at most
\[
 C\delta^3\int_t^\infty (u\lambda^3)^{-\alpha}\frac{du}{u}
   =\frac{C\delta^3}{\alpha}\Lambda(t,p)^{-\alpha}.
\]
Only the numerical majorant was integrated past $T$.

\lead{The input at $\xi/3$.}
For an oscillatory term set $D_j(s)=e^{i\theta(s,\xi)}C_j(s,\xi)/s$.
The bootstrap gives $W_\xi|D_j(s)|\lesssim\delta^3/s$, since
$W_\xi\lesssim\br{p/3}^{10}$.
The smaller input may still satisfy $s(p/3)^3<1$. Put
\[
 t_1=\max\{t,27p^{-3}\}.
\]
If $t<t_1$, then $1\le tp^3<27$, so $t_1/t\le27$ and
$1\le\Lambda(t,p)<27$. Hence
\[
 W_\xi\int_t^{\min(t',t_1)}|D_j(s)|\,ds
 \lesssim\delta^3\log 27\lesssim\delta^3\Lambda(t,p)^{-\alpha}.
\]
This step uses no time derivative of a profile.

\lead{Time integration by parts.}
If $t_1<t'$, then for $t_1\le s\le t'$ both input moduli $q=p,p/3$
satisfy $s q^3\ge1$. Since $W_\xi\lesssim\mathfrak w(s,q)$,
Proposition~\ref{prop:fourier} at $|\zeta|=q$ gives
\[
 W_\xi|\partial_s a_\tau(s,\zeta)|\lesssim\delta^3/s.
\]
Indeed $\Lambda(s,q)\ge1$, and the undifferentiated cubic factors in
that equation require only \eqref{di:boot}, even at modulus $p/9$.
The product rule and $s|\partial_s\theta|\le\delta^2$ now give
$W_\xi|\partial_s C_j|\lesssim\delta^5/s$ and
$W_\xi|D_j'|\lesssim\delta^3/s^2$. Consequently
\[
 \int_{t_1}^{t'}e^{is\Phi_j}D_j(s)\,ds
 =\left[\frac{e^{is\Phi_j}D_j(s)}{i\Phi_j}\right]_{t_1}^{t'}
  -\int_{t_1}^{t'}\frac{e^{is\Phi_j}}{i\Phi_j}D_j'(s)\,ds .
\]
After multiplication by $W_\xi$ this costs at most
$C\delta^3/(t_1|\Phi_j|)\lesssim\delta^3/\Lambda(t,p)$ since
$|\Phi_j|\gtrsim\lambda^3$ and $t_1\ge t$. Summing the finitely many
terms with bounded coefficients $\kappa_j$ yields
\begin{equation}
 W_\xi|w_\sigma(t',\xi)-w_\sigma(t,\xi)|
 \lesssim\delta^3\Lambda(t,p)^{-\alpha}
 \qquad(t_{\rm e}(p)\le t\le t'\le T).
 \label{di:cauchy}
\end{equation}

\lead{Closing the bootstrap.}
If $t_0(p)\le T$, take $t=t_0(p)$ in \eqref{di:cauchy}.
Then $W_\xi\asymp\br p^{10}$, $\Lambda(t_0(p),p)\ge1$ and
$|w_\s|=|a_\s|$. Thus \eqref{di:entry} propagates through $T$ even
when the rotation at $t_0$ is nontrivial. If $t_0(p)>T$ the entry
bound already covers $[1,T]$. At zero use the conserved mean.
Together with \eqref{di:ww} and the bound on $[0,1]$ this gives
\[
 \sup_{0\le s\le T}\mathcal B(s)\le C(\varepsilon+\delta^3)
       =\delta(C/C_0+C\delta^2).
\]
Choose $C_0$ so that $C/C_0<1/4$, then $\varepsilon$ so small that
$C\delta^2<1/4$ and $\nu<\nu_*$. All constants are independent of $T$.
By continuity the bootstrap norm cannot first reach $\delta$ at
a finite time. This proves \eqref{di:boot} globally.

\subsection{The outgoing profile and the global error}
For fixed $\xi\ne0$ let $w_\infty$ be the limit of $w_\s(t',\xi)$
as $t'\to\infty$ in \eqref{di:cauchy}. To replace the variable
phase speed by its limiting coefficient $gM_\infty$, put
$M_\infty=|w_\infty|^2$ and isolate the tail
\[
 I_t=\int_t^\infty\big(|a_\s(u,\xi)|^2-M_\infty\big)\,\frac{du}{u}.
\]
Since $|a_\s|=|w_\s|$, the difference in the integrand is
$O(\delta^4\Lambda(u,p)^{-\alpha})$. Hence
$|I_t|\lesssim\delta^4\Lambda(t,p)^{-\alpha}$. In the normalization
of Theorem~\ref{th:scattering} we obtain
\[
 \theta(t,\xi)=gM_\infty\log(6tp^3)
   -gM_\infty\log(6p^3t_{\rm e})+gI_{t_{\rm e}}-gI_t .
\]
Absorb the two constant terms into the outgoing profile by setting
\[
 \A_\s(\xi)=
   \exp\!\big(igM_\infty\log(6p^3t_{\rm e})-igI_{t_{\rm e}}\big)w_\infty .
\]
Then
$e^{-igM_\infty\log(6tp^3)}\A_\s=e^{-i\theta(t,\xi)-ig I_t}w_\infty$.
Only the tail $I_t$ enters the error. Using \eqref{di:cauchy}
and $W_\xi|w_\infty|\lesssim\delta$ gives
\begin{equation}\label{di:matching}
 \mathfrak w(t,p)\left|a_\s(t,\xi)-
  e^{-ig|\A_\s(\xi)|^2\log(6tp^3)}\A_\s(\xi)\right|
 \lesssim\varepsilon^3\Lambda^{-\alpha},\qquad t\ge t_{\rm e}(p).
\end{equation}
For $p\le1$ the logarithm in the definition of $\A_\s$ is simply
$\log 6$. A bound uniform in $p$ on the constant phase in the
$\log t$ convention would be unjustified.

Any two candidates with vanishing error at a fixed nonzero frequency
have the same modulus, hence the same phase factor and the same
complex amplitude. Reality gives the conjugation symmetry in
Theorem~\ref{th:scattering}. By convergence of the moduli,
\eqref{di:boot} and Fatou applied to \eqref{di:sob} give respectively
$\|\br{\xi}^{10}\A_\s\|_\infty+\|\br{\xi}^{20}\A_\s\|_2
\lesssim\varepsilon$.

\paragraph{Comparison below entry.}
This step supplies the cubic dependence in the global norm. We show
that for $0<p\le1$ and $1\le t\le p^{-3}$,
\begin{equation}\label{di:before}
 \int_1^t |\partial_u a_\s(u,\xi)|\,du
 \lesssim\varepsilon^3p(t^{1/3}-1).
\end{equation}
Put $N_0=u^{-1/3}\ge p$. Cut off $\rho\le4N_0$ smoothly with
support in $\rho\le8N_0$. The symbol is $O(p)$ on this bounded
support, so the central part costs $C\delta^3pN_0^2$ by area.
Outside, the low shells have $N\gtrsim N_0$ and a velocity
gap $\gtrsim N^2$. Indeed, smaller gaps on a common branch
would put the moduli within $O(c'N)$ of $\rho/\sqrt3$, forcing
the signed sum to have modulus at least $\rho/\sqrt3-O(c'N)>p$.
The low shell bound therefore sums to at most
$C\delta^3p/(uN_0)=C\delta^3p u^{-2/3}$.
On high shells the same argument with absolute distances excludes
small gaps. The new cutoff has bounded derivatives on the scale of
the low shells meeting its boundary, and at unit scale on high
shells meeting it since then $N_0\gtrsim1$. The high-frequency
estimates with the extra output factor $p$ cost
$C\delta^3p u^{-1-\alpha}$. The quintic bound retains this factor
as well by \eqref{di:split}. Integration proves \eqref{di:before}.

Compare $a_\s(t,\xi)$ to $a_\s(p^{-3},\xi)$ by \eqref{di:before}.
The variation and the error at entry in \eqref{di:matching} each
cost $O(\varepsilon^3)$. Between these times the comparison
profile changes by at most $|\A_\s(\xi)|^3|\log(tp^3)|$.
Since the output weight is bounded here, this proves the first
line of \eqref{intro:uniform}.

\paragraph{Integration in frequency.}
For the low frequencies use $z=t^{1/3}p$ to obtain
\begin{align*}
 \int_{p\le1}\br{\xi}^2|E_\s(t,\xi)|^2\,d\xi
 &\lesssim \varepsilon^6 t^{-1/3}
  \left[\int_0^1(1+3|\log z|)^2\,dz+
        \int_1^{t^{1/3}} z^{-6\alpha}\,dz\right]\\
 &\lesssim \varepsilon^6 t^{-1/3},
\end{align*}
since $6\alpha>1$. On the remaining frequencies,
\begin{equation}\label{di:high-error}
 \|\br{\xi}E_\s\|_{L^2(p>1)}
 \lesssim\varepsilon^3 t^{-\alpha}
        \|\br{\xi}^{1-8/5}\|_{L^2(p>1)}
 \lesssim\varepsilon^3 t^{-\alpha}.
\end{equation}
Plancherel now gives \eqref{di:target}. The all-frequency weight
keeps the cubic constant in this estimate. A Sobolev tail alone at
$B=t^{1/200}$ would cost $C\varepsilon t^{-19/200}$.

\paragraph{Regularity of the profile.}
Let $0<p=|\xi|\le1$ and $d=|\xi'-\xi|/p\in(0,1/2]$.
At $t=8p^{-3}d^{-2}$ both values of $\Lambda$ are at least one
and comparable to $d^{-2}$. Cauchy--Schwarz and \eqref{di:band}
on the interval between the frequencies give
\[
 |a_\s(t,\xi')-a_\s(t,\xi)|
 \lesssim\sqrt{dp}\,(\varepsilon t^\nu+\delta^3p^{-1/2})
 \lesssim\varepsilon d^{1/2-2\nu}.
\]
For either frequency $\zeta$, apply the inverse phase rotation
$z\mapsto z\exp(ig|z|^2\log(6t|\zeta|^3))$ to
\eqref{di:matching}. On $|z|\lesssim\varepsilon$ its Lipschitz
constant is $O(1+\varepsilon^2|\log d|)$ by the difference of squares.
The two logarithms differ by $O(d)$, and the two approximation
errors before rotation are $O(\varepsilon^3 d^{2\alpha})$.
Consequently
\[
 |\A_\s(\xi')-\A_\s(\xi)|
 \lesssim \varepsilon d^{1/2-2\nu}(1+|\log d|).
\]
On a compact interval $I$ away from zero, take $t=C|\xi-\xi'|^{-2}$
for small separations and use $Z_1$ to bound the $L^2(I)$ norm of
the profile derivative by $C_I\varepsilon t^\nu$. The same calculation gives local
H\"older continuity with any exponent below $1/2-2\nu$.
This completes the proof of Theorem~\ref{th:scattering}.
\subsection{Averaging the exterior error over the output}\label{sec:average}

The transition correction in Theorem~\ref{th:transition} requires
more decay than direct integration of \eqref{di:matching} over a
frequency shell gives. As the output varies, so do the stationary
points. We can therefore use the second of the translation estimates
\[
 \|f(\cdot+r)-f\|_\infty\le |r|^{1/2}\|f'\|_2,\qquad
 \|f(\cdot+r)-f\|_2\le |r|\|f'\|_2 .
\]
The gain survives summation over the stationary annuli.

\begin{lemma}\label{le:average}
Let $0<P\le1/2$, $u=tP^3\ge1$, $a_0=1/2-\nu$ and $\alpha=1/4-\nu$.
For either sign of $\xi$ on $P\le|\xi|\le 2P$ one has
\begin{equation}\label{di:average}
 \|E_\s(t,\xi)\|_{L^2_\xi(P\le|\xi|\le2P)}
 \lesssim \varepsilon^3\sqrt P \big(u^{-a_0}+P t^{-\alpha}\big).
\end{equation}
\end{lemma}

\begin{proof}
We first prove the same bound times $t^{-1}$ for the remainder
in \eqref{di:ode}. All four leading triples for each input branch are
kept exactly as in that equation. We give the changes to the proof of
Proposition~\ref{prop:fourier}.

\lead{Three frequency variables.}
For $\xi=\xi_1+\xi_2+\xi_3$, put
\[
 \mathcal T_b(G_1,G_2,G_3)(\xi)
   =\int b(\xi_1,\xi_2,\xi_3)\prod_{i=1}^3G_i(\xi_i)
               \,d\xi_1\,d\xi_2 .
\]
Fourier inversion of $b$ and Plancherel in the output give
\begin{equation}\label{avg:trilin}
 \|\mathcal T_b(G_1,G_2,G_3)\|_2
 \lesssim\|\widehat b\|_{L^1(\R^3)}\|G_i\|_2
                  \|\check G_j\|_\infty\|\check G_k\|_\infty
\end{equation}
for any permutation. In fact each exponential from $b$ translates
the three inverse transforms independently in their product.
This proves the bound by Minkowski. The multiplier norm is
unchanged under invertible linear changes of the three variables.
In coordinates where its support is bounded, a uniform $C^2$
bound suffices since $\br z^{-2}\in L^2(\R^3)$.
In using this estimate remove the output exponential, which has
modulus one, and include the input exponentials
$e^{-it\omega_{\s_i}(\xi_i)}$ in $G_i$.
Always take smooth individual input cutoffs equal to one on the
projected supports \emph{after} integration by parts. Include
a smooth cutoff to a slightly enlarged output shell, equal to one
on the original shell. For a shell ending at one, extend the
low-frequency formulas smoothly using the scale $p=|\xi|$ in this
enlargement. Only their restriction to $p\le1$ is used.

\lead{Moving saddle and the central disk.}
On a common input branch write $a_i$ for the three input profiles and use $\xi_i=c_i\xi+p y_i$,
$y_3=-y_1-y_2$, where $(c_i)$ is a permutation of $(1,1,-1)$
or all $c_i=1/3$. On a sufficiently small fixed disk all input
moduli are comparable to $P$. Write
\[
 \Delta(\xi,y)=\prod_i a_i(t,c_i\xi+p y_i)
                           -\prod_i a_i(t,c_i\xi).
\]
For $|y|\lesssim r$ in this disk,
\begin{equation}\label{avg:moved}
 \|\Delta(\cdot,y)\|_{L^2_\xi}\lesssim\varepsilon^3\sqrt P\,r\,u^\nu ,
\end{equation}
where the norm includes the output cutoff. Indeed write a
difference as $p y_i\int_0^1 a_i'(t,c_i\xi+\theta p y_i)\,d\theta$.
The derivative of the frequency with respect to $\xi$ has modulus
at least $|c_i|/2$ on each sign. Use \eqref{di:band-scaled} to bound the $L^2$
norm of this derivative of $a_i$ by $C\varepsilon P^{-1/2}u^\nu$,
and bound the other two factors in $L^\infty$. This is where we
gain $r$ in place of $\sqrt r$.

The smooth expansion at the frozen value has error bounded by
$C\varepsilon^3\sqrt P\,P^3u^{-2}$ in the output norm.
For large $u$, on the central disk of radius $O(r_0)$, $r_0=u^{-1/2}$,
use \eqref{avg:moved} and the factor $O(P^3)$ from Jacobian and
symbol. The error is
$C\varepsilon^3\sqrt P\,P^3 u^\nu r_0^3
=C\varepsilon^3\sqrt P\,t^{-1}u^{-1/2+\nu}$.
The case of bounded $u$ follows directly from \eqref{di:rem}.

\lead{Annuli with a single profile derivative.}
For $|y|\asymp r\ge r_0$ use the local phase $\psi$ from the stationary patch,
normalized by $s_*=tp^3\asymp u$, and
$V=\nabla\psi/|\nabla\psi|^2$. Let $b$ denote the cutoff times
the symbol of size $O(P)$ before including the Jacobian $p^2$.
All derivatives in the next step are in $y$, at fixed output.
Use $V\cdot\nabla e^{is_*\psi}=is_*e^{is_*\psi}$ to integrate
by parts once. Only on the term
$\operatorname{div}(bV)\Delta$ integrate once more.
Ignoring factors of modulus one, the three resulting multiplier
sizes in the $dy$ integral, \emph{before} multiplication by $p^2$,
are
\[
 \begin{array}{c|ccc}
 & b V\cdot\nabla\Delta/s_* &
 (\operatorname{div}(bV)) V\cdot\nabla\Delta/s_*^2 &
 \operatorname{div}((\operatorname{div}(bV))V)\Delta/s_*^2\\
 \hline
 \text{size}& P/(u r)&P/(u^2r^3)&P/(u^2r^4).
 \end{array}
\]
Since $\nabla_y$ kills the frozen value, the first two terms use
only products at the integration variables. In particular
\[
 \partial_{y_1}\Delta
 = p\big(a_1'a_2a_3-a_1a_2a_3'\big),\qquad
 \partial_{y_2}\Delta
 = p\big(a_1a_2'a_3-a_1a_2a_3'\big)
\]
with each profile evaluated at its own input frequency.
For these two terms change back to $d\xi_1d\xi_2=p^2\,dy$,
restoring the full phase before applying \eqref{avg:trilin}.
There is no further Jacobian factor. Each $\nabla_y$ on a profile
contributes an additional $O(P)$.
The indicated sizes bound the multiplier Fourier $L^1$ norms
after removal of the oscillation. Indeed use the linear coordinates
\[
 \left(\frac{\xi}{P},\,\frac{\xi_1-c_1\xi}{Pr},\,
                         \frac{\xi_2-c_2\xi}{Pr}\right).
\]
The ratio $p/P$ stays in a compact subset of $(0,\infty)$.
The normalized phase is smooth jointly in $p,y$ down to zero
after subtraction of the constant and common linear terms.
Its gradient vanishes at $y=0$ for every $p$.
Thus $\nabla\psi(p,rz)/r$ and $rV(p,rz)$ have uniformly
bounded derivatives on the annulus, including output derivatives
in the indicated coordinates. The normalized symbol and cutoff
satisfy the same smooth bounds. This proves the multiplier claim.

Put the differentiated profile in $L^2$ by \eqref{di:band-scaled}.
Use signed input cutoffs of width $O(P)$ with first derivative
$O(P^{-1})$, independent of $r$, since the saddle moves as
the output varies. Each undifferentiated input costs at most
$C\varepsilon(tP)^{-1/2}$ in physical supremum by \eqref{di:vdc}, as in
Section~\ref{sec:nonstat}. Hence the first term costs
\[
 C\varepsilon^3\frac{P^2}{ur}\,P^{-1/2}u^\nu(tP)^{-1}
 =C\varepsilon^3\frac{\sqrt P}{t}\,u^{-1+\nu}r^{-1}.
\]
The second has the extra factor $(ur^2)^{-1}\le1$. On the last
term retain the difference and use \eqref{avg:moved} directly.
The factors $P^2$ from the Jacobian, $r^2$ from the area and
$P/(u^2r^4)$ from the multiplier yield the same bound.
At $r=2^j r_0$ this gains $2^{-j}$ over the required bound,
so there is no logarithm. No term requires differentiating
a profile twice.

\lead{Nonstationary low shells.}
Use the partition of Section~\ref{sec:nonstat}
with $N\gtrsim P$ the input size, $N\lesssim1$,
and $U_0=tN^3\gtrsim1$. One index $k$ has modulus comparable to
$N$. The same integration by parts costs $P/(tN^2)$ on a
differentiated input and $P/(tN^3)$ otherwise, now in the
three-dimensional multiplier norm. To verify this use coordinates
$(\xi/P,\xi_1/N,\xi_2/N)$. The tangential derivative kills
the output cutoff. Common-branch velocity gaps divided by $N^2$
are smooth on the rescaled box and the selected gap is bounded
away from zero there. For mixed branches use the opposite pair
directly. A stationary cutoff meets this shell only if $P\asymp N$.
These observations also control derivatives in $\xi/P$, since
$P/N$ is bounded and the symbol contains the output factor.
Apply \eqref{avg:trilin} in the three cases, with the common factor $C\varepsilon^3$ suppressed.
\begin{align*}
 \frac{P}{tN^2}N^{-1/2}U_0^\nu\,t^{-2/3}
    &=\frac{\sqrt N P}{tN}\,U_0^{-2/3+\nu},\\
 \frac{P}{tN^2}t^{1/6}(tN)^{-1/2}t^{-1/3}
    &=\frac{\sqrt N P}{tN}\,U_0^{-2/3},\\
 \frac{P}{tN^3}\sqrt N(tN)^{-1/2}t^{-1/3}
    &=\frac{\sqrt N P}{tN}\,U_0^{-5/6}.
\end{align*}
These correspond respectively to the derivative on $k$, on
another profile, and on the multiplier. In the latter two cases
put $k$ in physical supremum. The remaining projection near zero
uses the global $t^{-1/3}$ estimate. The sum in $N$ costs at most
$C\varepsilon^3\sqrt P\, t^{-1}u^{-2/3+\nu}$.

\lead{High inputs and time integration.}
The high shell estimates in Section~\ref{sec:nonstat} and the proof
of \eqref{di:before} give the extra output
factor $p$ in the high-input and quintic estimates for $p\le1$.
Their cost is $C\varepsilon^3\sqrt P\,P t^{-1-\alpha}$ in this norm.
This proves the assertion for the remainder in \eqref{di:ode}.

For the time integration use Section~\ref{sec:time-profile}, now
with the bootstrap closed.
Write $w=w_\s$ and $a=a_\s$. In the rotating variable, Minkowski applied to the remainder
integrates each power against $ds/s$ from $t$ to infinity.
The nonresonant terms already cost $C\varepsilon^3 u^{-1}$ pointwise
by the time integration by parts there, allowing the initial
interval $1\le tp^3\le27$ for the input $p/3$ by enlarging the constant.
Thus $w(t)-w_\infty$ has the bound in \eqref{di:average}.
Since $|w|=|a|$ and $|w|+|w_\infty|\lesssim\varepsilon$, the squared
modulus difference gains a factor $C\varepsilon$ in that norm.
Another integration against $ds/s$ bounds the phase tail $I_t$
in the proof of \eqref{di:matching} with this same gain. Multiplication by $w_\infty$
and $|e^{ix}-1|\le |x|$ give \eqref{di:average}.
\end{proof}

The estimate \eqref{di:average} suffices for the transition
correction in Section~\ref{sec:match}. We will return to the large
inputs in Section~\ref{tr:moduli}, where the energy reconstruction
requires a bound for $\xi E_\s$ in $L^2$ on the whole line.
\section{The nonlinear profile at the sound rays}\label{sec:inner}

At $t|\xi|^3=1$ the bound in \eqref{di:matching} is of order
$\varepsilon^3$ and no longer yields convergence. To find the
profile in Theorem~\ref{th:sound} we rescale the corrected weight
\eqref{ma:two-result}. Its equation is first order in frequency.
The two profiles agree at zero, so one derivative of their
difference controls the physical norms required for the cubic.
Smallness of the other two factors then closes the comparison in
Proposition~\ref{prop:front-weight}. To compute the coefficient of
the derivative error, we use the oscillatory tail of the
Painlev\'e II solution to isolate the third harmonic in \eqref{harm:pair}.

When the two stationary frequencies meet at zero, the first
dispersion term relative to a sound ray is cubic,
\[
 \omega_+(\xi)-2\xi=\xi^3/4+O(\xi^5).
\]
We normalize its phase to $K^3/3$ at $\xi=K/L$ by taking
$t/(4L^3)=1/3$. Throughout this section write
\[
 L=L_0=(3t/4)^{1/3},\qquad x_\s(y)=\s(2t-Ly),\qquad
 \Omega_t=[-cL^2,2t/L]
\]
for a sufficiently small fixed $c>0$. The inward interval
$0\le y\le2t/L$ runs from the sound ray to $x=0$ for either sign.
Use $\nu=C\delta^2<1/1000$ from the global bootstrap,
$\delta=C_0\varepsilon$ with $C_0$ fixed. We take the same exponent
in \eqref{ma:two-result} and Theorem~\ref{th:scattering} by
enlarging the constant and reducing the data threshold if needed.

\subsection{The rescaled equation and its zero mode}

For small real $m$, define
\begin{equation}\label{c:pii}
 Q_m''=yQ_m+2Q_m^3,\qquad
 \lim_{y\to+\infty}Q_m(y)/\Ai(y)=\tanh m,
 \qquad R_m(K)=e^{iK^3/3}\widehat Q_m(-K).
\end{equation}
The solution is real, $Q_0=0$ and the Fourier transform is
initially distributional. To see the mKdV normalization, set
$w(\tau,x)=(3\tau)^{-1/3}Q_m(x/(3\tau)^{1/3})$ for $\tau>0$. Differentiating
\eqref{c:pii} gives $w_\tau+w_{xxx}=6w^2w_x$. For the mKdV flow,
Correia, C\^ote and Vega \cite{CCVDynamics} use the scale-invariant
Fourier derivative norm with weight $\tau^{-1/6}$ and select the
self-similar solution by its Fourier value at zero. Here we must
identify this value separately for the two sound rays.

On the GP side the same scaling must preserve the integral of
$F_\s$ and the cubic homogeneity of $\mathcal W_\s$. Thus set
\[
 A_{\s,t}(K)=a_\s(t,\s K/L),\qquad
 U_{\s,t}(y)=L F_\s(t,x_\s(y)),\qquad
 \mathfrak G_{\s,t}(y)=L^3\mathcal W_\s(h,v)(t,x_\s(y)).
\]
Recall $\mathcal W_\s(h,v)=\s v(v+\s h)(v+2\s h)/4$.
We shall prove the following bounds, including the inward $L^2$
estimate needed for the phase.

\begin{proposition}[Comparison at the two sound rays]\label{prop:front-weight}
Under the assumptions of Theorem~\ref{th:core}, for each $\s=\pm1$
and $t\ge1$,
\begin{equation}\label{c:weight-limit}
 \mathcal Z_{\s,t}:=\|\partial_K A_{\s,t}-R_{m_\s}'\|_{L^2(\R)}
 \lesssim \varepsilon t^{-1/6+\nu}+\varepsilon^3t^{-1/15}.
\end{equation}
For $f=F_\s,\s h,v,k$ write
$D_{\s,f}(y)=L f(t,x_\s(y))-Q_{m_\s}(y)$. Then
\begin{equation}\label{c:inner}
 \|D_{\s,f}\|_{L^\infty(\Omega_t)}
 +\|D_{\s,f}\|_{L^2(0,2t/L)}
 \lesssim \varepsilon t^{-1/15}.
\end{equation}
For $m_\s=0$ both right sides may be replaced by
$C\varepsilon t^{-1/6+\nu}$, without any condition on $m_{-\s}$
beyond the original smallness assumptions.
\end{proposition}

The first bound in \eqref{c:inner} is absolute. Relative to the
envelope $\varepsilon\br y^{-1/4}$ the error tends to zero on
$|y|=o(t^{4/15})$. This is the range in which the fifth-order
correction to the cubic dispersion is small at the critical points.

\lead{Fourier inversion.}
We compare the two phases
\[
 \Phi_t(K)=t(\omega_+(K/L)-2K/L),\qquad \Phi_{\rm A}(K)=K^3/3
\]
using the oscillatory transform
\[
 T_\varphi b(y)=\frac1{\sqrt{2\pi}}\int_{\R}
              e^{-i(yK+\varphi(K))}b(K)\,dK .
\]
For either orientation, at $\xi=\s K/L$ the Fourier inversion
kernel is $e^{ix_\s(y)\xi}=e^{2itK/L}e^{-iyK}$ and
$\omega_\s(\s K/L)=\omega_+(K/L)$. Hence
\begin{equation}\label{c:transform}
 U_{\s,t}=T_{\Phi_t} A_{\s,t},\qquad Q_m=T_{\Phi_{\rm A}}R_m,\qquad
 A_{\s,t}(0)=m_\s/\sqrt{2\pi}.
\end{equation}
The second equality holds in tempered distributions. For the third,
$j(0)=1$ and $v-k=\tfrac12\partial_x\log(m(h)/2)$, where
$m(h)=2+h^2/2$. Thus $\int F_\s=\int g_\s=m_\s$ by
\eqref{eq:sonicpair}. For comparison, the reflection
\begin{equation}\label{c:reflection}
 \widetilde g_\s(t,x)=-g_{-\s}(t,-x),\qquad
 (\widetilde h,\widetilde k,\widetilde v)(t,x)=(h,-k,-v)(t,-x)
\end{equation}
preserves \eqref{eq:sonicpair}, since
$(\widetilde P,\widetilde W)(t,x)=(-P,W)(t,-x)$.
It gives $\widetilde A_{+,t}=-A_{-,t}$ and
$\widetilde m_+=-m_-$. The sign in the definition of $A_{\s,t}$
therefore gives the same cubic phase at both fronts.
From \eqref{di:boot} and \eqref{di:ww},
\begin{equation}\label{c:scaled-A}
 \|A_{\s,t}\|_\infty+\|\partial_K A_{\s,t}\|_2
 =\|a_\s\|_\infty+L^{-1/2}\|\partial_\xi a_\s\|_2\lesssim\varepsilon .
\end{equation}

\lead{Rescaling the corrected weight.}
The absolute Jacobian $|dx|=L\,|dy|$ gives
\[
 \widehat{\mathcal W_\s(h,v)}(t,\s K/L)
       =L^{-2}e^{-2itK/L}\widehat{\mathfrak G}_{\s,t}(-K).
\]
Insert \eqref{ma:two-result} into
$i\partial_\xi a_\s=e^{it\omega_\s}\widehat{X_\s F_\s}$.
The chain rule supplies $\s/L$ and $t/L^3=4/3$, giving
\begin{equation}\label{c:scaled-eq}
 i\partial_K A_{\s,t}
   =\frac{4\s}{3}e^{i\Phi_t(K)}\widehat{\mathfrak G}_{\s,t}(-K)
        +\mathcal E_{\s,t},\qquad
 \|\mathcal E_{\s,t}\|_2\lesssim\varepsilon t^{-1/6+\nu}.
\end{equation}
Indeed the error norm is $L^{-1/2}$ times the $L^2_x$ norm
of $X_\s F_\s-t\mathcal W_\s$. The factorization of
$\mathcal W_\s$ distinguishes the two sound rays,
\[
 \frac{4\s}{3}\mathcal W_\s(\s q,q)=2q^3,\qquad
 \mathcal W_\s(-\s q,q)=0 .
\]
Thus a limiting profile $q$ on the matching ray gives the formal
right side $2e^{iK^3/3}\widehat{q^3}(-K)$, precisely the transform
of the nonlinear term in \eqref{c:pii}. We now select the solution
by fixing the integration constant at $K=0$.

\subsection{Selection of the Painlev\'e II solution}\label{sec:select}

For this step denote the real Airy coefficient by $\alpha$ and
write $\mathfrak q_\alpha=Q_{\operatorname{arctanh}\alpha}$.
This is the real Ablowitz--Segur family \cite{SegurAblowitz}.
For the classical boundary value problem see Hastings and McLeod
\cite{HastingsMcLeod}. We include the small-data argument to
track the dependence on $\alpha$ in the estimates.

\begin{lemma}\label{lem:front-family}
For small real $\alpha$ the solution $\mathfrak q_\alpha$ exists on the real
axis and is unique with the specified Airy coefficient.  Its data
at zero depend analytically on $\alpha$, with
$\mathfrak q_\alpha(0)=\alpha\Ai(0)+O(\alpha^3)$.  Uniformly for $Y\ge0$,
\begin{equation}\label{c:q}
 |\mathfrak q_\alpha(-Y)|\lesssim|\alpha|\langle Y\rangle^{-1/4},\qquad
 |\mathfrak q_\alpha'(-Y)|\lesssim|\alpha|\langle Y\rangle^{1/4}.
\end{equation}
If $|\alpha|+|\alpha'|\lesssim\delta$, then
\begin{equation}\label{c:lip}
 \begin{aligned}
 |\mathfrak q_\alpha(Y)-\mathfrak q_{\alpha'}(Y)|
 &\lesssim|\alpha-\alpha'|\Ai(Y),\\
 |\mathfrak q_\alpha(-Y)-\mathfrak q_{\alpha'}(-Y)|
 &\lesssim|\alpha-\alpha'|\langle Y\rangle^{-1/4+C\delta^2}.
 \end{aligned}
\end{equation}
\end{lemma}

\begin{proof}
On $[0,\infty)$ write $A=\Ai$ and $\mathfrak q_\alpha=A w$.  Integration of
$(A^2 w')'=2A^4w^3$ with the condition at infinity gives
\begin{equation}\label{c:airy-int}
 w(y)=\alpha+2\int_y^\infty A(u)^{-2}
                  \int_u^\infty A(s)^4w(s)^3\,ds\,du .
\end{equation}
Indeed, for any bounded $w$ at infinity, $A^2 w'$ has a limit there
and that limit must vanish by the growth of $A^{-2}$.  The positive
Airy function has size comparable to
$\langle y\rangle^{-1/4}\exp(-2y^{3/2}/3)$ on this half-line.
Thus the kernel in \eqref{c:airy-int} has finite mass. For $a>0$
small and $|\alpha|\le a$, the map preserves the fixed ball
$\|w\|_\infty\le 2a$ and has Lipschitz constant $O(a^2)<1/2$.
Comparing with the zero solution gives $\|w\|_\infty\le2|\alpha|$
and comparing two parameters gives the first bound in \eqref{c:lip}.
Substitution gives $w=\alpha+O(|\alpha|^3)$. Any competitor with
the stated limit belongs to the fixed ball on a sufficiently far
half-line, even when $\alpha=0$. Contraction there and Cauchy
uniqueness give uniqueness everywhere. Analytic
dependence follows by iteration for complex $\alpha$ in a small
disk, and the formula for $w'$ gives
$\mathfrak q_\alpha'(0)=\alpha\Ai'(0)+O(|\alpha|^3)$.

On $-1\le y\le0$ use continuous dependence on the Cauchy data.
For $Y\ge1$ put $z=2Y^{3/2}/3$ and $w_1(z)=Y^{1/4}\mathfrak q_\alpha(-Y)$.
Then
\[
 w_1''+\big(1+5/(36z^2)\big)w_1=\frac4{3z}w_1^3 ,
\]
where primes now refer to $z$.  For
$E_1=(w_1')^2+(1+5/(36z^2))w_1^2-2w_1^4/(3z)$,
\[
 E_1'=-5w_1^2/(18z^3)+2w_1^4/(3z^2).
\]
In a fixed small ball $E_1$ controls $w_1^2+(w_1')^2$ and
$E_1'\le C z^{-2}E_1^2$.  Since $E_1(2/3)\lesssim\alpha^2$,
integration and continuation give a global $O(\alpha^2)$ bound
for this energy.  This proves \eqref{c:q}.

For the second estimate in \eqref{c:lip}, the Airy Green kernel
for evolution from $0$ towards $-Y$ obeys
\[
 |G(-Y,-S)|\lesssim\langle Y\rangle^{-1/4}\langle S\rangle^{-1/4}
 \qquad (0\le S\le Y).
\]
Indeed the kernel is, up to sign, $\pi$ times the alternating
product of $\Ai$ and $\operatorname{Bi}$ at the two points.
Both Airy solutions are $O(\langle Y\rangle^{-1/4})$ at $-Y$.
For $b(Y)=\langle Y\rangle^{1/4}|\mathfrak q_\alpha(-Y)-\mathfrak q_{\alpha'}(-Y)|$
variation of constants yields
\[
 b(Y)\le C|\alpha-\alpha'|+
 C\delta^2\int_0^Y b(S)\frac{dS}{\langle S\rangle}.
\]
Two undifferenced factors in the cubic give
$\langle S\rangle^{-1/2}$, the difference gives
$\langle S\rangle^{-1/4}b(S)$ and the kernel gives the last
$\langle S\rangle^{-1/4}$.  Gronwall's inequality proves the claim.
\end{proof}

\lead{Total integral and the Fourier representative.}
The integral on the negative half-line is in general only
conditionally convergent. For $y\le-1$ write
$\mathfrak q_\alpha=(\mathfrak q_\alpha''-2\mathfrak q_\alpha^3)/y$
and integrate the second derivative by parts once. The boundary
term at $-R$ is $O(|\alpha|R^{-3/4})$ by \eqref{c:q}, and the
remaining integrands are $O(|\alpha||y|^{-7/4})$. The same estimate
holds with a smooth truncation, since a cutoff at scale $R$ has
derivative $O(R^{-1})$. The positive tail decays exponentially.

Choose $s_1=-i\alpha$, $s_2=0$, $s_3=i\alpha$ in the notation of
\cite[Section~2]{BBDI}. The real Ablowitz--Segur solution there
has coefficient $i s_1=\alpha$ at positive infinity, so by
Lemma~\ref{lem:front-family} it equals $\mathfrak q_\alpha$.
Thus the total integral theorem of Baik, Buckingham, DiFranco and
Its \cite[Theorem~2.1]{BBDI} gives
\begin{equation}\label{c:mass}
 \int_{\mathbb R}\mathfrak q_\alpha(y)\,dy
 =\frac12\log\frac{1+\alpha}{1-\alpha}
 =\operatorname{arctanh}\alpha .
\end{equation}
Appendix~\ref{sec:airy-integral} gives a proof using only the
Airy operator and the ODE. The mass $m_\s$ thus selects the unique
small coefficient $\alpha=\tanh m_\s$.

For any small real $m$, the Fourier transform of \eqref{c:pii}
in tempered distributions gives
\[
 -K^2\widehat Q_m(-K)=-i\partial_K[\widehat Q_m(-K)]
 +2\widehat{Q_m^3}(-K).
\]
Differentiating the phase in $R_m$ cancels the quadratic multiplier, so
\begin{equation}\label{c:weight-ode}
 i R_m'(K)=2e^{iK^3/3}\widehat{Q_m^3}(-K).
\end{equation}
Here the distributions are tempered, and the cubic phase and its
derivatives have at most polynomial growth. By \eqref{c:q} and
Airy decay, $Q_m^3\in L^2$. Subtracting the primitive from zero of
the $L^2$ derivative of $R_m$ leaves a constant distribution. Thus
$R_m$ has a locally absolutely continuous representative with
\[
 |R_m(K)-R_m(0)|\le 2\|Q_m^3\|_2\sqrt{|K|}
       \lesssim |m|^3\sqrt{|K|}.
\]
For $\chi\in C_c^\infty((-1,1))$ equal to one on $[-1/2,1/2]$ we have
\[
 \int_\R\chi(y/R)Q_m(y)\,dy
 =\int_\R\widehat\chi(\eta)e^{-i(\eta/R)^3/3}R_m(\eta/R)\,d\eta .
\]
The left side tends to $m$ by the tail estimate and \eqref{c:mass}.
On the right the growth bound permits dominated convergence for
$R\ge1$, and $\int\widehat\chi=\sqrt{2\pi}$. Consequently
\begin{equation}\label{c:common-zero}
 R_m(0)=m/\sqrt{2\pi},\qquad
 \|R_m'\|_2=2\|Q_m^3\|_2\lesssim |m|^3 .
\end{equation}
Comparing with \eqref{c:transform} fixes the additive constant for
the derivative comparison. This step does not require $Q_m\in L^2$.

\lead{Frequency tail of the cube.}
For $Q=Q_m$ and $M\ge1$ we also have
\begin{equation}\label{c:cube-tail}
 \|\widehat{Q^3}\|_{L^2(|K|>M)}\lesssim |m|^3 M^{-1/2}.
\end{equation}
Choose $\chi\in C^\infty_c((-2,2))$ equal to one on $[-1,1]$.
By \eqref{c:q} and Airy decay, $(1-\chi(y/M^2))Q^3$ costs
$O(|m|^3 M^{-1/2})$ in $L^2$.  We also have
$|Q^2Q'|\lesssim|m|^3\langle y\rangle^{-1/4}$ by
\eqref{c:q} for $y\le0$ and the Airy representation
\eqref{c:airy-int} for $y\ge0$.  Thus
$\|\partial_y(\chi(y/M^2)Q^3)\|_2\lesssim|m|^3 M^{1/2}$.
Plancherel on $|K|>M$ gives the remaining factor $M^{-1}$.

\subsection{An estimate with one frequency derivative}

In the cubic difference, two factors of size $O(\br y^{-1/4})$
leave the weight $\br y^{-1/2}$ on the third. A uniform estimate
for that factor alone would lose a logarithm upon squaring and
integrating. We therefore sum the squared suprema on the spatial
scales $|y|\sim r^2$ corresponding to $|K|\sim r$ in the stationary
equation $y+K^2=0$. For $r=2^j$, $j\ge0$, let
$S_r=\{r^2\le1+|y|<4r^2\}$. For an interval $I$ set
\[
 \|u\|_{\mathcal X(I)}^2=
 \sum_{r\ge1\ {\rm dyadic}}\|u\|_{L^\infty(S_r\cap I)}^2
       +\|u\|_{L^2(I\cap[0,\infty))}^2 ,
\]
where an empty intersection contributes zero.
The inward $L^2$ term will control the phase primitive in
\eqref{c:phase}. On each nonempty slab,
\[
 \|\br y^{-1/2}u\|_{L^2(S_r\cap I)}^2
 \lesssim r^{-2}|S_r|\|u\|_{L^\infty(S_r\cap I)}^2 .
\]
Since $|S_r|\lesssim r^2$, summation gives
\begin{equation}\label{c:slabs}
 \|u\|_{L^\infty(I)}+\|\br y^{-1/2}u\|_{L^2(I)}
 \lesssim\|u\|_{\mathcal X(I)}.
\end{equation}

Use a smooth dyadic partition away from zero with cutoffs $\chi_N$
on $N/2\le |K|\le2N$, split into signs. The sum over $N\le L$
defines $P_{\le L}$, acting by multiplication in $K$. Modifying the
endpoints by a fixed factor only changes constants. For $\varphi=\Phi_{\rm A}$ on
all shells and $\varphi=\Phi_t$ on $N\le L$ we have
\begin{equation}\label{c:dyad-geometry}
 \varphi'(K)\asymp N^2,\qquad |\varphi''(K)|\asymp N .
\end{equation}
Indeed $\Phi_t'=(t/L)(\omega_+'(K/L)-2)$ and $t/L^3=4/3$.
For $N>L$ one has $\Phi_t'\gtrsim LN$. Hence if the constant $c$ in $\Omega_t$ is small
enough, $|y+\Phi_t'|\gtrsim LN$ for $y\in\Omega_t$ on those shells.
Indeed $y\ge-cL^2$ and the derivative of either dispersion
is positive and monotone on each half-axis. For $y\ge0$ there is no
stationary point on a signed shell.

\begin{lemma}\label{c:dyad-anchor}
Suppose $b$ is locally absolutely continuous, $b(0)=0$ and
$b'\in L^2(\R)$. Then
\[
 \|T_{\Phi_{\rm A}} b\|_{\mathcal X(\R)}
 +\|T_{\Phi_t}P_{\le L} b\|_{\mathcal X(\R)}
 \lesssim\|b'\|_2.
\]
\end{lemma}
\begin{proof}
Let $d_M=\|b'\|_{L^2(M/2\le|K|\le2M)}$ and
$e_N=\sum_{M\le4N}(M/N)^{1/2}d_M$.
Finite overlap and summability in the dyadic index give
$\sum e_N^2\lesssim\|b'\|_2^2$. Integrating from zero on dyadic
intervals gives, for $b_N=\chi_N b$,
\[
 \|b_N\|_\infty\lesssim\sqrt N e_N,\quad
 \|b_N'\|_2\lesssim e_N,\quad
 \|b_N'\|_1\lesssim\sqrt N e_N .
\]
For $N\asymp r$ with $r\ge1$, \eqref{di:vdc} and \eqref{c:dyad-geometry}
give $C(N^{-1/2}\sqrt N+N^{-3/4})e_N\lesssim e_N$.
If $N\gg r$, \eqref{di:nonst} gives $CN^{-3/2}e_N$.
For $N\ll r$ and $r\ge2$, the derivative has modulus at least
$c_1r^2$ and the cost is $C\sqrt N r^{-2}e_N$.
For $r=1$, $N\ll1$ use absolute integration at cost
$CN^{3/2}e_N$. All estimates are bounded by
\[
 C e_N \min\big\{(N/r)^{1/2},(r/N)^{3/2}\big\}.
\]
Summation in $\ell^2$ follows from the $\ell^1$ norm of this kernel
in the difference of dyadic indices.

For $y\ge0$ on a shell $N\ge1$ the derivative of the phase has
modulus at least $c_1(y+N^2)$. Thus \eqref{di:nonst} gives the bound
$C\sqrt N e_N/(y+N^2)$, with $L^2(0,\infty)$ norm
$O(N^{-1/2}e_N)$. For $N<1$ Plancherel costs $C N e_N$.
These bounds sum by Cauchy--Schwarz. The same estimates for truncated
sums give convergence in $\mathcal X$ by the $\ell^2$ tails of $e_N$.
Since $|b(K)|\le\sqrt{|K|}\|b'\|_2$, the distributional limit
is the stated oscillatory transform.
\end{proof}

\subsection{Replacing the dispersion on the scaled line}

To locate the first scale where the two phases can differ by
order one, put $j_L(K)=j(K/L)=\sqrt{1+K^2/(4L^2)}$. Rationalizing
$j_L-1$ gives
\[
 \Delta=\Phi_t-\Phi_{\rm A}=-\frac{tK^5}{16L^5(1+j_L)^2},
 \qquad K\Delta'=(3+2/j_L)\Delta .
\]
Since $tL^{-5}\asymp t^{-2/3}$, the condition $tL^{-5}B^5\asymp1$
leads us to take $B=t^{2/15}$, local to this section.
For large $t$, $1<B<L$. On $|K|\sim N$ with $N\le B$ we have
\begin{equation}\label{c:dyad-phase}
 |\Phi_t-\Phi_{\rm A}|\lesssim(N/B)^5,\qquad
 |\Phi_t'-\Phi_{\rm A}'|\lesssim (N/B)^5/N .
\end{equation}
In the original frequency the threshold is
$|\xi|\asymp B/L\asymp t^{-1/5}$. Stewart \cite{Stewart}
uses this frequency width around the two degenerate frequencies
in the self-similar approximation for the Ablowitz--Ladik equation.

For the next lemma $a$ is any profile with
$\|a\|_\infty+\|a'\|_2\le C\varepsilon$.

\begin{lemma}\label{c:dyad-replace}
Uniformly for the profiles just specified,
\begin{align}
 \|(T_{\Phi_t}-T_{\Phi_{\rm A}})a\|_{\mathcal X(\Omega_t)}
 &\lesssim\varepsilon B^{-1/2},\label{c:dyad-disp}\\
 \|T_{\Phi_t}[(j_L^{-1}-1)a]\|_{\mathcal X(\Omega_t)}
 &\lesssim\varepsilon L^{-1/2},\label{c:dyad-j}\\
 \|T_{\Phi_t}(1-P_{\le L})a\|_{\mathcal X(\Omega_t)}
 &\lesssim\varepsilon L^{-1/2} .\label{c:dyad-high}
\end{align}
\end{lemma}
\begin{proof}
First work in the range \eqref{c:dyad-geometry}. For a multiplier
$w_N$ supported on the signed shell with
$|w_N|+N|w_N'|\le d_N$, the amplitude $w_N a$ costs
$C\varepsilon d_N$ in supremum and $C\varepsilon d_N(1+N^{-1/2})$ in derivative
$L^2$. For $N\ge1$ and $r\asymp N$ use \eqref{di:vdc} to get
$C\varepsilon d_N N^{-1/2}$. Only a bounded number of slabs occur here.
For $r\ll N$ and $r\gg N$, \eqref{di:nonst} gives
$C\varepsilon d_N\sqrt N/\max(N,r)^2$.
Summing their squares costs at most
$C\varepsilon^2d_N^2N^{-3}(1+\log(2+N))$. For $N<1$ use absolute
integration on the bounded slabs and \eqref{di:nonst} on all sufficiently
large slabs, where the bound is $C\varepsilon d_N/r^2$.

For the inward $L^2$ term, on $N\ge1$ use \eqref{di:nonst} with derivative
bounded below by $c_1(y+N^2)$ to get the pointwise bound
$C\varepsilon d_N\sqrt N/(y+N^2)$. Its $L^2(0,\infty)$ norm is
$O(\varepsilon d_N N^{-1/2})$. On $N<1$ use Plancherel at cost
$C\varepsilon d_N\sqrt N$. Thus
\begin{equation}\label{c:dyad-shell}
 \|T_\varphi(w_N a)\|_{\mathcal X(\R)}
    \lesssim\varepsilon d_N\min(1,N^{-1/2}).
\end{equation}
For the true phase above $L$, \eqref{di:nonst} with $H\gtrsim LN$ costs
$C\varepsilon d_N/(L\sqrt N)$ on every slab meeting $\Omega_t$. There are
$O(\log(2+L))$ such slabs. Since $2t/L=8L^2/3$, the inward
$L^2$ norm costs at most $C\varepsilon d_N/\sqrt N$. The two parts together
are bounded by $C\varepsilon d_N N^{-1/2}$. Summing in $N>L$ gives \eqref{c:dyad-high}
if $d_N\lesssim1$.

For \eqref{c:dyad-disp} take
$w_N=\chi_N(e^{-i(\Phi_t-\Phi_{\rm A})}-1)$ on $N\le B$ with phase
$\Phi_{\rm A}$. Then $d_N\lesssim(N/B)^5$ by \eqref{c:dyad-phase}.
For $N>B$ estimate the two phases separately with $d_N\lesssim1$,
using \eqref{c:dyad-high} above $L$ for the true phase. The dyadic sum
is bounded by
\[
 C\varepsilon\left(B^{-5}+\sum_{1\le N\le B}(N/B)^5N^{-1/2}
                    +\sum_{N>B}N^{-1/2}\right)
 \lesssim\varepsilon B^{-1/2}.
\]
For \eqref{c:dyad-j}, $w=j_L^{-1}-1$ satisfies
\[
 w=-\frac{(K/L)^2}{4j_L(1+j_L)},\qquad
 Kw'=(j_L^{-1}+j_L^{-2})w .
\]
Hence with $w_N=\chi_N w$ we have $d_N\lesssim\min(1,(N/L)^2)$ and the same
calculation, with the high estimate, gives $\varepsilon L^{-1/2}$.
The sums converge in $\mathcal X(\Omega_t)$ and represent the
restrictions of the distributional transforms, as follows by testing
the partial sums against smooth compactly supported functions. All
sums over $N$ in this proof are dyadic.
\end{proof}

\subsection{The comparison on the full frequency line}

\lead{Separation of the branches.}
For $\tau x\ge0$ we need
\begin{equation}\label{c:opposite}
 |F_{-\tau}(t,x)|+|J^{-1}F_{-\tau}(t,x)|\lesssim\varepsilon t^{-5/6}.
\end{equation}
On bounded frequencies the phase derivative has modulus at least
$2t$. Apply \eqref{di:nonst} on each half-axis using
$\|\partial_\xi a_{-\tau}\|_2\lesssim\varepsilon t^{1/6}$.
On a signed shell $|\xi|\sim N\gtrsim1$ the derivative has modulus
$\gtrsim tN$. More generally, whenever this last lower bound holds,
a smooth symbol of order $0\le q\le1$ on either branch contributes
at most
\begin{equation}\label{c:nonstat-high}
 C\varepsilon\big(t^{-1+\nu}N^{q-3/2}+t^{-1}N^{q-11}\big).
\end{equation}
Indeed the $L^1$ cost of the profile derivative times the localized
symbol is bounded by $C\varepsilon N^{q+1/2}t^\nu/N$ by
the bound for $Z_1$ in \eqref{ma:two-result}. The supremum and the term where the derivative hits
the symbol or cutoff are $O(\varepsilon N^{q-10})$. Now use
\eqref{di:nonst} and sum. This proves \eqref{c:opposite} and will
also apply to the higher derivatives at $x=0$ in
Section~\ref{sec:match}.

\begin{proof}[Proof of Proposition~\ref{prop:front-weight}]
It suffices to consider large $t$. On bounded time intervals the
claims follow from \eqref{c:scaled-A}, \eqref{c:common-zero},
\eqref{di:lin} and \eqref{c:q}.
Fix the sign $\s$, put $m=m_\s$, $Q=Q_m$ and abbreviate
$\mathcal X=\mathcal X(\Omega_t)$. By \eqref{c:transform} and
\eqref{c:common-zero}, $A_{\s,t}-R_m$ vanishes at zero.
Its derivative belongs to $L^2$ by \eqref{c:scaled-A} and
\eqref{c:common-zero}. Thus Lemmas~\ref{c:dyad-anchor}
and~\ref{c:dyad-replace} give
\begin{align}
 \|U_{\s,t}-Q\|_{\mathcal X}
 &\le \|T_{\Phi_{\rm A}}(A_{\s,t}-R_m)\|_{\mathcal X}
      +\|(T_{\Phi_t}-T_{\Phi_{\rm A}})A_{\s,t}\|_{\mathcal X}
      \nonumber\\
 &\lesssim\mathcal Z_{\s,t}+\varepsilon B^{-1/2} .
 \label{c:compare-U}
\end{align}
The phase difference acts on the actual bounded profile. No
supremum estimate on the transform of $Q$ is needed.

\lead{Returning to the physical variables.}
At $x=x_\tau(y)$ with $y\in\Omega_t$ we have $\tau x\ge0$.
The rescaled opposite branch in \eqref{c:opposite} costs at most
\[
 C\varepsilon L t^{-5/6}\big(\sqrt{\log(2+L)}+L\big)
 \lesssim\varepsilon L^{-1/2}
\]
in $\mathcal X$, by the number of slabs and the length of the
inward interval. Use the identities $v=F_\tau+F_{-\tau}$,
$\tau h=J^{-1}(F_\tau-F_{-\tau})$. In the $\tau$ coordinate,
$L(J^{-1}-1)F_\tau$ equals
$T_{\Phi_t}[(j_L^{-1}-1)A_{\tau,t}]$. Thus \eqref{c:dyad-j}
and $|v-k|=|d(h)h_x|\lesssim\varepsilon^2/t$ give
\begin{equation}\label{c:fields}
 \max_{f\in\{\tau h,v,k\}}\|L f(t,x_\tau(\cdot))-U_{\tau,t}\|_{\mathcal X}
       \lesssim\varepsilon L^{-1/2},\qquad \tau=\pm1.
\end{equation}
The cost of replacing $v$ by $k$ is $O(\varepsilon^2 L^2/t)$.
On both intervals \eqref{di:lin} gives
\[
 L(|h|+|v|)(t,x_\tau(y))\lesssim\varepsilon\br y^{-1/4}.
\]
Indeed the closer ray is at distance $L|y|$, and for $L|y|\ge t$
one has $|y|\lesssim L^2$. By \eqref{c:q} and Airy decay the
same bound holds for $Q_{m_\tau}$.

\lead{Convergence of the cubic.}
For any real $q$ we have
\[
 \mathcal W_\s(\s q,q)=\tfrac32\s q^3,\qquad
 \mathcal W_\s(-\s q,q)=0 .
\]
On the $\s$ interval subtract $(3\s/2)Q^3$ from
$\mathfrak G_{\s,t}$. In the difference of cubics two factors
are bounded in product by $C\varepsilon^2\br y^{-1/2}$.
The third is a field difference bounded by
\eqref{c:compare-U} and \eqref{c:fields}. By \eqref{c:slabs}
the $L^2$ error is $O(\varepsilon^2\mathcal Z_{\s,t}
+\varepsilon^3 B^{-1/2})$.

On the other interval use $z=4t/L-y$, so $x_\s(y)=x_{-\s}(z)$
and $|dz|=|dy|$. Here
$L(v+\s h)=Lv-(-\s Lh)$ is a difference of two fields approximated
by the same $U_{-\s,t}$. By \eqref{c:fields} this factor is
$O_{\mathcal X}(\varepsilon L^{-1/2})$ in $z$. The two remaining
factors cost $C\varepsilon^2\br z^{-1/2}$, so the entire cubic
costs $C\varepsilon^3 L^{-1/2}$ in $L^2$. This removes the
possibility of a second packet of fixed norm moving to $4t/L$.
In particular the bound does not involve $\mathcal Z_{-\s,t}$.

The two physical intervals meet only at zero. Outside both,
$\min_\tau|x-2\tau t|\gtrsim t$. Using \eqref{di:lin} on two
factors and \eqref{di:sob} on the third costs
$C\varepsilon^3 L^{5/2}/t\lesssim\varepsilon^3 L^{-1/2}$ in
$L^2_y$. The tail of $Q^3$ off its own interval, including the
part in the other interval, has the same bound by
$\|\br y^{-3/4}\|_{L^2(|y|\ge cL^2)}\lesssim L^{-1/2}$.
Combining the estimates gives
\begin{equation}\label{c:weight-cubic}
 \|\mathfrak G_{\s,t}-(3\s/2)Q^3\|_2
 \lesssim \varepsilon^2\mathcal Z_{\s,t}+\varepsilon^3 B^{-1/2}.
\end{equation}

\lead{Phase comparison and absorption.}
The Taylor error up to $B=t^{2/15}$ is of order one. Use
\eqref{c:cube-tail} separately on each dyadic shell, together
with \eqref{c:dyad-phase} and the elementary bound by two on the
difference of exponentials. This gives
\begin{align*}
 &\|(e^{i\Phi_t}-e^{i\Phi_{\rm A}})\widehat{Q^3}(-K)\|_2\\
 &\qquad\lesssim |m|^3\left[B^{-5}
    +\sum_{1\le N\le B}(N/B)^5N^{-1/2}+B^{-1/2}\right]
 \lesssim |m|^3 B^{-1/2}.
\end{align*}
The first term covers $|K|\lesssim1$ by Plancherel and the last
covers $|K|\gtrsim B$. Subtract \eqref{c:weight-ode} from
\eqref{c:scaled-eq}. Since $(4\s/3)(3\s/2)=2$, Plancherel and
\eqref{c:weight-cubic} yield
\[
 \mathcal Z_{\s,t}\le C\varepsilon t^{-1/6+\nu}
       +C\varepsilon^2\mathcal Z_{\s,t}
       +C\varepsilon^3 B^{-1/2}.
\]
Absorb the middle term and use $B^{-1/2}=t^{-1/15}$.
This proves \eqref{c:weight-limit}. Substitution into
\eqref{c:compare-U} and \eqref{c:fields} proves \eqref{c:inner}.

\lead{When the branch mass vanishes.}
Now $Q=R_m=0$ and $A_{\s,t}(0)=0$. There is no phase replacement.
Apply Lemma~\ref{c:dyad-anchor} to $T_{\Phi_t}P_{\le L}A_{\s,t}$
and use \eqref{c:dyad-high} on the remainder to obtain
\[
 \|U_{\s,t}\|_{\mathcal X}
 \lesssim\mathcal Z_{\s,t}+\varepsilon L^{-1/2}.
\]
The argument on the opposite interval still uses only
\eqref{c:fields}. Hence \eqref{c:weight-cubic} holds with
$L^{-1/2}$ in place of $B^{-1/2}$. Absorption in
\eqref{c:scaled-eq} gives
$\mathcal Z_{\s,t}\lesssim\varepsilon t^{-1/6+\nu}$.
The same estimate for the rescaled fields follows from
\eqref{c:fields}. This proves all the assertions.
\end{proof}

\subsection{Consequences for the two branches}

By the common value at zero and Cauchy--Schwarz,
\begin{equation}\label{c:integrated-weight}
 |A_{\s,t}(K)-R_{m_\s}(K)|
 \le\sqrt{|K|}\,\mathcal Z_{\s,t},\qquad K\in\R .
\end{equation}
Consequently, for every fixed $K_0>0$,
\begin{equation}\label{d:limit}
 a_\s(t,\s K/L)=R_{m_\s}(K)+
 O_{K_0}\big(\varepsilon t^{-1/6+\nu}+\varepsilon^3t^{-1/15}\big)
 \qquad (|K|\le K_0).
\end{equation}
By \eqref{c:weight-limit}, \eqref{c:scaled-A} and \eqref{c:common-zero},
\begin{equation}\label{c:weight-sharp}
 \lim_{t\to\infty}t^{-1/6}\|\partial_\xi a_\s(t)\|_2
 =2(3/4)^{1/6}\|Q_{m_\s}^3\|_2 .
\end{equation}
This is positive precisely for $m_\s\ne0$. Strong convergence on
the whole line also gives, for $0<\lambda<\Lambda$,
\begin{equation}\label{c:weight-interval}
 \lim_{t\to\infty}t^{-1/3}
 \int_{\lambda\le t|\xi|^3\le\Lambda}|\partial_\xi a_\s(t,\xi)|^2\,d\xi
 =(3/4)^{1/3}
 \int_{\lambda\le4|K|^3/3\le\Lambda}|R_{m_\s}'(K)|^2\,dK ,
\end{equation}
since $t|\xi|^3=4|K|^3/3$.

For comparison, in the self-similar region for mKdV, Charlier
and Lenells \cite[Theorem~2]{CLAiry} show that when the reflection
coefficient vanishes at zero, the Painlev\'e II term vanishes
and the next coefficient is a multiple of $\Ai'$. Here the
vanishing condition concerns one branch at a time.

\begin{corollary}[A branch of zero mass]\label{cor:front-zero}
Suppose $m_\s=0$. Then for $t\ge1$,
\begin{equation}\label{c:zero-der}
 \|\partial_\xi a_\s(t)\|_2+t^{1/2}\|F_\s(t)\|_\infty
       \lesssim\varepsilon t^\nu .
\end{equation}
For $0<p\le1$ one has
$|\A_\s(\pm p)|\lesssim\varepsilon p^{1/2-5\nu}$.
\end{corollary}
\begin{proof}
By the last assertion of Proposition~\ref{prop:front-weight} and
the norm conversion in \eqref{c:scaled-A} we get the derivative bound.
On the $\s$ interval divide the improved field estimate by $L$.
On the opposite half-line use \eqref{c:opposite}, and on the
remaining exterior use \eqref{di:lin} with distance $\gtrsim t$.
This proves \eqref{c:zero-der}, with bounded times covered by
\eqref{di:ww} and \eqref{di:lin}.

Write $0<p=|\xi|\le1$, $\alpha=1/4-\nu$. Integration from zero
gives $|a_\s(t,\xi)|\lesssim\varepsilon\sqrt p\,t^\nu$. Compare
moduli in \eqref{intro:uniform} at time $p^{-5}$ to get
\[
 |\A_\s(\xi)|\lesssim\varepsilon p^{1/2-5\nu}
       +\varepsilon^3p^{2\alpha}
 \lesssim\varepsilon p^{1/2-5\nu}.
\]
\end{proof}

\lead{Existence of a complex trace.}
We first show that the trace exists on each half-axis without
using the connection formula. Let $0<p\ll1$ and $p\le q\le2p$.
Compare all $q$ at one scaled frequency $K$ by taking
$t_q=(4/3)(K/q)^3$. Then $L(t_q)q=K$ and $6t_q q^3=8K^3$,
so the same rotation $\mathcal R_K(z)=z\exp(-i|z|^2\log(8K^3))$
works throughout the interval. We take $K=p^{-1/5}$ to make the
exterior and interior errors both $o(\varepsilon p^{1/8})$.
Indeed, with $\alpha=1/4-\nu$, by
\eqref{di:matching}, \eqref{c:integrated-weight} and
\eqref{c:weight-limit},
\begin{align*}
 |\mathcal R_K(\A_\s(\s q))-R_{m_\s}(K)|
 &\lesssim\varepsilon^3 K^{-3\alpha}
                +\varepsilon\sqrt K\,t_q^{-1/15}\\
 &\lesssim\varepsilon\big(p^{3\alpha/5}+p^{7/50}\big).
\end{align*}
Compare the values at $p$ and $q$ before inverting the rotation.
On a disk of radius $C\varepsilon$ its inverse has Lipschitz constant
$O(1+\varepsilon^2|\log p|)$ by the difference of squares.
Both powers exceed $1/8$. Thus the oscillation on $[p,2p]$ is at
most $C\varepsilon p^{1/8}$. Summing over shrinking dyadic intervals
and using conjugation gives a complex number $\mathcal C_\s^0$ with
\begin{equation}\label{c:trace-exists}
 \A_\s(\s p)=\mathcal C_\s^0+O(\varepsilon p^{1/8}),\qquad
 \A_\s(-\s p)=\overline{\mathcal C_\s^0}+O(\varepsilon p^{1/8}).
\end{equation}
Thus a single complex number determines the two one-sided traces
at zero. We identify it and improve the rate in
Section~\ref{sec:match}. For this we need the oscillatory asymptotics
of $Q_m$ and a finer comparison of the two dispersions.
\subsection{Normalization of the connection formula}

To compare the oscillatory tail with the rotation $\mathcal R_K$,
write its logarithmic phase coefficient and complex amplitude as
\begin{equation}\label{c:constants}
 n_m=\frac{\log\cosh m}{\pi},\qquad
 C_m=\operatorname{sgn}(m)\sqrt{n_m}\,
       \frac{\Gamma(1+i n_m)}{|\Gamma(1+i n_m)|},
 \qquad \operatorname{sgn}(0)=0 .
\end{equation}

\begin{lemma}\label{lem:front-connection}
For $Y\ge1$, uniformly for small real $m$,
\begin{equation}\label{c:connection}
 \begin{aligned}
 Q_m(-Y)
 &=\sqrt{2}\,Y^{-1/4}\operatorname{Re}\!
 \left[C_m e^{i(2Y^{3/2}/3-\pi/4)-i n_m\log(8Y^{3/2})}\right]
   +O(|m|Y^{-7/4}).
 \end{aligned}
\end{equation}
\end{lemma}

\begin{proof}
For the real Ablowitz--Segur connection formula see
\cite{SegurAblowitz,CM,DeiftZhouPII}. We use the homogeneous formula
in the convention of Dai and Hu \cite[Section~1.1]{DaiHu}.
Its Airy coefficient is
$k=\tanh m$ and its squared oscillation amplitude is
$d^2=-\pi^{-1}\log(1-k^2)=2n_m$.  The logarithmic term there is
$-3d^2\log Y/4$, and the constant phase is
\[
 -\tfrac32 d^2\log 2+\arg\Gamma(i d^2/2)
       +\tfrac{\pi}{2}\operatorname{sgn} k-\tfrac\pi4 .
\]
By $\Gamma(1+i n_m)=i n_m\Gamma(i n_m)$ this gives the displayed
leading term, including the sign for negative $m$, with a remainder
$o_m(Y^{-1/4})$ for each fixed $m\ne0$.  At $m=0$ the formula is
immediate.

For uniformity at small mass, we derive the remainder directly.
With $z$ and $w_1$ as in Lemma~\ref{lem:front-family}, put
$b(z)=e^{-iz}(w_1-iw_1')/2$.  Then $|b|\lesssim |m|$ and
$w_1=e^{iz}b+e^{-iz}\overline b$.  The equation for $w_1$ gives
\[
 b'=-\frac{2i}{z}|b|^2b
     +\sum_{\ell=2,-2,-4}\frac{e^{i\ell z}}{z}P_\ell(b,\overline b)
     +O(|m|z^{-2}),\qquad z\ge1 ,
\]
where the three polynomials are $-2i b^3/3$, $-2i b\overline b^2$
and $-2i\overline b^3/3$, respectively.  Let
$\vartheta(z)=2\int_1^z |b(u)|^2\,du/u$.
In $(e^{i\vartheta}b)'$ the resonant term cancels.
Since $|b'|\lesssim |m|/z$ and $|\vartheta'|\lesssim m^2/z$,
the derivative of $e^{i\vartheta}P_\ell/z$ is
$O(|m|^3 z^{-2})$.  Integration by parts against each nonconstant
exponential therefore yields
\[
 e^{i\vartheta}b=b_{\rm osc}+O(|m|/z),\qquad
 \vartheta=2|b_{\rm osc}|^2\log z+\vartheta_\infty+O(m^2/z).
\]
The second estimate follows by substituting the first one in the
integral for $\vartheta$.  Hence, for $B=b_{\rm osc} e^{-i\vartheta_\infty}$,
\[
 w_1(z)=2\operatorname{Re}
       \big[e^{iz}B e^{-2i|B|^2\log z}\big]+O(|m|/z).
\]
This coefficient is uniquely determined by the fixed-$m$ leading
term.  In fact evaluate both expansions at $z$ and $z+\pi/2$.
The logarithms change by $O(z^{-1})$, so the two complex amplitudes
after removal of $e^{iz}$ differ by $o_m(1)$.  Taking absolute values
gives $2|B|^2=n_m$, and then
$B=C_m e^{-i\pi/4-i n_m\log 12}/\sqrt{2}$ because
$8Y^{3/2}=12z$.  Substitution gives \eqref{c:connection} with a
uniform constant.  The bounded interval $2/3\le z\le1$ follows
from \eqref{c:q}.
\end{proof}

\subsection{The Fourier tail of the transition profile}\label{sec:tail}

For this computation write $Q=Q_m$, $R=R_m$ and $n=n_m$. On
$K>0$ put $d(K)=\mathcal R_K(C_m)=C_m(8K^3)^{-in}$, and extend
by conjugation to negative $K$. Thus $\mathcal D_m=R-d$ in
\eqref{def:defect}. For the mKdV self-similar solutions,
Correia, C\^ote and Vega \cite{CCVFourier} identified the
logarithmically rotating Fourier amplitude and a third harmonic of
order $|K|^{-3}$ whose derivative is of order $|K|^{-1}$. It is this
derivative that detects the change of dispersion in
Section~\ref{sec:third}. We compute the coefficient directly below
and \hyperref[trans:ccv]{compare the normalizations} after
\eqref{trans:finite-tail} in Section~\ref{sec:fixed-mass}.
Here we determine the constant of integration
from the ODE and its connection formula. Subtracting the
first harmonic in the equation for $R'$ will then give the
decay needed for the full correction \eqref{def:corrected}.

\begin{proposition}\label{prop:defect}
Uniformly for sufficiently small real $m$,
\begin{equation}\label{c:mass-majorant}
 |\mathcal D_m(K)|\lesssim |m|^3
 \begin{cases}
  1+\big|\log |K|\big|,&0<|K|\le1,\\
  |K|^{-3},&|K|>1 .
 \end{cases}
\end{equation}
Consequently $\|R_m\|_\infty\lesssim |m|$ and
\begin{equation}\label{harm:weighted}
 \|\br K^a\mathcal D_m\|_2\lesssim_a |m|^3\quad(0\le a<5/2),
 \qquad \|\mathcal D_m\|_2\asymp |m|^3.
\end{equation}
\end{proposition}

\begin{proof}
\lead{Bounded frequencies.}
For any fixed $K_0>1$, \eqref{c:common-zero} gives
$|R(K)-m/\sqrt{2\pi}|\lesssim_{K_0}|m|^3\sqrt{|K|}$ for
$|K|\le K_0$. Taylor expansion of \eqref{c:constants} gives
$C_m=m/\sqrt{2\pi}+O(|m|^3)$. Use
$|(8K^3)^{-in}-1|\le n|\log(8K^3)|$ for $K>0$ to obtain
\eqref{c:mass-majorant} on this bounded range, by conjugation.

\lead{Differentiated asymptotics.}
Use $z=2Y^{3/2}/3$ as before. With $B=C_m e^{-i\pi/4-in\log12}/\sqrt2$
we have, for $Y\ge2$,
\[
 Q(-Y)=Y^{-1/4}(w_0(z)+e(z)),\qquad
 w_0(z)=B e^{iz}z^{-in}+\bar B e^{-iz}z^{in}.
\]
Here $|\partial_z^j e|\lesssim |m|/z$ for $0\le j\le4$.
For order zero use \eqref{c:connection}.
For order one use $w_1'=i(e^{iz}b-e^{-iz}\bar b)$ and
$b=Bz^{-in}+O(|m|/z)$. For higher orders use
\[
 e''+e=\frac4{3z}w_1^3-\frac5{36z^2}w_1-(w_0''+w_0).
\]
The last parenthesis and its first two derivatives are
$O(|m|/z)$ by the explicit formula. The equation for $w_1$ gives
$|w_1''|\lesssim|m|$, so the other terms on the right have the
same bounds. This proves the claim without differentiating an
unspecified error.

Choose $\chi$ zero for $Y\le1$ and one for $Y\ge2$, smooth.
Then
\[
 Q(-Y)^3=\chi(Y)Y^{-3/4}
   \left(3|B|^2 B e^{iz}z^{-in}+B^3e^{3iz}z^{-3in}
        +\text{complex conjugates}\right)+H(Y).
\]
The cutoff expression is understood to vanish for $Y\le1$.
For $Y\ge2$ every term in the difference has an error factor, so
$|\partial_Y^jH|\lesssim |m|^3 Y^{-9/4+j/2}$ for $Y\ge2$,
$0\le j\le4$. The remaining half-line has bounded Sobolev
norms through order four of size $O(|m|^3)$ by the ODE and
Airy decay. On a smooth dyadic piece $Y\sim N\ge1$ the $L^2$
cost is $C|m|^3N^{-7/4}$ and four derivatives cost
$C|m|^3N^{1/4}$. Thus for $P\ge2$,
\begin{equation}\label{harm:Ht}
 \|\widehat H\|_{L^2(P<K<2P)}
 \lesssim |m|^3\left(P^{-4}+
     \sum_{N\ge1\ {\rm dyadic}} N^{-7/4}\min(1,N^2/P^4)\right)
 \lesssim |m|^3 P^{-7/2}.
\end{equation}
In the sum split at $P^2$. In particular the $L^1$ cost on the
same interval is $O(|m|^3P^{-3})$.

\lead{Transform of each harmonic.}
In $\widehat{Q^3}(-K)$ the kernel in $Y=-y$ is
$e^{-iKY}/\sqrt{2\pi}$. For $\ell=1,3$,
\begin{align}
 &\frac1{\sqrt{2\pi}}\int_1^\infty
 \chi(Y)Y^{-3/4}e^{i\ell z-iKY}z^{-i\ell n}\,dY\nonumber\\
 &\hspace{8mm}=\frac{\sqrt{2\ell}}{K}\,
 e^{i\pi/4-iK^3/(3\ell^2)}
 \left(\frac{2K^3}{3\ell^3}\right)^{-i\ell n}
 +O(K^{-4}).\label{harm:stat}
\end{align}
Indeed the saddle is $Y=(K/\ell)^2$ and the curvature is
$\ell^2/(2K)$. On its fixed relative neighborhood $Y=K^2u$
gives prefactor $K^{1/2}$ and parameter $K^3$. The smooth
stationary phase error costs $K^{1/2}(K^3)^{-3/2}$.
Off that neighborhood, on $Y\sim N$, each integration by parts
costs $C/[N(K+\sqrt N)]$ after scaling, against a total amplitude
$O(N^{1/4})$. This also applies to the conjugate terms everywhere.
Arbitrarily many integrations are allowed, uniformly in small $n$.
A dyadic truncation gives the stated representative of the
distributional transform, by convergence locally uniformly for
large $K$ and in tempered distributions.

\lead{The constant of integration.}
Apply the proof of \eqref{harm:stat} to $Q(-Y)$ itself.
The difference from $\chi(Y)Y^{-1/4}w_0(z)$ belongs to $L^1$
by \eqref{c:connection}, so its transform is $o(1)$.
The saddle calculation now has prefactor $K^{3/2}$ and
error $O(|m|K^{-3})$. After multiplication by $e^{iK^3/3}$
its leading term is
$\sqrt2\,B e^{i\pi/4}(2K^3/3)^{-in}=d(K)$.
The conjugate has no saddle. Thus $R(K)-d(K)\to0$
as $K\to+\infty$.

\lead{Integration at infinity.}
Substitute \eqref{harm:stat} in \eqref{c:weight-ode}.
The first harmonic is exactly $3n\,d(K)/K=i d'(K)$ since
$2|B|^2=n$ and $12(2/3)=8$. Thus
\[
 i\mathcal D_m'(K)=\frac{2\sqrt6}{K}B^3 e^{i\pi/4+8iK^3/27}
        (2K^3/81)^{-3in} + h_1(K),
 \qquad \|h_1\|_{L^1(P,2P)}\lesssim |m|^3 P^{-3}.
\]
The error uses \eqref{harm:Ht} and the smooth remainders.
The oscillatory term has primitive from infinity bounded by
$C|m|^3K^{-3}$, by one integration against the cubic phase
whose derivative is $8K^2/9$. The constant of integration is zero
by the preceding calculation for $Q$. Summing the $L^1$ bounds
geometrically gives \eqref{c:mass-majorant} at large positive $K$.
Conjugation gives the negative half-line. Combining with the bounded
frequency estimates proves the supremum bound on $R$ and the
weighted upper bound in \eqref{harm:weighted}.

\lead{Lower bound.}
The difference of the two limiting moduli at the origin is
\[
 \frac{|m|}{\sqrt{2\pi}}-\sqrt{n_m}
 =\frac{|m|^3}{12\sqrt{2\pi}}+O(|m|^5).
\]
It is positive for $m\ne0$ since $\log\cosh m<m^2/2$.
By Cauchy--Schwarz,
$|R_m(K)-R_m(0)|\le C|m|^3\sqrt{|K|}$.
On a fixed interval $0<K<K_0$ with $K_0$ sufficiently small we
therefore have
\[
 |\mathcal D_m(K)|\ge |R_m(K)|-\sqrt{n_m}\gtrsim |m|^3.
\]
This proves the lower bound in \eqref{harm:weighted}. When $m=0$
the entire difference vanishes.
\end{proof}

In particular $\br{\xi}\mathcal D_m(\s L\xi)$ belongs to
$L^2_\xi$. For $L\ge1$ the squared norm of its part above
$|\xi|=1$ is bounded by
\[
 C|m|^6L^{-1}\int_L^\infty (K/L)^2K^{-6}\,dK
 \lesssim |m|^6 L^{-6}.
\]
Thus this part of the correction costs only $O(|m|^3 t^{-1})$
in $H^1$. The definition \eqref{def:corrected} needs no
frequency cutoff.

\subsection{The contribution of the third harmonic}\label{sec:third}

The slower term in \eqref{c:weight-limit} comes from the difference
of the two phases on the third harmonic. We isolate this term and
show that its primitive is small. This will give both the leading
coefficient in the derivative norm and a stronger bound near zero.

Fix a branch and write $m=m_\s$, $n=n_m$, $Q=Q_m$, $R=R_m$,
$A=A_{\s,t}$, $U=U_{\s,t}$ and $\mathfrak G_t=\mathfrak G_{\s,t}$.
Keep $d(K)$ from Section~\ref{sec:tail}. Subtracting
\eqref{c:weight-ode} from \eqref{c:scaled-eq} gives
$i(A-R)'=\mathcal J_{\s,t}+\mathcal E_{\s,t}$, where the
difference of the cubic terms is
\begin{equation}\label{harm:J}
 \mathcal J_{\s,t}(K)
 =\frac{4\s}{3}e^{i\Phi_t(K)}\widehat{\mathfrak G_t}(-K)
    -2e^{i\Phi_{\rm A}(K)}\widehat{Q^3}(-K).
\end{equation}
The central interval $|y|\lesssim N^2$ will cost a factor
$L^{-2}N^{9/2}$ from the fifth-order phase correction, while the
inward tail costs $N^{-3/2}$. Balancing these gives
$N=L^{1/3}$, with both factors equal to $L^{-1/2}$.
Write $\lambda_t=t^{-1/6+\nu}$.
Take a smooth even cutoff $\chi$ equal to one on $[-1,1]$,
supported in $[-2,2]$. For a sufficiently small fixed $c_*>0$ put
\[
 \chi_L(y)=\chi(y/(c_*L^2)),\quad \chi_N^0(y)=\chi(y/N^2),
 \qquad \psi(Y)=\chi_L(Y)-\chi_N^0(Y)\quad(Y>0).
\]
We work at large $t$, so $\chi_L=1$ on the support of $\chi_N^0$.
Choose $2c_*<c$ so that $\operatorname{supp}\chi_L\subset\Omega_t$.
For either odd phase $\varphi=\Phi_t$ or $\Phi_{\rm A}$, the
triples in Section~\ref{sec:geometry} give two phase differences,
\[
 \varphi(K)-2\varphi(K)-\varphi(-K)=0,\qquad
 \Theta_\varphi(K)=\varphi(K)-3\varphi(K/3).
\]
Only the equal triple retains a phase difference between the two
dispersions. Its Airy stationary point has $Y=(K/3)^2$. We therefore
isolate the third harmonic by setting, for $K>0$,
\begin{equation}\label{harm:osc}
 H_t(K)=-i\sqrt3\,\frac{\psi(K^2/9)}K d(K/3)^3
 \left(e^{i\Theta_{\Phi_t}(K)}-e^{i\Theta_{\Phi_{\rm A}}(K)}\right),
 \qquad H_t(-K)=\overline{H_t(K)} .
\end{equation}

\begin{proposition}\label{harm:strongpair}
For each branch, uniformly for large $t$,
\begin{equation}\label{harm:pair}
 \|i(A-R)'-H_t\|_2\lesssim \varepsilon\lambda_t,\qquad
 \|\mathcal J_{\s,t}-H_t\|_2\lesssim \varepsilon^3\lambda_t.
\end{equation}
Since $H_t=0$ on $|K|\le N$, both bounds hold there with $H_t$
omitted. Moreover, on the whole line,
\begin{equation}\label{harm:primitive}
 |A(K)-R(K)|\lesssim \varepsilon\sqrt{|K|}\,\lambda_t+|m|^3 L^{-1}.
\end{equation}
\end{proposition}

\begin{proof}
\lead{Reduction to one physical cube.}
By \eqref{c:slabs}, \eqref{c:fields} and the opposite-front cancellation in the
proof of \eqref{c:weight-cubic},
\begin{equation}\label{harm:red}
 \|\mathfrak G_t-(3\s/2)\chi_L U^3\|_2\lesssim\varepsilon^3 L^{-1/2}.
\end{equation}
Indeed on the chosen front use the two factors bounded in
product by $C_1\varepsilon^2\br y^{-1/2}$ and \eqref{c:fields} on the difference
from $U$. At the other front the factor $v+\s h$ is itself a
difference. At distances $\gtrsim t$ from both fronts use
\eqref{di:lin} twice and \eqref{di:sob} once. Cutting away $|y|\gtrsim c_*L^2$
on the chosen front costs $C_1\varepsilon^3 L^{-1/2}$ by the envelope.
The same cutoff on $Q^3$ has this cost.
For a function $f$ set
\[
 P_\varphi(f)(K)=2 e^{i\varphi(K)}
                      \widehat{\chi_L f^3}(-K).
\]
The difference $P_{\Phi_t}(U)-P_{\Phi_{\rm A}}(Q)$ approximates both
$i(A-R)'$ and $\mathcal J_{\s,t}$ in $L^2$, with errors bounded by
$C_1\varepsilon\lambda_t$ and $C_1\varepsilon^3 L^{-1/2}$, respectively.
This follows from \eqref{harm:J}, \eqref{harm:red} and \eqref{c:scaled-eq}, using
$(4\s/3)(3\s/2)=2$. The cubic dependence in the second bound
will be essential in estimating the scattering error.

\lead{Use the exact dispersion on the comparison profile.}
First replace $U=T_{\Phi_t}A$ by $V=T_{\Phi_t}R$ in the model
calculation. We prove
\begin{equation}\label{harm:model}
 \|P_{\Phi_t}(V)-P_{\Phi_{\rm A}}(Q)-H_t\|_2\lesssim |m|^3 L^{-1/2}.
\end{equation}
All uses of $V$ are on the support of $\chi_L$. From \eqref{c:common-zero},
\eqref{c:cube-tail} and Proposition~\ref{prop:defect},
\[
 \|R\|_\infty+\|R'\|_2\lesssim |m|,\qquad
 \|R'\|_{L^2(|K|\sim r)}\lesssim |m|^3 r^{-1/2}\quad(r\ge1).
\]
Here we also used \eqref{c:weight-ode} to pass from the tail of
$\widehat{Q^3}$ to that of $R'$.
On a signed shell $|K|\sim r\ge1$ the localized amplitude
therefore costs $O(|m|)$ in supremum and derivative $L^1$.
If the derivative of $yK+\varphi(K)$ has modulus at least $D_0$
on this shell, monotonicity and one integration by parts give
$C_1|m|/D_0$. The same applies on $|K|\le1$ on each half-axis.
For $r>L$ and $\varphi=\Phi_t$ we may take $D_0\gtrsim Lr$,
by the small choice of $c_*$. In particular all high tails of the
oscillatory integrals converge locally on this interval.

\lead{Central interval and inward side.}
For $|y|\le2N^2$ the input shells $|K|\ge C_2N$ cost
$O(|m|N^{-2})$ pointwise in either transform by the preceding
bounds. Indeed the derivative dominates $r^2$ through $L$,
and the sum above $L$ costs $O(|m|L^{-2})$ for the true phase.
Since $C_2N\le t^{2/15}$ for all sufficiently large $t$,
below $C_2N$ use \eqref{c:dyad-shell} on the multiplier
$e^{-i(\Phi_t-\Phi_{\rm A})}-1$ with cutoff on each shell.
Its size plus $r$ times its first derivative is
$O(L^{-2}r^5)$ by \eqref{c:dyad-phase}. Thus \eqref{c:slabs} gives
\[
 \|\br y^{-1/2}(V-Q)\|_{L^2(|y|\le2N^2)}
 \lesssim |m|\left(L^{-2}N^{9/2}+N^{-2}\sqrt{\log(2N)}\right)
 \lesssim |m| L^{-1/2}.
\]
The low-shell bound also controls the supremum of that part of
the difference. Thus $|V|+|Q|\lesssim |m|\br y^{-1/4}$ here.
For $N^2\le y\le2c_*L^2$ the derivative dominates $y+K^2$
through $L$. The preceding shell bounds sum to
$C_1|m|\log(2+y)/y$ including the tail above $L$.
Both cubes on this inward range cost $O(|m|^3N^{-3/2})$
in $L^2$ since $\log(2+y)/y\lesssim y^{-3/4}$.

For the central output phase use
$|\Phi_t(K)-\Phi_{\rm A}(K)|\lesssim L^{-2}|K|^5$ on the whole line,
by the rationalized formula preceding \eqref{c:dyad-phase}. The cost in $L^2$ is
bounded by
\[
 C_1 L^{-2}\|\partial_y^5(\chi_N^0 Q^3)\|_2
 \lesssim |m|^3 L^{-2}N^{9/2}=|m|^3 L^{-1/2}.
\]
In fact $|Q^{(j)}(-Y)|\lesssim_j |m|\br Y^{-1/4+j/2}$ for
$0\le j\le5$ by \eqref{c:q} and differentiating the ODE.
The fifth derivative of the cube thus grows at most like
$\br Y^{7/4}$. Derivatives on the cutoff cost less.
Together these estimates handle the central part by writing
$V^3-Q^3=(V-Q)(V^2+VQ+Q^2)$ before changing the output phase.

\lead{First stationary phase on the outward side.}
The remaining cutoff is $\psi(Y)$ at $y=-Y<0$.
Partition it smoothly into $Y\asymp r^2$ for dyadic
$r$ with $N\lesssim r\lesssim \sqrt{2c_*}\,L$.
Write $q_\varphi=q_\varphi(Y)>0$ for the solution of
$\varphi'(q_\varphi)=Y$ and
$S_\varphi(Y)=Yq_\varphi-\varphi(q_\varphi)$.
Here $q_\varphi\asymp r$, $\varphi''(q_\varphi)\asymp r$.
Uniformly on each such interval,
\begin{equation}\label{harm:oneway}
 T_\varphi R(-Y)=
 \frac{e^{iS_\varphi(Y)-i\pi/4}d(q_\varphi)}
      {\sqrt{\varphi''(q_\varphi)}}+\text{complex conjugate}
       +O(|m|r^{-3/2}).
\end{equation}
To check uniformity put $K=ru$, $Y=r^2v$. The functions
$r^{-3}\varphi(ru)$ form a smooth family on bounded $u$,
including $r/L=0$, since
\[
 r^{-3}\Phi_t(ru)=\frac{2u^3}{3(1+j(ru/L))}.
\]
The positive saddle stays in a fixed compact subinterval of
$(0,\infty)$ with curvature bounded away from zero. On this
patch replace $R$ by $d$ at cost $O(|m|^3r^{-2})$ by
\eqref{c:mass-majorant} and absolute integration. All rescaled derivatives
of $d(ru)$ are bounded by $C_j|m|$. The stationary remainder is
$O(|m| r(r^3)^{-3/2})$. For the negative saddle use conjugation.
Away from both patches the preceding nonstationary estimates
sum to $C_1 |m|r^{-2}\log(2+r)$, which is sufficient.
This proves \eqref{harm:oneway} and the envelope for $V$ over the
rest of the cutoff. Replacing either field by the two leading
waves in its cube costs $O(|m|^3 r^{-3/2})$ in $L^2$ on the slab,
using $r^{-1}$ from two factors and $O(r)$ from its square root
length. The sum costs $O(|m|^3 L^{-1/2})$.

\lead{Second stationary phase on each cubic.}
For $K>0$, the two positive harmonics in the cube have phases
$\ell S_\varphi(Y)-KY$ with $\ell=1,3$.
Since $S_\varphi'=q_\varphi$ and $S_\varphi''=1/\varphi''(q_\varphi)$,
the critical point is $Y=\varphi'(K/\ell)$ with positive
curvature $\ell/\varphi''(K/\ell)$. The critical phase before
the exterior multiplier is $-\ell\varphi(K/\ell)$.
The conjugate waves have no critical point.
Multiplying by $2e^{i\varphi(K)}$ gives the following two terms
after summing the partition.
\begin{align}
 &\frac{6n\,d(K)\psi(\varphi'(K))}{\varphi''(K)},\nonumber\\
 &-\frac{2i}{\sqrt3}\frac{d(K/3)^3\psi(\varphi'(K/3))}
           {\varphi''(K/3)} e^{i\Theta_\varphi(K)} .
 \label{harm:twoway}
\end{align}
Indeed the first multiplicity is three and the signs give
$e^{-i\pi/4}e^{i\pi/4}=1$. For the third they give
$e^{-3i\pi/4}e^{i\pi/4}=-i$.

Here is the remainder estimate including frequencies off the
slab. In $Y=r^2v$ the prefactor is $O(|m|^3r^{1/2})$, the
parameter is $r^3$, and all amplitude derivatives in $v$ obey
the same bound after the common prefactor is included. The rescaled action has uniformly positive
second derivative on a fixed enlarged interval, since
\[
 \partial_v^2\big[r^{-3}S_\varphi(r^2v)\big]
       =\frac{r}{\varphi''(q_\varphi(r^2v))}\asymp1.
\]
For $K/r$ in a
fixed bounded interval the smooth stationary remainder is
$O(|m|^3r^{-4})$. One can extend the interval slightly beyond
the cutoff support, using the stationary formula with zero
amplitude there and integrating by parts if the saddle lies
outside that extension. For $K/r$ sufficiently large, two
integrations by parts cost
$C_1|m|^3 r^{1/2}[r^2(K+r)]^{-2}$. The two $L^2_K$ costs sum
to $O(|m|^3 r^{-7/2})$, summable in the indicated range.
For negative output frequencies use conjugation.

\lead{Comparison of the two symbols.}
For $q$ on the union of the cutoff supports,
\[
 \Phi_t'(q)=q^2(1+O(q^2/L^2)),\qquad
 \Phi_t''(q)=2q(1+O(q^2/L^2)),\qquad |Y\psi'(Y)|\lesssim1.
\]
Thus replacing $\psi(\varphi'(q))/\varphi''(q)$ by
$\psi(q^2)/(2q)$ costs $O(q/L^2)$ supported on
$c_1N\le q\le C_1L$. This bound holds also across cutoff edges
by the mean value theorem. The resulting $L^2$ error in
\eqref{harm:twoway} is $O(|m|^3L^{-1/2})$. The first terms now
cancel exactly. Keeping the distinct third phases gives precisely
\eqref{harm:osc}, proving \eqref{harm:model}.

\lead{Absorption after a primitive.}
Let $\mathfrak h_t(K)=-i\int_0^K H_t(u)\,du$. On the support in \eqref{harm:osc},
$K\gtrsim N$, $K\lesssim \sqrt{c_*}\, L$ up to an absolute factor.
Both $\Theta_\varphi'$ are comparable to $K^2$ there and
$|\Theta_\varphi''|\lesssim K$. Each amplitude in
\eqref{harm:osc} and its derivative cost $C|m|^3/K$ and
$C|m|^3/K^2$. One integration by parts on any initial interval
therefore gives
\begin{equation}\label{harm:smallh}
 \|\mathfrak h_t\|_\infty\lesssim |m|^3 N^{-3}=|m|^3 L^{-1}.
\end{equation}
Put $Z_*=\|(A-R-\mathfrak h_t)'\|_2$. The primitive was based at zero,
so $A-R-\mathfrak h_t$ vanishes there. Use Lemma~\ref{c:dyad-anchor} on this difference
with phase $\Phi_t$ up to frequency $L$. Although $\mathfrak h_t$ need not decay at infinity, for
$P_{\le L}\mathfrak h_t$ Plancherel costs
$C\sqrt L\,\|\mathfrak h_t\|_\infty$. Above $L$ use \eqref{c:dyad-high} separately
on $A$ and $R$. This gives
\[
 \|\br y^{-1/2}(U-V)\|_{L^2(\operatorname{supp}\chi_L)}
       \lesssim Z_*+\varepsilon L^{-1/2}.
\]
Only weighted $L^2$ is needed here. The envelope bounds for
$U,V$ just proved or supplied by \eqref{di:lin} show that
$\|P_{\Phi_t}(U)-P_{\Phi_t}(V)\|_2
 \lesssim\varepsilon^2(Z_*+\varepsilon L^{-1/2})$.
Combining with \eqref{harm:red} and \eqref{harm:model} yields
$Z_*\lesssim \varepsilon\lambda_t+C_1\varepsilon^2 Z_*$. Absorb the last term.
Substitution in the comparison for $\mathcal J_{\s,t}$ gives
the second bound of \eqref{harm:pair}.
Finally $H_t=0$ on $|K|\le N$ by the choice of $\psi$. Since the
difference vanishes at zero, we have
$|A(K)-R(K)|\le\sqrt{|K|} Z_*+\|\mathfrak h_t\|_\infty$.
This proves \eqref{harm:primitive} by \eqref{harm:smallh}.
\end{proof}

\phantomsection\label{harm:local}
\lead{Corollary for the central and inward regions.}
For every branch mass, with $D_{\s,f}$ as in
Proposition~\ref{prop:front-weight},
\[
 \|D_{\s,f}\|_{L^\infty(|y|\le L^{2/3})}
 +\|D_{\s,f}\|_{L^2(0,2t/L)}
 \lesssim\varepsilon t^{-1/6+\nu}.
\]
In addition, $A-R=O_{K_0}(\varepsilon t^{-1/6+\nu})$ for
$|K|\le K_0$ by \eqref{harm:primitive}.

\begin{proof}
Keep $N=L^{1/3}$ and $V=T_{\Phi_t}R$ from the proof above,
now on all of $\Omega_t$. Take $t$ large, since bounded times
follow from \eqref{di:lin} and \eqref{c:q}. We first estimate
$U-V$. Above frequency $L$ apply \eqref{c:dyad-high} to $A$ and $R$.
Below $L$ the part with amplitude $A-R-\mathfrak h_t$ costs
$O(\varepsilon\lambda_t)$ in $\mathcal X$ by Lemma~\ref{c:dyad-anchor}
and \eqref{harm:pair}. The remaining primitive costs
$O(|m|^3L^{-1/2})$ in $L^2$ by \eqref{harm:smallh} and Plancherel.
For $|y|\le N^2$ its frequencies below $C_2N$ cost at most
$C|m|^3 N/L$ by absolute integration. On each higher signed
shell $|K|\sim r$ up to $L$ the phase derivative dominates $r^2$
for $C_2$ large, and $\int_{|K|\sim r}|\mathfrak h_t'|\lesssim|m|^3$
by \eqref{harm:osc}. One integration by parts therefore costs
$C|m|^3 r^{-2}$, summing to $O(|m|^3N^{-2})$.

For $V-Q$ the central comparison in the proof of \eqref{harm:model}
already gives the supremum estimate. On $y\ge0$ the input shells
below $C_2N$ cost $O(|m|L^{-2}N^{9/2})$ in $L^2$ by
\eqref{c:dyad-shell}. Above $C_2N$ replace $R$ by $d$ in both
transforms at cost $O(|m|^3N^{-5/2})$ by \eqref{c:mass-majorant}
and Plancherel. On a signed shell $|K|\sim r$ set $K=ru$.
For either phase, the derivative in $u$ of $yru+\varphi(ru)$
has size comparable to $r(y+D_r)$, with
$D_r=r^2$ except that $D_r=Lr$ for $\Phi_t$ above $L$.
The next two derivatives are $O(rD_r)$ by the formulas for the
dispersion, and the localized amplitude $d(ru)$ has $C^2$ norm
$O(|m|)$. Integrating twice by parts gives the pointwise bound
$C|m|/[r(y+D_r)^2]$. Its $L^2(0,\infty)$ norm is
$O(|m|r^{-1}D_r^{-3/2})$, summing to $O(|m|N^{-4})$.
This proves both estimates for $U-Q$. Apply \eqref{c:fields}
to obtain the same bounds for the other fields.
\end{proof}

\subsection{The exact coefficient of the derivative error}

\begin{corollary}\label{harm:sharp}
For either sign, with $m=m_\s$ and $n=n_m$,
\begin{equation}\label{harm:limit}
 \lim_{t\to\infty} L^{2/5}\mathcal Z_{\s,t}^2
 =6n^3\int_0^\infty \frac{|e^{-5iu^5/243}-1|^2}{u^2}\,du.
\end{equation}
Thus the $t^{-1/15}$ rate in \eqref{c:weight-limit} is sharp
whenever $m\ne0$.
\end{corollary}
\begin{proof}
By \eqref{harm:pair} the norm error after multiplication
by $L^{1/5}$ tends to zero. In \eqref{harm:osc} the phase difference
satisfies
\[
 \Theta_{\Phi_t}(K)-\Theta_{\Phi_{\rm A}}(K)
  =-\frac{5K^5}{243L^2}+O(K^7/L^4).
\]
Indeed $\Phi_t=K^3/3-K^5/(48L^2)+O(K^7/L^4)$ and
$(1-3^{-4})/48=5/243$. Set $K=L^{2/5}u$.
Then $\psi(K^2/9)\to1$ for every fixed $u>0$, since
$L^{1/3}\ll L^{2/5}\ll L$. The difference of exponentials
is bounded by $C_1\min(u^5,1)$ on the support of $\psi$,
using the rationalized formula preceding \eqref{c:dyad-phase} and the
trivial bound by two.
After squaring and dividing by $u^2$ we obtain the integrable
majorant $C_1^2\min(u^8,u^{-2})$. Since $|d(K/3)|^6=n^3$, the
factor three in the squared amplitude and the two half-lines give
\eqref{harm:limit} by dominated convergence.

To evaluate the integral $I$, put $a=5/243$, $v=au^5$ and
integrate by parts. The boundary terms vanish at both endpoints.
We get
\[
 I=\frac{2a^{1/5}}5\int_0^\infty(1-\cos v)v^{-6/5}\,dv
   =2a^{1/5}\int_0^\infty v^{-1/5}\sin v\,dv
   =2a^{1/5}\Gamma(4/5)\cos(\pi/10).
\]
For the last equality take imaginary parts in
$\int_0^\infty v^{-1/5}e^{-(\eta-i)v}\,dv
 =\Gamma(4/5)(\eta-i)^{-4/5}$ and let $\eta\downarrow0$.
The tails are uniformly bounded by a constant times the lower
endpoint to the power $-1/5$ by monotonicity. Since
$t^{1/15}=(4/3)^{1/15}L^{1/5}$ we obtain
\begin{equation}\label{harm:coefficient}
 \lim_{t\to\infty}t^{1/15}\mathcal Z_{\s,t}
 =(4/3)^{1/15}\big[12 n^3(5/243)^{1/5}
              \Gamma(4/5)\cos(\pi/10)\big]^{1/2}.
\end{equation}
For $m=0$ the limit is zero, consistently with the faster bound
in Proposition~\ref{prop:front-weight}.
\end{proof}
\section{Matching to the exterior radiation}\label{sec:match}

To identify the trace \eqref{c:trace-exists} in Theorem~\ref{th:sound},
we match the real fields at two nearby points on the oscillatory
side of a sound ray. Their values determine both quadratures of
the complex amplitude. The Fourier comparison gives an independent
identification and the sharper rate \eqref{c:trace-rate}.
For Theorem~\ref{th:transition} we compare changes in time at fixed
physical frequency. The common linear contribution then cancels,
retaining the cubic dependence on the data in
Proposition~\ref{prop:corrected}. Finally, we integrate the phase
density from $x=0$ to each front to obtain \eqref{c:phase}.

\subsection{The exterior formula with a moving critical point}

To follow a stationary point as it approaches zero, parametrize the
ray by its positive critical frequency $p$. Write
\[
 x_p=t\omega_+'(p),\qquad \Phi=x_p p-t\omega_+(p),\qquad
 \tau=tp^3,\qquad p>0 .
\]
Here $\alpha=1/4-\nu$ as in Theorem~\ref{th:scattering}.
The shift $\theta/p$ in the next lemma permits recovery of a complex
coefficient from two measurements of a real field.

\begin{lemma}\label{lem:front-stationary}
Fix $P_*>0$ and $\theta_*>0$.  For $0<p\le P_*$, $|\theta|\le\theta_*$
and $\tau$ sufficiently large depending on these constants,
\begin{equation}\label{c:stationary}
 \begin{aligned}
 \begin{pmatrix} k\\ \sigma h \end{pmatrix}\big(t,\sigma(x_p+\theta/p)\big)
 &=\frac{2}{\sqrt{t\omega_+''(p)}}
   \begin{pmatrix}1\\ 1/j(p)\end{pmatrix}
   \operatorname{Re}\!\left[e^{i(\Phi+\theta-\pi/4)}
                        a_\sigma(t,\sigma p)\right]\\
 &\quad+O\big(\varepsilon(tp)^{-1/2}\tau^{-\alpha}\big).
 \end{aligned}
\end{equation}
The same formula holds with $a_\sigma(t,\sigma p)$ replaced by
$\mathcal A_\sigma(\sigma p)
 e^{-i|\mathcal A_\sigma(\sigma p)|^2\log(6\tau)}$
in the same range.
\end{lemma}

\begin{proof}
It suffices to consider $\sigma=+1$ by \eqref{c:reflection}.
By \eqref{di:lin}, $v-k=hh_x/(4+h^2)=O(\delta^2/t)$, and $F_-$ and $J^{-1}F_-$ are
$O(\delta t^{-5/6})$ by \eqref{c:opposite}.  For the
other branch, first restrict to a fixed small neighborhood of
$\xi/p=1$ and put $\xi=pz$.  The phase $x_p\xi-t\omega_+(\xi)$ is
$\tau\psi_p(z)$ with
\[
 \psi_p(z)=\frac{p z\omega_+'(p)-\omega_+(pz)}{p^3},\qquad
 \psi_p'(1)=0,\qquad \psi_p''(1)=-\omega_+''(p)/p .
\]
The family extends smoothly to $p=0$ on this patch, with limit
$(3z-z^3)/4$.  The second derivative is uniformly negative there
for $0<p\le P_*$.  Include $e^{i\theta z}$, the cutoff and either
$1$ or $1/j(pz)$ in a smooth amplitude $b(z)$ with uniform bounds.
For $f(z)=a_+(t,pz)$ on this patch $I$,
\[
 \|f\|_{L^\infty(I)}\lesssim\delta,\qquad
 \|f'\|_{L^2(I)}\lesssim\delta\tau^\nu.
\]
Indeed the derivative norm is bounded by $\sqrt p$ times the
$L^2$ norm of $\partial_\xi a_+$ on a band of size $p$.
For $p\le1$ use \eqref{di:band-scaled}, and for $p\ge1$ use
$CZ_1/p$ on this band. The full rescaled derivative norm would grow as $\tau^{1/6}$
for nonzero mass by \eqref{c:weight-sharp}.

Freeze $f$ at $1$.  Smooth stationary phase gives, including the
factor $p/\sqrt{2\pi}$ of Fourier inversion,
\[
 \frac{e^{i(\Phi-\pi/4)}b(1)f(1)}{\sqrt{t\omega_+''(p)}}
       +O(\delta p\,\tau^{-3/2}).
\]
To bound the difference, let $r=\tau^{-1/2}$.  Before restoring
the Jacobian, the region $|z-1|\le r$ costs
$C\delta\tau^\nu r^{3/2}$.  Outside it keep
$f(z)-f(1)$ in one integration by parts.  The differentiated
profile contributes at most
\[
 C\tau^{-1}\|f'\|_{L^2(I)}
 \left(\int_{I\cap\{|z-1|>r\}}|z-1|^{-2}\,dz\right)^{1/2}
 \lesssim \delta\tau^{-1+\nu}r^{-1/2}.
\]
For the boundary terms and the derivative of $b/\psi_p'$ use
$|f(z)-f(1)|\lesssim\delta\tau^\nu|z-1|^{1/2}$.
This gives the same bound, since the integral of $s^{-3/2}$ from
$r$ to infinity is $2r^{-1/2}$.  Both regions therefore cost
$C\delta p\,\tau^{-3/4+\nu}=C\delta(tp)^{-1/2}\tau^{-\alpha}$ after rescaling.  The patch at $-p$
gives the conjugate contribution by reality.

On the remaining bounded frequencies the derivative of the full
phase, including the displacement, has modulus at least
$c t(p^2+\xi^2)$.  In fact the velocity is a smooth strictly
increasing function of $\xi^2$ with derivative bounded below on
compact sets, $|\xi^2-p^2|\gtrsim p^2+\xi^2$ off the patches,
and $|\theta|/p\le\theta_* t p^2/\tau$.  The second derivative
has modulus at most $Ct|\xi|$.  One integration by parts bounds
these frequencies by
\[
 C\delta\left(\frac1{tp^2}+t^{-5/6}p^{-3/2}\right).
\]
Indeed, the smooth amplitude including the patch cutoffs has bounded
total variation. Multiply the reciprocal phase derivative by a
second cutoff equal to one on this support and vanishing on slightly
smaller neighborhoods of the stationary points. This costs $C/(tp^2)$ in
supremum and variation and $Ct^{-1}p^{-3/2}$ in $L^2$ by scaling.  Relative to $(tp)^{-1/2}$ the two
terms gain $\tau^{-1/2}$ and $\tau^{-1/3}$.  Above a sufficiently
large fixed frequency depending on $P_*$ use
\eqref{c:nonstat-high}. The high-frequency error and the opposite
branch are $O_{P_*}(\delta t^{-5/6})$, which suffices since
$\tau\lesssim_{P_*}t$ and $\alpha<1/3$. This proves
\eqref{c:stationary}. For the replacement by the limiting profile
use \eqref{di:matching} and $\Lambda\asymp_{P_*}\tau$.
\end{proof}

\subsection{The complex trace and the overlap}

\begin{proposition}\label{prop:front-trace}
With $\beta_{\rm tr}=1/2-6\nu$ one has
\begin{equation}\label{c:trace}
 \mathcal A_\sigma(\sigma p)=C_{m_\sigma}+O(\varepsilon p^{\beta_{\rm tr}}),
 \qquad
 \mathcal A_\sigma(-\sigma p)=\overline{C_{m_\sigma}}
                            +O(\varepsilon p^{\beta_{\rm tr}})
 \qquad (p\downarrow0).
\end{equation}
Let $Y=(x_p-2t)/L_0$.  Throughout the overlap
$tp^3\to\infty$, $tp^5\to0$, we have
\begin{equation}\label{c:overlap}
 \begin{pmatrix}k\\ \sigma h\end{pmatrix}(t,\sigma x_p)
 =L_0^{-1}Q_{m_\sigma}(-Y)\begin{pmatrix}1\\1\end{pmatrix}
    +o\big(\varepsilon L_0^{-1}Y^{-1/4}\big).
\end{equation}
This error is measured on the envelope of the oscillation, including
at its zeros.
\end{proposition}

\begin{proof}
Fix either sign and put $m=m_\s$. The expansions
$\omega_+(p)=2p+p^3/4+O(p^5)$ and
$\omega_+'(p)=2+3p^2/4+O(p^4)$ give
\begin{equation}\label{c:geometry}
 \begin{aligned}
 Y^{1/2}&=L_0p(1+O(p^2)),&
 \Phi&=2Y^{3/2}/3+O(tp^5),\\
 \frac{2L_0}{\sqrt{t\omega_+''(p)}}&=\sqrt2\,Y^{-1/4}(1+O(p^2)),&
 8Y^{3/2}&=6\tau(1+O(p^2)).
 \end{aligned}
\end{equation}
For the displaced point use $Y_\theta=Y+\theta/(L_0p)$.
For bounded $\theta$, its relative change is $O(\tau^{-1})$ and
\[
 \tfrac23(Y_\theta^{3/2}-Y^{3/2})
 =\theta+O(p^2+\tau^{-1}).
\]
In particular, the logarithm in \eqref{c:connection} is
$\log(6\tau)+O(p^2+\tau^{-1})$.  This explains the factor $6$
in the choice of renormalized profile.

Fix $K\gg1$ and take $t\to\infty$ with $p=K/L_0$.
Then $\tau=4K^3/3$, $\Phi\to2K^3/3$, $Y_\theta\to K^2+\theta/K$
and $2L_0/\sqrt{t\omega_+''(p)}\to\sqrt2\,K^{-1/2}$.
In the $k$ component of \eqref{c:stationary} use the limiting
profile, \eqref{c:inner} and \eqref{c:trace-exists}.
Taking the upper limit of the normalized error gives
\[
 \left|\frac{Q_m(-K^2-\theta/K)}{\sqrt2\,K^{-1/2}}
  -\re\!\left[e^{i(2K^3/3+\theta-\pi/4)}
                    \mathcal R_K(\mathcal C_\s^0)\right]\right|
 \lesssim \varepsilon K^{-3\alpha}.
\]
Here $6\tau=8K^3$. By \eqref{c:connection} the same estimate
with $C_m$ in place of $\mathcal C_\s^0$ costs $C|m|K^{-3}$,
since the phase increment is $\theta+O(K^{-3})$ and the
logarithm and relative amplitude change by $O(K^{-3})$.
For $\theta=0,\pi/2$ we control the real and negative imaginary
parts of the same complex difference. Hence
\[
 |\mathcal R_K(\mathcal C_\s^0)-\mathcal R_K(C_m)|
       \lesssim\varepsilon K^{-3\alpha}.
\]
Taking moduli and sending $K\to\infty$ gives
$|\mathcal C_\s^0|=|C_m|$. The two rotations thus cancel
in the absolute difference, so $\mathcal C_\s^0=C_m$ even
at zero mass.

\lead{Rate of approach to the trace.}
We now choose the matching time so that the exterior error
$(tp^3)^{-\alpha}$ has size $p^{2\alpha}$. For $0<p\ll1$
take $t=(4/3)p^{-5}$, so $K=L_0p=p^{-2/3}$. By \eqref{harm:primitive},
\[
 |A_{\s,t}(K)-R_m(K)|
 \lesssim \varepsilon\sqrt K\,t^{-1/6+\nu}+|m|^3L_0^{-1}
 \lesssim \varepsilon p^{1/2-5\nu}+|m|^3p^{5/3}.
\]
The differences from $\mathcal R_K(\A_\s(\s p))$ and
$\mathcal R_K(C_m)$ on the two sides cost respectively
$O(\varepsilon^3p^{2\alpha})$ and $O(|m|^3 p^2)$ by
\eqref{di:matching} and \eqref{c:mass-majorant}. Invert the
common rotation on the disk of radius $C\varepsilon$ as in the
proof of \eqref{c:trace-exists}. We get
\begin{equation}\label{c:trace-rate}
 |\A_\s(\s p)-C_m|
 \lesssim\varepsilon p^{1/2-5\nu}(1+\varepsilon^2|\log p|)
 \lesssim\varepsilon p^{1/2-6\nu},\qquad 0<p\le1 .
\end{equation}
Here $\sup_{0<p\le1}p^\nu|\log p|=1/(e\nu)$ and
$\varepsilon^2/\nu$ is bounded for nonzero data. For $p$ bounded
below use the uniform bounds, and for zero data the estimate
is immediate. Conjugation gives \eqref{c:trace}. On the
zero-mass branch Corollary~\ref{cor:front-zero} avoids the logarithm.

\lead{The full overlap.}
In the full overlap $tp^3\to\infty$, $tp^5\to0$, we have $p\to0$
and $Y^{1/2}\sim L_0p$. In particular $Y=o(L_0^2)$ and
\[
 t^{-1/15}Y^{1/4}\lesssim (tp^5)^{1/10}=o(1).
\]
Consequently \eqref{c:inner} gives \eqref{c:overlap} throughout
this range, including at the zeros of $Q_m$. To see the agreement
of the two oscillatory formulas directly, insert \eqref{c:trace}
into \eqref{c:stationary} with the limiting profile. After division
by $L_0^{-1}Y^{-1/4}$, the change is
$O\big(\varepsilon p^{\beta_{\rm tr}}(1+\log(6\tau))\big)=o(\varepsilon)$ since
$\tau\le p^{-2}$ eventually. Then \eqref{c:geometry} gives the
phase and amplitude of \eqref{c:connection} for both components,
using $j(p)\to1$.
\end{proof}

\begin{remark}\label{rem:front-fixed}
One can also identify the trace entirely in Fourier variables.
For fixed $K>0$ with $4K^3/3\ge1$, let $t\to\infty$ at
$p=K/L_0$ in \eqref{di:matching}. By \eqref{d:limit} and
\eqref{c:trace-exists},
\begin{equation}\label{c:match-Fourier}
 |R_m(K)-\mathcal R_K(\mathcal C_\s^0)|
       \lesssim \varepsilon^3(4K^3/3)^{-\alpha}.
\end{equation}
Since $R_m(K)-\mathcal R_K(C_m)\to0$ by
\eqref{c:mass-majorant}, taking moduli and then cancelling equal
rotations again gives $\mathcal C_\s^0=C_m$. This argument
requires neither a choice of logarithmic phase modulo $2\pi$
nor a uniform limit in a growing interval of $K$.
\end{remark}

\subsection{The limiting error and the transition correction}
\label{sec:transition-error}

At $\xi=\s K/L$ the $H^1$ multiplier $\br\xi$ acts on the
rescaled scattering error as a time-dependent weight. Fix $\s$,
let $m=m_\s$, $R=R_m$, $Q=Q_m$ and write
\[
 L_s=(3s/4)^{1/3},\qquad L=L_t=L_0,\qquad
 W_t(K)=\br{K/L},\qquad E_t^*(K)=E_\s(t,\s K/L).
\]
Here $s\ge1$ is a time variable and $L_0$ denotes the scale in the
introduction. We estimate the error in two norms. The first gives
the corrected scattering bound. The second quantifies convergence
to the leading coefficient in \eqref{intro:exact}.

\begin{proposition}\label{prop:corrected}
For $t\ge1$,
\begin{equation}\label{c:strong-error}
 \|W_t(E_t^*-\mathcal D_m)\|_2+
 \|W_t E_t^*-\mathcal D_m\|_2
 \lesssim \varepsilon^3 t^{-1/12+\nu}.
\end{equation}
\end{proposition}

\begin{proof}
We split at $|K|=M$. Above $M$, Lemma~\ref{le:average} gives
a tail of order $M^{-1+3\nu}$ in addition to the high frequency
error. Below $M$, integrating the derivative estimate in
\eqref{harm:pair} from zero costs $M t^{-1/6+\nu}$. Balancing
$M^{-1}=M t^{-1/6}$ gives $M=t^{1/12}$. For large $t$ we have
$2\le M\le L_s^{1/3}$ for every $s\ge t$, so the cutoff in
\eqref{harm:osc} makes $H_s$ vanish throughout this inner range.

\lead{Exterior shells.}
For $2\le R_0\le L$ take a shell $K\in[R_0/2,R_0]$,
at time $t$, with $P=R_0/(2L)$. Lemma~\ref{le:average} gives
\begin{equation}\label{c:majorant}
 \|E_t^*\|_{L^2(R_0/2,R_0)}
 \lesssim\varepsilon^3\left[R_0^{-1+3\nu}
       +(R_0/L)^{3/2}t^{1/6-\alpha}\right].
\end{equation}
Indeed $u=R_0^3/6\ge1$ and $\sqrt{LP}\asymp\sqrt{R_0}$.
This estimate has no lower threshold depending on time.
The defect costs $C|m|^3 R_0^{-5/2}$ there by
\eqref{c:mass-majorant}. Summing the two geometric tails down from $L$
to $M$ costs $C\varepsilon^3(M^{-1+3\nu}+t^{1/6-\alpha})$.
The last shell can
be restricted to its intersection with $[M,L]$. Here $W_t\le\sqrt2$.
On $|K|>L$ use \eqref{di:high-error} and \eqref{c:mass-majorant}
to obtain
\[
 \|W_t E_t^*\|_{L^2(|K|>L)}
 \lesssim \varepsilon^3 L^{1/2}t^{-\alpha},\qquad
 \|W_t\mathcal D_m\|_{L^2(|K|>L)}
 \lesssim |m|^3 L^{-5/2}.
\]
Thus the range above $M$ costs $O(\varepsilon^3t^{-1/12+\nu})$.
We shall also use \eqref{c:majorant} at later times with the same
$R_0=M$, independent of the later time.

\lead{The scaled flux.}
At time $s\ge t$ let $p>0$, $q=L_s p$ and
$x_{\s,s}(y)=\s(2s-L_s y)$. Write
\[
 \mathfrak H_s(y)=L_s^3(\mathcal C_\s+\mathcal P)(s,x_{\s,s}(y)),\qquad
 \mathfrak G_s(y)=L_s^3\mathcal W_\s(h,v)(s,x_{\s,s}(y)).
\]
The rescaled flux $\mathfrak H_s$ obtained from \eqref{di:split}
governs time evolution, while $\mathfrak G_s$ in \eqref{c:scaled-eq}
controls the frequency derivative. To use \eqref{harm:pair} for the time
evolution we compare \eqref{harm:J} with its flux analogue
\begin{equation}\label{c:time-F}
 \mathcal F_s(q)=\s e^{i\Phi_s(q)}\widehat{\mathfrak H_s}(-q)
                  -2 e^{i\Phi_{\rm A}(q)}\widehat{Q^3}(-q).
\end{equation}
With $b=1/6-\nu$ we claim
\begin{equation}\label{c:time-pair}
 \|(A_{\s,s}-R)'\|_{L^2(0,M)}\lesssim\varepsilon s^{-b},\qquad
 \|\mathcal F_s\|_{L^2(0,M)}\lesssim\varepsilon^3 s^{-b}.
\end{equation}
The first bound follows from \eqref{harm:pair}. For the second
observe the exact identity
\begin{align}
 \mathcal C_\s+\mathcal P-\tfrac43\mathcal W_\s
 ={}&-\tfrac{\s}3v(v^2-h^2)+\s(J-1)(h^2v)
                   +h(h^2)_{xx}/8+\mathcal P .\label{c:flux}
\end{align}
Its $L^2_x$ norm is $O(\varepsilon^3/s)$. Indeed in the first term, on the
$\tau$ front ($\tau=\pm1$ here), $L_s(v-\tau h)$ costs
$C\varepsilon L_s^{-1/2}$ in the norm of \eqref{c:slabs} by
\eqref{c:fields}. The other two scaled factors contribute
$C\varepsilon^2\br y^{-1/2}$. Hence on this front
\[
 \|v(v^2-h^2)\|_{L^2_x}
 \lesssim L_s^{-5/2}\varepsilon^2\cdot\varepsilon L_s^{-1/2}
 \lesssim\varepsilon^3/s .
\]
Outside both intervals use \eqref{di:lin} on two factors and
\eqref{di:sob} on the third. In the second term
$|j(\xi)-1|\le|\xi|/2$ reduces the bound to a derivative of
the product. In every differentiated monomial, put a pair
containing a derivative in $L^\infty$ at cost $C\varepsilon^2/s$
by \eqref{di:lin}, one field in $L^2$ and any remaining factors in
$L^\infty$. This works also for $h(h^2)_{xx}$ and the quintic
terms in \eqref{di:split}, since the $m$ in that formula is
$2+h^2/2\ge2$.
Consequently
\begin{equation}\label{c:fluxdiff}
 \|\mathfrak H_s-\tfrac43\mathfrak G_s\|_2\lesssim\varepsilon^3 L_s^{-1/2}.
\end{equation}
By Plancherel the same bound holds for
$\|\mathcal F_s-\mathcal J_{\s,s}\|_2$ with
$\mathcal J_{\s,s}$ from \eqref{harm:J}. Now $H_s=0$ on
$(0,M)$, so the second bound of \eqref{harm:pair} gives
\eqref{c:time-pair} without any restriction on the other mass.

\lead{Evolution at fixed physical frequency.}
For a fixed $p>0$ define
\[
 Y(s,p)=a_\s(s,\s p)-R(q),\qquad
 Z(s,p)=\mathcal R_q(\A_\s(\s p))-\mathcal R_q(C_m),\qquad q=L_s p .
\]
Then $Y-Z=E_\s(s,\s p)-\mathcal D_m(q)$. Equations \eqref{di:split} and \eqref{c:weight-ode} give
\begin{equation}\label{c:time}
 i s\partial_s Y(s,p)=\frac q3\,\mathcal F_s(q)
                 \qquad\text{at fixed }p.
\end{equation}
Indeed the flux transform is
$L_s^{-2}e^{-2isp}\widehat{\mathfrak H_s}(-q)$ and
$s p/(4L_s^2)=q/3$. Also $s\partial_s q=q/3$.
The chain rule is legitimate since $R$ is locally absolutely
continuous and $s\mapsto q$ is a smooth increasing diffeomorphism
on each compact time interval for $p>0$.

To compare $Z$ at two times we use $\mathcal T_\eta(z)=z e^{-i\eta|z|^2}$.
For $|z|,|w|\le r$ one has
\begin{equation}\label{c:rotation}
 |(\mathcal T_\eta-I)(z)-(\mathcal T_\eta-I)(w)|\le 3r^2|\eta|\,|z-w|.
\end{equation}
Indeed the term with $z-w$ costs at most $r^2|\eta|\,|z-w|$.
For the difference of the two exponentials multiply
$|\eta|\,\big||z|^2-|w|^2\big|$ by $|w|$. Keeping the identity
term on the left of \eqref{c:rotation} supplies the factor
$\varepsilon^2$ needed to multiply the first bound of \eqref{c:time-pair}.

\lead{Constant terminal times on each interval.}
A moving terminal time cannot be substituted directly into an
estimate integrated over the output frequency at a fixed time.
For the inner range use the disjoint intervals and times
\[
 I_j=(2^{-j-1}M,2^{-j}M],\qquad S_j=t\,2^{3j},\qquad j\ge0 .
\]
For $K\in I_j$ we have $p=K/L$ and $q=L_{S_j}p=2^jK\in(M/2,M]$.
Apply \eqref{c:majorant} at $S_j$ with $R_0=M$.
The contribution of $\mathcal D_m$ is $O(|m|^3M^{-5/2})$
in the terminal $q$ variable. Since $1/6-\alpha<0$ and
$M\le L_{S_j}$, pulling back by $q=2^j K$ gives
\[
 \|Y(S_j,p)-Z(S_j,p)\|_{L^2(I_j;dK)}
 \lesssim \varepsilon^3 2^{-j/2}
       \left(M^{-1+3\nu}+t^{1/6-\alpha}\right).
\]
By \eqref{c:common-zero} and \eqref{c:transform} the profile
difference vanishes at zero. Thus the first part of
\eqref{c:time-pair} gives
\begin{align*}
 \|Y(S_j,p)\|_{L^2(I_j;dK)}
 &\le 2^{-j/2}\left\|\int_0^q (A_{\s,S_j}-R)'(r)\,dr
                    \right\|_{L^2(0,M;dq)}\\
 &\le 2^{-j/2}M\|(A_{\s,S_j}-R)'\|_{L^2(0,M)}
 \lesssim\varepsilon 2^{-j/2} M t^{-b}.
\end{align*}

Since $\mathcal T_{\eta_1}\mathcal T_{\eta_2}=\mathcal T_{\eta_1+\eta_2}$, the two
rotated values defining $Z(t,p)$ are obtained from those at
$S_j$ by $\mathcal T_{-3j\log2}$. Thus by \eqref{c:rotation},
\[
 |Z(t,p)-Z(S_j,p)|\lesssim\varepsilon^2 j\,|Z(S_j,p)|.
\]
Use $|Z(S_j,p)|\le |Y(S_j,p)|+|Y(S_j,p)-Z(S_j,p)|$ and the
two bounds just proved. The series with weights $(1+j)2^{-j/2}$
converges.

For $K\in I_j$ set $S(K)=S_j$. Integrate \eqref{c:time} with
the indicator of $t\le s\le S(K)$. At each fixed $s$, the union
of the active intervals maps injectively under $K\mapsto
q=(s/t)^{1/3}K$ into $(0,M]$. Hence by Minkowski,
\begin{align}
 \|Y(t,p)-Y(S(K),p)\|_{L^2(0,M;dK)}
 &\le \tfrac M3\int_t^\infty(t/s)^{1/6}
      \|\mathcal F_s\|_{L^2(0,M)}\,\frac{ds}s \nonumber\\
 &\lesssim \varepsilon^3 M t^{-b} .\label{c:mink}
\end{align}
The Jacobian is $dK=(t/s)^{1/3}dq$. We may first truncate at
finite time and pass to the limit by the integrable bound.
In particular all the $L^2$ estimates have been applied at fixed
times. This avoids taking traces of a space-time estimate along
moving curves.

\lead{Summation.}
For $0<K\le M$, $p=K/L$ and $S=S(K)$ write
\begin{align*}
 E_t^*(K)-\mathcal D_m(K)
   &=Y(S,p)-Z(S,p)\\
   &\quad +[Y(t,p)-Y(S,p)]-[Z(t,p)-Z(S,p)] .
\end{align*}
The three bounds above control the right side in $L^2(0,M)$. Use $W_t\le\sqrt2$ there, conjugation
on the negative half-line and the exterior bounds above $M$. We get
\[
 \|W_t(E_t^*-\mathcal D_m)\|_2
 \lesssim\varepsilon^3\big(Mt^{-1/6+\nu}
                     +M^{-1+3\nu}+t^{1/6-\alpha}\big)
 \lesssim\varepsilon^3t^{-1/12+\nu}.
\]
Since $|W_t-1|\le |K|/L$ and $\|K\mathcal D_m\|_2\lesssim |m|^3$
by \eqref{harm:weighted}, this proves the second estimate as well.
For bounded $t\ge1$ use \eqref{di:target}, \eqref{harm:weighted}
and $L\asymp1$.
\end{proof}

\begin{proof}[Proof of Theorem~\ref{th:transition}]\phantomsection\label{proof:transition}
Plancherel and \eqref{def:corrected} give
\[
 \|F_\s(t)-B_\s^{\,\mathrm{tr}}(t)\|_{H^1}
 =L^{-1/2}\|W_t(E_t^*-\mathcal D_m)\|_2 .
\]
The first part of \eqref{c:strong-error} proves \eqref{intro:corrected}.
For $m=m_\s=0$ we have $\mathcal D_0=0$, so on this branch
\begin{equation}\label{c:zero-scatter}
 \|F_\s(t)-B_\s(t)\|_{H^1}\lesssim\varepsilon^3 t^{-1/4+\nu}
 \qquad (t\ge1).
\end{equation}
For any mass the second part and the reverse triangle inequality give
\[
 t^{1/6}\|F_\s(t)-B_\s(t)\|_{H^1}
 =(4/3)^{1/6}\|\mathcal D_m\|_2+O(\varepsilon^3t^{-1/12+\nu}).
\]
The size of the coefficient follows from \eqref{harm:weighted}.
The derivative of the correction costs
$L^{-3/2}\|K\mathcal D_m\|_2\lesssim |m|^3t^{-1/2}$.
Consequently $\|\partial_x(F_\s-B_\s)\|_2
\lesssim\varepsilon^3t^{-1/4+\nu}$, proving the claim about
the derivative part of \eqref{intro:exact}.
\end{proof}

Restricting \eqref{c:strong-error} to $4|K|^3/3$ in any fixed
interval gives the corresponding norm limit on that part of the
transition region. Proposition~\ref{prop:obstruction} detects a
modulus discrepancy at $4K^3/3=1$ itself.

\subsection{The physical phase at each front}

Recall $\Psi=\phi-h/2$ from \eqref{primitive}.  The quadratic
density $2\Psi_x=hk$ contributes to leading order in the phase.
Its leading term changes sign between the two fronts. A Painlev\'e
function and the integral of its square also occur in the transition
formulas of Wang and Fan \cite{WFfront} for the GP field with
limits $\pm1$. Here we compute the two contributions to the real
coordinate $\phi$ directly from its spatial derivative.

\begin{proposition}\label{prop:front-phase}
There is a real constant $\gamma=\lim_{t\to\infty}\Psi(t,0)$.
For each fixed $Y_*>0$, uniformly on $|y|\le Y_*$,
\begin{equation}\label{c:phase}
 \begin{aligned}
 \phi(t,x_\sigma(y))=\gamma
 &+\frac1{2L_0}\left(\sigma Q_{m_\sigma}(y)
                     +\int_y^\infty Q_{m_\sigma}(r)^2\,dr\right)\\
 &+O_{Y_*}\big(\varepsilon t^{-1/2+\nu}\big).
 \end{aligned}
\end{equation}
If $m_\s=0$ then $\phi(t,x_\s(y))=\gamma+
O_{Y_*}(\varepsilon t^{-1/2+\nu})$.
\end{proposition}

\begin{proof}
At $x=0$ both phases have derivative of modulus $\gtrsim t$ on
bounded frequencies.  One integration by parts gives
$O(\delta t^{-5/6})$ for $h,v,h_x,h_{xx},v_x$ there, including
the high frequencies by \eqref{c:nonstat-high}.  The multiplier
for $h_{xx}$ has order one due to $J^{-1}$.  Thus $k,k_x,P,P_x$
obey the same bound, and $2\Psi_t=(Ph)_x-h^2-k^2-3P^2$ gives
$\Psi(t,0)=\gamma+O(\delta^2 t^{-2/3})$.

Integrating the first equation of \eqref{primitive} from the origin
gives the exact identity
\[
 2L_0\big[\Psi(t,x_\sigma(y))-\Psi(t,0)\big]
 =\int_y^{2t/L_0}(\sigma L_0h)(t,x_\sigma(r))
                   (L_0k)(t,x_\sigma(r))\,dr .
\]
Thus reversal of the integration direction at the left front cancels
the sign change in $hk$. Put $\rho(t)=t^{-1/6+\nu}$.
Take $t$ large enough that $[-Y_*,2t/L_0]\subset\Omega_t$ and
$Y_*\le\min(L_0^{2/3},2t/L_0)$. On this interval the two factors
under the integral differ from $Q=Q_{m_\s}$ by at most
$C_{Y_*}\varepsilon\rho(t)$ in $L^2$. This follows from the
\hyperref[harm:local]{central and inward estimates} on
p.~\pageref{harm:local}, using the supremum bound on the fixed
negative interval. Since
$\|Q\|_{L^2(-Y_*,\infty)}\lesssim_{Y_*}|m_\s|$, Cauchy--Schwarz
bounds the integrated difference from $Q^2$ by
\[
 C_{Y_*}\big(\varepsilon |m_\s|\rho(t)
           +\varepsilon^2\rho(t)^2\big).
\]
The tail of $Q^2$ above $2t/L_0$ is exponentially small by Airy
decay. Divide by $2L_0$ and add $h/2$ using the central
estimate once more. The error at $x=0$ is bounded by
$C\varepsilon L_0^{-1}\rho(t)$. This proves \eqref{c:phase}.
\end{proof}

\leavevmode\phantomsection\label{proof:sound}Proposition~\ref{prop:front-weight},
\eqref{d:limit}, \eqref{c:weight-sharp} and Corollary~\ref{harm:sharp} give the
profile limits and derivative estimates in Theorem~\ref{th:sound}.
The \hyperref[harm:local]{central and inward estimates} give the
improved rate on $|y|\le L_0^{2/3}$, and
Propositions~\ref{prop:front-trace} and~\ref{prop:front-phase}
give the trace, matching and phase formulas. For a branch of
zero mass we also use Corollary~\ref{cor:front-zero}.
The improvement from $p^{1/2-5\nu}$ to $\sqrt p$ for $|\A_\s(\pm p)|$
follows from \eqref{rad:root} below. Its proof uses only
Theorem~\ref{th:scattering} and the spatial equations.

\section{The phase shelf and the soliton displacement}\label{sec:physical}

To locate the core we use its defining equation at time $t$, avoiding
a time integral of the velocity in \eqref{eq:center}. Write
$s=\sin\beta$. By \eqref{D}, \eqref{eq:center} and \eqref{globalphase},
\[
 D(t,z(t))=0,\qquad \dx D-2a=w_+-w_-,\qquad
 2\dx(\phi-h/2)=hk .
\]
Here $\dx D$ denotes the derivative of the coordinate and $D_x=-i\dx$
in a Fourier multiplier. The phase already involves a primitive of a
quadratic density. We find a local correction to $D$ that puts the
displacement in the same form. Lemma~\ref{lem:measure} then converts
the scattering of Theorem~\ref{th:scattering} into limits for both
coordinates in Proposition~\ref{prop:two}.

Inside the sound cone, Proposition~\ref{phys:cone} gives the rates
in Theorem~\ref{th:core}. For Theorem~\ref{th:physical} we need
estimates uniform across the sound rays. Lemmas~\ref{tr:transportlemma}
and~\ref{tr:modlemma} give the rate in Proposition~\ref{rate:uniform},
and Sections~\ref{sec:inner} and~\ref{sec:match} supply the leading
corrections at the rays. We also recover the two radiation densities
and the past intercept from the initial data.

Throughout, $\phi$ is the real phase of \eqref{chart}. Its limits
$\phi_\s=\s(\beta_0-\beta)$ are fixed in time by \eqref{eq:charttime}
and the spatial decay of $P,W$. For clarity the prescribed endstates
are the two complex values
\[
 u(t,-\infty)=-e^{-i\beta_0},\qquad
 u(t,+\infty)=e^{i\beta_0}.
\]
Indeed $e^{i\phi_\s}(\s a+is)=\s\cos\beta_0+i\sin\beta_0$ by
\eqref{eq:fixedends}. This allows the angle $\beta$ in the core
to differ from $\beta_0$.

\subsection{The outgoing quadratic measures}
To compute the quadratic densities we first express their factors
in terms of the scattering waves. Inverting the definitions of $F_\s$
and $v$ gives
\[
 h=J^{-1}(F_+-F_-),\qquad k=F_++F_--d(h)h_x .
\]
Replace $F_\s$ by $B_\s$ from \eqref{def:B} and keep the linear
terms here and in \eqref{eq:hkfields}. This gives
\begin{equation}\label{phys:linear}
 h_L=J^{-1}(B_+-B_-),\quad k_L=B_++B_-,\quad P_L=\tfrac12\dx h_L,\quad W_L=\tfrac12\dx k_L.
\end{equation}
By \eqref{di:target} and the definitions of $h,v$ we have
\[
 \|h-h_L\|_{H^2}+\|v-k_L\|_{H^1}\lesssim\varepsilon^3 t^{-1/6}.
\]
For the quadratic errors in \eqref{eq:hkfields} use \eqref{di:lin}
and \eqref{di:sob}. In particular
\[
 \|d(h)h_x\|_{H^1}
 \lesssim \|h\|_\infty\|h_x\|_{H^1}+\|h_x\|_\infty\|h_x\|_2
 \lesssim \varepsilon^2 t^{-1/3}.
\]
Since $2P=h_x+hk$, we have
$\|P\|_\infty\lesssim\varepsilon t^{-1/2}+\varepsilon^2t^{-2/3}$.
The same product estimate yields
\[
 \|hk\|_{H^1}+\|h^2+k^2+P^2\|_2\lesssim\varepsilon^2 t^{-1/3}.
\]
Consequently
\begin{equation}\label{phys:replace}
 \|k-k_L\|_{H^1}+\|P-P_L\|_{H^1}+\|W-W_L\|_2
 \lesssim\varepsilon^3 t^{-1/6}+\varepsilon^2 t^{-1/3}.
\end{equation}

Each field in \eqref{phys:linear} is a sum of multipliers applied to
$B_\s$. For their products we need the mass to the left of a moving
point $x$. The corresponding frequency cutoff is on the group
velocity $\omega_\s'$, as the following lemma shows.
\begin{lemma}[Transport of quadratic densities]\label{lem:measure}
Let $m,n$ be smooth symbols of at most linear growth. Uniformly in $x$,
\begin{equation}\label{phys:measure}
 \int_{-\infty}^x (m(D_x)B_\s)\overline{(n(D_x)B_\s)}\,dy
 =\int_{\omega_\s'(\xi)\le x/t}m(\xi)\overline{n(\xi)}|\A_\s(\xi)|^2\,d\xi+o(1).
\end{equation}
For opposite branches the product on the left tends to zero in $L^1$.
\end{lemma}
\begin{proof}
First take $m=n$ and push the measure $|m(D_x)B_\s|^2\,dx$
forward by $x\mapsto x/t$. Put $b=m\A_\s$ and
$\chi(t,\xi)=\s\sg(\xi)|\A_\s(\xi)|^2\log(6t|\xi|^3)$.
The mass $\|b\|_2^2$ is finite by Theorem~\ref{th:scattering}.
By Plancherel its characteristic function at $\ell\in\R$ is
\[
 \int b(\xi-\ell/t)\overline{b(\xi)}
 \exp\{it[\omega_\s(\xi)-\omega_\s(\xi-\ell/t)]
          +i[\chi(t,\xi)-\chi(t,\xi-\ell/t)]\}\,d\xi .
\]
On $r\le|\xi|\le r^{-1}$, $0<r<1$, the two arguments lie on the same
half-axis in $r/2\le|\xi|\le2/r$ for large $t$. Thus
$b(\xi-\ell/t)\to b(\xi)$ uniformly. Taylor expansion and local
H\"older continuity of $\A_\s$ give, for some $0<\alpha\le1$,
\begin{align*}
 t[\omega_\s(\xi)-\omega_\s(\xi-\ell/t)]
    &=\ell\omega_\s'(\xi)+O_{r,\ell}(t^{-1}),\\
 \chi(t,\xi)-\chi(t,\xi-\ell/t)
    &=O_{r,\ell}(t^{-\alpha}\log(2+t)).
\end{align*}
Indeed the two logarithms differ by $O_{r,\ell}(t^{-1})$.
Off the annulus Cauchy--Schwarz bounds the integral by $\|b\|_2$
times the $L^2$ tail of $b$, uniformly in $t$. Letting $t\to\infty$
and then $r\downarrow0$ gives $\int |b|^2e^{i\ell\omega_\s'}\,d\xi$.
After normalization if the mass is positive, the continuity theorem
for characteristic functions gives weak convergence to the pushforward
of $|b|^2\,d\xi$ by $\omega_\s'$.

Since $\s\omega_\s'=4j-2/j$ is strictly increasing in $|\xi|$,
all its level sets are finite, including at speed $2$. Thus the
limiting measure has no atoms. Given $\eta>0$, choose a finite
partition including the two tails with mass at most $\eta$ in each
interval. Convergence at the endpoints and monotonicity bound the
uniform error by $2\eta$ for large times. This proves the cumulative
assertion for squares. Polarize using $m\pm n$ and $m\pm in$.
Since $\s\omega_\s'\ge2$, the $L^2$ norm of $m(D_x)B_\s$ on
$\s x\le0$ tends to zero. Cauchy--Schwarz on the two half-lines
proves the last assertion.
\end{proof}

For the displacement we also need the linear approximation to $w_\pm$.
Isolating the constant coefficient part of \eqref{eq:fixedbranch} gives
\[
 (\dx\pm2a)w_\pm=W+sP-P^2/4-w_\pm^2 .
\]
We therefore put $T_\pm=(\dx\pm2a)^{-1}$ and
$w_{\pm,L}=T_\pm(W_L+sP_L)$. Moving $w_\pm^2$ to the left gives
a linear equation with coefficient $\pm2a+w_\pm$ of fixed sign
and modulus at least $a$. Variation of constants, integrating from
the end where the complementary solution grows, gives
\[
 |w_\pm(t,x)|\le\int_\R e^{-a|x-y|}|W+sP-P^2/4|(t,y)\,dy .
\]
Thus $\|w_\pm\|_\infty\lesssim_a\varepsilon t^{-1/2}$ by \eqref{di:lin} and \eqref{eq:hkfields}. Applying $T_\pm:L^2\to H^1$ in \eqref{eq:fixedbranch} and using \eqref{phys:replace} gives
\begin{equation}
 \|w_\pm-w_{\pm,L}\|_{H^1}
 \lesssim_a\varepsilon^3 t^{-1/6}+\varepsilon^2t^{-1/3}.\label{phys:w}
\end{equation}
Indeed $P^2$ and $w_\pm^2$ in the equation cost
$O_a(\varepsilon^2 t^{-1/2})$ in $L^2$ by their supremum bounds and
the uniform $L^2$ estimates. If one uses $B_\s^{\,\mathrm{tr}}$ in
\eqref{phys:linear}, the same argument and \eqref{intro:corrected}
replace the term $\varepsilon^3 t^{-1/6}$ in all three comparisons
by $\varepsilon^3 t^{-1/4+\nu}$. The quadratic errors are
unchanged. When both masses vanish, the same improvement holds
for the original comparison waves by \eqref{c:zero-scatter}.
We use the original $B_\s$ in the transport argument, so it is
independent of the connection formula. Later we exploit the derivative
in the linear parts of $P,W$ to obtain the stronger energy estimate
\eqref{rate:energy} with these same waves.

If $f,g$ are two of the approximated fields and $f_L,g_L$ their
linear replacements, the error of the product satisfies
\[
 \|fg-f_Lg_L\|_1\le
 \|f-f_L\|_2\|g\|_2+\|f_L\|_2\|g-g_L\|_2=o(1).
\]
In particular the error of any partial integral is uniform in its
endpoint. With $\rho=\s/j(\xi)$ the symbols on $B_\s$ for
$k,h,g_\pm,w_\pm$ are respectively
\begin{equation}
 1,\qquad \rho,\qquad (1\pm\rho)/2,\qquad
 \frac{i\xi(1+s\rho)}{2(i\xi\pm2a)}.\label{phys:symbols}
\end{equation}
The sign $\pm$ on $w_\pm$ refers to the two branches at the \emph{core} parameter, independently of the sonic index $\s$.

\subsection{Two cumulative limits}
Let $b_\pm$ denote the spatial intercepts at time zero,
\[
 b_\pm=\lim_{x\to\pm\infty}\left(x-\frac{D(0,x)}{2a}\right).
\]
These limits exist because $\dx D(0,x)-2a=w_+(0,x)-w_-(0,x)$
is Schwartz. The intercepts can differ from the initial center $z_0$.
In fact $D(0,z_0)=0$ gives the oriented integrals
\[
 b_\pm-z_0=-\frac1{2a}\int_{z_0}^{\pm\infty}(w_+-w_-)(0,y)\,dy.
\]
The left limits $\phi_-,b_-$ fix the constants of integration.
The coefficients of the two quadratic densities, computed below
from \eqref{phys:symbols}, lead to the velocity profiles
\begin{align}
 \Gamma(c)&=\phi_-+\frac12\sum_{\s=\pm1}\s
 \int_{\omega_\s'(\xi)\le c}\frac{|\A_\s(\xi)|^2}{j(\xi)}\,d\xi, \label{phys:phase}\\
 \B(c)&=b_--\frac14\sum_{\s=\pm1}
 \int_{\omega_\s'(\xi)\le c}\frac{|\A_\s(\xi)|^2}{j(\xi)(j(\xi)-\s s)}\,d\xi . \label{phys:shift}
\end{align}
These are bounded continuous functions with finite limits at both ends. The gap in the velocity ranges makes both constant on $[-2,2]$.

\begin{proposition}\label{prop:two}
As $t\to+\infty$, uniformly in $x$,
\begin{equation}\label{phys:both}
 \phi(t,x)=\Gamma(x/t)+o(1),\qquad
 D(t,x)/(2a)=x-2st-\B(x/t)+o(1).
\end{equation}
The limits of $\Gamma$ and $\B$ at $+\infty$ are $\phi_+$ and
$b_+$, respectively.
\end{proposition}

\begin{proof}
In \eqref{globalphase} use $e_+-e_-=hk$. The same-branch
coefficient of $hk$ is $\rho$ by \eqref{phys:symbols}. All these
symbols preserve reality. The mixed products tend to zero in
$L^1$ by Lemma~\ref{lem:measure}. Since $\|h\|_\infty=o(1)$,
integration gives the first limit. The integral over the whole
line gives $\Gamma(+\infty)=\phi_+$.

For the displacement we seek a primitive with a quadratic derivative.
Adding the two equations for $w_\pm$ produces $-2a(w_+-w_-)$,
which accounts for $\dx D-2a$. The remaining linear source is
also present in $(k+sh)_x$. To cancel it, set
\[
 V=2s+P,\qquad G=k+sh-w_+-w_-,\qquad
 Q=2a[D-2a(x-2st)]-G .
\]
The identities we need are
\begin{align}
 Q_x&=(1+s)g_+^2+(1-s)g_-^2-w_+^2-w_-^2, \label{phys:qx}\\
 Q_t+VQ_x&=-2a^2hk+P_xG . \label{phys:qt}
\end{align}
Put $U=W+sP-P^2/4$. By \eqref{eq:hkfields} and
\eqref{eq:fixedbranch},
\begin{align*}
 (k+sh)_x&=2U-(1+s)g_+^2-(1-s)g_-^2,\\
 (w_++w_-)_x&=2U-2a(w_+-w_-)-w_+^2-w_-^2.
\end{align*}
Subtracting these identities and using $\dx D-2a=w_+-w_-$
gives \eqref{phys:qx}. Similarly, the time equations in
\eqref{eq:hkfields} and \eqref{pair} give
\[
 (k+sh)_t=\dx\big(P_x-2a^2h-V(k+sh)\big),\qquad
 (w_++w_-)_t=\dx\big(P_x-V(w_++w_-)\big).
\]
Hence $G_t=\dx(-2a^2h-VG)$. Since
$(\partial_t+V\dx)D=0$ and $(\partial_t+V\dx)(x-2st)=P$,
\[
 Q_t+VQ_x=-4a^2P+2a^2h_x+P_xG=-2a^2hk+P_xG.
\]
This proves \eqref{phys:qt}.

By Cauchy--Schwarz, \eqref{di:sob} and \eqref{eq:fixedbranch},
$Q_x,Q_t$ belong to $L^1_x$ locally uniformly in time. Thus $Q$
has finite spatial limits, and
\[
 \|Q(t,\cdot)-Q(0,\cdot)\|_1\le\int_{\min(0,t)}^{\max(0,t)}\|Q_t(\tau,\cdot)\|_1\,d\tau<\infty .
\]
The limits are therefore independent of $t$. Since $G(0,\pm\infty)=0$,
we obtain $Q(t,\pm\infty)=-4a^2 b_\pm$.

Insert \eqref{phys:symbols} in \eqref{phys:qx}. For the $g$ terms
take the weighted sum of the squares $(1\pm\rho)^2/4$.
For the two $w$ terms the squared moduli coincide. The difference is
\begin{align*}
 &\frac{(1+s)(1+\rho)^2+(1-s)(1-\rho)^2}{4}
      -\frac{\xi^2(1+s\rho)^2}{2(\xi^2+4a^2)}\\
 &\qquad=\frac12\left[1+2s\rho+\rho^2-
       \frac{j^2-1}{j^2-s^2}(1+s\rho)^2\right]
 =\frac{a^2}{j(j-\s s)}.
\end{align*}
Here $\xi^2+4a^2=4(j^2-s^2)$ and $\rho=\s/j$.
Applying Lemma~\ref{lem:measure} and integrating from the left gives
$Q(t,x)=-4a^2\B(x/t)+o(1)$ uniformly. Use
\[
 \frac{D(t,x)}{2a}=x-2st+\frac{Q(t,x)+G(t,x)}{4a^2}
\]
and $\|G\|_\infty=o(1)$ for the second assertion. Integration
over the whole line gives $\B(+\infty)=b_+$.
\end{proof}

Set $\gamma=\Gamma(0)$ and $b_\infty=\B(0)$. Since $h(t,0)\to0$,
$\gamma$ agrees with the limit of $\Psi(t,0)$ used at the fronts.
At $c=0$ only the negative velocity branch has been integrated
from the left. Integration from the right reverses the sign of the positive
velocity contribution in each primitive. Thus
\begin{equation}\label{phys:intercepts}
 \gamma-\phi_\s=-\frac12\int_\R\frac{|\A_\s|^2}{j}\,d\xi,\qquad
 b_\infty=b_\s+\frac{\s}{4}\int_\R\frac{|\A_\s|^2}{j(j-\s s)}\,d\xi .
\end{equation}
In particular $b_+\le b_\infty\le b_-$ and
$4(b_--b_+)=J_-+J_+$. The two phase identities have the same
sign. Using $\phi_++\phi_-=0$ gives
\[
 \gamma=-\frac14\sum_{\s=\pm1}\int_\R\frac{|\A_\s|^2}{j}\,d\xi,
 \qquad
 4(\beta_0-\beta)=\sum_{\s=\pm1}\s\int_\R\frac{|\A_\s|^2}{j}\,d\xi.
\]
The last equality agrees with \eqref{eq:anglefrommass}.

\subsubsection{Displacement from the prescribed center}\label{phys:initial-center}
The displacement relative to the prescribed center is $b_\infty-z_0$, obtained by adding
$b_\s-z_0$ to the corresponding signed integral in
\eqref{phys:intercepts}. More explicitly $D(0,z_0)=0$ and
$Q(0,-\infty)=-4a^2b_-$ give
\[
 b_\infty-z_0
 =\frac{G(0,z_0)+\int_{-\infty}^{z_0}Q_x(0,x)\,dx}{4a^2}
 -\frac14\int_\R\frac{|\A_-|^2}{j(j+s)}\,d\xi.
\]
The integral of $Q_x$ and the radiation term are both
$O_a(\varepsilon^2)$, whereas $G(0,z_0)$ may have a linear part.
Indeed at $t=0$ equations \eqref{eq:fixedbranch} and
\eqref{eq:hkfields} give
\[
 w_\ell(0)=\tfrac12 T_\ell\dx(k_0+sh_0)+O_{H^1,a}(\varepsilon^2)
 \qquad(\ell=\pm1).
\]
The symbol of $(T_++T_-)\dx/2$ is $\xi^2/(\xi^2+4a^2)$.
Thus Sobolev embedding yields
\[
 b_\infty-z_0=\big[(-\dx^2+4a^2)^{-1}(k_0+sh_0)\big](z_0)
                    +O_a(\varepsilon^2).
\]
For $h_0=0$, $k_0=\eta f$ with $f$ a nonnegative, nonzero Schwartz
function, the first variation is positive since the kernel is
$e^{-2a|x|}/(4a)$.

\begin{remark}[Equal spatial intercepts and different final centers]
The two spatial intercepts alone do not determine $b_\infty$.
Take $\beta_0=0$, a fixed $z_0$ and a nonzero real Schwartz function
$f$. For $\kappa=\pm1$ and small $\eta>0$ put
\[
 g=J^{-1}f-\frac{\langle f,J^{-1}f\rangle}{\|f\|_2^2}f,
 \qquad h_0=\kappa\eta f,\qquad k_0=\eta g.
\]
Then $g\perp f$ and $\langle J^{-1}f,g\rangle=\|g\|_2^2>0$
since $1/j$ has no level set of positive measure. Both data are
prepared by Proposition~\ref{prop:constructchart}, with $\beta=s=0$.
Changing $\kappa$ reverses $P_0$ and preserves $W_0$. Hence
$1+W_0-P_0^2/4$ is unchanged. By \eqref{eq:fixedbranch}--\eqref{eq:coreformula}
both data have identical $r_{\pm,0}$, $D(0)$ and $b_\pm$.

Since $v(0)-k_0=O_{L^2}(\eta^2)$, \eqref{di:target} at $t=1$ gives
\[
 \left\|\,|\A_\s|-\tfrac\eta2|\widehat g+\kappa\s j\widehat f|\,\right\|_2
 =O(\eta^2).
\]
Here $\|a_\s(1)-a_\s(0)\|_2=O(\eta^3)$ by integration of
\eqref{di:split} for unit time using \eqref{di:sob}, and we used
$\big||z|-|w|\big|\le|z-w|$. Differencing the squares gives
\[
 J_+-J_-=\kappa\eta^2\re\int
       \widehat g\,\overline{\widehat f}/j\,d\xi+O(\eta^3)
       =\kappa\eta^2\|g\|_2^2+O(\eta^3).
\]
By \eqref{phys:intercepts},
$b_\infty=(b_-+b_+)/2+(J_+-J_-)/8$. Hence the two final
intercepts differ by $\eta^2\|g\|_2^2/4+O(\eta^3)$.
\end{remark}

\subsection{The center and the strict subsonic cone}
At the zero of $D$, the uniformity in \eqref{phys:both} gives
\[
 z(t)-2st=\B(z(t)/t)+o(1)=O(1),\qquad z(t)/t\longrightarrow 2s\in(-2,2).
\]
The center thus lies on the common plateau for large $t$. Applying
\eqref{phys:both} there gives $z(t)-2st\to b_\infty$ and
$\phi(t,z(t))\to\gamma$.

For the rate we localize the corrected weight in \eqref{ma:two-result}
before taking its norm. This avoids the $t^{1/6}$ growth of the
full Fourier derivative. The bound $O_a(\varepsilon t^{-1+\nu})$
for $z'-2s$ is not integrable in time. We estimate $Q$ and $\Psi$
by averaging along rays, then use $D(t,z(t))=0$ to recover the
position directly. Write $I_d(t)=[-dt,dt]$ and
$y_c=x-2st-b_\infty$.

\begin{proposition}[Convergence inside the sound cone]\label{phys:cone}
Let $2|s|<d<2$ and $\nu=C\varepsilon^2<1/1000$ as in Theorem~\ref{th:scattering}.
For sufficiently large $t$,
\begin{align*}
 \sup_{I_d(t)}\big(|Q+4a^2b_\infty|+|\Psi-\gamma|\big)
 &\lesssim_{a,d}\varepsilon^2 t^{-2+2\nu},\\
 \|u-e^{i\gamma}q_\beta(y_c)\|_{H^1(I_d(t))}
 &\lesssim_{a,d}\varepsilon t^{-1+\nu},\\
 |z(t)-2st-b_\infty|+|z'(t)-2s|+|\phi(t,z(t))-\gamma|
 &\lesssim_{a,d}\varepsilon t^{-1+\nu}.
\end{align*}
The norms on an interval use the field and its ordinary derivatives
restricted to the interval, without extension by zero.
\end{proposition}

\begin{proof}
\lead{Coercivity.}
Fix $d<d'<2$. For $f$ supported in $I_{d'}(t)$, put
$v_\s=\omega_\s^\prime$ and $X_\s=x-tv_\s(D_x)$. Since $|v_\s|\ge2$ and
$|v_\s|\asymp\br{\xi}$,
\[
 \|X_\s f\|_2\ge t\big(\|v_\s(D_x)f\|_2-d'\|f\|_2\big)
 \ge (1-d'/2)t\|v_\s(D_x)f\|_2.
\]
Apply this also to $f_x$ and use $[\dx,X_\s]=1$. Thus
$t\|f\|_{H^2}\lesssim_{d'}\|X_\s f\|_{H^1}$ for $t\ge1$.
Take $f=\chi F_\s$, $\chi(x)=\chi_0(x/t)$ smooth and supported
in this cone, equal to one on $I_d(t)$. For a multiplier $m$
with bounded first derivative and $r=1,2$, the Fourier difference
$m(\xi)-m(\xi-\eta)$ gives
\[
 \|[m(D_x),\chi]u\|_{H^r}
 \lesssim_r\|m'\|_\infty
 \big\||\eta|\br{\eta}^r\widehat\chi(\eta)\big\|_1\|u\|_{H^r}
 \lesssim_{\chi_0,r}t^{-1}\|m'\|_\infty\|u\|_{H^r}.
\]
This follows by Young's inequality and the change of variable
$t\eta$. Apply it to $v_\s$ with $r=1$.

By \eqref{ma:two-result},
$\|X_\s F_\s-t\mathcal W_\s\|_{H^1}\lesssim\varepsilon t^\nu$, where
$\mathcal W_\s=\s v(v+\s h)(v+2\s h)/4$. On the support of $\chi$,
\eqref{di:lin} bounds the undifferentiated fields and one derivative by
$C_{d'}\varepsilon t^{-1/2}$. In every product put two factors in
$L^\infty$ there, the remaining one in $L^2$ by \eqref{di:sob}.
Hence $t\|\chi\mathcal W_\s\|_{H^1}\lesssim_{d'}\varepsilon^3$.
Commuting the cutoff through $X_\s$ and using the preceding estimates,
we obtain
\begin{align*}
 t\|\chi F_\s\|_{H^2}
 &\lesssim_{d'} \|\chi(X_\s F_\s-t\mathcal W_\s)\|_{H^1}
   +t\|\chi\mathcal W_\s\|_{H^1}+t\|[v_\s(D_x),\chi]F_\s\|_{H^1}\\
 &\lesssim_{d'} \varepsilon t^\nu+\varepsilon^3+\varepsilon .
\end{align*}

\lead{Recovering the fields.}
For $h$ commute $\chi$ through $J^{-1}$ using the same inequality
with $r=2$ and \eqref{di:sob}. Thus $h,v$ obey this $H^2$ estimate on
each strict subsonic cone. The product rule in \eqref{eq:hkfields} gives, with
$E=\varepsilon t^{-1+\nu}$,
\[
 \|h,v\|_{H^2(I_d)}+\|k,P\|_{H^1(I_d)}
       +\|W\|_{L^2(I_d)}\lesssim_d E .
\]
Here and below a norm of a list means the sum. Use the exponential kernel bound preceding \eqref{phys:w}, first with the source restricted to a slightly larger
strict cone, then with its complement. Young's inequality and the
exponentially small kernel tail give $\|w_\ell\|_{L^2(I_d)}
\lesssim_{a,d} E$. The spatial Riccati equation gives the same
bound for its first derivative.

\lead{Averaging on rays.}
For either $A=Q$ or $\Psi$, the identities \eqref{primitive}, \eqref{phys:qx} and
\eqref{phys:qt} now give
\[
 \|A_x\|_{L^1(I_d)}+\|A_t\|_{L^1(I_d)}\lesssim_{a,d} E^2.
\]
In particular $P_xG$ only needs two $L^2$ norms.
Choose a nonnegative smooth $\eta$ supported in $(-d,d)$ with
integral one. The average $\overline A(t)=\int\eta(c)A(t,tc)\,dc$
has the same limit as $A(t,0)$ by \eqref{phys:both}. Its derivative is
\[
 \overline A'(t)=\int\eta(c)(A_t+cA_x)(t,tc)\,dc
                    =O_{a,d}(E^2/t).
\]
The change of variables $x=tc$ supplies the factor $1/t$ needed
for time integration. Comparing each point to the average gives
\[
 \sup_{x\in I_d(t)}\big|A(t,x)-\overline A(+\infty)\big|
 \le \|A_x(t)\|_{L^1(I_d(t))}
   +\int_t^\infty |\overline A'(\tau)|\,d\tau
 \lesssim_{a,d} \varepsilon^2t^{-2+2\nu}.
\]

Since $\sqrt t E^2\lesssim E$, \eqref{primitive} and the definition of $Q$
give
\[
 \|\phi-\gamma\|_{H^1(I_d)}
 +\|D/(2a)-y_c\|_{H^1(I_d)}\lesssim_{a,d} E .
\]
For the differentiated terms use $P$ and $(w_+-w_-)/(2a)$.
By \eqref{eq:coreformula}, with $\zeta=D/(2a)$,
\[
 u=e^{i\phi}\left[q_\beta(\zeta)
       +\sum_{\ell=\pm1}\tfrac12(1+\ell\tanh(a\zeta))(w_\ell-iP/2)\right].
\]
The weights and their first derivatives are uniformly bounded.
For the difference of the two soliton terms use boundedness
of $q_\beta,q_\beta',q_\beta''$. For instance,
\[
 |\dx(q_\beta(\zeta)-q_\beta(y_c))|
 \lesssim_a|\dx\zeta-1|+|\zeta-y_c|.
\]
We use $|e^{i\phi}-e^{i\gamma}|\le|\phi-\gamma|$, and the derivative of $e^{i\phi}$ costs $|P|$.
This gives the field estimate.

Finally the $H^1$ embedding constant on intervals of length at least one is uniform.
Apply it to $P$, $G$ and $h$ at $z(t)$, using $D(t,z)=0$ and $z'=2s+P(t,z)$, to get
the last estimate. More precisely,
\[
 z-2st-b_\infty=-G(t,z)/(4a^2)+O_{a,d}(E^2),\qquad
 \phi(t,z)-\gamma=h(t,z)/2+O_{a,d}(E^2).
\]
\end{proof}

Taking $d=1+|s|$ in the center estimate gives \eqref{center:claim}.
The preceding proof also gives the $H^1$ assertion of
Theorem~\ref{th:core}.

\subsection{Whole-line reconstruction in the energy variables}
At a square-root edge of $\Gamma$, the derivative of $\Gamma(x/t)$
fails to be locally square integrable. We therefore
differentiate the exact field before replacing the phase. To separate
the core from the two endstates, use the weights in the reconstruction
of $R$ in \eqref{eq:coreformula}.
Let $c_\ell=\ell a+is$, $\ell=\pm1$, and
\[
 L_\ell(y)=(1+\ell\tanh(ay))/2,\quad S=e^{i\gamma}q_\beta(y_c),\quad
 U_\ell=e^{i\phi}(r_\ell+i(s-P/2)),\quad b_{\ell,L}=w_{\ell,L}-iP_L/2 .
\]
The quantities $b_{\ell,L}$ are fields, distinct from the constants
$b_\ell$. By \eqref{eq:coreformula},
$u=\sum_\ell L_\ell(D/(2a))U_\ell$. For bounded $y_c$,
$D/(2a)-y_c$ and $(\dx D)/(2a)-1$ tend uniformly to zero. For
large $|y_c|$, $D/(2a)$ and $y_c$ have the same sign and
$|D/(2a)|\ge|x-z(t)|/2$, by $\dx D\ge a$ and $z(t)-2st-b_\infty=o(1)$.
The difference of the two weights and its $x$ derivative are
therefore bounded by $C_a e^{-c_a|y_c|}$. Dominated convergence
in $y_c$ and the uniform bounds on $U_\ell,\partial_xU_\ell$
permit the replacement of $L_\ell(D/(2a))$ by $L_\ell(y_c)$
with error tending to zero in $H^1$. Since
$\sum_\ell L_\ell(y_c)c_\ell=q_\beta(y_c)$ we obtain
\begin{equation}\label{phys:glue}
 u=S+\sum_\ell L_\ell(y_c)(U_\ell-e^{i\gamma}c_\ell)+o_{H^1}(1).
\end{equation}
This is a statement about the difference of the two sides. The individual backgrounds need not lie in $L^2$.

\lead{The field and its derivative.}
Write $d_\ell=w_\ell-iP/2$, so that $U_\ell=e^{i\phi}(c_\ell+d_\ell)$.
We have $\|d_\ell\|_\infty=o(1)$, $\|d_\ell\|_{H^1}\lesssim_a\varepsilon$
and $\|d_\ell-b_{\ell,L}\|_{H^1}=o(1)$ by \eqref{phys:replace}
and \eqref{phys:w}. By \eqref{phys:glue}, Sobolev embedding and
\eqref{phys:both},
\[
 u=e^{i\phi}\left(q_\beta(y_c)+\sum_\ell L_\ell(y_c)d_\ell\right)
       +o_{H^1}(1)
   =e^{i\Gamma(x/t)}q_\beta(y_c)+o_{L^\infty}(1).
\]
Differentiate \eqref{phys:glue} before replacing the phase.
Terms with $L_\ell'(y_c)$ vanish in $L^2$ by exponential decay
and the local convergence of $U_\ell$ to $e^{i\gamma}c_\ell$.
For the other terms use
\[
 \dx U_\ell=e^{i\phi}(\dx d_\ell+iP c_\ell+iP d_\ell),\qquad
 \|P d_\ell\|_2\le\|P\|_2\|d_\ell\|_\infty=o(1).
\]
We may now replace $d_\ell,P$ in the linear terms by $b_{\ell,L},P_L$,
and $e^{i\phi}$ by $e^{i\Gamma(x/t)}$ on the bounded $L^2$ quantities.
This proves the first of the following two expansions.
\begin{align}
 u_x&=S_x+e^{i\Gamma(x/t)}\sum_\ell L_\ell(y_c)
       \big[\dx b_{\ell,L}+iP_L c_\ell\big]+o_{L^2}(1),\label{phys:ux}\\
 |u|^2&=|S|^2+2\re\sum_\ell L_\ell(y_c)\bar c_\ell b_{\ell,L}+o_{L^2}(1).\label{phys:density}
\end{align}

\lead{The squared modulus.}
Use the representation with $e^{i\phi}$ above. Upon squaring, the
$H^1$ remainder contributes $o_{L^2}(1)$ by the uniform supremum
bounds. The common phase drops out. The quadratic term has $L^2$
norm at most $C\sum_\ell\|d_\ell\|_\infty\|d_\ell\|_2=o(1)$.
In the linear terms first replace $d_\ell$ by $b_{\ell,L}$, then
$q_\beta(y_c)$ by $c_\ell$ since
\[
 \|L_\ell(y_c)(q_\beta(y_c)-c_\ell)b_{\ell,L}\|_2
 \lesssim_a\|b_{\ell,L}\|_\infty=o(1)
\]
by exponential localization and Sobolev embedding. This proves
\eqref{phys:density}. The order of these operations matters. The
\hyperref[intro:edge]{square-root edge of the shelf} precludes
differentiating the limiting phase in $L^2$ when either mass is
nonzero. On $|x|\le dt$, $2|s|<d<2$, the radiation terms in
both expansions tend to zero in $L^2$ by
Lemma~\ref{lem:measure} applied to the corresponding multipliers.
Proposition~\ref{phys:cone} gives a rate there for the full field.

\subsection{The size of the shelf in the field norm}
On the ray $x=tc$, the argument $y_c=t(c-2s)-b_\infty$ tends to
the end with sign $\ell(c)=\sg(c-2s)$ for $c\ne2s$. There the
reference wave $q_{\beta_0}$ has limit $e^{i\phi_{\ell(c)}}c_{\ell(c)}$
by \eqref{eq:fixedends}, whereas the solution carries the phase
$\Gamma(c)$. Their difference defines the shelf
\[
 H_{\rm sh}(c)=c_{\ell(c)}
 \big[e^{i\Gamma(c)}-e^{i\phi_{\ell(c)}}\big].
\]
Values at the single excluded point are immaterial. Then
\begin{equation}\label{phys:shelf}
 \begin{aligned}
  u(t,tc)-q_{\beta_0}(tc-2st-b_\infty)&\longrightarrow H_{\rm sh}(c)\quad\text{in }L^2(dc),\\
  \lim_{t\to\infty}t^{-1/2}
  \|u(t,\cdot)-q_{\beta_0}(\cdot-2st-b_\infty)\|_2
  &=\|H_{\rm sh}\|_{L^2(dc)} .
 \end{aligned}
\end{equation}

\lead{The limiting function.}
For $\s=\pm1$ and $r\in\R$ set
\[
 I_\s(r)=\int_{\omega_+'(\xi)>r}\frac{|\A_\s(\xi)|^2}{j(\xi)}\,d\xi.
\]
For $c>2s$ the entire negative branch lies to the left of $c$,
so integrating from $+\infty$ gives $\Gamma(c)-\phi_+=-I_+(c)/2$.
For $c<2s$ the positive branch lies to the right, and integration
from $-\infty$ gives $\Gamma(c)-\phi_-=-I_-(-c)/2$. Thus, with
$\s=\ell(c)$, the endstate identity \eqref{eq:fixedends} yields
\[
 H_{\rm sh}(c)
 =(\s\cos\beta_0+i\sin\beta_0)\big(e^{-iI_\s(\s c)/2}-1\big).
\]
In particular $H_{\rm sh}\in L^2(dc)$ by
Theorem~\ref{th:scattering}, since $\omega_+'\lesssim\br{\xi}$
and hence $I_\s(r)\lesssim r^{-2}\int\br{\xi}^{2}|\A_\s|^2\,d\xi$
for $r\ge2$. Changing variables $r=\s c$ in each half and using
$I_\s(r)=I_\s(2)$ for $r\le2$ gives
\begin{equation}\label{phys:shelf-norm}
 \|H_{\rm sh}\|_2^2
 =4\sum_{\s=\pm1}\left[
 (2-2\s s)\sin^2\!\frac{I_\s(2)}4+
 \int_2^\infty\sin^2\!\frac{I_\s(r)}4\,dr\right].
\end{equation}

\lead{Local convergence and tails.}
The uniform field formula and \eqref{eq:fixedends} give pointwise
convergence to $H_{\rm sh}(c)$ for $c\ne2s$, hence $L^2(dc)$
convergence on bounded intervals by uniform
boundedness. For the tails, \eqref{di:boot} and \eqref{di:sob} give
\[
 \|xF_\s\|_2\le\|\partial_\xi a_\s\|_2+
                   t\|\omega_\s' a_\s\|_2\lesssim\varepsilon t
 \qquad(t\ge1).
\]
The bounded commutator of $x$ with $J^{-1}$ gives the same bound
for $xh$, and
$\|xk\|_2\le\|xv\|_2+C\|xh\|_2\|h_x\|_\infty$
gives it for $xk$. For $|x|\ge At$, $A\ge4$, use
\eqref{globalphase} from the nearer end to get
\[
 |\phi(t,x)-\phi_{\sg x}|
 \le\frac{|h(t,x)|}2+\frac{\|xh\|_2\|xk\|_2}{2|x|^2}
 \le\frac{|h(t,x)|}2+C\varepsilon^2t^2/x^2 .
\]
After $x=tc$ the first term costs $O(\varepsilon t^{-1/2})$ in
$L^2(dc)$ and the second $O(\varepsilon^2 A^{-3/2})$. For the
field itself the terms $d_\ell$ cost $O_a(\varepsilon t^{-1/2})$.
Both soliton tails are exponentially small in $L^2(|c|\ge A)$
since $|y_c|\gtrsim t|c|$ there for sufficiently large $t$.
Using the representation with the exact phase and the matching
endstates we conclude that
\[
 \limsup_{t\to\infty}
 \|u(t,tc)-q_{\beta_0}(y_c)\|_{L^2(|c|\ge A)}
 \lesssim_a \varepsilon^2 A^{-3/2}.
\]
Letting $A\to\infty$ proves strong convergence on the whole line.
The norm identity follows from $dx=t\,dc$.

\lead{Positivity.}
Each $I_\s(2)$ is small and nonnegative. If $\A_\s$ is nonzero,
then $I_\s(2)>0$ and the corresponding interval of length
$2-2\s s>0$ contributes strictly positively. If both profiles vanish,
\eqref{di:target} and \eqref{phys:replace} imply $g_\pm,P\to0$ in
$L^2$. Conservation of $M_\pm=\int(g_\pm^2+P^2/4)$ forces
$g_{\pm,0}=0$. Conversely, zero initial factors give just the
travelling wave. The comparison in \eqref{phys:shelf} uses the
initial angle $\beta_0$ and the asymptotic core trajectory $2st+b_\infty$.
It preserves the prescribed endstates even when $\beta\ne\beta_0$.

This positivity holds even when $m_+=m_-=0$, provided at least one
initial factor is nonzero. The signed means $m_\s$ control the
sound-ray amplitudes, whereas the shelf measures the full densities.
\subsection{Quantitative transport at the sound speeds}\label{tr:transport}

To quantify \eqref{phys:both}, we separate transport at a fixed
time from convergence of the Fourier density. For a multiplier
$m(D_x)$ and $v_\s=\omega_\s'$ the two comparisons are
\[
 \int_{x\le tc}|m(D_x)F_\s(t,x)|^2\,dx
 \ \longleftrightarrow\
 \int_{v_\s\le c}|m a_\s(t)|^2\,d\xi
 \ \longleftrightarrow\
 \int_{v_\s\le c}|m\A_\s|^2\,d\xi .
\]
Estimate \eqref{tr:finite} controls the first difference and
\eqref{tr:mod} the second, both uniformly in $c$.

\subsubsection{Comparison at a fixed time}

\begin{lemma}\label{tr:transportlemma}
For $t\ge1$, let $|m(\xi)|\lesssim\br{\xi}$, $|m'(\xi)|\lesssim1$
and put $f=m(D_x)F_\s(t)$, $b=m a_\s(t)$. Then
\begin{equation}\label{tr:finite}
 \sup_{c\in\R}\left|\int_{x\le tc}|f(x)|^2\,dx
          -\int_{v_\s\le c}|b|^2\,d\xi\right|
 \lesssim\varepsilon^2t^{-1/3}.
\end{equation}
The same bound holds for two such symbols on the same branch
by polarization. For opposite branches the product of the two
spatial fields has $L^1$ norm $O(\varepsilon^2 t^{-1/2})$.
\end{lemma}

\begin{proof}
By \eqref{di:sob} and \eqref{di:boot},
\[
 \|b\|_\infty+\|b\|_2\lesssim\varepsilon,\qquad
 \|b'\|_2\lesssim\varepsilon t^{1/6}.
\]
The error comes from spatial and group velocities on opposite
sides of the dividing ray. To isolate these contributions,
let $\mathsf P_c$ be multiplication by $\mathbf 1_{x/t\le c}$
and $\Pi_c$ the Fourier projection onto $v_\s\le c$. By Plancherel
the difference in \eqref{tr:finite} equals
\[
 \langle\mathsf P_c f,(1-\Pi_c)f\rangle
 -\langle(1-\mathsf P_c)f,\Pi_c f\rangle .
\]
The two mixed terms in the expansion cancel without commuting the
projections.

\lead{Separated intervals.}
Let $I$ be a spatial interval of length at most $Ctr$, $r>0$,
and $E$ a union of a bounded number of frequency intervals.
Suppose that $x/t$ for $x\in I$ and $v_\s(\xi)$ for $\xi\in E$
lie on opposite sides of $c_0$, with $|x/t-c_0|\ge r$ on $I$.
Then
\begin{equation}\label{tr:separated}
 \left\|\int_E e^{i(x\xi-t\omega_\s(\xi))}b(\xi)\,d\xi
     \right\|_{L^2_x(I)}
 \lesssim\varepsilon(t^{-1/2}r^{-1/2}+t^{-5/6}r^{-1}).
\end{equation}
Integrate once using
$\partial_\xi(x\xi-t\omega_\s)=t(x/t-v_\s)$.
Split at the origin so the reciprocal is monotone on each interval.
The endpoints and the differentiated reciprocal cost
$C\varepsilon/(tr)$ pointwise, giving the first term of
\eqref{tr:separated}. On the term with $b'$ use
\[
 \frac1{|x/t-v_\s(\xi)|}
 =\int_0^\infty e^{-u|x/t-c_0|}e^{-u|v_\s(\xi)-c_0|}\,du .
\]
The denominator has fixed sign. At each $u$, take out the spatial
factor in supremum on $I$ and apply Plancherel on the whole line.
The cost is at most $Ct^{-1}e^{-ur}\|b'\|_2$. Integrating in $u$
proves \eqref{tr:separated}. For unbounded intervals one can first
truncate in frequency and pass to the limit in $L^2$.

\lead{Mass near the dividing ray.}
Choose the innermost width $r_0=t^{-2/3}$ so that the two errors
in \eqref{tr:separated} agree. At this scale
$t^{-1/2}r_0^{-1/2}=t^{-5/6}r_0^{-1}=r_0^{1/4}$.
On $|x/t-c|\le r$, $r\ge r_0=t^{-2/3}$, the $L^2$ norms of
$f,\Pi_cf,(1-\Pi_c)f$ are each bounded by $C\varepsilon r^{1/4}$.
For $r\ge1$ this follows from the global norm. For $r\le1$,
the set $|v_\s-c|\le2r$ has length $O(\sqrt r)$ uniformly in $c$.
Indeed $v_+'$ is bounded below on $[1,\infty)$, and
\[
 \frac{d}{du}v_+(\sqrt u)=\frac{u+6}{(u+4)^{3/2}}
\]
is bounded below on $[0,1]$. Use Plancherel and $\|b\|_\infty$
on this frequency set. On its complement apply
\eqref{tr:separated} with $c_0=c\pm2r$. All frequency restrictions
are unions of a bounded number of intervals by monotonicity on each
half-axis. Both terms in \eqref{tr:separated} are bounded by
$C\varepsilon r^{1/4}$ since $r\ge r_0$.

\lead{Summation.}
The part of the two inner products on $|x/t-c|\le r_0$
costs $C\varepsilon^2\sqrt{r_0}$. On each of the two intervals
$r\le|x/t-c|\le2r$, use \eqref{tr:separated} with $c_0=c$ for the
opposite velocity projection and the preceding local bound for $f$.
The sum over $r=2^k r_0$, $k\ge0$, costs at most
\[
 C\varepsilon^2\sum_r(t^{-1/2}r^{-1/4}+t^{-5/6}r^{-3/4})
 \lesssim\varepsilon^2t^{-1/3}.
\]
This proves \eqref{tr:finite}. On the half-line $\s x\le0$ the
velocity gap is at least two. For $|x/t|\le1$ on that side, take
$c_0=\s$ and $r=1$ in \eqref{tr:separated}. Farther out take
$c_0=0$ and sum over $r=2^k$, $k\ge0$. Thus $f$ has $L^2$ norm
$O(\varepsilon t^{-1/2})$ on this half-line. Cauchy--Schwarz on
the two half-lines proves the opposite-branch assertion.
\end{proof}

\subsubsection{Convergence of the Fourier densities}\label{tr:moduli}

\begin{lemma}\label{tr:modlemma}
Under the hypotheses of Theorem~\ref{th:scattering}, let
$\Delta_\s(t,\xi)=|a_\s(t,\xi)|^2-|\A_\s(\xi)|^2$. For $t\ge1$,
\begin{align}
 \int_\R\br{\xi}^2|\Delta_\s|\,d\xi
    &\lesssim\varepsilon^4 t^{-1/3},\label{tr:mod}\\
 \int_\R |\xi|\br{\xi}|\Delta_\s|\,d\xi
    &\lesssim\varepsilon^4 t^{-1/2+\nu}.\label{tr:mod1}
\end{align}
\end{lemma}

\begin{proof}
The power in \eqref{intro:uniform} on a fixed annulus does not
suffice. We refine the proof of Lemma~\ref{le:average} for the
moduli, using output $L^2$ estimates also for large inputs.
Set $p=|\xi|$. Below $p=t^{-1/3}$ the first case of
\eqref{intro:uniform} and the two supremum bounds give
$|\Delta_\s|\lesssim\varepsilon^4(1+|\log(tp^3)|)$. On either
half-axis, the substitution $z=t^{1/3}p$ gives, for $k=0,1$,
\[
 \int_0^{t^{-1/3}}p^k|\Delta_\s|\,dp
 \lesssim\varepsilon^4 t^{-(k+1)/3}\int_0^1 z^k(1+3|\log z|)\,dz .
\]

On either half-axis we claim that
\begin{align}
 \big\||a_\s(t)|-|\A_\s|\big\|_{L^2(P\le p\le2P)}
 &\lesssim\varepsilon^3\sqrt P\,(tP^3)^{-1/2+\nu},
 \label{tr:low}\\
 \big\||a_\s(t)|-|\A_\s|\big\|_{L^2(n\le p\le n+1)}
 &\lesssim\varepsilon^3 t^{-1/2+\nu}.\label{tr:unit}
\end{align}
Here $0<P\le1/2$, $tP^3\ge1$ in \eqref{tr:low} and $n\ge1$
in \eqref{tr:unit}. Constants are independent of $P,n$.

\lead{The remainder before taking moduli.}
We estimate the complex remainder $\mathcal R_\s$ in \eqref{di:ode}
before integrating in time. To control the derivative of the
radiation in the energy expansion we keep one power of $p$ on
the entire high-frequency region. We shall prove
\begin{align*}
 \|\mathcal R_\s(t)\|_{L^2(P\le p\le 2P)}
 &\lesssim\varepsilon^3t^{-1}\sqrt P\,(tP^3)^{-1/2+\nu},\\
 \|p\mathcal R_\s(t)\|_{L^2(p\ge1)}
 &\lesssim\varepsilon^3t^{-3/2+\nu}.
\end{align*}
The first bound uses the range of \eqref{tr:low}. For the second
it suffices to consider large $t$, since for bounded $t\ge1$
we can use \eqref{di:rem} and
$p/\mathfrak w(t,p)\le p^{-3/5}$ on $p\ge1$.

For $p\le1$ keep the stationary patches and the low nonstationary
shells from Section~\ref{sec:average}. Put $u=tP^3$. By
\eqref{avg:moved}, the central disk costs
$C\varepsilon^3\sqrt P\,P^3u^\nu u^{-3/2}$ in the remainder.
The frozen error costs $C\varepsilon^3\sqrt P\,P^3u^{-2}$.
The moving annuli $r\gtrsim u^{-1/2}$ cost
$C\varepsilon^3\sqrt P\,t^{-1}u^{-1+\nu}r^{-1}$ each by
\eqref{avg:trilin}, and the low nonstationary shells cost
$C\varepsilon^3\sqrt P\,t^{-1}u^{-2/3+\nu}$ in total.
Their sum is $O(\varepsilon^3\sqrt P\,t^{-1}u^{-1/2+\nu})$.
For bounded $u$ the full remainder already satisfies this estimate
by \eqref{di:rem}. Since
$\sqrt P(tP^3)^{-1/2+\nu}=t^{-1/2+\nu}P^{-1+3\nu}
\ge t^{-1/2+\nu}$, it remains to bound the other contributions
by $C\varepsilon^3t^{-3/2+\nu}$ in output $L^2$ with weight
$\br{\xi}$.

\lead{Nonstationary inputs of size at least a fixed constant.}
For low output estimate this part on all of $|\xi|\le1$.
For high output use the signed unit interval in \eqref{tr:unit}.
In both cases insert a smooth output cutoff on a slightly larger
interval of bounded length. In the partition of
Section~\ref{sec:nonstat}, extend the low saddle radius as a
multiple of $p$ through $p=1$ for the first estimate and the high
radius as a constant through $p=1$ for the second. In the second
case keep $p\ge3/4$ on the enlargement, so all input shells have
size $N\gtrsim1$. In the first, only the nonstationary shells
$N\gtrsim1$ remain to be treated. The saddle cutoffs vanish there
for $p$ near zero.

On a shell of size $N\gtrsim1$ use coordinates
$(\xi,\xi_1,\xi_2)$ with $\xi_3=\xi-\xi_1-\xi_2$. A partition into
smooth boxes of fixed small side uses $O(N^2)$ boxes since $\xi$
ranges over a bounded length and $|\xi_i|\lesssim N$. In each relevant box
choose a point of the nonstationary support. There, fix $k$ with
$|\xi_k|\sim N$ and a pair with a velocity gap bounded below by a
fixed constant. Both bounds persist throughout a slight enlargement
of the box by the uniform Lipschitz bound for velocities.

Including the cutoffs, the cubic symbol has multiplier Fourier
$L^1$ norm at most $CN^2$ per box, or $CN^2/t$ after one
tangential integration by parts. In fact the bounds of
Section~\ref{sec:nonstat} hold also for derivatives in the
output coordinate on these boxes. In the last term of the symbol
the factor $j(\xi_k)^{-1}$ saves $N^{-1}$ even after differentiation.
The velocities have bounded derivatives of every positive order. Every
saddle cutoff meeting the shell has radius bounded below.
The tangential derivative in the chosen pair preserves the
output and differentiates the phase to the signed velocity gap.
Hence the reciprocal used in the integration by parts has bounded
derivatives as well. These estimates control two derivatives of
each resulting multiplier in box coordinates, as required in
\eqref{avg:trilin}.

\lead{Summing the input projections.}
Remove the output exponential and apply \eqref{avg:trilin} with
one profile in $L^2$ and two inverse transforms in $L^\infty$.
After any integration by parts localize each input by a smooth
cutoff to an enlarged interval of fixed width, equal to one on
the projection of the box. Use translates $\chi_l$ of one cutoff
with centers $l$ on a fixed sufficiently fine lattice. Write
$P_l=\chi_l(D_x)$. For either branch,
\begin{align*}
 \sum_l\|P_l F_\tau\|_\infty&\lesssim\varepsilon t^{-1/3},&
 \|P_l F_\tau\|_\infty&\lesssim\varepsilon t^{-1/2}|l|^{-4}
                 \quad (|l|\gg1),\\
 \sum_l\|\chi_l\partial_\xi a_\tau\|_2&\lesssim\varepsilon t^{1/6},&
 \sum_l\|\chi_l a_\tau\|_2&\lesssim\varepsilon .
\end{align*}
For bounded $l$ use the uniform kernel $L^1$ bound and
\eqref{di:lin}. For large $l$ the kernel of the multiplier with
symbol $\chi_l(\xi)(l/\xi)^4$ also has bounded $L^1$ norm, by
the uniform $C^2$ bound after translation. Apply it to $\dx^4F_\tau$
and use \eqref{di:lin} again. This proves the first line. For
the second use bounded overlap and Cauchy--Schwarz in the form
$\sum_l\|\chi_l f\|_2\lesssim
(\sum_l\br l^{-2})^{1/2}\|\br{\xi} f\|_2$, followed by
\eqref{di:boot} and \eqref{di:sob}.

Fix an output interval and the index $k$. Once the centers of
the other two input projections are fixed, the sum constraint
leaves only $O(1)$ possible boxes, since the output interval has
bounded length. Thus we sum the two corresponding input norms
by the preceding estimates and take a supremum over the center
of the $k$th input. This avoids an $N^2$ factor in the box count.
For input size $N$ there are $O(N)$ output intervals and
$\br{\xi}\lesssim N$. Squaring and summing in these intervals
and taking the square root therefore costs at most $CN^{3/2}$.

To choose where to integrate by parts, balance $N^{-20}$ against
$t^{-1}N^{-1}$, ignoring the loss $t^\nu$. This gives $U=t^{1/19}$.
Including the summation cost and the multiplier bound, but suppressing
$C\varepsilon^3$, the three estimates in the weighted output norm are
\[
 \begin{array}{ll}
 N>U,\ \text{no integration by parts}
   &N^{7/2}N^{-20}t^{-2/3},\\
 N\le U,\ \text{derivative on }k
   &N^{7/2} t^{-1}N^{-1}t^\nu t^{-2/3},\\
 N\le U,\ \text{derivative elsewhere}
   &N^{7/2}t^{-1}t^{1/6}t^{-1/3}t^{-1/2}N^{-4}.
 \end{array}
\]
The first line uses \eqref{di:sob} on $k$ and the second uses
$Z_1/N$ from \eqref{ma:two-result}. In the third line place
the differentiated input in $L^2$, or either input other than
$k$ if the derivative hits the multiplier. The projection at $k$
stays in $|\xi_k|\sim N$, so the estimate by four derivatives
costs $C\varepsilon t^{-1/2}N^{-4}$ even for bounded $N\gtrsim1$
by choosing the fixed box width sufficiently small. The first
two dyadic sums cost
\[
 t^{-2/3}U^{-33/2}=t^{-3/2-2/57},\qquad
 t^{-5/3+\nu}U^{5/2}=t^{-3/2-2/57+\nu}.
\]
The third costs $O(t^{-5/3}\sum_{N\gtrsim1}N^{-1/2})=O(t^{-5/3})$.

For the quintic flux in \eqref{di:split} use the global bound
$\|\dx\mathcal P\|_{H^1}\lesssim\varepsilon^5t^{-5/3}$.
In each term put a pair containing a derivative in $L^\infty$
at cost $C\varepsilon^2/t$ by \eqref{di:lin}, two more factors
in $L^\infty$ at cost $C\varepsilon^2t^{-2/3}$, and one in $L^2$
by \eqref{di:sob}. The extra factors and smooth denominators
are bounded.

\lead{Stationary patches at high output.}
Here $p\ge1$ and the natural scale is one. Write
$\xi_i=c_i\xi+y_i$, where $(c_i)$ is a permutation of $(1,1,-1)$
or all $c_i=1/3$, and $y_1+y_2+y_3=0$. All input moduli are
comparable to $p$ and stay away from zero on the enlarged patches.
The symbol and its derivatives are bounded since every inverse
$j$ on an input saves $O(p^{-1})$. The Hessians at the four
triples are uniformly invertible by the computation leading to
\eqref{di:saddle}. Write $\psi(\xi,y)=\Phi(\xi,y)-\Phi(\xi,0)$,
where $y=(y_1,y_2)$ in these coordinates. On $y=rz$, $|z|\sim1$,
\[
 r^{-1}\nabla_y\psi(\xi,rz)=
 \int_0^1\nabla_y^2\psi(\xi,\theta rz)\,z\,d\theta .
\]
This uses stationarity at zero for every output. The right side
is bounded away from zero on a sufficiently small patch, and all
its derivatives in $\xi,z$ are bounded uniformly since they only
use derivatives of $\omega_\tau$ of order at least two.

On $n\le p\le n+1$, \eqref{di:band} and $|c_i|\ge1/3$ give
\[
 \left\|\prod_i a_\tau(t,c_i\xi+y_i)-\prod_i a_\tau(t,c_i\xi)
 \right\|_{L^2_\xi}\lesssim\varepsilon^3 r t^\nu n^{-21},
 \qquad |y|\lesssim r ,
\]
with the enlarged output cutoff understood. Indeed, as in
\eqref{avg:moved}, one difference costs
$|y_i|\int_0^1|a_\tau'(t,c_i\xi+\theta y_i)|\,d\theta$, with
$L^2$ norm at most $C\varepsilon rt^\nu/n$. The other two
profiles each cost $C\varepsilon n^{-10}$ by \eqref{di:boot}.
The smooth expansion of the frozen term in Lemma~\ref{le:annulus}
has error $O(\varepsilon^3t^{-2}n^{-30})$. With $r_0=t^{-1/2}$
the central disk costs $C\varepsilon^3r_0^3t^\nu n^{-21}$.

On a larger annulus integrate by parts once, then once more only
on the term where the derivative hit the multiplier. As in
Section~\ref{sec:average}, the two terms with one differentiated
profile have multiplier costs $C/(tr)$ and $C/(t^2r^3)$,
respectively. Use the linear coordinates up to translation
$(\xi-\xi_{\rm mid},y_1/r,y_2/r)$, with $\xi_{\rm mid}$ the
interval center, to bound the Fourier $L^1$ norms. Restore the full
phase before applying \eqref{avg:trilin}. The differentiated profile
costs $C\varepsilon t^\nu/n$ in $L^2$. Use fixed-width projections
away from zero containing the input ranges of the moving patches.
Each ordinary projected input costs
$C\varepsilon t^{-1/2}n^{-4}$ in physical supremum by the same
four-derivative estimate, since all input moduli are comparable
to $n$. As $tr^2\ge1$, the two terms together cost
$C\varepsilon^3t^{-2+\nu}r^{-1}n^{-9}$. On the remaining term
multiply $C/(t^2r^4)$ by the area $O(r^2)$ and the preceding
bound on the translated difference. This gives the same estimate
with $n^{-21}$ in place of $n^{-9}$. Summing over dyadic radii
from $r=t^{-1/2}$ gives $O(\varepsilon^3 t^{-3/2+\nu}n^{-9})$.
The squares are summable in $n$ even after multiplication of the
norm by $n+1$. This completes the two remainder estimates.

\lead{Time integration.}
Use the rotating variable $w=w_\s$ of Section~\ref{sec:time-profile}.
Integrating each oscillatory term from $t$ to infinity there
costs at most $C\varepsilon^3/(\mathfrak w(t,p)t\min(p^3,1))$
pointwise. If $1\le tp^3<27$, the absolute estimate up to
$27p^{-3}$ has this same bound with an enlarged constant.
This gives $C\varepsilon^3\sqrt P(tP^3)^{-1}$ on the low shell
in $L^2$. On $p\ge1$ the cost in $L^2$ with weight $p$ is
$C\varepsilon^3/t$ since $p/\mathfrak w(t,p)\le p^{-3/5}$.
Minkowski applied to the remainder at fixed frequencies now gives
\begin{align*}
 \|w(t)-w_\infty\|_{L^2(P\le p\le 2P)}
 &\lesssim\varepsilon^3\sqrt P\,(tP^3)^{-1/2+\nu},\\
 \|p(w(t)-w_\infty)\|_{L^2(p\ge1)}
 &\lesssim\varepsilon^3t^{-1/2+\nu}.
\end{align*}
Since $|w|=|a_\s|$ and $|w_\infty|=|\A_\s|$, these imply
\eqref{tr:low}--\eqref{tr:unit}.

\lead{Summation in the output.}
For $t\le8$ both claims follow directly from \eqref{di:target}
by Cauchy--Schwarz. For $t\ge8$ start doubling shells at
$P=t^{-1/3}$ and use $[1/2,1]$ for the last part if necessary.
On a low shell use $|a_\s|+|\A_\s|\lesssim\varepsilon$ and
Cauchy--Schwarz in \eqref{tr:low}. With weight $p^k$, $k=0,1$,
the cost is
\[
 C\varepsilon^4t^{-1/2+\nu}P^{k-1/2+3\nu}.
\]
For $k=0$ the sum is dominated by $P\sim t^{-1/3}$, giving
exactly $t^{-1/3}$. For $k=1$ the sum is dominated by $P\sim1$.
On the high intervals either weight times the sum of the moduli
costs $C\varepsilon n^{-8}$ by \eqref{di:boot} and
Theorem~\ref{th:scattering}. Summing \eqref{tr:unit} with this
factor proves \eqref{tr:mod}--\eqref{tr:mod1}.
\end{proof}

\phantomsection\label{tr:complex}
\lead{The derivative of the scattering error.}
The estimates in the proof of Lemma~\ref{tr:modlemma} also control
the full complex error. For $t\ge1$, with $0<P\le1/2$ and $tP^3\ge1$
in the first bound, we have
\begin{align*}
 \|E_\s(t)\|_{L^2(P\le p\le 2P)}
 &\lesssim\varepsilon^3\sqrt P\,(tP^3)^{-1/2+\nu},\\
 \|pE_\s(t)\|_{L^2(p\ge1)}
 &\lesssim\varepsilon^3t^{-1/2+\nu}.
\end{align*}
Indeed, in either of these two norms $X$ (including the weight
$p$ in the second), the phase tail $I_t$ in the proof of
\eqref{di:matching} gives
\[
 \|E_\s(t)\|_X
 \le \|w(t)-w_\infty\|_X
 +C\varepsilon^2\int_t^\infty
     \|w(u)-w_\infty\|_X\,\frac{du}{u}.
\]
One factor $\varepsilon$ comes from the difference of squared
moduli in $I_t$, the other from $w_\infty$. The preceding estimates
on $w-w_\infty$ therefore pass to $E_\s$, since $1/2-\nu$ is
bounded away from zero.

Below $p=t^{-1/3}$ the squared $L^2$ norm of $pE_\s$ is bounded by
\[
 C\varepsilon^6t^{-1}\int_0^1 z^2(1+3|\log z|)^2\,dz
\]
by \eqref{intro:uniform}, with $z=t^{1/3}p$. For $t\ge8$, use the doubling
intervals from $t^{-1/3}$ to one, with $[1/2,1]$ as above.
On each interval the $L^2$ norm of $pE_\s$ costs
$C\varepsilon^3t^{-1/2+\nu}P^{3\nu}$. For $\varepsilon>0$,
$\sum_P P^{6\nu}\lesssim\min(\log(2t),1/\nu)$, by counting the
intervals or summing geometrically. Squaring and summing thus gives
\[
 \|\dx(F_\s-B_\s)\|_2=\|pE_\s\|_2
 \lesssim\varepsilon^3 t^{-1/2+\nu}
      \big(1+\min(\log(2t),1/\nu)\big)^{1/2}
 \lesssim\varepsilon^2t^{-1/2+\nu},
\]
since $\nu=C\varepsilon^2$. For $1\le t\le8$ use \eqref{di:target}
directly. For $\varepsilon=0$ the error vanishes identically.
\subsection{Rates for the phase, the displacement and the field}\label{rate:rates}

\begin{proposition}\label{rate:uniform}
Under the hypotheses of Theorem~\ref{th:core}, uniformly in $x$ for $t\ge1$,
\begin{align}
 |\Psi(t,x)-\Gamma(x/t)|+|Q(t,x)+4a^2\B(x/t)|
    &\lesssim_a \varepsilon^2t^{-1/3},\label{rate:uniformq}\\
 |\phi(t,x)-\Gamma(x/t)|+
 \left|D(t,x)/(2a)-x+2st+\B(x/t)\right|
    &\lesssim_a \varepsilon t^{-1/3}.\label{rate:uniformfield}
\end{align}
Both time exponents are sharp if at least one signed mass is nonzero.
On the velocity line one also has
\begin{align}
 \|\phi(t,tc)-\Gamma(c)\|_{L^2(dc)}
    &\lesssim_a \varepsilon t^{-1/2}+\varepsilon^4 t^{-1/2+\nu},\label{rate:L2phase}\\
 \|u(t,tc)-q_{\beta_0}(tc-2st-b_\infty)-H_{\rm sh}(c)\|_{L^2(dc)}
    &\lesssim_a (\varepsilon+\varepsilon^2\sqrt{|b_\infty|})t^{-1/2}
                    +\varepsilon^4t^{-1/2+\nu}.\label{rate:L2field}
\end{align}
\end{proposition}

\begin{proof}[Proof of the uniform upper bounds]
Use $F_\s$ in place of $B_\s$ in \eqref{phys:linear}--\eqref{phys:replace} and \eqref{phys:w}. All linear scattering errors then disappear. The
nonlinear errors in $L^2_x$ are $O_a(\varepsilon^2t^{-1/3})$. Hence the
errors in $hk$ and $Q_x$ are $O_a(\varepsilon^3t^{-1/3})$ in $L^1_x$.
Apply Lemma~\ref{tr:transportlemma} to the symbols in
\eqref{phys:symbols}. The current squared moduli can be
replaced by the limiting ones at cost $O_a(\varepsilon^4t^{-1/3})$
by \eqref{tr:mod}. This proves \eqref{rate:uniformq}.
Add back $h/2$ and $G/(4a^2)$ and use \eqref{di:lin} and the bounds on
$w_\ell$ to get \eqref{rate:uniformfield}.
\end{proof}

\phantomsection\label{rate:field}
\lead{Uniform field estimate.}
For sufficiently large $t$ the field formula of Theorem~\ref{th:physical}
holds with error $O_a(\varepsilon t^{-1/3})$ in $L^\infty$. In
\eqref{eq:coreformula} the terms $d_\ell=w_\ell-iP/2$ cost
$O_a(\varepsilon t^{-1/2})$. Replace $\phi$ by $\Gamma(x/t)$ and
$D/(2a)$ by $x-2st-\B(x/t)$ using \eqref{rate:uniformfield}.
For $|x|\le 2t$ the last argument equals $y_c$. Outside this
interval $|y_c|\gtrsim_a t$ for large $t$, and
$\|\B-b_\infty\|_\infty\lesssim_a\varepsilon^2$ by \eqref{phys:shift}.
The last replacement in $q_\beta$ therefore costs
$O_a(\varepsilon^2 e^{-c_a t})$.

\lead{Energy estimate.}
Denote by $\mathcal E(t)$ the sum of the $L^2_x$ norms of the
remainders in \eqref{phys:ux} and \eqref{phys:density}, with the
original waves $B_\s$. For all sufficiently large $t$,
\begin{equation}\label{rate:energy}
 \mathcal E(t)\lesssim_a\varepsilon t^{-1+\nu}
 +\varepsilon^2t^{-1/2}\big(t^\nu+\sqrt{\log(2t)}\big).
\end{equation}
This estimate uses only the differentiated linear scattering error,
together with \eqref{rate:L2phase} to change the phase on the
radiation terms. We give its proof in Section~\ref{rate:energyproof}
after establishing \eqref{rate:L2phase}.

\subsubsection{The first correction at each of the two sound rays}

At each sound ray the primitive of the squared front must be
compared with the square-root edge already included in $\Gamma$.
Passing from $\Psi$ to $\phi$ then restores the local term $h/2$.
Use $L=L_0=(3t/4)^{1/3}$, $x_\s(y)=\s(2t-Ly)$, $q=Q_{m_\s}$,
$n=\pi^{-1}\log\cosh m_\s$, and put
\[
 \mathcal P_\s^0(y)=\frac12\int_y^\infty q^2-n\sqrt{(-y)_+},\qquad
 \mathcal P_\s^1(y)=\mathcal P_\s^0(y)+\frac{\s}{2}q(y).
\]
These real functions give the first corrections to the shelf.
For $|y|\le Y$ set $x=x_\s(y)$, $c=x/t$, and write
\[
 r_t=t^{-1/6+\nu},\qquad
 \mathfrak e_\s(t)=\varepsilon |m_\s|r_t+\varepsilon^2r_t^2,\qquad
 \kappa_\s=\frac{\s}{2(1-\s s)} .
\]
Uniformly on this interval as $t\to\infty$ we have
\begin{align}
 L(\Psi-\Gamma(c))&=\mathcal P_\s^0(y)+O_{a,Y}(\mathfrak e_\s(t)),\nonumber\\
 L\big[Q/(4a^2)+\B(c)\big]
     &=\kappa_\s\mathcal P_\s^0(y)+O_{a,Y}(\mathfrak e_\s(t)),\label{rate:front0}\\
 L(\phi-\Gamma(c))&=\mathcal P_\s^1(y)+O_{a,Y}(\varepsilon r_t),\nonumber\\
 L\big[D/(2a)-x+2st+\B(c)\big]
     &=\kappa_\s\mathcal P_\s^1(y)+O_{a,Y}(\varepsilon r_t).\label{rate:front1}
\end{align}
In \eqref{rate:front0} the errors are $O_{a,Y}(\varepsilon^2t^{-1/6+\nu})$
for every mass. When $m_\s=0$ both leading coefficients vanish
and these two errors improve to $O_{a,Y}(\varepsilon^2t^{-1/3+2\nu})$,
even if $m_{-\s}\ne0$.

\begin{proof}[Proof of the expansions and sharpness]
\lead{The velocity integrals.}
For $y\ge0$ we have $\Gamma(c)=\gamma$ and $\B(c)=b_\infty$
for large $t$. For $y<0$ let $p>0$ solve $v_+(p)=2-Ly/t$.
Since $v_+(p)=2+3p^2/4+O(p^4)$ and $L^3=3t/4$,
$Lp=\sqrt{-y}(1+O_Y(L^{-2}))$. The interval $|\xi|\le p$
is added on the right and removed on the left. Thus
\[
 \Gamma(c)-\gamma=\int_0^p\frac{|\A_\s(\xi)|^2}{j(\xi)}\,d\xi,
 \qquad
 \B(c)-b_\infty=-\frac{\s}{2}\int_0^p
        \frac{|\A_\s(\xi)|^2}{j(\xi)(j(\xi)-\s s)}\,d\xi .
\]
We need a density estimate uniform in the data. We use \eqref{rad:root},
whose proof below uses only the spatial system and the qualitative
scattering limits of Section~\ref{sec:physical}, independently of
the rates here. Since $\sqrt n\lesssim |m_\s|$, factoring the
difference of squares gives
\[
 \big||\A_\s(\xi)|^2-n\big|
 \lesssim\varepsilon |m_\s|\sqrt{|\xi|}+\varepsilon^2|\xi|,
 \qquad 0<|\xi|\le1 .
\]
The even weights differ from their values at zero by $O_a(\xi^2)$.
After multiplication by $L$, the total error is bounded by
$C_{a,Y}(\varepsilon|m_\s|L^{-1/2}+\varepsilon^2L^{-1}+nL^{-2})$,
which is $O_{a,Y}(\mathfrak e_\s(t))$. For either sign of $y$,
\[
 L\big(\Gamma(c)-\gamma,\B(c)-b_\infty\big)
 =(1,-\kappa_\s)n\sqrt{(-y)_+}+O_{a,Y}(\mathfrak e_\s(t)).
\]

\lead{The spatial integrals.}
Let $I$ be the unoriented interval from zero to $x$.
The \hyperref[harm:local]{central and inward estimates}
applied to $k,\s h$ give, on $-Y\le u\le 2t/L$,
\[
 Lg_\s(t,x_\s(u))=q(u)+O_{L^2_u}(\varepsilon r_t),\qquad
 Lg_{-\s}(t,x_\s(u))=O_{L^2_u}(\varepsilon r_t).
\]
Indeed $2g_{\pm\s}=k\pm\s h$. Use the supremum estimate on
the bounded negative part and the inward $L^2$ estimate elsewhere.
The same error bounds hold in supremum on $[-Y,Y]$.
Lemma~\ref{lem:front-family} gives $\|q\|_{H^1(-Y,\infty)}\lesssim_Y |m_\s|$.
Indeed on $u\ge0$, \eqref{c:lip} with the zero solution gives
$|q(u)|\lesssim |m_\s|\Ai(u)$. Thus $q''$ is integrable and $q'$
has limit zero since $q\to0$. Integrating the equation gives
$q'(u)=-\int_u^\infty (v q(v)+2q(v)^3)\,dv$, with the required
$L^2$ bound.
Expanding the squares gives a mixed term of size at most
$C_Y\varepsilon |m_\s|r_t$ by Cauchy--Schwarz and a quadratic
error of size $C_Y\varepsilon^2r_t^2$. Since $x_\s'(u)=-\s L$,
$hk=g_+^2-g_-^2$ and the Airy tail above $2t/L$ is exponentially
small, we obtain
\begin{align*}
 L\int_0^x g_\s^2&=\s\int_y^\infty q^2+O_Y(\mathfrak e_\s(t)),
 & L\int_I g_{-\s}^2&\lesssim_Y\varepsilon^2r_t^2,\\
 L\int_0^x hk&=\int_y^\infty q^2+O_Y(\mathfrak e_\s(t)).
\end{align*}

\lead{The Riccati terms on the interval.}
Write $F=k+sh$ and $F_0(x')=(1+\s s)q((2t-\s x')/L)/L$ on $I$.
By \eqref{eq:fixedbranch} and \eqref{eq:hkfields},
\[
 (\dx+2\ell a)w_\ell=\tfrac12 F_x+H_\ell,\qquad
 H_\ell=\tfrac14(h^2+k^2)+\tfrac s2hk-w_\ell^2 .
\]
To avoid differentiating the error $F-F_0$, set
$e=w_\ell-(F-F_0)/2$. Then
\[
 (\dx+2\ell a)e=\tfrac12 F_{0,x}-\ell a(F-F_0)+H_\ell .
\]
Integrate from the left endpoint for $\ell=1$ and the right
endpoint for $\ell=-1$. The boundary value is $O_{a,Y}(\varepsilon/L)$
by \eqref{di:lin}, the supremum bound on $w_\ell$ and the bound
on $q$. The boundary term decays exponentially with distance from
that endpoint, so its $L^2(I)$ norm has the same bound. Young's
inequality for the one-sided kernel gives
\begin{align*}
 \|w_\ell\|_{L^2(I)}
 &\lesssim_{a,Y}\varepsilon/L+\|\dx F_0\|_{L^2(I)}
             +\|F-F_0\|_{L^2(I)}+\|H_\ell\|_{L^2(I)}\\
 &\lesssim_{a,Y}\varepsilon/L+|m_\s|L^{-3/2}
           +\varepsilon L^{-1/2}r_t+\varepsilon^2/L .
\end{align*}
The last term uses the global $L^\infty$ and $L^2$ bounds on
$h,k,w_\ell$. As $L^{-1}\lesssim r_t^2$, we conclude that
$L\int_I w_\ell^2\lesssim_{a,Y}\varepsilon^2r_t^2$.

\lead{Combining the two integrals.}
Proposition~\ref{phys:cone} controls the values of $L(\Psi-\gamma)$
and $L(Q+4a^2b_\infty)$ at zero by $O_a(\varepsilon^2 Lt^{-2+2\nu})$.
Integrating \eqref{primitive} and \eqref{phys:qx} from zero to $x$
therefore gives
\[
 L\big(\Psi-\gamma,Q/(4a^2)+b_\infty\big)
 =\tfrac12(1,\kappa_\s)\int_y^\infty q^2
       +O_{a,Y}(\mathfrak e_\s(t)),
\]
where $\s(1+\s s)/(4a^2)=\kappa_\s/2$. Combining with the velocity
integrals proves \eqref{rate:front0}. Finally, $Lh=\s q+O_Y(\varepsilon r_t)$
and $LG=(1+\s s)q+O_{a,Y}(\varepsilon r_t)$ since
$G=k+sh-w_+-w_-$ and $Lw_\ell=O_a(\varepsilon t^{-1/6})$.
Adding $Lh/2$ and $LG/(4a^2)$ in the two coordinates proves
\eqref{rate:front1}.

At $y=0$, $\mathcal P_\s^0(0)>0$ when $m_\s\ne0$.
Also $\mathcal P_\s^1(0)=\s m_\s\Ai(0)/2+O(m_\s^2)$ by Lemma~\ref{lem:front-family}.
Both are nonzero for small fixed nonzero mass. This proves
sharpness in \eqref{rate:uniformq} and \eqref{rate:uniformfield}. If both masses vanish a faster uniform estimate
is given in Corollary~\ref{rate:zero} below.
\end{proof}

\lead{The field at a front.} Compare the two terms in \cite[Theorem~1.1]{WFfront}.
Take $x=x_\s(y)$ with $|y|\le Y$ and $t$ large enough, depending
also on $z_0$. Then $|y_c|\gtrsim_a t$.
Since $D/(2a)-y_c=O_a(\varepsilon)$ by \eqref{rate:uniformfield}
and \eqref{phys:shift}, replacing $q_\beta(D/(2a))$ by
$q_\beta(y_c)$ costs $O_a(\varepsilon e^{-c_at})$.
Use $P,w_\ell=O_a(\varepsilon t^{-1/2})$ and apply \eqref{c:phase}
in the formula for the field to obtain
\[
 u(t,x_\s(y))=e^{i\gamma}\left[q_\beta(y_c)+\frac{i c_\s}{2L}
 \left(\s q(y)+\int_y^\infty q(r)^2\,dr\right)\right]
 +O_{a,Y}(\varepsilon t^{-1/2+\nu}).
\]
Here $q_\beta(y_c)-c_\s=O_a(e^{-c_at})$ in the correction and
the Taylor error in the phase is $O_Y(\varepsilon^2L^{-2})$.
Keeping the soliton in the first term makes the estimate exact
for zero radiation. The improved local error uses the
\hyperref[harm:local]{central and inward estimates} through
Proposition~\ref{prop:front-phase}.

\subsubsection{A stronger estimate on the velocity line}

\begin{proof}[Proof of \eqref{rate:L2phase} and \eqref{rate:L2field}]
We compare primitives in $L^2(dc)$ before replacing the limiting
squared moduli. The primitive of a finite measure can lie in $L^2(dc)$ only if
the total mass vanishes. We keep track of this cancellation when
separating the two branches.

\lead{Finite-time comparison in $L^2(dc)$.}
For $f,b$ of Lemma~\ref{tr:transportlemma} the difference of the
two cumulative integrals in \eqref{tr:finite} has $L^2(dc)$ norm
$O(\varepsilon^2t^{-1/2})$. To see this, let $\mathfrak d_t(\eta)$ denote the
difference of the characteristic functions of the two measures.
The norm in question equals $(2\pi)^{-1/2}\|\mathfrak d_t(\eta)/\eta\|_2$
by Plancherel. Indeed the measures have equal mass and finite
first moments, so the primitive vanishes at both ends and belongs
to $L^1\cap L^\infty$. The moment on the physical side follows
by differentiating $e^{-it\omega_\s}b$ once, using \eqref{di:sob} and \eqref{di:boot}.
With $h_*=\eta/(2t)$,
\[
 \mathfrak d_t(\eta)=\int b(\xi-h_*)\overline{b(\xi+h_*)}
                 e^{i\eta \overline v_{h_*}(\xi)}\,d\xi
       -\int |b(\xi)|^2e^{i\eta v_\s(\xi)}\,d\xi ,
\]
where $\overline v_h(\xi)=\tfrac12\int_{-1}^1v_\s(\xi+rh)\,dr$ in this
calculation. In particular $\overline v_0=v_\s$.

For $|h|\le1/2$, $|\overline v_h''|$ is bounded below on $|\xi|\le1$
because $v_\s''=48\s/(\xi^2+4)^{5/2}$ has constant sign. On $|\xi|\ge1$, $|\overline v_h'|$ is bounded
below. Both amplitudes above have supremum and $L^1$ norm
$O(\varepsilon^2)$, and first derivative in $L^1$ and $L^2$ of size
$O(\varepsilon^2 t^{1/6})$. Thus for $1\le|\eta|\le t$ each integral
is bounded by
\[
 C\varepsilon^2\big(|\eta|^{-1/2}+t^{1/6}|\eta|^{-3/4}\big).
\]
Use \eqref{di:vdc} on the central interval and \eqref{di:nonst}
on each tail, where the latter costs
$O(\varepsilon^2 t^{1/6}|\eta|^{-1})$. Write $T=t^{2/3}$. On $T\le|\eta|\le t$
the second summand is no larger than the first. Dividing by
$|\eta|$ costs $O(\varepsilon^2/T)$ in $L^2$ on this range. Beyond $t$
the trivial bound costs $O(\varepsilon^2t^{-1/2})$ in that norm.

On $|\eta|\le T$ the replacement of the shifted product by $|b|^2$
costs $C\varepsilon^2|\eta|t^{-5/6}$ by the derivative in $L^2$.
After division the cost is $C\varepsilon^2 t^{-5/6}\sqrt T$ in $L^2$.
For the phase difference write
$E=\eta(\overline v_{h_*}-v_\s)$. Taylor expansion with the symmetric
average gives $\|E\|_\infty+\|E'\|_\infty\lesssim|\eta|^3/t^2$.
Apply the previous oscillatory bound with phase $\eta v_\s$
and amplitude $(e^{iE}-1)|b|^2$. Its bounds acquire precisely
this last factor. After division the resulting $L^2$ cost for
$1\le|\eta|\le T$ is at most
\[
 C\varepsilon^2 t^{-2}\big(T^2+t^{1/6}T^{7/4}\big)
 \lesssim\varepsilon^2t^{-2/3}.
\]
Below one use absolute integration. This proves the finite-time
claim, also for mixed symbols by polarization.

\lead{Removing the mixed branches.}
Here one can exploit the exact form of $hk$. Put
$\mathfrak p(h)=h-2\arctan(h/2)$, so
$hk=hv-\dx \mathfrak p(h)$ since $\mathfrak p'(h)=h^2/(4+h^2)$.
The local primitive costs $O(\varepsilon^3t^{-1/2})$ in $L^2(dc)$.
For $hv$ the opposite-branch density is
$(J^{-1}F_+)F_--(J^{-1}F_-)F_+$. Its integral up to $x$
is, with $K$ the real even convolution kernel of $J^{-1}$,
\[
 \int K(z)\int
 [\mathbf{1}_{y\le x}-\mathbf{1}_{y-z\le x}] F_+(y-z)F_-(y)\,dy\,dz .
\]
Indeed change variables and reflect $z$ in the second integral.
The kernel has finite first absolute moment, for instance by the
representation
$J^{-1}=\pi^{-1/2}\int_0^\infty u^{-1/2}e^{-u}e^{u\dx^2/4}\,du$.
For fixed $z$ the inner integral is a signed interval average
times $|z|$. Young's inequality gives the $L^2_x$ bound
$\||z|K\|_1\|F_+\|_\infty\|F_-\|_2=O(\varepsilon^2t^{-1/3})$.
Passing to $L^2(dc)$ gains $t^{-1/2}$. The diagonal terms now
use the finite-time comparison with symbols $1$ and $1/j$.

\lead{Cancellation of the total masses.}
For each sign define the signed measure
$\mu_{\s,t}=(v_\s)_\#(\Delta_\s\,d\xi/j)$ on the velocity line,
where $\#$ denotes pushforward. Write $\mathfrak m_\s=\int_\R\Delta_\s\,d\xi/j$.
After the preceding comparisons for $2(\Psi-\Gamma)$,
the remaining measure $\mu_{+,t}-\mu_{-,t}$ has zero total mass by
$\int hv=\int hk$, \eqref{eq:anglefrommass} and \eqref{phys:intercepts}. Thus $\mathfrak m_+=\mathfrak m_-$. To bound the sum,
complete the square using $P=(h_x+hk)/2$.
\[
 M_++M_-=\tfrac12\int(k^2+h^2+P^2)
 =\sum_\s\int|a_\s|^2+
     \tfrac18\int h^2\left(v^2-\frac{h_x^2}{4+h^2}\right).
\]
Here $v=k+hh_x/(4+h^2)$ and
$\sum_\s\int |a_\s|^2=\tfrac12\int(v^2+h^2+h_x^2/4)$.
The last term costs $O(\varepsilon^4t^{-2/3})$. Sending $t$ to infinity
uses \eqref{di:target}, giving $M_++M_-=\sum_\s\int|\A_\s|^2$.
Since $|1-1/j|\lesssim|\xi|\br{\xi}$, \eqref{tr:mod1} bounds
$|\mathfrak m_\s-\int\Delta_\s|$ by $C\varepsilon^4t^{-1/2+\nu}$.
Combining this with $\mathfrak m_+=\mathfrak m_-$ and the estimate for the sum gives
\begin{equation}\label{rate:signed}
 |\mathfrak m_\s|+\left|\int_\R\Delta_\s\,d\xi\right|
       \lesssim\varepsilon^4t^{-1/2+\nu}.
\end{equation}

Subtract the point mass $\mathfrak m_\s\delta_{2\s}$ from $\mu_{\s,t}$. Its new primitive
has norm bounded by
\[
 \int |v_\s(\xi)-2\s|^{1/2}\,|\Delta_\s(\xi)|/j\,d\xi
 \lesssim \varepsilon^4t^{-1/2+\nu}
\]
by Minkowski and \eqref{tr:mod1}. The square root is the $L^2$
norm of the difference of two step functions. The two removed
atoms, with their branch signs restored, give a step supported
on $[-2,2]$ of the same order. This proves the result for $\Psi$.
Adding $h/2$ costs $O(\varepsilon t^{-1/2})$, giving \eqref{rate:L2phase}.

\lead{Comparing the fields.}
The errors from $w_\ell,P$ in the exact gluing formula cost
$O_a(\varepsilon t^{-1/2})$ in $L^2(dc)$. By $Q(t,-\infty)=-4a^2b_-$, $\|Q_x\|_1\lesssim_a\varepsilon^2$ and
\eqref{phys:intercepts}, $\sup_x|Q+4a^2 b_\infty|\lesssim_a\varepsilon^2$
and $\|G\|_\infty\lesssim_a\varepsilon$. Hence
$|D/(2a)-y_c|\lesssim_a\varepsilon$ globally. The mean value theorem and
the exponential decay of $q_\beta'$ give an additional
$O_a(\varepsilon t^{-1/2})$ for replacing the argument of $q_\beta$.
Use \eqref{rate:L2phase} to replace the phase. Now set
$\ell_*=\sg y_c$ almost everywhere. In the expression
$e^{i\Gamma(c)}q_\beta(y_c)-q_{\beta_0}(y_c)$ replacing both
waves by their respective end values costs
$C_a\varepsilon^2(1+|y_c|)e^{-c_a|y_c|}$ pointwise. Indeed
$|\Gamma|+|\beta-\beta_0|\lesssim\varepsilon^2$, and the derivative
in the angle of the decaying tail satisfies the same exponential
bound with one linear factor. The change from $\ell_*$ to
$\sg(c-2s)$ affects an interval of length $|b_\infty|/t$,
with pointwise cost $C\varepsilon^2$ by \eqref{eq:fixedends}. This proves
\eqref{rate:L2field}.
\end{proof}

\subsubsection{The derivative and the squared modulus}\label{rate:energyproof}

\begin{proof}[Proof of \eqref{rate:energy}]
We separate the localized error in the core, the differentiated
scattering error and the cost of replacing the phase. We use the
original waves $B_\s$ throughout.

\lead{Replacing the weights near the core.}
Take $d=1+|s|$. The proof of Proposition~\ref{phys:cone}
bounds $D/(2a)-y_c$, $\phi-\gamma$ and $d_\ell=w_\ell-iP/2$ in
$H^1(I_d(t))$ by $C_a\varepsilon t^{-1+\nu}$. Globally the first
two differences and their first derivatives are $O_a(\varepsilon)$
in supremum by \eqref{rate:uniformfield},
\eqref{phys:phase}--\eqref{phys:shift} and the spatial equations.
On the complement of $I_d(t)$ we have $|y_c|\gtrsim_a t$ for
large $t$, so the difference $L_\ell(D/(2a))-L_\ell(y_c)$ and its
derivative are $O_a(\varepsilon e^{-c_a|y_c|})$. Inside the cone use
the bounded first two derivatives of $L_\ell$. This bounds the
$H^1$ remainder in \eqref{phys:glue} by $C_a\varepsilon t^{-1+\nu}$.
The same split gives this bound in $L^2$ for
$L_\ell'(y_c)(U_\ell-e^{i\gamma}c_\ell)$ and
$L_\ell(y_c)(q_\beta(y_c)-c_\ell)d_\ell$.

\lead{Linear and quadratic errors.}
In the linear parts of $P$ and $W$ every scattering error carries
one spatial derivative. Since $\br p/j(p)\le2$, the
\hyperref[tr:complex]{weighted complex estimate} in
Section~\ref{tr:moduli} gives
\[
 \|\dx(h-h_L)\|_{H^1}+\|\dx(v-k_L)\|_2
 \lesssim\sum_\s\|pE_\s(t)\|_2
 \lesssim\varepsilon^2 t^{-1/2+\nu}.
\]
In particular the $t^{-1/6}$ error of the undifferentiated waves
does not enter. Put
\[
 \mathcal N(t)=\varepsilon^2t^{-1/2}
                  \big(t^\nu+\sqrt{\log(2t)}\big).
\]
Recall $v-k=hh_x/(4+h^2)$. By \eqref{di:lin},
$\|\dx(v-k)\|_2\lesssim\varepsilon^2t^{-1/2}$, placing a differentiated
factor in $L^\infty$ and another factor in $L^2$ in every term.
By \eqref{di:lp} and $\|k\|_4\le\|v\|_4+\|h\|_4\|h_x\|_\infty/4$,
\[
 \|h^2\|_2+\|k^2\|_2+\|hk\|_2
 \lesssim \varepsilon^2t^{-1/2}\sqrt{\log(2t)},\qquad
 \|\dx(hk)\|_2\lesssim\varepsilon^2t^{-1/2}.
\]
The squares of $P,w_\ell$ cost $O_a(\varepsilon^2 t^{-1/2})$
in $L^2$ by their supremum bounds. Hence \eqref{eq:hkfields} gives
$\|P-P_L\|_{H^1}+\|W-W_L\|_2\lesssim_a\mathcal N(t)$. Now
\[
 w_\ell-w_{\ell,L}
   =T_\ell[W-W_L+s(P-P_L)-P^2/4-w_\ell^2].
\]
Since $T_\ell:L^2\to H^1$ is bounded, we also have
$\|d_\ell-b_{\ell,L}\|_{H^1}\lesssim_a\mathcal N(t)$.

\lead{Changing the phase before linearizing the radiation.}
In $\dx U_\ell=e^{i\phi}(\dx d_\ell+iPc_\ell+iP d_\ell)$
the last product costs $O_a(\varepsilon^2t^{-1/2})$ in $L^2$.
The other terms still involve the actual radiation fields. They
satisfy
\[
 \|\dx d_\ell+iPc_\ell\|_\infty\lesssim_a\varepsilon t^{-1/2}.
\]
Indeed $2P_x=h_{xx}+h_xk+hk_x$ and
$w_{\ell,x}=W+sP-P^2/4-2\ell a w_\ell-w_\ell^2$, so this follows
from \eqref{di:lin} and \eqref{eq:hkfields}. Passing from $dc$ to
$dx$ in \eqref{rate:L2phase} costs $\sqrt t$. We conclude that
\begin{align*}
 \big\|(e^{i\phi}-e^{i\Gamma(x/t)})(\dx d_\ell+iPc_\ell)\big\|_2
 &\le \|\phi-\Gamma(x/t)\|_2\|\dx d_\ell+iPc_\ell\|_\infty\\
 &\lesssim_a(\varepsilon+\varepsilon^4 t^\nu)\varepsilon t^{-1/2}
 \lesssim_a\mathcal N(t).
\end{align*}
We can now replace $d_\ell,P$ by $b_{\ell,L},P_L$ in $H^1$.
This proves the claim for \eqref{phys:ux} without differentiating
$\Gamma$ or requiring a dispersive estimate on $B_\s$.

For \eqref{phys:density}, first factor out $e^{i\phi}$ as in the
display following \eqref{phys:glue}. This phase cancels in the
squared modulus, and the quadratic term satisfies
\[
 \left\|\,\left|\sum_\ell L_\ell(y_c)d_\ell\right|^2\,\right\|_2
 \le C\sum_\ell\|d_\ell\|_\infty\|d_\ell\|_2
 \lesssim_a\varepsilon^2 t^{-1/2}.
\]
In the linear terms replace
$q_\beta(y_c)$ by $c_\ell$ on the factor $L_\ell(y_c)d_\ell$ using
the first step, then $d_\ell$ by $b_{\ell,L}$ using the second.
This completes the proof.
\end{proof}
\subsection{The radiation densities from the initial data}\label{rad:initial}

The initial factors determine both densities $|\A_\s|^2$ without
evolving the solution. We first recover them as measures from the
real conservation laws in Lemma~\ref{lem:branchflux}. This gives
the past-to-future displacement by time reversal. We then derive
a pointwise formula using a linear system in $x$.

\subsubsection{Conserved quantities and moments}
Assume the hypotheses of Theorem~\ref{th:core}. The symbol
$\rho=\s/j(\xi)$ of \eqref{phys:symbols} records both the branch
and the absolute frequency. In this variable
\[
 \omega_\s'(\xi)=4/\rho-2\rho,\qquad
 \frac{1}{j(\xi)(j(\xi)-\s s)}=\frac{\rho^2}{1-s\rho}.
\]
Thus a single measure on a compact interval determines
$\Gamma-\phi_-$ and $\B-b_-$ for fixed $s$. Define $\mu$ on $[-1,1]$ by
\[
 \int f(\rho)\,d\mu(\rho)
   =\sum_{\s=\pm1}\int_\R f\big(\s/j(\xi)\big)|\A_\s(\xi)|^2\,d\xi .
\]
It has no atoms, since every level set of $\s/j$ is finite.
In particular $\{0,1,-1\}$ has zero mass. We use $\lambda$ here
for the parameter in \eqref{pair}. For $|\lambda|\le1/2$ put
$l=\sqrt{1-\lambda^2}$ and let $r=l+w^{(\lambda)}$ be the solution
with positive background given by \eqref{eq:fixedbranch} with
$(s,a)$ replaced by $(\lambda,l)$. Define
\[
 M(\lambda)=\int_\R \big((w^{(\lambda)})^2+P^2/4\big)\,dx .
\]
The contraction and the time equation hold uniformly on this
interval since $l\ge\sqrt3/2$ and \eqref{di:sob} gives uniform
smallness of $W,P$ in $H^1,H^2$, respectively.
We also use the original positive branch $w^{(s)}=w_+$ at the
core parameter, allowing dependence on $a$. By \eqref{flux},
$M(\lambda)$ is conserved at each such parameter. It can therefore
be computed at time zero.

\begin{proposition}\label{rad:moments}
For $\ell=\pm1$ and $\lambda\in[-1/2,1/2]\cup\{s\}$,
\begin{equation}\label{rad:transforms}
 M_\ell=\frac12\int(1+\ell\rho)\,d\mu,\qquad
 M(\lambda)=\frac12\int\frac{1-\rho^2}{1-\lambda\rho}\,d\mu .
\end{equation}
The two masses $M_\pm$ and the values of $M(\lambda)$ near zero
determine $\mu$ and both $|\A_\s|^2$ off zero.
\end{proposition}

\begin{proof}
The proof of \eqref{phys:w} with $(s,a)$ replaced by $(\lambda,l)$
approximates $w^{(\lambda)}$ by
$(\dx+2l)^{-1}(W_L+\lambda P_L)$ in $L^2$ with error $o(1)$.
The symbols on $B_\s$ for $w^{(\lambda)}$ and $P$ are therefore
$i\xi(1+\lambda\rho)/(2(i\xi+2l))$ and $i\xi\rho/2$, respectively,
where $\rho=\s/j(\xi)$. The error in the integrated squares
is $o(1)$ by Cauchy--Schwarz. Products of opposite branches tend
to zero in $L^1$ by Lemma~\ref{lem:measure}. Plancherel gives the
coefficient of $|\A_\s|^2$ in $M(\lambda)$ as
\[
 \frac{\xi^2(1+\lambda\rho)^2}{4(\xi^2+4l^2)}
       +\frac{\xi^2\rho^2}{16}
 =\frac{1-\rho^2}{4}
       \left(\frac{1+\lambda\rho}{1-\lambda\rho}+1\right).
\]
For $M_\ell$ the coefficient is
$(1+\ell\rho)^2/4+(1-\rho^2)/4$ by \eqref{phys:symbols}.
Taking the limit gives \eqref{rad:transforms}.

Let $\mu_k=\int\rho^k\,d\mu$. Expanding the denominator in a
uniformly convergent geometric series for $|\lambda|\le1/2$ gives
\[
 \mu_0=M_++M_-,\qquad \mu_1=M_+-M_-,\qquad
 \mu_{k+2}=\mu_k-\frac{2}{k!}M^{(k)}(0)\quad(k\ge0).
\]
All derivatives here are taken in the exact identity
\eqref{rad:transforms}. The moments determine $\mu$ by density
of the polynomials in $C[-1,1]$. For $p>0$ the two maps
$p\mapsto\s/j(p)$ are injective with disjoint ranges. Pulling
back the measure on each range gives $2|\A_\s(p)|^2\,dp$
by the symmetry in Theorem~\ref{th:scattering}. Continuity away
from zero then gives the pointwise assertion.
\end{proof}

For $\rho=\s/j(\xi)$ the velocity $\omega_\s'(\xi)$ equals
$c_*(\rho)=4/\rho-2\rho$. Thus \eqref{phys:phase} and
\eqref{phys:shift} become
\begin{equation}\label{rad:bothmu}
 \begin{aligned}
  \Gamma(c)&=\phi_-+\tfrac12\int_{c_*(\rho)\le c}\rho\,d\mu,\\
  \B(c)&=b_- -\tfrac14\int_{c_*(\rho)\le c}
                           \frac{\rho^2}{1-s\rho}\,d\mu .
 \end{aligned}
\end{equation}
On either exterior interval $|c|>2$ let $\rho(c)$ be the unique
inverse in $[-1,1]\setminus\{0\}$. The two signed measures satisfy
$d\B(c)=-\rho(c)\,d\Gamma(c)/(2(1-s\rho(c)))$ there.

\lead{The sum of the two shifts.}
There is a spatial check on the factor $1/4$ in \eqref{phys:intercepts}.
Indeed $\int(W+\lambda P)=(\mu_0+\lambda\mu_1)/2$ by
Lemma~\ref{lem:branchflux}. Integrating \eqref{pair} at $t=0$
and using \eqref{rad:transforms} yields
\begin{equation}\label{rad:spatial}
 \begin{aligned}
  2l\int_\R w^{(\lambda)}(0,x)\,dx
   &=\tfrac12(\mu_0+\lambda\mu_1)-M(\lambda)\\
   &=\frac{l^2}{2}\int\frac{\rho^2}{1-\lambda\rho}\,d\mu .
 \end{aligned}
\end{equation}
At $\lambda=s$, subtract the two spatial Riccati equations to get
$\dx\log(\dx D)=-(w_++w_-)$ by \eqref{D}. As $\dx D\to2a$ at
both ends, $\int w_-=-\int w_+$. Thus at time zero, with
\hyperref[intro:J]{$J_\s$ as defined before Theorem~\ref*{th:physical}},
\[
 b_--b_+=\frac{1}{2a}\int_\R(w_+-w_-)\,dx
   =\frac1a\int_\R w_+\,dx=\frac{J_-+J_+}{4}.
\]

\subsubsection{The past and future centers}\label{rad:past}
Write $b_{\rm out}=b_\infty$. To obtain the past intercept apply
the forward result to $\widetilde u(t,x)=\overline{u(-t,x)}$.
Its initial data are prepared with the same $z_0$,
$\widetilde\beta_0=-\beta_0$ and
$\widetilde g_{\ell,0}=g_{-\ell,0}$. Indeed this exchanges the
factors, sends $h_0$ to $-h_0$ and fixes $k_0$. It preserves
\eqref{di:data} and gives $\widetilde\beta=-\beta$,
$\widetilde s=-s$ and $\widetilde a=a$ by \eqref{eq:anglefrommass}.
The initial $P_0,\phi_0$ change sign, while $W_0$ and the
potential at the core parameter are unchanged. Consequently the
initial branches $r_{\pm,0}$ and $D(0,\cdot)$ are unchanged, as
are the two spatial intercepts $b_\pm$.

By \eqref{eq:hkfields}, \eqref{globalphase} and uniqueness,
\[
 (\widetilde h,\widetilde k,\widetilde P,\widetilde W,\widetilde\phi)(t,x)
      =(-h,k,-P,W,-\phi)(-t,x).
\]
The transport equation \eqref{D} gives
$\widetilde D(t,x)=D(-t,x)$ and hence $\widetilde z(t)=z(-t)$.
In particular
\[
 b_{\rm in}:=\lim_{t\to-\infty}(z(t)-2st)=\widetilde b_\infty .
\]
Now $\widetilde M_\ell=M_{-\ell}$ and
$\widetilde M(\lambda)=M(-\lambda)$ for $|\lambda|\le1/2$,
since the spatial equations at the two parameters agree at
time zero. The reflected measure under $\rho\mapsto-\rho$
has precisely these transforms. Proposition~\ref{rad:moments}
therefore gives $\widetilde\mu(E)=\mu(-E)$ for every Borel set $E$.
In particular $|\widetilde\A_\s|^2=|\A_{-\s}|^2$ off zero.
Together with $\widetilde s=-s$ this yields
$\widetilde J_\s=J_{-\s}$. Applying \eqref{phys:intercepts}
in both time directions gives
\begin{equation}\label{rad:inout}
 \begin{aligned}
 b_{\rm in}&=b_--J_+/4=b_++J_-/4,\\
 b_{\rm out}-b_{\rm in}&=(J_+-J_-)/4,\qquad
 b_{\rm out}+b_{\rm in}=b_-+b_+ .
 \end{aligned}
\end{equation}
Since $\gamma=-\frac14\int|\rho|\,d\mu$ in our normalization,
$\widetilde\gamma=\gamma$ and $\phi(t,z(t))\to-\gamma$ as
$t\to-\infty$. The rates for the center, speed and phase in
\eqref{center:claim} apply with $|t|$ and these past parameters.

\subsubsection{A linear system for the densities}\label{rad:volterra}
To recover a density at frequency $p>0$ directly from $h_0,k_0$,
we continue the spatial equation in $l=\sqrt{1-\lambda^2}$.
The denominator $\xi^2+4l^2$ then singles out $\xi=\pm p$ as
$l\to ip/2$. The derivative term in the potential from
\eqref{eq:hkfields} is $(k_0+\lambda h_0)'/2$. To separate it
from the quadratic terms, for $\s=\pm1$ and $0\le\re l<1$ set
\[
 \lambda=\s\sqrt{1-l^2},\qquad H_\lambda=(k_0+\lambda h_0)/2,
 \qquad d=lh_0^2/8 .
\]
The square root positive on $0<l<1$ is holomorphic in the open
strip since $\re(1-l^2)=1-(\re l)^2+(\im l)^2>0$. With primes
denoting $x$ derivatives, solve
\begin{equation}\label{rad:linear}
 \begin{aligned}
 U'&=dU-(H_\lambda+d)V,& U(-\infty)&=1,\\
 V'&=(-H_\lambda+d)U-(2l+d)V,& V(-\infty)&=0 .
 \end{aligned}
\end{equation}
Here $U,V$ are local to this system. Write
$U_{\s,\infty}(l)=\lim_{x\to+\infty}U(x)$.

\begin{proposition}\label{rad:direct}
Under the hypotheses of Theorem~\ref{th:core}, for every $p>0$,
\begin{equation}\label{rad:log}
 |\A_\s(\pm p)|^2=\pi^{-1}\log|U_{\s,\infty}(ip/2)|.
\end{equation}
The squared modulus extends smoothly and evenly through zero, with
$|\A_\s(p)|^2=n_{m_\s}+O_{\rm data}(p^2)$ as $p\to0$.
Uniformly under the size condition \eqref{di:data},
\begin{equation}\label{rad:root}
 \left||\A_\s(p)|-\sqrt{n_{m_\s}}\right|
 \lesssim\varepsilon\sqrt p,\qquad 0<p\le1 .
\end{equation}
\end{proposition}

\begin{proof}
\lead{Construction.}
Integrate the first equation of \eqref{rad:linear} from the left.
In the second use
\[
 V(x)=\int_{-\infty}^x e^{-2l(x-y)}
     \big[(-H_\lambda+d)U-dV\big](y)\,dy .
\]
On compact parameter sets in $0\le\re l<1$ the two integral
kernels are bounded by a fixed integrable function $g(y)$,
since $|e^{-2l(x-y)}|\le1$ for $y\le x$. The $k$th iterate of
the integral operator on bounded functions has norm at most
$\|g\|_1^k/k!$ by the ordering of the variables. This proves
existence and uniqueness of the bounded solution, holomorphy
in the open strip and continuity to $\re l=0$ at each $x$.
Since $U'$ is integrable with a common majorant on each compact
parameter set, $U_{\s,\infty}$ exists with the same properties.

\lead{The real spatial equation.}
First take $0<\s\lambda<1/2$ real and $l=\sqrt{1-\lambda^2}$.
At time zero \eqref{eq:hkfields} gives
\[
 \mathcal V_\lambda=l^2+W_0+\lambda P_0-P_0^2/4
       =l^2+H_\lambda'+H_\lambda^2+l^2h_0^2/4 .
\]
Put $r=l+w^{(\lambda)}(0,x)$,
$C(x)=\exp(\int_{-\infty}^x w^{(\lambda)}(0,y)\,dy)$ and
$B=(r-H_\lambda)C/l$. Using $r'=\mathcal V_\lambda-r^2$ gives
\[
 C'=lB+(H_\lambda-l)C,\qquad B'=-(H_\lambda+l)B+(l+2d)C .
\]
Hence $U=(B+C)/2$, $V=(B-C)/2$ solve \eqref{rad:linear} with the
required limits, since $B/C\to1$ at both ends. In particular
$U_{\s,\infty}(l)=C(+\infty)$. For $\rho=\tau/j(\xi)$ one has
\[
 \frac{l\rho^2}{4(1-\lambda\rho)}
   =\frac{l(1+\lambda\tau/j(\xi))}{\xi^2+4l^2}.
\]
Substitute in \eqref{rad:spatial} and exponentiate to obtain
\begin{equation}\label{rad:analytic}
 U_{\s,\infty}(l)=\exp\!\left(
   \sum_{\tau=\pm1}\int_\R
   \frac{l(1+\lambda\tau/j(\xi))}{\xi^2+4l^2}
                    |\A_\tau(\xi)|^2\,d\xi\right).
\end{equation}
Both sides are holomorphic for $0<\re l<1$. Indeed the denominators
have no zeros on the real integration contour and the integrands
admit integrable majorants on compact parameter sets. The identity
theorem extends \eqref{rad:analytic} from $\sqrt3/2<l<1$ to the
strip. This argument continues the exponential directly.

\lead{Boundary values.}
Fix $p>0$ and take $l=\delta+ip/2$ with $\delta\downarrow0$.
In the exponent replace $\lambda=\s j(p)+O_p(\delta)$ by $\s j(p)$.
The resulting error is $O_p(\delta(1+|\log\delta|))$. Indeed
\[
 \frac{l}{\xi^2+4l^2}
 =\frac14\left(\frac1{2l-i\xi}+\frac1{2l+i\xi}\right).
\]
Near $\pm p$ the singular terms are bounded in modulus by
$C/(\delta+|\xi\mp p|)$ and the densities are bounded there.
Away from both points use integrability of the densities.
The real parts of the two reciprocals are Poisson kernels of mass
$\pi$ centered at $\pm p$ with width $2\delta$. By continuity
and evenness of the densities, the limiting real part of the exponent is
\[
 \frac{\pi}{4}\sum_{\tau=\pm1}(1+\s\tau)
 \big(|\A_\tau(p)|^2+|\A_\tau(-p)|^2\big)=\pi|\A_\s(p)|^2 .
\]
Taking absolute values in \eqref{rad:analytic} and passing to the
limit proves \eqref{rad:log}.

\lead{Behavior at zero.}
On the imaginary axis $l=ip/2$ write $Y=(U,e^{ipx}V)^{\mathsf T}$.
Then $Y'=\mathcal K_pY$ with
\[
 \mathcal K_p=
 \begin{pmatrix}
 d&-(H_\lambda+d)e^{-ipx}\\
 (-H_\lambda+d)e^{ipx}&-d
 \end{pmatrix}.
\]
Since $d$ is imaginary and $H_\lambda$ real, direct differentiation
gives $|U|^2-|V|^2=1$. Both entries of $Y$ have limits at $+\infty$
by integrability of the matrix. Denoting the second limit by $V_*(p)$,
we get $|U_{\s,\infty}(ip/2)|^2=1+|V_*(p)|^2$.

At $p=0$ one has $H_\lambda=g_{\s,0}$ and $d=0$. The sum and
difference of the two entries solve scalar equations with
coefficients $-g_{\s,0},g_{\s,0}$ respectively. Hence
$Y(+\infty)=(\cosh m_\s,-\sinh m_\s)^{\mathsf T}$.
For Schwartz data every parameter derivative of $\mathcal K_p$
has an integrable majorant on bounded $p$ intervals. Successive
differentiation of the integral equation and Gronwall's inequality
give smooth limiting entries. As $\mathcal K_{-p}=\overline{\mathcal K_p}$,
the squared modulus in \eqref{rad:log} has a smooth even extension
with value $\pi^{-1}\log\cosh m_\s=n_{m_\s}$ at zero.

For the uniform estimate use only \eqref{di:data}. In particular
$\|g_{\s,0}\|_1+\|xg_{\s,0}\|_2\lesssim\varepsilon$. For $0<p\le1$,
\[
 \int |e^{ipx}-1||g_{\s,0}(x)|\,dx
 \le\|xg_{\s,0}\|_2\|(e^{ipx}-1)/x\|_2
 \lesssim\varepsilon\sqrt p
\]
by scaling. Since $|\lambda-\s|\lesssim p^2$ and
$\|d\|_1\lesssim p\varepsilon^2$, this gives
$\|\mathcal K_p\|_1\lesssim\varepsilon$ and
$\|\mathcal K_p-\mathcal K_0\|_1\lesssim\varepsilon\sqrt p$.
Gronwall's inequality yields
$|V_*(p)-V_*(0)|\lesssim\varepsilon\sqrt p$. By \eqref{rad:log},
$|\A_\s(p)|=(2\pi)^{-1/2}\sqrt{\log(1+|V_*(p)|^2)}$.
The function $r\mapsto\sqrt{\log(1+r^2)}$ is Lipschitz on $r\ge0$,
as its derivative tends to one at zero and is bounded elsewhere.
This proves \eqref{rad:root}.
\end{proof}

\phantomsection\label{rad:sech}
\lead{An explicit example with equal densities.}
Take $g_{+,0}=g_{-,0}=g$, where $g(x)=\eta\sech(x/w)$,
$w>0$ is fixed and $0<|\eta|\ll1$. Then $m_+=m_-=:m=\pi w\eta$,
$k_0=2g$, $h_0=P_0=\phi_0=0$ and $\beta=\beta_0$.
At $l=ip/2$ both systems \eqref{rad:linear} reduce to
$U'=-gV$, $V'=-gU-ipV$. Eliminating $V$ gives
$U''+(ip-g'/g)U'-g^2U=0$. With $z=(1+\tanh(x/w))/2$ and
$c_{\rm hyp}=(1+ipw)/2$ this becomes
\[
 z(1-z)U_{zz}+(c_{\rm hyp}-z)U_z-(w\eta)^2U=0 .
\]
This is the hypergeometric equation in the scattering calculation
for a decaying hyperbolic secant potential
\cite[Section~4.1]{CaudrelierDoyon}. In their notation take
$A=1/w$, $V=x_0=\phi_0=0$, $k=-p/2$ and coupling constant
$c_{\rm CD}=w\eta$, reversing the spatial coordinate.
The solution $\vphantom{F}{}_2F_1(iw\eta,-iw\eta;c_{\rm hyp};z)$ is one at $z=0$
and $-U'/g=O(\sqrt z)$ there. Thus it gives the required left
normalization. With $\Gamma$ denoting Euler's gamma function, Gauss's
summation formula at $z=1$ gives
\[
 U_{\s,\infty}(ip/2)=\frac{\Gamma(c_{\rm hyp})^2}
 {\Gamma(c_{\rm hyp}+iw\eta)\Gamma(c_{\rm hyp}-iw\eta)} .
\]
By $|\Gamma(1/2+iu)|^2=\pi/\cosh(\pi u)$ and \eqref{rad:log},
\[
 |\A_+(p)|^2=|\A_-(p)|^2=:\rho(p)
 =\frac1{2\pi}\log\!\left(1+\sinh^2(m)\sech^2(\pi wp/2)\right).
\]
As a check, $\int_\R \rho\,dp=2m^2/(\pi^2w)=\|g\|_2^2$.
Indeed, put $u=\pi wp/2$. The derivative in $m$ of the integral
of the logarithm with respect to $du$ is $4m$, by $z=\tanh u$,
and the integral vanishes at $m=0$. Despite the equality of
the densities, a grey soliton undergoes a nonzero displacement
of the sign of $s$, since \eqref{rad:inout} gives
\[
 b_{\rm out}-b_{\rm in}
 =\frac{s}{2}\int_\R\frac{\rho(p)}{j(p)(j(p)^2-s^2)}\,dp .
\]
For $s=0.32$, $z_0=0$, $\eta=0.006$ and $w=7$, quadrature gives
$b_{\rm out}-b_{\rm in}\simeq89.5944\times10^{-6}$.

\phantomsection\label{rad:reflection}
\lead{Comparison with the reflection coefficient.}
The logarithm in \eqref{rad:log} also occurs in the trace formulas
of inverse scattering \cite{DPMV,CJ,Koch}. We record the precise
conversion in the conventions of Ossi, Prinari and Yang
\cite[(2.2)--(2.7), (2.14)]{OPY}. Take background amplitude $q_0=1$, $t=0$,
$k=-\lambda=-\s j(p)$ and denote their spectral square root by
$\mu=-p/2$. Thus $z=k+\mu$ is real, $z\ne0,\pm1$ and
$\mu=(z-z^{-1})/2$. If $\rho_{\rm sc}=b_{\rm sc}/a_{\rm sc}$
is their reflection coefficient, then
\begin{equation*}\tag{\theequation a}\label{rad:reflection-law}
 |\A_\s(\pm p)|^2=-\frac1{2\pi}\log(1-|\rho_{\rm sc}(z)|^2),
 \qquad
 \lim_{p\downarrow0}|\rho_{\rm sc}(z)|=|\tanh m_\s|.
\end{equation*}

Here is a direct verification. In \eqref{sonic:ZS} take
$l=ip/2$ and $A=e^{lx}(U-V)$. With $Z=e^{lx}(U+V)$ we have
\[
 A'=H_\lambda A+lZ,\qquad
 Z'=-H_\lambda Z+(l+2d)A .
\]
Consequently $A''=\mathcal V_\lambda A$. A common phase rotation
of the two ends conjugates the spatial equation by a constant
diagonal unitary and preserves the reflection modulus. We keep the
original end phases. Write $u_\ell=e^{i\phi_\ell}(\ell a+is)$ for the two limits.
At either end $\ell=\pm1$ the first Jost column has leading vector
$(1,i\bar u_\ell/z)^{\mathsf T}e^{lx}$, the second
$(-iu_\ell/z,1)^{\mathsf T}e^{-lx}$. Their $A$ components are
$\alpha_\ell e^{lx}$ and $\bar\alpha_\ell e^{-lx}$, where
\[
 \alpha_\ell=\tfrac12 e^{-i\phi_\ell/2}
       \big(1+(s+i\ell a)/z\big),\qquad
 0<|\alpha_+|=|\alpha_-|.
\]
Our $A$ is asymptotic to $e^{lx}$ on the left and
$U_{\s,\infty}(l)e^{lx}-V_*(p)e^{-lx}$ on the right, with the
same expansions after one derivative, by \eqref{rad:linear}.
Since $\lambda\ne s$, these data determine the vector via
\eqref{sonic:ZS}. Comparing the two coefficients in the first
column of the scattering relation gives
\[
 U_{\s,\infty}(l)=a_{\rm sc}(z)\alpha_+/\alpha_-,
 \qquad -V_*(p)=b_{\rm sc}(z)\bar\alpha_+/\alpha_- .
\]
Now use $|U_{\s,\infty}|^2-|V_*|^2=1$, \eqref{rad:log} and the
values at $p=0$. This proves \eqref{rad:reflection-law}.
The two virtual levels allow nonzero reflection at the edges.
The signed mass determines the Airy coefficient, whereas the
reflection modulus alone loses its sign.

This comparison also identifies the kernels in the phase and
the shift. Set $\zeta_0=-s+ia$ and
$L_{\rm sc}(z)=\log(1-|\rho_{\rm sc}(z)|^2)$. Then
\[
 \gamma-\phi_\s=\frac1{2\pi}\int_{\s z<0}
             L_{\rm sc}(z)\,\frac{dz}{|z|},\qquad
 \frac{J_\s}{4}=-\frac1{2\pi}\int_{\s z<0}
             \frac{L_{\rm sc}(z)}{|z-\zeta_0|^2}\,dz .
\]
Indeed $z=-\s j(p)-p/2$ covers one of the two intervals separated
by $-\s$ on that half-axis. We have
$|dz|/|z|=dp/(2j(p))$ and
$|z-\zeta_0|^2=2|z|(j(p)-\s s)$. Both measures in the display
are invariant under $z\mapsto1/z$, as is $L_{\rm sc}$ by
\cite[(2.10)--(2.12)]{OPY}. Thus the second interval doubles the
first. Substitution in \eqref{phys:intercepts} and
\eqref{intro:shift} proves the formulas. The logarithmic integral
against the inverse squared distance to the soliton parameter is
the radiation term familiar from \cite[Theorem~1.1]{CJ}.

\phantomsection\label{rad:vartanian}
\lead{Comparison with Vartanian's displacement formula.}
Vartanian \cite{VartII} computes the outgoing position minus the
incoming position. We compare the continuous-spectrum term in the
first formula of \href{https://arxiv.org/pdf/nlin/0210050\#page=14}{Corollary~2.2.2
of the preprint}. Take $s<0$ and write $\zeta_0=e^{i\varphi}$,
so $\cos\varphi=-s$, $\sin\varphi=a$ and $0<\varphi<\pi/2$.
His moving coordinate in (48) is $x+2t\cos\varphi=x-2st$.
Thus the superscripts $+$ and $-$ on the two intercepts refer
to $t\to+\infty$ and $t\to-\infty$, respectively, even though
$x\to\mp\infty$ along this ray.

In his Definition~2.1.1 the spectral parameters are
\[
 \lambda_{\rm V}(z)=\tfrac12(z+z^{-1})=k=-\lambda,\qquad
 k_{\rm V}(z)=\tfrac12(z-z^{-1})=\mu .
\]
Rotate the field so that its right limit is one and write its
left limit as $e^{i\theta}$. The right Jost columns then agree.
His left columns are ours multiplied by $e^{i\theta/2}$ and
$e^{-i\theta/2}$, respectively, so $|r(z)|=|\rho_{\rm sc}(z)|$.
The continuous terms in his (49) are $\pm I_{\rm V}/2$, where
\[
 I_{\rm V}=\left(\int_0^\infty-\int_{-\infty}^0\right)
 \frac{L_{\rm sc}(z)}{2\pi(z^2-2z\cos\varphi+1)}\,dz
 =-\frac{J_-}{4}+\frac{J_+}{4}.
\]
Indeed $z^2-2z\cos\varphi+1=|z-\zeta_0|^2$, and the positive
and negative half-axes correspond to $\s=-1$ and $\s=+1$,
respectively. Subtracting the two intercepts therefore gives
the contribution $I_{\rm V}$, exactly the displacement in
\eqref{rad:inout}. Our derivation of \eqref{rad:inout} from the
two radiation densities applies to either sign of $s$ and to
the black soliton $s=0$, which lies outside the two open
velocity sectors in that corollary.

\phantomsection\label{rad:parity}
\lead{A sign check at the two fronts.}
We compare the first correction to the field \emph{relative to}
its leading value at each front. At $x=x_\s(y)=\s(2t-Ly)$, the
variables of Wang and Fan \cite[Theorem~1.1]{WFfront} satisfy
\[
 \xi_{\rm WF}=\frac{x}{2t},\qquad \tau^{1/3}=(3t/4)^{1/3}=L,\qquad
 s_{\rm WF}=-\s\,\tfrac83(\xi_{\rm WF}-\s)\tau^{2/3}=y .
\]
In each version let $u_\s,\varphi_\s$ denote its real Painlev\'e
function and constant angle at that front. Set
$U_\s=u_\s(y)e^{i\varphi_\s}$ and $I_\s^{\rm WF}=\int_y^\infty u_\s(r)^2\,dr$.
After division by the leading background, the two versions of
Wang and Fan's Theorem~1.1 give the following coefficients of $i/(2L)$.
\begin{center}
\begin{tabular}{@{}lcc@{}}
\toprule
Wang and Fan & Left & Right\\
\midrule
\href{https://arxiv.org/pdf/2211.03914v3\#page=5}{arXiv:2211.03914v3},
p.~5, after (1.5) and in (1.9)
 & $-U_- - I_-^{\rm WF}$ & $U_+ + I_+^{\rm WF}$\\
Published article \cite[p.~2883, (1.7), (1.13)]{WFfront}
 & $-U_- + I_-^{\rm WF}$ & $U_+ - I_+^{\rm WF}$\\
\bottomrule
\end{tabular}
\end{center}
In the same units our field expansion gives
$\s Q_{m_\s}(y)+\int_y^\infty Q_{m_\s}(r)^2\,dr$.
Indeed in $2\Psi_x=hk=g_+^2-g_-^2$ the minus sign on the left
cancels the reversal of orientation in the integral from $0$ to
$x_-(y)$. The following symmetry test is independent of the
matching argument.

Take $\beta_0=z_0=0$, $g_{+,0}=g=-g_{-,0}$ with $g$ real,
even, Schwartz, small and of integral $m>0$. Then $h_0=2g$,
$k_0=0$, $\beta=0$, $\phi_0=g$ and $R_0'+R_0^2=1+g^2$.
The two branches are interchanged by $r(x)\mapsto-r(-x)$,
so $R_0(0)=0$ and $R_0$ is odd. Thus
$u_0=e^{ig}(R_0-ig'/2)$ is odd and belongs to
$\tanh+H^{4,4}$. By uniqueness $u(t,-x)=-u(t,x)$.
The leading values at reflected rays are opposite, so the
coefficients \emph{relative to} those values must agree.

Both versions use the same spatial system and Jost normalization
\cite[(2.1)--(2.5)]{WFfront}. To check that this example has
nonzero edge reflection, denote their spectral variable by $z_W$.
At time zero their column
$(\psi_1,\psi_2)^{\mathsf T}$ gives
$Y=(\psi_2,-i\psi_1)^{\mathsf T}$ in \eqref{sonic:ZS} with
$\lambda=(z_W+z_W^{-1})/2$. At $z=-z_W$ the transformed first
and second columns equal, respectively, $-i$ times the second
column and the first column in the normalization of \cite{OPY}.
This follows by inserting the two limiting values $\pm1$ in
the Jost vectors above. Hence $|r(z_W)|=|\rho_{\rm sc}(-z_W)|$
and $|r(-1)|=\tanh m>0$ by \eqref{rad:reflection-law}.

Equality of the two relative coefficients in a given row would give
\[
 U_-+U_+=\pm(I_-^{\rm WF}+I_+^{\rm WF}),
\]
with the plus sign for the published article and the minus sign
for the preprint. It suffices that this hold on a positive open interval, since
both sides are real analytic. Divide by $\Ai(y)$ and send
$y\to+\infty$. The right side tends to zero, so the two Airy
coefficients have the same nonzero modulus and cancel after
multiplication by the phases. Uniqueness with the prescribed
Airy tail and oddness of the equation in the dependent variable
then make the left side zero identically, whereas $I_-^{\rm WF}+I_+^{\rm WF}>0$.
Thus neither printed pair is consistent with this symmetry.
In \eqref{c:phase}, $Q_{-m}=-Q_m$ gives identical relative
corrections, as required.

For the published right front the sign can also be seen in the
two moments of the Cauchy integral \cite[(4.40)]{WFfront}.
Write $E(z)=I+E_1/z+o(1/z)$ at infinity and
$W_E=\mu_E(V^E-I)$ in the notation there. Evaluating the Cauchy
integral at zero and expanding it at infinity gives
\[
 E(0)-I+E_1
 =\frac1{2\pi i}\int_{\Sigma^E} W_E(\zeta)(\zeta^{-1}-1)\,d\zeta .
\]
The factor in parentheses vanishes at $+1$. Thus the simple pole
of the leading matching term there contributes opposite residues
to $E(0)-I$ and $E_1$. In \cite[Proposition~4.10,
(4.41)--(4.42)]{WFfront} both are assigned the leading term
$-M_1^\infty/L$. Keeping (4.41) gives $+M_1^\infty/L$ in
$E(0)-I$. It is the inverse at zero in the reconstruction of
\cite[Section~4.5]{WFfront} that supplies the integrated square,
so this change reverses its sign in (1.13). This calculation
concerns the leading residue only. The parity test above does
not require a bound on the matching error.

\lead{Sharpness of the uniform bound at zero mass.}
If $m_\s=0$, then $|\A_\s(\pm p)|=O_{\rm data}(p)$ for fixed
Schwartz data. The uniform bound $|\A_\s(\pm p)|\lesssim
\varepsilon\sqrt p$ from \eqref{rad:root} is sharp in the class
\eqref{di:data}. To see this choose a real Schwartz function $f$
with $\int f=0$ and $F_*=\int e^{iy}f(y)\,dy\ne0$. For $0<p\le1$
take
\[
 g_{\s,0}(x)=\eta p^{3/2}f(px),\qquad g_{-\s,0}=0,\qquad
 \eta=c_f\varepsilon .
\]
Both signed masses vanish. The $L^2$ norms of $g_{\s,0}$ and
$xg_{\s,0}$ are $\eta p\|f\|_2$ and $\eta\|yf\|_2$, respectively,
with an extra factor $p$ per derivative of the rescaled functions.
Thus a fixed sufficiently small $c_f>0$ gives \eqref{di:data}.
At frequency $p$, $H_\lambda=(1+j(p))g_{\s,0}/2$ and
$\|d\|_1=O_f(\eta^2p^3)$. Since $\|\mathcal K_p\|_1\lesssim_f
\eta\sqrt p$, the terms of order at least two in the integral
equation for $Y$ cost $O_f(\eta^2p)$. The first iterate gives
\[
 V_*(p)=-\tfrac12(1+j(p))\eta\sqrt p\,F_*+O_f(\eta^2p).
\]
Consequently $|\A_\s(p)|\gtrsim_f\varepsilon\sqrt p$ for these
data by \eqref{rad:log} and $|U_{\s,\infty}|^2=1+|V_*|^2$.

The density calculation uses the conservation laws, the scattering
result of Section~\ref{sec:scattering} and the linear system
\eqref{rad:linear}. It recovers the modulus of the trace independently
of the connection formula. The argument of a nonzero trace is
identified in Proposition~\ref{prop:front-trace}.
\subsection{Uniform convergence when both signed masses vanish}

A nonzero signed mass forces an error of order $t^{-1/3}$ at the
corresponding sound speed. If both masses vanish, the vanishing
of the densities compensates for the small velocity derivative
at both thresholds. The phase shelf itself can still be nonzero.

\begin{corollary}\label{rate:zero}
Suppose $m_+=m_-=0$ under the hypotheses of Theorem~\ref{th:core}.
The estimates \eqref{rate:uniformq} and \eqref{rate:uniformfield}
hold with $t^{-1/3}$ replaced by $t^{-1/2+\nu}$. The same
improvement holds for the uniform field estimate of
Theorem~\ref{th:physical}.
\end{corollary}

\begin{proof}
Put $r=t^{-1/2+\nu}$. For $1\le t\le16$ the preceding uniform estimates suffice.
The case of zero radiation is exact. Assume $t\ge16$ and $\varepsilon>0$.
We first prove two bounds for a single branch with $m_\s=0$,
allowing arbitrary mass on the other branch within the hypotheses.

\lead{Change in the density.}
We claim
\begin{equation}\label{rate:zero-mod}
 \int_\R\br{\xi}^2|\Delta_\s|\,d\xi\lesssim\varepsilon^2 r .
\end{equation}
For $p=|\xi|\ge1$ use \eqref{tr:mod1}. On $p_0=t^{-1/4}\le p\le1$
use doubling intervals beginning at $p_0$, with $[1/2,1]$ for
the last one if necessary. Write $\delta_\s=\big||a_\s|-|\A_\s|\big|$.
On $P\le p\le2P$, \eqref{rad:root} gives $\|\A_\s\|_2\lesssim\varepsilon P$. Also $tP^3\ge1$, so
\eqref{tr:low} gives
$\|\delta_\s\|_2\lesssim\varepsilon^3r P^{-1+3\nu}$ on the interval.
Use $|\Delta_\s|\le2|\A_\s|\delta_\s+\delta_\s^2$. Summing both
terms gives at most
\[
 C\varepsilon^4r\sum_P P^{3\nu}
   +C\varepsilon^6r^2p_0^{-2+6\nu}
 \lesssim\varepsilon^2r .
\]
Indeed the first sum costs $O(1/\nu)$ with $\nu=C_0'\varepsilon^2$
for a fixed positive $C_0'$, and $rp_0^{-2+6\nu}=t^{-\nu/2}$.
Below $p_0$, positivity gives
\[
 \int_{p<p_0}|\Delta_\s|
 \le 2\int_{p<p_0}|\A_\s|^2+
                    \left|\int_{p<p_0}\Delta_\s\right|.
\]
The first term is $O(\varepsilon^2 p_0^2)$ by \eqref{rad:root}.
For the second subtract the integral over $p\ge p_0$ from the
signed integral in \eqref{rate:signed}. This proves \eqref{rate:zero-mod}.

\lead{Transport with a bounded limiting velocity density.}
Take $m,b,f$ as in Lemma~\ref{tr:transportlemma} and put $v_*=v_\s$.
For every interval $B$ on the velocity line,
\begin{equation}\label{rate:band}
 \int_{v_*\in B}|b|^2\,d\xi\lesssim\varepsilon^2(|B|+r).
\end{equation}
In fact $|m\A_\s|^2\lesssim\varepsilon^2|v_*'|$ by
\eqref{rad:root} near zero and Theorem~\ref{th:scattering} away
from zero. Change variables on each half-axis and use
\eqref{rate:zero-mod} for the difference.
It follows that $\|f\|_{L^2(|x/t-c|\le R)}\lesssim\varepsilon\sqrt R$
for $R\ge r$, uniformly in $c$. Use \eqref{rate:band} on
$|v_*-c|\le 2R$ and \eqref{tr:separated} on the complement.
The same proof applies to either sharp velocity projection.

Let $\chi$ be smooth, equal to one on $(-\infty,-1]$ and zero
on $[1,\infty)$, with $0\le\chi\le1$. Replace $\Pi_c$ in the
pairing identity of Lemma~\ref{tr:transportlemma} by the multiplier
$\chi((v_*-c)/r)$. By \eqref{rate:band} the change in the frequency
integral is $O(\varepsilon^2 r)$. The two new pieces on
$|x/t-c|\le 2r$ each have $L^2$ norm $O(\varepsilon\sqrt r)$
by the preceding bound and Plancherel on the transition interval.
This region costs $O(\varepsilon^2r)$.

On a spatial interval $R\le|x/t-c|\le2R$ on one side, $R\ge2r$,
write $b_{\rm cut}$ for the amplitude $b$ times the smooth cutoff on the
opposite velocity side. Then
\[
 \|b_{\rm cut}'\|_2\lesssim\varepsilon(t^\nu+r^{-1/2})
 \lesssim\varepsilon r^{-1/2}.
\]
Use \eqref{c:zero-der} and \eqref{ma:two-result} for the derivative
of $b$, and \eqref{rate:band} with bounded $v_*'$ on the cutoff
derivative. The divider $c_0=c+r$ on the right and $c_0=c-r$
on the left separates the support of $b_{\rm cut}$ from the spatial
interval by at least $R/2$. Integrate by parts as in
\eqref{tr:separated}, now without endpoint terms. The derivative
of $b_{\rm cut}$ costs $C\varepsilon t^{-1}R^{-1}r^{-1/2}$ in $L^2_x$.
For the differentiated reciprocal use
$z^{-2}=\int_0^\infty u e^{-uz}\,du$ for $z>0$.
By \eqref{rate:band},
\[
 \|v_*' b_{\rm cut}e^{-u|v_*-c_0|}\|_2
       \lesssim\varepsilon(u^{-1/2}+\sqrt r).
\]
Indeed split the velocity distances into intervals
$[k/u,(k+1)/u]$ and sum with exponential weights. Plancherel
therefore bounds this term by
\[
 C\varepsilon t^{-1}\int_0^\infty
 u e^{-uR/2}(u^{-1/2}+\sqrt r)\,du
 \lesssim \varepsilon t^{-1}R^{-3/2}.
\]
Pairing with $f$ on each spatial interval costs an additional
factor $C\varepsilon\sqrt R$. Summation over $R=2^kr$, $k\ge1$,
costs $O(\varepsilon^2/(tr))=O(\varepsilon^2r)$. This proves
\eqref{tr:finite} with $r$ in place of $t^{-1/3}$.

\lead{Return to the two coordinates.}
With both masses zero, \eqref{c:zero-der} gives
$\|h,v\|_\infty\lesssim\varepsilon r$ since $J^{-1}$ has an
integrable kernel. The same holds for $k$ by its definition.
The differentiated fields in the proof of \eqref{phys:replace}
still satisfy \eqref{di:lin}. Hence the nonlinear errors there
and in \eqref{phys:w} are $O_a(\varepsilon^2r)$ with $F_\s$ in
place of $B_\s$. Use the improved transport bound by polarization,
\eqref{rate:zero-mod} and the opposite-branch bound in
Lemma~\ref{tr:transportlemma} in the proof of
\eqref{rate:uniformq}. Adding back the local terms and comparing
the two soliton arguments as in the \hyperref[rate:field]{uniform field estimate}
finishes the proof.
\end{proof}

Equations \eqref{phys:intercepts}, \eqref{rad:inout} and
\eqref{rad:log}, together with Proposition~\ref{rate:uniform}
and the field estimates above, complete Theorem~\ref{th:physical}.
The estimate \eqref{rad:root} supplies the remaining assertion
of Theorem~\ref{th:sound}.
\section{Sharpness and the transition obstruction}\label{sec:transition}

How much of the error in Theorem~\ref{th:transition} can be
removed by changing the phase? For a fixed solution the smallest
pointwise error is
\[
 \inf_{\vartheta\in\R}
 |a_\s(t,\xi)-e^{i\vartheta}\A_\s(\xi)|
 =\big||a_\s(t,\xi)|-|\A_\s(\xi)|\big|.
\]
We compute this discrepancy on the scale $t|\xi|^3\asymp1$.
Its cubic term detects the obstruction for small nonzero mass.
At fixed nonzero mass we determine the oscillations and prove
that the zeros of $M_m$ are isolated. Proposition~\ref{prop:best-phase}
then gives the optimal leading constant in \eqref{trans:bestnorm}
for arbitrary measurable phases, in comparison with the constant
in \eqref{intro:exact} for the prescribed phase.

Two other sharpness questions require varying the data.
Proposition~\ref{prop:saturation} tests the power $13/12$ in
\eqref{ann:main} on one stationary patch at a single time.
The localized estimate \eqref{di:band} excludes this family for
solutions. To test the exterior power $1/4$ in \eqref{intro:uniform}
of Theorem~\ref{th:scattering}, Proposition~\ref{prop:exterior-sharp}
uses solutions depending on the observation time. Sharpness of
the corrected $H^1$ estimate \eqref{intro:corrected} remains open.

\subsection{A saturating family for a stationary patch}\label{sec:saturation}

\begin{proposition}\label{prop:saturation}
The exponent $13/12$ of Lemma~\ref{le:annulus} cannot be increased uniformly under its profile assumptions. This holds on the resonant patch of the present equation, even
for three restrictions of one real even function. For the difference
from the frozen product, the power $2^{-j/2}$ on annuli of radius
$r=2^js^{-1/2}$ is also optimal with the same power of $s$.
\end{proposition}
\begin{proof}
Here $s$ denotes the scaled oscillation parameter as in Lemma~\ref{le:annulus}. Let $\omega(q)=2q\sqrt{1+q^2/4}$ and choose $p=s^{-1/3}$, $t=s^2$, so $tp^3=s$. Near $(p,p,-p)$ use $p(1+u),p(1+v),-p(1+u+v)$ as inputs. Then
\[
 \psi_p(u,v)=\frac{\omega(p)-\omega(p(1+u))-\omega(p(1+v))+\omega(p(1+u+v))}{p^3},
 \quad \psi_p=\kappa_p uv+O(|(u,v)|^3)
\]
with $\kappa_p=\omega''(p)/p\to\kappa=3/2$. In fact for
$g_p(z)=p^{-3}[\omega(p+pz)-\omega(p)-pz\omega'(p)]$ we have
\[
 \psi_p(u,v)=g_p(u+v)-g_p(u)-g_p(v),\qquad
 g_p''(z)=\omega''(p+pz)/p .
\]
On the enlarged projection intervals $g_p''$ is uniformly positive
with bounded derivatives of each fixed order. The rescaled smooth symbol $b_p$ includes a patch cutoff equal to one near zero. For the symmetrized cubic of Section~\ref{sec:scattering}, $b_p(0)=-i\omega''(p)/(3p)\to-i/2=:b_*$.

The stationary scale in $u,v$ is $s^{-1/2}$. A bump of this
width in the rescaled variable has derivative of $L^2$ size
$s^{1/4}$ at unit amplitude. We choose its amplitude so that
$s^{-1/12}s^{1/4}=s^{1/6}$, saturating the derivative bound in \eqref{ann:data}.
Fix a real, even, smooth compactly supported $\chi$ equal to one
near zero, and a smooth nonnegative $\beta$ supported in $(3.99,4.01)$
with $\beta(4)>0$. At this time take
\[
 a_s(q)=\delta\left[\chi(q)+s^{-1/12}
      \beta\left(\sqrt s\,(|q|/p-1)\right)\right].
\]
The bump has frequency width $p/\sqrt s$. For the bump alone the differentiated $L^2$ cost is
\[
 \|\partial_q(a_s-\delta\chi)\|_2
 =\sqrt2\,\delta s^{-1/12}(\sqrt s/p)^{1/2}\|\beta'\|_2
 \asymp\delta s^{1/3}.
\]
On the bump, multiplication by $q$ supplies a factor $O(p)$.
Together with compact support this gives
\[
 \|a_s'\|_2\lesssim\delta t^{1/6},\qquad
 \|q a_s'\|_2+\|\br q^{10}a_s\|_\infty+\|\br q^{20}a_s\|_2\lesssim\delta .
\]
Thus \eqref{ann:data} holds with $w=1$ and $C\delta$ in place
of $\delta$, independently of $s$. All three local factors at
the saddle are $\delta$.
In the notation of Lemma~\ref{le:annulus},
$f_1(z)=f_2(z)=a_s(p+pz)$ and $f_3(z)=a_s(-p+pz)$.
Thus $D_*=\delta s^{-1/12}s^{1/4}\|\beta'\|_2
\asymp\delta s^{1/6}$. The frozen product contributes
$O(\delta^3s^{-2})$ to the error by smooth stationary phase.
The error tested here is inside the normalized integral, before
restoring the factor $p^3$ in the evolution. Any pair among $u,v,u+v$ is a linear coordinate system with
absolute Jacobian one. Terms with at least two bumps therefore
occupy area $O(s^{-1})$ and cost $O(\delta^3s^{-7/6})$.

A single bump in $\sqrt{s}u$ is negligible. Indeed $\partial_v\psi_p$ equals $u\int_0^1 g_p''(v+\theta u)\,d\theta$. Two integrations in $v$ gain $(s|u|)^{-2}$, with $|u|\sim s^{-1/2}$, and the $u$ width gives another $s^{-1/2}$. The total cost is $O(\delta^3s^{-1/12-3/2})$. The same holds
interchanging $u,v$.

For the third bump put $T=\sqrt s(u+v)$ and $z=(u-v)/2$. The Jacobian is $s^{-1/2}$. For $w=T/\sqrt s$ the phase in $z$ is even with second derivative
$-g_p''(w/2+z)-g_p''(w/2-z)$. Its unique stationary point is zero,
with curvature tending to $-2\kappa$. Write
$\lambda_p(w)=g_p(w)-2g_p(w/2)$ for the phase there. Then
$s\lambda_p(T/\sqrt s)=\kappa_p T^2/4+O(s^{-1/2})$ uniformly
on the support of $\beta$. Smooth stationary phase in $z$ with
remainder $O(s^{-3/2})$ inside the $T$ integral gives
\[
 \lim_{s\to\infty}\frac{s^{13/12}}{\delta^3}\mathcal E_s
 =\frac{b_*}{2\pi}\sqrt{\frac{\pi}{\kappa}}\,
 e^{-i\pi/4}\int e^{i\kappa T^2/4}\beta(T)\,dT\ne0 .
\]
The phases in the last integral occupy an arc of length less
than $\pi$. All three bumps lie outside $|y|\le2s^{-1/2}$, since
$|u+v|\le\sqrt2|y|$. The limit therefore tests the sum of the
exterior integrals of the product difference in the proof of
Lemma~\ref{le:annulus}.

\lead{One annulus outside the central disk.} In the integral of the product
difference insert $\rho(\sqrt s\,y)$ with $\rho$ smooth,
nonnegative, radial, supported on $2.75<|Y|<2.90$ and positive
near $|Y|=\sqrt8$. On this support the two axis bumps vanish.
With $Y=(U,V)=\sqrt s\,y$, the limit after the same normalization
is, by dominated convergence,
\[
 \frac{b_*}{2\pi}\int_{\R^2}
    e^{i\kappa UV}\rho(Y)\beta(U+V)\,dY\ne0 .
\]
Indeed $2UV=(U+V)^2-|Y|^2$ gives $3.75<UV<4.27$ on the
support of the integrand. The phases lie in an arc of length
less than $\pi$, and the amplitude is positive near $(2,2)$.

Replacing the coefficient $\delta$ of the bump by $\delta^3$,
keeping the background fixed, gives
$\|a_s'\|_2\lesssim\delta+\delta^3t^{1/6}$. The lower bound
becomes of order $\delta^5 s^{-13/12}$ at fixed $\delta>0$.

\lead{The dyadic gain far from the stationary disk.}
Let $I_r$ denote the same integral of the product difference, now
with cutoff $\rho(y/r)$. In the proof of Lemma~\ref{le:annulus}
its bound was
\[
 |I_r|\lesssim A D_*(A+s^{-1/4}D_*)s^{-3/2}r^{-1/2}
 = A D_*(A+s^{-1/4}D_*)s^{-5/4}2^{-j/2}.
\]
Let $r=o(1)$ and $\sqrt{s}\,r\to\infty$. Take a smooth radial
$\rho\ge0$ supported on $1<|y|<2$, positive near $(1,1)$,
and take $\beta_1\ge0$ smooth, supported sufficiently close to
$2$ and positive there. Keep $p=s^{-1/3}$ and
$\lambda_p(w)=\psi_p(w/2,w/2)$ as above.
For $0\le\theta\le1/6$ set
\[
 h=\frac{s^\theta}{s r^{3/2}},\quad w=|q|/p-1,\qquad
 a(q)=\delta\left[\chi(q)+h\beta_1(w/r)\cos(s\lambda_p(w))\right].
\]
This is one real even profile. On the bump $|\lambda_p'(w)|\asymp r$.
In local coordinates the derivative costs at most
$C\delta h(r^{-1/2}+sr^{3/2})\lesssim\delta s^\theta$.
Thus $D_*\lesssim\delta s^\theta$ and
$h=s^{\theta-1/4}(\sqrt s\,r)^{-3/2}=o(1)$.
In physical frequency the derivative costs at most
$C\delta s^\theta p^{-1/2}$, compatible with both global weights
above. The smooth background is constant
throughout the projection windows.

The axis terms cost $O(\delta^3 h r^2(sr^2)^{-2})$ by two
integrations transverse to the corresponding input, since the differentiated variable
does not occur in that bump and the rescaled phase derivative
is bounded below. The terms
with at least two bumps cost $O(\delta^3 h^2r^2)$. Relative to
$\delta^3h r/\sqrt{s}$ these costs are $O((sr^2)^{-3/2})$
and $O(s^{\theta-1/4}(\sqrt s\,r)^{-1/2})$. Both tend to zero.

In the remaining term set $u+v=rT$, $(u-v)/2=rZ$.
The Jacobian is $r^2$ and the phase divided by $r^2$
has a unique stationary point in $Z$ at zero with second
derivative tending to $-2\kappa$. At this point the total
exponential times the cosine equals
$\frac12(1+e^{2is\lambda_p(rT)})$. On the support of $\beta_1$,
$|\partial_T[\lambda_p(rT)/r^2]|\gtrsim1$ with bounded higher
derivatives. One integration by parts in $T$ eliminates the
oscillatory term in the limit. Uniform stationary phase with
parameter $sr^2$ therefore gives
\[
 \boxed{\quad
 \frac{I_r}{\delta^3s^{-3/2+\theta}r^{-1/2}}
 \ \longrightarrow\
 \frac{b_* e^{-i\pi/4}}{4\pi}\sqrt{\frac{\pi}{\kappa}}
 \int \rho(T/2,T/2)\beta_1(T)\,dT\ne0 .\quad}
\]
At $\theta=1/6$ the size is $\delta^3s^{-13/12}2^{-j/2}$.
Consequently neither the time power nor the dyadic gain can be increased uniformly in this range.
The construction is made separately for each annulus.

\end{proof}

The bump with the original coefficient has derivative norm
$\asymp\delta s^{1/3}$ on the band $p/2<|q|<2p$, by a change of
variables and $\|\beta'\|_2>0$. For a solution at these scales
\eqref{di:band} allows at most
$C(\varepsilon s^{2\nu}+\delta^3s^{1/6})$. Even with coefficient
$\delta^3$ in the bump, the derivative exceeds this bound as $s\to\infty$ at fixed positive
$\delta$. Thus the family tests the assumptions of \eqref{ann:main}
and is excluded by the localized commuting variation.
For $s=tp^3\ge1$, $p\le1$ the actual estimates are
\[
 D_*\lesssim\varepsilon p^{1/2-3\nu}s^\nu+\delta^3
 \lesssim\delta s^\nu,\qquad
 p^3|\mathcal E_s|\lesssim \delta^3 t^{-1}s^{-1/4+\nu}
\]
by \eqref{di:band} and \eqref{ann:tame}. These also hold at entry.
Even the localized bound can be tested at one time. At fixed
$p\in(0,1/4]$ use a cutoff constant one on the patch and height
$\delta s^{-1/4+\nu}$ for the bump. The same calculation with
$\kappa_p$ in place of $\kappa$ gives order
$\delta^3s^{-5/4+\nu}$ on the normalized patch.
Section~\ref{sec:exterior-sharp} tests the time evolution itself.

\subsection{The modulus discrepancy at entry}\label{sec:entry-obstruction}

Fix a solution as in Theorem~\ref{th:core}. For either branch write
$m=m_\s$, $n=n_m$ and $L_t=(3t/4)^{1/3}$, which is $L_0$ in
the introduction. For $p>0$ put $K=L_t p$, $\tau=tp^3=4K^3/3$.
Entry means $K=K_*=(3/4)^{1/3}$. Define
\[
 M_m(K)=|R_m(K)|-\sqrt{n_m}.
\]
We will use $D(K)$ for its cubic coefficient, independently of
the spatial coordinate in \eqref{D}. By \eqref{d:limit} and
\eqref{c:trace}, locally uniformly for $K>0$ at fixed data,
\[
 a_\s(t,\s K/L_t)\to R_m(K),\qquad
 |\A_\s(\s K/L_t)|\to\sqrt{n_m}.
\]
Hence the difference of the two moduli tends to $M_m(K)$.
Only the signed branch mass enters these limits.

\begin{proposition}[Failure of phase-only approximation at entry]\label{prop:obstruction}
Let $0<|m|$ be sufficiently small. There is a constant $d_*>0$
independent of the data such that
\begin{equation}\label{trans:entry}
 \lim_{t\to\infty}
 \left\{|a_\s(t,\s t^{-1/3})|-|\A_\s(\s t^{-1/3})|\right\}
 =d_*|m|^3+O(|m|^5).
\end{equation}
For $J_*=[1,4/3]$ and every real measurable phase $\vartheta_t$,
\begin{equation}\label{trans:lower}
 \liminf_{t\to\infty} t^{1/6}
 \|a_\s(t,\s p)-e^{i\vartheta_t(p)}\A_\s(\s p)\|_{L^2(p>0,\ tp^3\in J_*)}
 \gtrsim |m|^3 .
\end{equation}
On each interval $I\subset[1,\infty)$ of positive length there
exists a fixed $\tau_I\in I$ at which the absolute limiting
modulus discrepancy is at least $c_I|m|^3$ for $0<|m|\le m_I$,
where $c_I,m_I>0$ may depend on $I$.
\end{proposition}

For example, set $g_{+,0}=m\chi_0$, $g_{-,0}=0$ with $\chi_0$
real Schwartz of integral one. Then $h_0=k_0=m\chi_0$ and
\eqref{di:data} holds with $\varepsilon=C_{\chi_0}|m|$.
Keeping $\beta_0,z_0$ fixed, \eqref{initial} gives a family of
solutions with $m_+=m$ and $m_-=0$. The joint limit in this
family will follow from \eqref{trans:simult}.

\lead{The cubic term in the transition profile.}
By \eqref{c:weight-ode}, $R_m'(K)=-2i e^{iK^3/3}\widehat{Q_m^3}(-K)$
in $L^2$. To expand this derivative we compare $Q_m^3$ with $m^3\Ai^3$.
For $y\ge0$ the linear term in the Airy integral equation is
$(\tanh m)\Ai(y)$. For $S\ge y$ the kernel is bounded by
$C\Ai(y)\operatorname{Bi}(S)$ by monotonicity of
$\operatorname{Bi}/\Ai$. Since $\operatorname{Bi}\Ai^3$
is integrable there, the contraction in Section~\ref{sec:select}
gives $Q_m=m\Ai+O(|m|^3\Ai)$ and an $O(|m|^3)$ error for the
derivative at zero. For $Y\ge0$ variation of constants on $[-Y,0]$
and \eqref{c:q} give
\begin{align*}
 |Q_m(-Y)-m\Ai(-Y)|
 &\lesssim \br Y^{-1/4}\left[|m|^3+
  \int_0^Y \br S^{-1/4}|Q_m(-S)|^3\,dS\right]\\
 &\lesssim |m|^3\br Y^{-1/4}(1+\log(2+Y)).
\end{align*}
Factoring the difference of cubes provides a further
$O(|m|^2\br Y^{-1/2})$. The square of
$\br Y^{-3/4}(1+\log(2+Y))$ is integrable. Thus
$\|Q_m^3-m^3\Ai^3\|_2\lesssim|m|^5$. Plancherel and
Cauchy--Schwarz on the interval from zero to $K$ give, by
\eqref{c:common-zero},
\begin{equation}\label{trans:B3}
 \begin{aligned}
 R_m(K)&=c_0m+m^3 B_3(K)+O(|m|^5\sqrt{|K|}),\\
 B_3(K)&=-2i\int_0^K e^{iu^3/3}\widehat{\Ai^3}(-u)\,du,\qquad
 c_0=(2\pi)^{-1/2}.
 \end{aligned}
\end{equation}
The estimate uses the Fourier transform of the cube in $L^2$
throughout.

\lead{The full complex coefficient.}
Let $\gamma_E$ denote Euler's constant.
For $K\ne0$ define
\[
 \mathcal D^{(3)}(K)=B_3(K)+\frac{c_0}{12}
      +i\sg(K)c_0^3\big(\gamma_E+\log(8|K|^3)\big).
\]
We claim that
\begin{equation}\label{trans:small}
 m^{-3}\mathcal D_m\longrightarrow\mathcal D^{(3)}
          \quad\text{strongly in }L^2(\R_K)\quad(m\to0).
\end{equation}
The expansion is valid for both signs of $m$ since $Q_{-m}=-Q_m$.
Since $n_m=c_0^2m^2(1-m^2/6+O(m^4))$ and
$\Gamma(1+in)/|\Gamma(1+in)|=1-i\gamma_E n+O(n^2)$,
\begin{equation}\label{trans:C}
 C_m^{\sg K}
  =c_0m-m^3(c_0/12+i\sg(K)c_0^3\gamma_E)+O(|m|^5).
\end{equation}
For fixed $K\ne0$ expand the remaining exponential in
\eqref{def:defect}. This gives the stated pointwise limit after
division by $m^3$. The majorant \eqref{c:mass-majorant} divided by
$|m|^3$ is independent of $m$ and belongs to
$L^2(\br K^{2a}dK)$ for $0\le a<5/2$, proving
\eqref{trans:small} even with these weights. In particular the coefficient in
\eqref{intro:exact} equals
$(4/3)^{1/6}|m|^3(\|\mathcal D^{(3)}\|_2+o(1))$ as $m\to0$.
We improve the $o(1)$ to $O(m^2)$ in \eqref{trans:fifth-norm}.
The terms defining $\mathcal D^{(3)}$ must be kept together at infinity.

\subsection{The Fourier transform of the Airy cube}
By \eqref{trans:B3}, the derivative of the cubic coefficient is
determined by $\widehat{\Ai^3}$. To control the real part of the
coefficient up to the transition in Proposition~\ref{prop:obstruction},
we derive
an ordinary differential equation for this transform and compute
its data at zero.
Set $u=\Ai$, $f=u^3$ and $F=\widehat f$.
Since $f''=6u(u')^2+3yf$ and $f'''=6(u')^3+7yf'+3f$,
one more differentiation and a Fourier transform give
\[
 f^{(4)}-10y f''-10 f'+9y^2f=0,\qquad
 -9F''+10i\eta^2F'+(\eta^4+10i\eta)F=0 .
\]
The latter equation is regular even at zero. Distributional solutions are analytic, for example by reduction to a first-order system and multiplication by the inverse fundamental matrix. We need its initial data
\begin{equation}
 F(0)=A=\frac{4^{1/6}\Gamma(1/6)}{4\sqrt6\,\pi^2},
 \qquad F'(0)=iB=i\,\frac{4^{5/6}\Gamma(5/6)}{4\sqrt6\,\pi^2}.
 \label{ab}
\end{equation}

\lead{Regularization.} In this calculation $a>0$ is a regularization
parameter. Moving the Airy contour gives
\[
 \widehat{e^{ay}\Ai(y)}(\eta)=(2\pi)^{-1/2}e^{i(\eta+ia)^3/3}.
\]
In the triple convolution take $q$ to be the sum of the first
two frequencies and $z$ half their difference. The identity
\[
 \frac{(q/2+z+ia)^3+(q/2-z+ia)^3}{3}
 =\frac{(q+2ia)^3}{12}+(q+2ia)z^2
\]
reduces the $z$ integral to a Gaussian. Hence
\[
 \widehat{e^{3ay} f}(\eta)=
 \frac{1}{4\sqrt2\,\pi^2}
 \int_\R (2a-iq)^{-1/2}
 e^{i[(q+2ia)^3/12+(\eta-q+ia)^3/3]}\,dq .
\]
Use the principal square root. Write $\Phi$ for the phase in
brackets. For $|\eta|\le1$, $0<a\le1$, the exponential is bounded
and $|\partial_q\Phi|\gtrsim q^2$ on the tails. To pass to the
limit also in the first derivative, observe that for $j,\ell=0,1$
and $|q|$ large,
\[
 \left|\partial_q^\ell\left(
 \frac{(2a-iq)^{-1/2}[i(\eta-q+ia)^2]^j}{\partial_q\Phi}
 \right)\right|\lesssim |q|^{2j-5/2-\ell}.
\]
One integration by parts therefore bounds the tails $|q|>R$
of the integral and its $\eta$ derivative by $O(R^{-5/2})$ and
$O(R^{-1/2})$, respectively. Near zero the majorant $C|q|^{-1/2}$
is integrable. We may thus take $a\downarrow0$ in both improper
integrals. The limit represents $F$ since $e^{3ay} f\to f$ in $L^2$.

At $\eta=0$ the remaining phase is $-q^3/4$, the square root contributes $e^{i\pi/4}q^{-1/2}$ for $q>0$, and the derivative contributes $iq^2$. Pair positive and negative half-axes and use
\[
 \int_0^\infty q^{r-1}e^{-iq^3/4}\,dq=
 \tfrac13 4^{r/3}\Gamma(r/3)e^{-i\pi r/6},
 \qquad r=\tfrac12,\tfrac52 .
\]
In both cases the real cosine factor is $\sqrt3/2$. This proves \eqref{ab} including the sign of $F'(0)$.

\begin{proof}[Proof of Proposition~\ref{prop:obstruction}]
For small $m\ne0$ we have
$\sqrt{n_m}=c_0|m|(1-m^2/12+O(m^4))$. Factoring $c_0m$ in
\eqref{trans:B3} before taking the modulus gives, uniformly on
compact $K$ intervals,
\begin{equation}\label{d}
 M_m(K)=|m|^3 D(K)+O(|m|^5),\qquad
 D(K)=c_0/12+\re B_3(K).
\end{equation}

Thus $D(K)=\re\mathcal D^{(3)}(K)$ for $K\ne0$.
By the equation for $F$, $D$ is even and real analytic across zero.
We show that it is positive through entry.

Let $\theta=4K^3/27$. The substitution $H(K)=e^{5iK^3/27}F(-K)$ gives
\[
 H''+\tfrac{16}{81}K^4 H=0,\quad H(0)=A,\quad H'(0)=-iB,\qquad
 D'(K)=2\im(e^{i\theta}H(K)).
\]
Temporarily write $H=A c-iB d$ for the real basis with initial data $(1,0)$ and $(0,1)$ respectively. Up to $K=1$, hence through $K_*=(3/4)^{1/3}$, one has $c\ge0$ and $0\le d\le K$. Indeed until a first zero, concavity and integration twice give
\[
 1\ge c(K)\ge1-\tfrac{16}{81}K^6/30,\qquad
 K\ge d(K)\ge K-\tfrac{16}{81}K^7/42,
\]
excluding such a zero. Since $0\le\theta\le4/27$, the first bound
and $\sin\theta\ge\theta(1-\theta^2/6)$ give
$c(K)\sin\theta\ge(49/50)\theta$. Integrating the formula for
$D'$ gives
\[
 \frac{D(K)}B\ge\frac{D(0)}B-K^2+
       \frac{2}{27}\frac{49}{50}\frac AB K^4
   >\frac78-K^2+\frac{2}{27}\frac{49}{50}\frac95 K^4>0
 \qquad (0\le K\le1).
\]
The last polynomial decreases on this interval. To check the
constants, log convexity yields
$G=\Gamma(5/6)=\tfrac65\Gamma(11/6)\le
 \tfrac65(\sqrt\pi/2)^{1/3}<231/200$. By reflection and
$157/50<\pi<22/7$,
\[
 (A/B)^6=\frac{\pi^6}{4G^{12}}>(9/5)^6,\qquad
 (D(0)/B)^6=\frac{\pi^9}{27648G^6}>(7/8)^6 .
\]
This proves \eqref{trans:entry} with $d_*=D(K_*)$.
The time limit is taken for fixed $m$. If $I$ has positive
length, real analyticity and $D(0)>0$ give a point with
$4K^3/3\in I$ where $D(K)\ne0$. At this point \eqref{d} proves
the last assertion for $|m|$ sufficiently small depending on $I$.

On $J_*=[1,4/3]$ we have $K_*\le K\le1$. By \eqref{d} the
limiting modulus discrepancy is at least $c |m|^3$ there for
all sufficiently small $m\ne0$. Uniform convergence for fixed
data gives half this bound at all sufficiently large times.
Taking the reverse triangle inequality and using
$dp=t^{-1/3}\,d(\tau^{1/3})$ proves \eqref{trans:lower}.
\end{proof}

The norm in \eqref{trans:lower} can be minimized at each time
by aligning the phases wherever both factors are nonzero.
We compute the optimal coefficient, also for unbounded sets of
scaled frequencies, in Proposition~\ref{prop:best-phase}.

\lead{Rational check.}
For a numerical enclosure of $d_*=D(K_*)$, integrate the power
series for $c(K_*x)$ and $d(K_*x)/K_*$ against $\sin(x^3/9)$ and
$\cos(x^3/9)$, respectively, on $[0,1]$. The rescaled equation is
$z''=-x^4z/9$. All four alternating series have decreasing terms
there. Bounding the two gamma values as described below gives
\[
 \boxed{\quad 0.00637323662266392794 < D(K_*) < 0.00637323662266392795 .\quad}
\]

For reproducibility, the recursion for a basis series $\sum a_l x^l$ of the rescaled equation is $a_l=-a_{l-6}/(9l(l-1))$ for $l\ge6$, starting from $1$ or $x$. Index the nonzero terms
in each of the four alternating series by $j=0,1,\ldots$ and truncate
at $j=11$ and $j=12$. The powers in the two basis series are $6j$
and $6j+1$, respectively. All lower polynomials are nonnegative on $[0,1]$ so that products of the corresponding lower and upper polynomials bound the integrals. For $k=1,5$ use
\[
 \Gamma(k/6)=6\int_0^\infty x^{k-1}e^{-x^6}\,dx .
\]
On $[0,2]$ Taylor's formula with a signed remainder gives lower and
upper sums through orders 251 and 250 in $x^6$. The remaining integral
including the factor six is at most $2^{k-6}e^{-64}$. One can bound
$e^{-64}$ above by the reciprocal of $\sum_{j=0}^{149}64^j/j!$.
For $\pi$ use Machin's identity
$\pi=16\arctan(1/5)-4\arctan(1/239)$ with alternating sums through
indices 41 and 42, starting at zero. Bracket positive roots by
integer bisection to within $10^{-50}$. The same calculation gives
$A>0.072$, $B<0.0371$ and
$D(0)>0.0332$. Thus for $0\le K\le1$ the preceding integral
inequality even gives
\[
 D(K)\ge 0.0332-0.0371K^2+\frac{2}{27}\frac{49}{50}\,0.072K^4
       >0.0013 .
\]
Positivity already followed analytically above.

\subsection{The cubic coefficient at large scaled frequency}\label{sec:cubic-tail}

We first take the cubic coefficient at fixed $K$ and then let
$K\to+\infty$. Write $b_0=c_0^3=(2\pi)^{-3/2}$.
Put $z=4K^3/27=\tau/9$ for $K>0$. Substituting $H=\sqrt K\,h(z)$
gives Bessel's equation with index $1/6$. The two initial
conditions, using $\Gamma(1/6)\Gamma(5/6)=2\pi$, give
\[
 H(K)=\frac{\sqrt K}{6\pi}(J_{-1/6}(z)-iJ_{1/6}(z)).
\]
Indeed the constant term and slope are respectively
\[
 \frac{(2/27)^{-1/6}}{6\pi\Gamma(5/6)}=A,\qquad
 -i\frac{(2/27)^{1/6}}{6\pi\Gamma(7/6)}=-iB .
\]
In the \href{https://dlmf.nist.gov/10.17.E3}{Bessel expansions} the phases are $z-\pi/6,z-\pi/3$.
The first correction to each cosine is its sine divided by
$9z$, because $-(4(1/6)^2-1)/8=1/9$. Thus
\[
 e^{iz}H(K)=\frac{b_0}{K}\left[
 \frac32(1+i/\tau)-\frac{i\sqrt3}2e^{2i\tau/9}(1-i/\tau)
 +O(\tau^{-2})\right].
\]
For the full cubic coefficient, $B_3'=-2ie^{iz}H$.
Using $dK/d\tau=K/(3\tau)$ and differentiating the logarithm
in $\mathcal D^{(3)}$ cancels the imaginary $1/\tau$ term.
Consequently
\begin{equation}\label{trans:db}
 \frac{d}{d\tau}\mathcal D^{(3)}(K(\tau))
 =b_0\left[\tau^{-2}-
 \frac{e^{2i\tau/9}}{\sqrt3\,\tau}(1-i/\tau)+O(\tau^{-3})\right].
\end{equation}
Here $K(\tau)=(3\tau/4)^{1/3}$.

\lead{Integration from infinity.}
Passing to the pointwise limit in \eqref{c:mass-majorant} after division by
$|m|^3$ fixes zero as the constant at infinity. For frequency
$a=2/9$, two integrations by parts give
$\int_\tau^\infty e^{iav}dv/v=-e^{ia\tau}/(ia\tau)+O(\tau^{-2})$.
One suffices for the oscillation divided by $v^2$. Integrating
\eqref{trans:db} with the negative sign from the upper endpoint gives
\begin{equation}\label{trans:complex}
 \boxed{\quad
 \mathcal D^{(3)}(K)=\frac{b_0}{\tau}
    \left[-1+\frac{3i\sqrt3}2 e^{2i\tau/9}\right]
            +O(\tau^{-2}) .\quad}
\end{equation}
The two amplitudes have different absolute values. Thus
$|\mathcal D^{(3)}(K)|\asymp\tau^{-1}$ at infinity, whereas
its real part
\[
 D(K)=-\frac{b_0}{\tau}
       \left[1+\frac{3\sqrt3}{2}\sin(2\tau/9)\right]+O(\tau^{-2})
\]
changes sign infinitely often. In Section~\ref{sec:fixed-mass}
we compute the additional logarithmic phase at fixed nonzero mass.

\lead{Independent normalization.}
To determine both integration constants without using
\eqref{c:mass-majorant}, write
\[
 W(z)=z^{-1/2}e^{iz}(J_{-1/6}(z)-iJ_{1/6}(z)),\qquad
 B_3(K)=-\frac{i\sqrt3}{6\pi}\int_0^{4K^3/27} W(v)\,dv .
\]
At zero $W=O(z^{-2/3})$. At infinity the leading term is
$\sqrt3 c_0/z$ plus a constant times $e^{2iz}/z$, followed
by $O(z^{-2})$. Only the real leading term requires subtraction
in the complex integral. For $\lambda=\pm1/6$ and
$1/6<\mu<1/2$ use
\begin{align*}
 I_\lambda(\mu)&=\int_0^\infty z^{\mu-1}e^{iz}J_\lambda(z)\,dz\\
 &=\frac{2^{-\mu}e^{i\pi(\mu+\lambda)/2}}{\sqrt\pi}
      \frac{\Gamma(\mu+\lambda)\Gamma(1/2-\mu)}
           {\Gamma(1+\lambda-\mu)} .
\end{align*}
Both endpoints are absolutely integrable in this strip. To
recover the second line insert $e^{-az}$, $a>0$, and use the
\href{https://dlmf.nist.gov/10.9.E4}{Poisson integral}
\[
 J_\lambda(z)=\frac{(z/2)^\lambda}{\sqrt\pi\,\Gamma(\lambda+1/2)}
 \int_{-1}^1 e^{izt}(1-t^2)^{\lambda-1/2}\,dt .
\]
Integrating $z$ first gives
$\Gamma(\mu+\lambda)(a-i(1+t))^{-\mu-\lambda}$. For the limit
the powers of $1+t$ and $1-t$ are $-\mu-1/2$ and $\lambda-1/2$,
both greater than $-1$. Substitution $v=(1+t)/2$ yields
$2^{\lambda-\mu}\mathrm B(1/2-\mu,\lambda+1/2)$ for the
remaining real integral. Together with the Poisson constant
this proves the formula.

\lead{Cancellation at the endpoint.}
Write $\rho=1/2-\mu$. For $x=1/2+\lambda$ the individual
expansion is
\[
 I_\lambda(1/2-\rho)=c_0 e^{i\pi x/2}
 \left[\rho^{-1}+\log2-\gamma_E-2\psi_0(x)-i\pi/2+O(\rho)\right].
\]
Here $\psi_0$ is the digamma function. Its reflection and
triplication identities give
\[
 \psi_0(2/3)-\psi_0(1/3)=\pi/\sqrt3,\qquad
 \psi_0(2/3)+\psi_0(1/3)=-2\gamma_E-3\log3 .
\]
Since $e^{i\pi/6}-ie^{i\pi/3}=\sqrt3$,
\[
 \int_0^\infty v^{-\rho} W(v)\,dv
 =I_{-1/6}(\mu)-iI_{1/6}(\mu)
 =\sqrt3 c_0\left[\rho^{-1}+\gamma_E+\log54-i\pi/6+O(\rho)\right].
\]
The imaginary part tends to $-\pi/(2\sqrt{6\pi})$.
To pass to the endpoint in the full integral subtract
$\sqrt3 c_0\mathbf1_{v\ge1}/v$ from $W$ before taking the limit.
This removes exactly $\sqrt3 c_0/\rho$. The remaining tail from
$z\ge1$ costs $O(z^{-1})$ uniformly for $0\le\rho\le1/6$ by
one integration by parts on $v^{-1-\rho}e^{2iv}$. The integral
near zero is dominated by $Cv^{-5/6}$. It follows that
\[
 B_3(K)=-c_0/12-i b_0\big(\gamma_E+\log(8K^3)\big)+O(K^{-3}),
 \qquad K\to+\infty,
\]
since $54z=8K^3$. This verifies the normalization of the entire
complex discrepancy and supplies an independent boundary
condition for \eqref{trans:db}.
\subsection{Sharpness of the exterior exponent for prepared solutions}\label{sec:exterior-sharp}

We now test the power $1/4-\nu$ in \eqref{di:rem} and
\eqref{intro:uniform} along solutions. We adapt the bump from
Proposition~\ref{prop:saturation} to the initial Fourier profile,
choosing its height so that the first derivative of the profile
has $L^2$ norm $O(\varepsilon)$.
Its contribution to the change of modulus over $[T,(1+c)T]$
gives a lower bound with power $1/4$. The estimates below concern
uniformity over the data in \eqref{di:data} with the cubic factor
$\varepsilon^3$ retained.

\begin{proposition}\label{prop:exterior-sharp}
Fix $|\beta_0|<\pi/2$ and $z_0\in\R$ as in the construction of
\eqref{initial}. As $T\to\infty$, take either a fixed $p\in(0,1/4]$
or $p=p_T>0$ tending to zero, with $S=Tp^3\to\infty$ in both
cases. There are constants $c,c_1>0$ independent of $T$ and,
for each sufficiently large $T$, real Schwartz factors satisfying
\eqref{di:data} with $m_+=m_-=0$ and $\varepsilon\asymp T^{-2}$
such that the corresponding solution satisfies
\begin{align}
 |\mathcal R_+(T,q)|&\gtrsim \varepsilon^3p^{3/2}T^{-1}S^{-1/4},
       \label{sharp:rem}\\
 |a_+((1+c)T,q)|-|a_+(T,q)|&\gtrsim \varepsilon^3p^{3/2}S^{-1/4}
       \label{sharp:change}
\end{align}
uniformly on the interval
\[
 I_{T,p}=\{p(1+\lambda/\sqrt S)\colon |\lambda|\le c_1\}.
\]
Here $\mathcal R_+$ is the remainder in \eqref{di:ode}.
For fixed $p$ the same solutions also satisfy
\begin{equation}\label{sharp:fixed}
 |\A_+(q)|-|a_+(T,q)|\gtrsim \varepsilon^3p^{3/2}S^{-1/4}
 \qquad(q\in I_{T,p}).
\end{equation}
\end{proposition}

For fixed $p$, $\Lambda(T,q)\asymp S$ and $\mathfrak w(T,q)\asymp1$
on this interval. Consequently no fixed exponent greater than $1/4$
is possible uniformly in \eqref{di:rem} or in the exterior part of
\eqref{intro:uniform}. For the latter, \eqref{sharp:fixed} applies
even if the phase of the comparison wave is arbitrary.

When $p$ tends to zero, \eqref{sharp:change} implies that at $q=p$
the error against any common comparison modulus is at least half
the change at one of the two times. For instance, one may choose
dyadic $p\asymp1/\log T$, so $p^{3/2}$ decays more slowly than
any positive power of $S^{-1}$. For $p=T^{-b}$, $0<b<1/3$,
the factor is exactly $S^{-3b/(2(1-3b))}$.

\begin{proof}
\lead{Preparation.}
Use $\omega=\omega_+$, $\eta=T^{-2}$ and set
\[
 \kappa_*=\lim_{T\to\infty}\frac{\omega''(p)}p>0.
\]
This is $3/2$ when $p\to0$. Choose an even real smooth cutoff
$\chi$ supported in sufficiently small neighborhoods of $\pm1$
and equal to one near both points. Fix a nonnegative, nonzero,
smooth bump $\rho$ supported sufficiently close to $Z_0>0$ with
$\kappa_* Z_0^2/4=5\pi/2$. Put
\[
 A_T(k)=\sqrt p\left[\chi(k/p)+S^{-1/4}
           \rho\big(\sqrt S(|k|/p-1)\big)\right].
\]
Prescribe $\widehat v_0=\eta A_T$, $h_0=J^{-1}v_0$ and
$k_0=v_0-h_0 h_0'/(4+h_0^2)$. Thus
$a_+(0)=\eta A_T$ and $a_-(0)=0$. The functions
$g_{\s,0}=(k_0+\s h_0)/2$ are real Schwartz. Both $v_0,h_0$ have
zero integral, and $v_0-k_0=\dx\log(1+h_0^2/4)/2$ has zero
integral as well.

For large $T$ the support of $A_T$ stays in a fixed compact set, and
$\|A_T\|_2\lesssim p$, $\|A_T'\|_2\lesssim1$. Indeed the derivative
of the bump costs at most
$C\sqrt p\,S^{-1/4}(\sqrt S/p)^{1/2}=C$.
This derivative is supported where $\chi(k/p)=1$, so the
derivative of $\sqrt p\,\chi(k/p)$ alone gives
$\|A_T'\|_2\ge\|\chi'\|_2>0$. Thus $\|v_0\|_{H^{20}}+\|h_0\|_{H^{21}}+
\|xv_0\|_{H^1}+\|xh_0\|_{H^2}\lesssim\eta$ by Plancherel.
The additional term in $k_0$ costs $O(\eta^2)$ also in the
weighted norm, by putting $x$ on $h_0$ and using the product rule.
In particular $\|x k_0\|_2\gtrsim\eta$, and \eqref{di:data} holds with $\varepsilon=C\eta$ for a fixed
large $C$. Proposition~\ref{prop:constructchart} gives the datum
\eqref{initial} with the prescribed center and spatial limits.

\lead{Comparison with the cubic on free waves.}
Write $(h^0,v^0)$ for the free fields from the profiles
$(A_T,0)$, so $\widehat v^0=e^{-it\omega}A_T$ and
$h^0=J^{-1}v^0$. Let $\mathcal C_T(t,q)$ be the cubic contribution
to $\partial_t a_+(t,q)$ in \eqref{di:split} evaluated on these fields,
including the outer derivative and the output oscillation.
Fix $M>1$. By \eqref{di:sob} and the definition of $v$,
$\|v\|_{H^{20}}+\|h\|_{H^{21}}\lesssim\eta$. Consequently
\eqref{di:split} gives, for $0\le t\le MT$,
\[
 \|\br{\xi}\partial_t a_\s\|_2\lesssim\eta^3,\qquad
 |\partial_t a_\s(t,k)|\lesssim |k|\eta^3\quad(|k|\le1).
\]
Indeed the local products in the cubic flux have $H^3$ norm
$O(\eta^3)$, and $\|\mathcal P\|_{H^3}\lesssim\eta^5$ by the same
Sobolev product estimates. This allows one derivative for the
multiplier $J$ on $h^2v$ and one for the outer derivative.
For the pointwise estimate take the $L^1$ norm of each local
product, with two factors in $L^2$ and the rest in $L^\infty$,
keeping $j(k)$ on the output of $h^2v$. Integrate in time and
use $v=F_++F_-$ and $h=J^{-1}(F_+-F_-)$ to get
\[
 \|h-\eta h^0\|_{H^2}+\|v-\eta v^0\|_{H^1}\lesssim_M T\eta^3 .
\]
For the cubic difference use the same $L^1$ estimate with the
difference in $L^2$. This uses at most two derivatives on $h$.
It follows that, on $I_{T,p}$,
\[
 \partial_t a_+(t,q)=\eta^3\mathcal C_T(t,q)+O_M(pT\eta^5).
\]
Choose $c_1$ small enough that $\rho(\lambda)=0$ for
$|\lambda|\le c_1$. Here $a_+(t,q)=\eta\sqrt p+O_M(pT\eta^3)$.
Consequently $\overline{a_+}/|a_+|=1+O_M(\sqrt p\,T\eta^2)$,
and hence
\begin{equation}\label{sharp:mod}
 \partial_t|a_+(t,q)|=\eta^3\re\mathcal C_T(t,q)+O_M(pT\eta^5).
\end{equation}
The error divided by $\eta^3p^{9/2}S^{-5/4}$ is
$O_M(T^{-7/4}p^{1/4})$, which tends to zero also when $p$ shrinks.

\lead{The three resonant contributions.}
Put $t=\tau T$, $1\le\tau\le M$. For our compact frequency support
the only triples adding to $q$ have two inputs near $p$ and one
near $-p$. The three permutations give identical integrals
by symmetry and unit absolute Jacobian. In one of them use the
inputs $q+pu,q+pv,-q-p(u+v)$. Define
\[
 \psi(u,v)=p^{-3}[\omega(q)-\omega(q+pu)-\omega(q+pv)
                                  +\omega(q+p(u+v))],
 \qquad \kappa_q=\omega''(q)/p .
\]
The frequency Jacobian, symbol scaling and three amplitude
factors supply $p^2p(\sqrt p)^3=p^{9/2}$ outside the integral.
Let $b$ be the symmetrized symbol divided by $p$, multiplied
by a smooth cutoff supported in a small disk about zero and
equal to one on the support of this permutation. The resonant symbol computation following \eqref{di:saddle}
gives $b(0)=-i\kappa_q/3$. With $f$ defined by
\[
 f(w)=\chi(q/p+w)+S^{-1/4}\rho(\lambda+\sqrt S\,w),
\]
the contribution of this permutation is
\[
 \frac{p^{9/2}}{2\pi}\iint e^{i\tau S\psi(u,v)} b(u,v)
                      f(u)f(v)f(u+v)\,du\,dv .
\]
On this patch the support lies in a fixed small saddle disk by
the choice of $\chi$. The phase and symbol meet the hypotheses
of Lemma~\ref{le:annulus}. Indeed $q/p\to1$ and
$\omega''(q+pw)/p$ is uniformly smooth and bounded below by a
positive constant for small $|w|$. Hence $\psi_u$ and $\psi_v$
are respectively $v$ and $u$ times smooth positive factors
bounded away from zero. The symbol is uniformly smooth since its
output factor is proportional to $q$ before division by $p$.
Also $\kappa_q\to\kappa_*$ uniformly on our output interval.

After removing the factor $p^{9/2}$, the product of the three
$\chi$ factors contributes $-i/(3\tau S)+O_M(S^{-2})$ by smooth
stationary phase, since the Hessian has determinant $-\kappa_q^2$
and signature zero. Any two of $u,v,u+v$ form a coordinate
system of unit absolute Jacobian. Hence terms with at least two
bumps cost $O(S^{-3/2})$ by their area and heights.
For a single bump in $u$ we have
$|\psi_v|\gtrsim |u|\asymp S^{-1/2}$, with $\psi_v/u$ uniformly
smooth and positive. Two integrations in $v$ give a gain
$O(S^{-1})$. Including the width and height costs $O(S^{-7/4})$.
The same holds for the bump in $v$.

For the last bump put $Z=\sqrt S(u+v)$ and $z=(u-v)/2$.
The Jacobian is $S^{-1/2}$. For $Z$ in a fixed compact set the
unique critical point in $z$ is zero, since the two positive
inputs there have equal velocities and $\omega'$ is strictly
increasing in this range. At this point
\[
 S\psi=\kappa_q Z^2/4+O(S^{-1/2}),\qquad
 \psi_{zz}=-2\kappa_q+O(S^{-1/2}).
\]
Both other cutoffs equal one there. Apply stationary phase
in $z$ as in the proof of Lemma~\ref{le:annulus}, uniformly in
$Z,\lambda,\tau$. The curvature contributes
$e^{-i\pi/4}\sqrt{\pi/(\tau S\kappa_q)}(1+O(S^{-1/2}))$.
Including the height $S^{-1/4}$, the Jacobian and all three
permutations gives
\begin{align}
 \mathcal C_T(\tau T,q)
   &=p^{9/2}\left[-\frac{i}{\tau S}
          +3 S^{-5/4}\big(L(\tau,\lambda)+o_M(1)\big)\right],
          \label{sharp:cubic}\\
 L(\tau,\lambda)
   &=\frac{-i\kappa_*e^{-i\pi/4}}{6\pi}
       \sqrt{\frac{\pi}{\tau\kappa_*}}\int_\R
         e^{i\tau\kappa_*Z^2/4}\rho(Z+\lambda)\,dZ .\nonumber
\end{align}
Here the error is uniform for $|\lambda|\le c_1$ and $1\le\tau\le M$.

\lead{A lower bound between two times.}
The real part of $-i e^{-i\pi/4} e^{i\tau\kappa_*Z^2/4}$ is
$\sin(\tau\kappa_*Z^2/4-\pi/4)$. It is positive near
$(\tau,Z)=(1,Z_0)$. Choose the bump support, $c_1$ and $c>0$
so that $\re L$ is bounded below by a positive constant for
$1\le\tau\le1+c$. By \eqref{sharp:mod} and \eqref{sharp:cubic}
with $M\ge1+c$,
\[
 \partial_t|a_+(t,q)|\gtrsim \eta^3p^{9/2}S^{-5/4}
        \qquad(T\le t\le(1+c)T,\ q\in I_{T,p}).
\]
Integration in $t$ and $Tp^3=S$ give \eqref{sharp:change}.

In \eqref{di:ode} the resonant term has zero radial component.
All other leading terms involve $a_-(t,q)$ or $a_\s(t,q/3)$,
which vanish initially and are $O_M(pT\eta^3)$ by the pointwise
estimate above. Thus at $t=T$ their contribution is
$O((pT\eta^3)^3/T)=O(pT\eta^5)$.
The radial projection of $\mathcal R_+$ therefore gives
\eqref{sharp:rem}. These two conclusions use only
finite-time comparison with the free waves and the uniform
Sobolev estimate.

\lead{The specified time for a fixed exterior frequency.}
Now keep $p$ fixed. For each fixed $M>1$, integrating
\eqref{sharp:mod} and \eqref{sharp:cubic} gives
\[
 \frac{|a_+(MT,q)|-|a_+(T,q)|}{\eta^3p^{3/2}S^{-1/4}}
   =3\int_1^M\re L(\tau,\lambda)\,d\tau+o_M(1).
\]
Replacing $|a_+(MT,q)|$ by $|\A_+(q)|$ on the left costs
at most $C_p M^{-1/4}$ in the limit superior as $T\to\infty$
by \eqref{intro:uniform}. Indeed $MTq^3\asymp MS$ and
$\nu=C\varepsilon^2=O(T^{-4})$ gives $(MS)^\nu\to1$ at fixed $M$.
The constant $C_p$ is independent of $M$. The division by
$p^{3/2}$ here is why we keep $p$ fixed in this last step.

For $x=\kappa_*Z^2/4$ near $5\pi/2$, two integrations by parts give
\[
 \int_1^\infty \tau^{-1/2}\sin(x\tau-\pi/4)\,d\tau
   =\frac{\cos(x-\pi/4)}x+E(x),\qquad |E(x)|\le x^{-2}.
\]
Indeed the second boundary term costs $1/(2x^2)$ and the integral
of the absolute second derivative of $\tau^{-1/2}$ is $1/2$.
One integration by parts bounds the tail from $M$ by
$2M^{-1/2}/x$. Hence the improper integral is uniformly convergent
and strictly positive on a small fixed neighborhood. Reducing the
bump support and $c_1$ if necessary, we may let $M\to\infty$
after $T\to\infty$ to obtain
\[
 \frac{|\A_+(q)|-|a_+(T,q)|}{\eta^3p^{3/2}S^{-1/4}}
   =3\int_1^\infty\re L(\tau,\lambda)\,d\tau+o(1)
\]
uniformly for $|\lambda|\le c_1$. The integral has a
positive lower bound there since $\rho$ is nonnegative and nonzero. This proves \eqref{sharp:fixed}.
\end{proof}

\lead{Averaging over the output.}
For fixed $p$ the interval $I_{T,p}$ has length $2c_1p/\sqrt S$
and lies inside $[P,2P]$ for $P=2p/3$ and large $T$.
By \eqref{sharp:fixed},
\begin{align*}
 \big\||a_+(T,q)|-|\A_+(q)|\big\|_{L^2_q(P\le q\le 2P)}
 &\ge \big\||a_+(T,q)|-|\A_+(q)|\big\|_{L^2_q(I_{T,p})}\\
 &\gtrsim \varepsilon^3p^2S^{-1/2}.
\end{align*}
Thus $1/2$ is the limiting uniform time exponent on such a fixed
shell both for the modulus in \eqref{tr:low} and for the complex
error in the \hyperref[tr:complex]{refinement} of Section~\ref{tr:moduli}.
Indeed, for every real measurable phase $\vartheta$ we have
\[
 \|a_+(T,q)-e^{i\vartheta(q)}\A_+(q)\|_{L^2_q(I_{T,p})}
 \gtrsim \varepsilon^3p^2 S^{-1/2}.
\]
For $p\to0$, take the $L^2_q(I_{T,p})$ norm of the change in
\eqref{sharp:change} before applying the triangle inequality.
For any common comparison modulus, at least one of the two times
then gives the same lower bound in this norm.

The data and their sizes vary with $T$. This argument leaves open
the removal of the loss $\nu$ in \eqref{intro:uniform} and gives
no lower bound along a single fixed solution. Both transition
corrections vanish since $m_+=m_-=0$. The lower bound on
$I_{T,p}$ decays too fast to establish sharpness of the corrected
whole-line estimate \eqref{intro:corrected}.
\subsection{A pointwise estimate through the transition}\label{sec:point-transition}

The estimate \eqref{c:strong-error} compares the full transition
correction in $L^2$. We now obtain a pointwise estimate uniform
through entry and down to arbitrarily small nonzero frequencies. Using
\eqref{d:limit} and \eqref{c:trace} separately would give an error
linear in $\varepsilon$. To recover the cubic factor we compare
changes at fixed physical frequency as in Section~\ref{sec:transition-error}.

Write $m=m_\s$, $n=n_m$, $L_t=(3t/4)^{1/3}$ and
$E_t^*(K)=E_\s(t,\s K/L_t)$. For $K>0$ let
\[
 \mathcal R_K(z)=z e^{-i|z|^2\log(8K^3)},\qquad
 d(K)=\mathcal R_K(C_m),\qquad
 V_t(K)=\mathcal R_K(\A_\s(\s K/L_t)).
\]
Extend $d,V_t$ by conjugation to negative $K$. Thus
$E_t^*=A_{\s,t}-V_t$ and $\mathcal D_m=R_m-d$. Put
$D_t(K)=|A_{\s,t}(K)|-|\A_\s(\s K/L_t)|$.

\begin{proposition}\label{prop:point-transition}
Under the hypotheses of Theorem~\ref{th:core}, for $t\ge1$,
$K\ne0$ and $p=|K|/L_t$,
\begin{equation}\label{trans:pall}
 |E_t^*(K)-\mathcal D_m(K)|\lesssim
 \varepsilon^3\min\big(p^{3/8-3\nu/2},t^{-1/12+\nu/3}\big).
\end{equation}
For any $K_0>0$ and $I=(0,K_0]$ one has
\begin{equation}\label{trans:point}
 \sup_{K\in I}\big(
  |E_t^*(K)-\mathcal D_m(K)|+|D_t(K)-M_m(K)|\big)
     \lesssim_I \varepsilon^3 t^{-1/8+\nu/2}.
\end{equation}
In particular, if $0<\varepsilon\le C|m|$, then uniformly on $I$
\begin{equation}\label{trans:simult}
 \frac{|a_\s(t,\s K/L_t)|-|\A_\s(\s K/L_t)|}{|m|^3}
       =D(K)+O_{I,C}\big(m^2+t^{-1/8+\nu/2}\big).
\end{equation}
\end{proposition}

Consequently the lower bound at entry in
Proposition~\ref{prop:obstruction} holds for all sufficiently large
$t$ and all sufficiently small nonzero $|m|$, with independent
thresholds for $\varepsilon\le C|m|$ at fixed $C$. The same is true on $J_*=[1,4/3]$.
For general data the normalized time error in \eqref{trans:simult}
carries the factor $(\varepsilon/|m|)^3$.

\begin{proof}
Here $s$ denotes physical time. Put $L=L_s$, $b=1/6-\nu$,
$B=c_1 L^{1/3}$ with $c_1$ a small fixed constant and
$\Phi_s(k)=s(\omega_+(k/L)-2k/L)$, $\Phi_{\rm A}(k)=k^3/3$.
Let $\mathcal F_s$ be the scaled flux difference in \eqref{c:time-F}.
We first prove, for large $s$ and $0<q\le B/100$,
\begin{equation}\label{trans:flux}
 |\mathcal F_s(q)|\lesssim \varepsilon^3
   \left[s^{-b}\br q^{-1/2}\log(2+q)+B^{-2+3\nu}\right].
\end{equation}
The following comparison also constructs the continuous
representative used for the limiting flux.

\lead{Truncating the scaled flux.}
At physical output $\xi=\s p$ with $p=q/L$, the first term
in \eqref{c:time-F} equals
\[
 \s L^2 e^{is\omega_\s(\s p)}
          \widehat{\mathcal C_\s+\mathcal P}(s,\s p).
\]
Use $k_i=\s L \xi_i$, $\sum k_i=q$ and
$\rho=(\sum k_i^2)^{1/2}$. The Jacobian cancels $L^2$. The three inputs in the scaled
convolution are $a_{\s_i}(s,\s k_i/L)$ with $k_3=q-k_1-k_2$.
In the cubic convolution insert a smooth cutoff $\zeta(\rho/B)$ equal
to one for $\rho\le B$ and zero above $2B$.
The omitted part costs $C\varepsilon^3B^{-2+3\nu}$, as follows.
For physical shells $N\gtrsim B/L$ below one, the input size
is much larger than $p$, so there are no saddles. The last
three low-shell estimates in Section~\ref{sec:nonstat} bound the contribution
to $\partial_s a_\s$ by
$C\varepsilon^3 p(sN)^{-1}(sN^3)^{-1/3+\nu}$ per shell. The proof requires
$sN^3\gtrsim1$ and separation, both valid even if $sp^3<1$.
On each rescaled shell the additional cutoff has
uniformly bounded derivatives. In \eqref{di:split} the outer
derivative and the coefficient $-1/4$ give a factor $-i\s p/4$.
Multiplying the bound by $4L^2/p$ to recover the scaled flux gives $C\varepsilon^3(LN)^{-2+3\nu}$, summable as claimed. For $N\gtrsim1$
the high-frequency estimates of Section~\ref{sec:nonstat}
retain the factor $p$ and hence a scaled cost $C\varepsilon^3 L^2s^{-1-1/4+\nu}$.
The full quintic term costs $C\varepsilon^5 L^2 s^{-3/2}\log(2+s)$ by
the estimate following \eqref{di:split}. Each of these is admissible.

\lead{The other branches.}
Inside the cutoff each input profile
$a_{\s_i}(s,\s k_i/L)$ has supremum and $L^2$ derivative in
$k_i$ bounded by $C\varepsilon$. Indeed in the derivative estimate
of \eqref{di:boot} the change of variables gives a factor $L^{-1/2}$
which cancels the growth $s^{1/6}$. The symbol here is the
bracket in Section~\ref{sec:geometry} multiplied by $\s$, with the output
derivative removed. For a mixed triple choose opposite branches
and move one frequency against the other. The phase derivative
is at least $4s/L$ in modulus and its next derivative is
$O(B)$ by the bound on $\omega''$. The symbol and the cutoff
have size $O(1)$ and scaled derivatives $O(1/B)$ in the $k_i$.
One integration by parts therefore costs
$C\varepsilon^3 L^{-2}(B+B^{3/2})$. For the differentiated profile
use the $L^1$ cost $C\varepsilon\sqrt B$ in its own variable and the
length $CB$ in an independent variable. For three opposite
inputs the constant terms of the symbol cancel, leaving
$O(B^2/L^2)$. Absolute integration gives $C\varepsilon^3 B^4/L^2$,
which is $O(\varepsilon^3B^{-2})$.

\lead{The limiting truncated cubic.}
For equal input signs $\s_i=\s$ the linear terms cancel.
The phase is $\Phi_s(q)-\sum_i\Phi_s(k_i)$ and the symbol
is $2+O(\rho^2/L^2)$. Define
\[
 U_B(q)=\frac{2}{2\pi}\iint \zeta(\rho/B)
    e^{i(\Phi_{\rm A}(q)-\sum_i\Phi_{\rm A}(k_i))}
                 \prod_i R_m(k_i)\,dk_1dk_2 .
\]
We compare the retained contribution with $U_B$. For
$|k|\le 2B$, put $Y_s(k)=A_{\s,s}(k)-R_m(k)$.
The common value at zero and the vanishing of $H_s$ in \eqref{harm:pair}
on this range give
\[
 \|Y_s'\|_{L^2(-2B,2B)}\lesssim\varepsilon s^{-b},\qquad
 |Y_s(k)|\lesssim\varepsilon\sqrt{|k|}s^{-b}.
\]
Both $A_{\s,s}$ and $R_m$ are $O(\varepsilon)$ there. On
$|k|\asymp r\ge1$ the derivative of $R_m$ costs
$C|m|^3r^{-1/2}$ in $L^2$ by \eqref{c:weight-ode} and \eqref{c:cube-tail}.

For $\rho\lesssim1$ use absolute integration, with phase and
symbol errors $O(L^{-2})$. For $1\lesssim\rho\sim r\le 2B$
use smooth dyadic pieces and coordinates $k_i=r x_i$.
Telescope the product of the three profiles and the multiplier,
including in the latter the exponential of the difference of
the two phases.
For a changed input the gain in supremum and in $L^2$ of one
$x_i$ derivative is
\[
 \|Y_s(r\,\cdot)\|_\infty+\|\partial_x Y_s(r\,\cdot)\|_2
       \lesssim \varepsilon g_r,\qquad g_r=\sqrt r\,s^{-b},
\]
on the projection intervals, by rescaling the $L^2$ estimate
and integrating from zero. For a changed phase or
symbol the smooth multiplier gains $C g_r$ in any fixed
$C^j$ norm on this shell. Indeed, after factoring the Airy
exponential, the phase difference and its scaled derivatives
are $O(r^5/L^2)$ by Taylor expansion as in \eqref{c:dyad-phase}. This is
$O(g_r)$ since $r^{9/2}\lesssim L^{3/2}$. The symbol discrepancy
costs only $O(r^2/L^2)$. In particular $g_r$ stays bounded.

The common Airy phase has parameter $r^3$. When $q\asymp r$,
cut out small disks about its four stationary triples as in
Section~\ref{sec:nonstat}. Translate each center to zero and factor out
the constant phase there, including at the equal triple.
Every coordinate stays away from zero on the original scaled
projections. Choose $c_1$ small enough for all enlarged
projections to lie in $|k|\le L^{1/3}$, where \eqref{harm:pair} applies. The $L^2$ norm of one $x_i$ derivative
of either unchanged profile is at most $C\varepsilon$ there by the
preceding band estimates. Dividing out the gain $g_r$ from
the changed factor or multiplier, apply \eqref{ann:tame}, including
the leading term, with $s$ in that lemma equal to $r^3$.
The rescaled phase is a sum of single-variable cubics with
curvatures bounded away from zero on the disks. The determinant
and gradient conditions follow exactly as in Section~\ref{sec:geometry}.
Including the Jacobian $r^2$ gives
$C\varepsilon^3 g_r r^{-1}$ per patch.

Off those disks, including the case $r\gg q$, the scaled
gradient is bounded below. Indeed the three squared inputs
cannot all be close without approaching one of the four triples.
For an unchanged factor, the $L^1$ cost of an $x_i$ derivative
on its projection is at most
$C\varepsilon(1+\log(2+r))$ by summing the derivative bounds on dyadic
intervals from one to $2r$ up to a fixed factor, and using
\eqref{c:common-zero} near zero and the bound for $Y_s'$ on the whole interval.
For a changed input the cost is $C\varepsilon g_r$ by Cauchy--Schwarz.
One planar integration by parts thus bounds the shell by
$C\varepsilon^3 r^{-1}g_r\log(2+r)$. The sum from
$r\gtrsim\max(1,q)$ gives the first term in \eqref{trans:flux}.

\lead{Identifying the limit without an unrestricted convolution.}
Write $G_s(q)=\s e^{i\Phi_s(q)}\widehat{\mathfrak H_s}(-q)$
for the first term of \eqref{c:time-F}. Collecting the estimates,
for $2\le B\le c_1 L^{1/3}$ and $0<q\le B/100$ we have
\[
 |G_s(q)-U_B(q)|\lesssim \varepsilon^3
 \left[s^{-b}\br q^{-1/2}\log(2+q)+B^{-2+3\nu}\right].
\]
Indeed, all upper bounds on the cutoff used only $B^3\lesssim L$
and the inclusion of the enlarged projections in $|k|\le L^{1/3}$.
Hold $B$ fixed
and send the physical time to infinity. Take the initial time in \eqref{c:time-pair}
equal to the observation time $s$, so that its interval up to
$s^{1/12}$ eventually contains $[0,B/100]$. Thus $G_s$ converges in $L^2$ on this fixed interval to
$2e^{iq^3/3}\widehat{Q_m^3}(-q)$. Passing to the limit in the
comparison with $U_B$ along an almost everywhere convergent
subsequence gives an essential supremum bound
$C\varepsilon^3B^{-2+3\nu}$ for the difference. Since $U_B$ is continuous,
the essential supremum bound on $U_B-U_{B'}$ holds everywhere
on the common interval. The approximants therefore converge uniformly
on every fixed compact interval as $B\to\infty$. With that continuous representative
the bound holds everywhere. Applying it at the original
$B=c_1 L^{1/3}$ proves \eqref{trans:flux}. This step avoids taking an unrestricted triple convolution of the Fourier transform of $Q_m$.

\lead{Returning to a fixed frequency.}
Take $p>0$ sufficiently small and put $q=L_s p$. Let
$S=c_2 p^{-9/2}$ with $c_2>0$ small enough that
$q\le c_1 L_s^{1/3}/100$ for $1\le s\le S$. Indeed
$q/L_s^{1/3}\lesssim p s^{2/9}\le c_2^{2/9}$.
At the terminal time $q(S)\asymp p^{-1/2}$. Put
\[
 Y(s,p)=a_\s(s,\s p)-R_m(q),\qquad
 Z(s,p)=\mathcal R_q(\A_\s(\s p))-\mathcal R_q(C_m).
\]
By \eqref{c:time}, $is\partial_sY=q\mathcal F_s(q)/3$.
The representative just constructed agrees with the derivative
identity \eqref{c:weight-ode} almost everywhere. The smooth change of variable
$s\mapsto q$ preserves null sets on compact time intervals.

For $1\le t\le S$ integrate \eqref{trans:flux} from $t$ to $S$.
The bounded initial time range, if present, costs $O(\varepsilon^3 p)$.
Indeed there $q\lesssim p$, the physical products in the flux
cost $O(\varepsilon^3)$ in $L^1$ by \eqref{di:sob}, and $j(\s p)$ is bounded.
The limiting flux costs $O(\varepsilon^3)$ near zero by the comparison
with $U_B$ at a fixed $B$. Hence
\begin{align*}
 |Y(t,p)-Y(S,p)|
 &\lesssim \varepsilon^3 p+\varepsilon^3\int_t^S
 \left[s^{-b}\sqrt q\,\log(2+q)+q s^{-2/9+\nu/3}\right]\frac{ds}s\\
 &\lesssim\varepsilon^3
 \left[\sqrt p\,S^\nu\log^2(2+S)+pS^{1/9+\nu/3}\right]\\
 &\lesssim\varepsilon^3\left[p^{1/2-9\nu/2}\log^2(2/p)+p^{1/2-3\nu/2}\right].
\end{align*}
For the first term use $s^{-b}\sqrt q\lesssim\sqrt p\,s^\nu$
and bound $s^\nu\le S^\nu$ before integration. The constants
stay bounded as $\nu\downarrow0$.

At time $S$ use \eqref{intro:uniform} and \eqref{c:mass-majorant} to get
\[
 |Y(S,p)-Z(S,p)|\lesssim
  \varepsilon^3\big(q(S)^{-3/4+3\nu}+q(S)^{-3}\big)
  \lesssim \varepsilon^3 p^{3/8-3\nu/2}.
\]
By \eqref{c:rotation} applied separately at $q(t)$ and $q(S)$, the identity
part $\A_\s(\s p)-C_m$ cancels on subtraction. Since
$p\lesssim q(t)\le q(S)\lesssim p^{-1/2}$, \eqref{c:trace-rate} gives
\[
 |Z(t,p)-Z(S,p)|\lesssim
 \varepsilon^2\log(2/p)|\A_\s(\s p)-C_m|
 \lesssim \varepsilon^3 p^{1/2-6\nu}\log(2/p).
\]
Since $\nu<10^{-3}$, the terminal bound dominates all these
errors. For $t>S$ the same bound follows directly from
\eqref{intro:uniform} and \eqref{c:mass-majorant} since
$q(t)\ge q(S)$. When $p$ is bounded below, those estimates give
a bound of $C\varepsilon^3$ throughout. Thus at $K=L_t p$,
\[
 |E_t^*(K)-\mathcal D_m(K)|=|Y(t,p)-Z(t,p)|
     \lesssim\varepsilon^3 p^{3/8-3\nu/2}.
\]
For $p\le t^{-2/9}$ this is $O(\varepsilon^3 t^{-1/12+\nu/3})$.
Above this range, use \eqref{intro:uniform} and
\eqref{c:mass-majorant} directly, since
$t\min(p,1)^3\ge t^{1/3}$. Conjugation gives \eqref{trans:pall}
on both half-axes. For $K\in I$, $p\lesssim_I t^{-1/3}$, proving
the first bound in \eqref{trans:point}.

\lead{The signed difference of the moduli.}
We record the elementary inequality used to compare the two
modulus differences. Put
$\mathfrak m(v,h)=|v+h|-|v|$. It is $1$-Lipschitz in $h$. For $w\ne0$,
\begin{equation}\label{trans:mod-base}
 |\mathfrak m(v,h)-\mathfrak m(w,h)|
      \lesssim |h|\min(1,|v-w|/|w|).
\end{equation}
Indeed the left side is at most $2\min(|h|,|v-w|)$. This suffices
if either $|h|$ or $|v-w|$ exceeds $|w|/4$. In the remaining
case integrate the gradient of $|z+h|-|z|$ on the segment from
$w$ to $v$. Its size is at most $C|h|/|w|$ by the Hessian bound
for the Euclidean norm.

We have $D_t=\mathfrak m(V_t,E_t^*)$ and
$M_m=\mathfrak m(d,\mathcal D_m)$. If $m=0$ then
$\mathcal D_m=M_m=0$, so $|D_t|\le|E_t^*|$. If $m\ne0$, apply
\eqref{trans:mod-base} with $w=d(K)$ and $|w|=\sqrt n$ to obtain
for $K\in I$
\begin{align*}
 |D_t-M_m|&\le |E_t^*-\mathcal D_m|+
   C|\mathcal D_m|\,|V_t-d(K)|/\sqrt n\\
 &\lesssim_I \varepsilon^3 t^{-1/8+\nu/2}+
        |m|^2\varepsilon p^{1/2-6\nu}(1+|\log p|^2)
 \lesssim_I \varepsilon^3 t^{-1/8+\nu/2}.
\end{align*}
Indeed \eqref{c:mass-majorant}, \eqref{c:trace-rate} and
\eqref{c:rotation} apply, with $|\log K|\le C_I+|\log p|$ since
$p\lesssim K\le K_0$. For $p\ge1$ use the supremum bounds instead.
Combine \eqref{trans:point} with \eqref{d} to get \eqref{trans:simult}.
\end{proof}
\subsection{The exterior tail at fixed mass}\label{sec:fixed-mass}

For each fixed $K\ne0$, $m^{-3}\mathcal D_m(K)\to\mathcal D^{(3)}(K)$
as $m\to0$, as shown just after \eqref{trans:C}.
Equation~\eqref{trans:complex} gives the large-$K$ asymptotics of
this coefficient. At a fixed nonzero mass the relative phase
of the first and third harmonics acquires a logarithmic drift.
To compute the leading error in the modulus we need one more term
in the expansion of the fundamental in Section~\ref{sec:tail}.
We start from the connection formula \eqref{c:connection}.

For $K>0$ recall that $n=n_m$, $d(K)=C_m(8K^3)^{-in}$,
$\tau=4K^3/3$ and $M_m(K)=|R_m(K)|-\sqrt n$. In taking the
modulus we need the phase of the third harmonic relative to the
fundamental. For $m\ne0$ the argument of
$d(K/3)^3 e^{8iK^3/27}/d(K)$ is
\[
 \chi_m(\tau)=2\tau/9+2\arg C_m-2n\log(6\tau)+9n\log 3 .
\]
Only the value of this angle modulo $2\pi$ will enter.

\begin{proposition}\label{prop:fixed-mass}
Uniformly for sufficiently small real $m$ and $K\ge1$,
\begin{equation}\label{trans:finite-tail}
 \begin{aligned}
 \mathcal D_m(K)
 &=K^{-3}\left[\left(-\frac{3n}{4}-\frac{in^2}{8}\right)d(K)
   +\frac{9i\sqrt3}{8}\,d(K/3)^3 e^{8iK^3/27}\right]\\
 &\quad+O(|m|^3K^{-6}).
 \end{aligned}
\end{equation}
In particular $|\mathcal D_m(K)|\asymp |m|^3 K^{-3}$ for all
sufficiently large $K$, uniformly in these masses. For $m\ne0$,
\begin{equation}\label{trans:finite-modulus}
 M_m(K)=-\frac{n^{3/2}}{\tau}
   \left[1+\frac{3\sqrt3}{2}\sin\chi_m(\tau)\right]
        +O(n^{3/2}\tau^{-2}).
\end{equation}
The signed modulus discrepancy changes sign infinitely often for
each fixed small nonzero mass.
\end{proposition}

\begin{proof}
\lead{One more term in the oscillatory solution.}
For $Y>0$ write $z=2Y^{3/2}/3$ and
$w(z)=Y^{1/4}Q_m(-Y)$. Define
\[
 B=2^{-1/2}C_m e^{-i\pi/4-in\log12},\qquad
 u=B e^{iz}z^{-in},\qquad w_0=u+\bar u .
\]
Here $2|B|^2=n$. The differentiated estimates in the proof of
Proposition~\ref{prop:defect} give
$|w-w_0|+|w'-w_0'|\lesssim |m|/z$ for $Y\ge2$.
This extends to $z\ge1$ by \eqref{c:q} on the remaining bounded
interval. The equation for $w$ is
\[
 w''+w=\frac4{3z}w^3-\frac5{36z^2}w .
\]
Set
\[
 \alpha=\frac n2+i\left(\frac{17n^2}{12}-\frac5{72}\right),
 \qquad w_1=\alpha u-u^3/6+\overline{\alpha u-u^3/6},
 \qquad w_a=w_0+z^{-1}w_1 .
\]
We claim
\begin{equation}\label{trans:finite-ode}
 |\partial_z^j(w-w_a)|\lesssim_j |m|z^{-2}
        \qquad (z\ge1,\ 0\le j\le7).
\end{equation}

Indeed $u'=i(1-n/z)u$. Inserting $w_a$ in the equation, the
coefficients of $u/z$ and $u^3/z$ agree since
$2n=4|B|^2$ and $-8(-1/6)=4/3$. The coefficients of $u/z^2$
agree by
\[
 in-n^2+(2n-2i)\alpha
   =4n\alpha+2n\bar\alpha-n^2/6-5/36.
\]
The conjugate identities treat the negative harmonics. Hence
the residual
$\mathcal E=w_a''+w_a-4w_a^3/(3z)+5w_a/(36z^2)$ is a sum of
terms
\[
 c_\ell z^{-2}e^{i\ell z}z^{-i\ell n},
 \qquad \ell=\pm3,\pm5,\qquad |c_\ell|\lesssim |m|,
\]
and a remainder of size $O(|m|z^{-3})$ through seven derivatives.
Indeed the cube at order $z^{-1}$ is $3w_0^2w_1$ and contains
no higher harmonics, and all remaining terms are finite sums
of harmonics with powers $z^{-j}$, $j\ge3$.

For $e=w-w_a$, write
\[
 e''+e=\left[\frac4{3z}(w^2+ww_a+w_a^2)-\frac5{36z^2}\right]e-\mathcal E.
\]
Since $e,e'\to0$ and the right side is integrable, the solution
and its derivative are integrals of the right side from $z$ to
infinity against $\sin(v-z)$ and $-\cos(v-z)$, respectively.
In the displayed residual terms the resulting frequencies are
$\ell\pm1\ne0$. One integration by parts costs $O(|m|z^{-2})$
since the derivative of $v^{-2-i\ell n}$ costs $O(v^{-3})$.
The remaining residual and the term $e/z^2$ obey the same bound
by absolute integration, using $e=O(|m|/z)$. Thus
\[
 E(z):=|e(z)|+|e'(z)|\le C|m|z^{-2}
                  +Cm^2\int_z^\infty E(v)\,\frac{dv}{v}.
\]
The integral operator sends $z^{-b}$ to $z^{-b}/b$ for $b>0$.
Iterate the inequality starting with $E(z)\lesssim |m|/z$.
For $Cm^2<1/2$ the term containing the original bound tends to
zero and the resulting geometric series costs $O(|m|z^{-2})$.
The equation for $w$ and the bounds on $w,w'$ imply bounded
derivatives of $w$ through order seven by induction. Differentiate
the equation for $e$ successively, using
$\partial_z^j\mathcal E=O_j(|m|z^{-2})$, to prove
\eqref{trans:finite-ode}.

\lead{The remainder in the transform of the cube.}
Let $\zeta(Y)$ be smooth, zero for $Y\le1$ and one for $Y\ge2$.
Subtract from $Q_m(-Y)^3$ the function
\[
 \zeta(Y)Y^{-3/4}\big(w_0^3+3z^{-1}w_0^2w_1\big)
\]
extended by zero at the left. The remainder $H$ satisfies
$|\partial_Y^j H|\lesssim_j |m|^3Y^{-15/4+j/2}$ for $Y\ge2$,
$0\le j\le7$, by \eqref{trans:finite-ode} and $dz/dY=\sqrt Y$.
On $Y\le2$ the corresponding $L^2$ norms cost $O(|m|^3)$.
Indeed \eqref{c:q} controls the data on the bounded part. On the
decaying side \eqref{c:lip} and \eqref{c:airy-int} bound $Q_m,Q_m'$
by $C|m|$ times polynomial multiples of the Airy envelope.
The equation then gives the higher derivatives on both parts.

On a smooth dyadic piece $Y\sim N\ge1$ the $L^2$ costs of $H$
and its seventh derivative are $O(|m|^3N^{-13/4})$ and
$O(|m|^3N^{1/4})$, respectively. For $P\ge2$, Plancherel
as in \eqref{harm:Ht} gives
\[
 \|\widehat H\|_{L^2(P,2P)}
 \lesssim |m|^3\left(P^{-7}
 +\sum_{N\ge1\ {\rm dyadic}}N^{-13/4}\min(1,N^{7/2}/P^7)\right)
 \lesssim |m|^3P^{-13/2}.
\]
Indeed the sum below $P^2$ costs $O(P^{-7}(P^2)^{1/4})$
and the rest costs $O((P^2)^{-13/4})$. Thus
$\|\widehat H\|_{L^1(P,2P)}\lesssim |m|^3P^{-6}$.

\lead{Stationary coefficients.}
The Fourier kernel for $\widehat{Q_m^3}(-K)$ in $Y$ is
$e^{-iKY}/\sqrt{2\pi}$. The positive harmonics of the retained
cube have phases $\ell z-KY$ for $\ell=1,3,5$ and the negative
ones have no stationary point. Put $Y=K^2v$. The stationary
point is $v=\ell^{-2}$ and the parameter is $K^3$. The amplitude
factor including the Jacobian has size $K^{1/2}$ for $w_0^3$
and $K^{-5/2}$ for the second term. Away from a fixed relative
neighborhood of the stationary point, use dyadic intervals
$Y\sim N$. Each integration by parts gains $C/[N(K+\sqrt N)]$
against size $O(|m|^3N^{1/4})$, since derivatives of the
logarithmic factors in $Y/N$ are uniformly bounded. Eight such
integrations suffice. This also treats the negative harmonics.
A smooth truncation tending to infinity gives the distributional
transform as in \eqref{harm:stat}.

On the stationary patches the scaled amplitudes have uniformly
bounded derivatives after the indicated powers and the coefficients
of the harmonics are removed. Keep two terms for $w_0^3$ and
one for $3z^{-1}w_0^2w_1$. The respective remainders cost
\[
 O\big(|m|^3 K^{1/2}(K^3)^{-5/2}\big)
 \quad\text{and}\quad
 O\big(|m|^3 K^{-5/2}(K^3)^{-3/2}\big),
\]
both $O(|m|^3K^{-7})$. For the fundamental the retained expression
inside the parentheses in the cube is
\[
 3|B|^2u\left(1+\frac{2\alpha+\bar\alpha-n/12}{z}\right),
\]
since the coefficient of $u$ in $w_0^2w_1$ is
$|B|^2(2\alpha+\bar\alpha)-|B|^4/6$.

For $\ell=1$ the phase is $\varphi(v)=2v^{3/2}/3-v$ and the
leading amplitude is proportional to $v^r$, $r=-3/4-3in/2$.
Write $\varphi_j=\varphi^{(j)}(1)$. The relative stationary
correction multiplying $K^{-3}$ is
\[
 i\left[\frac{r(r-1)}{2\varphi_2}
      -\frac{r\varphi_3}{2\varphi_2^2}
      -\frac{\varphi_4}{8\varphi_2^2}
      +\frac{5\varphi_3^2}{24\varphi_2^3}\right]
 =i(r^2-r/2-1/12).
\]
Indeed Taylor expansion at the saddle uses the quadratic amplitude,
the linear amplitude times the cubic phase, the quartic phase and
the square of the cubic phase. The Gaussian moments divided by
the zeroth moment are $(2j-1)!!(i/\varphi_2)^j$ at order $2j$
in the scaled variable $K^{3/2}(v-1)$. Here
$(\varphi_2,\varphi_3,\varphi_4)=(1/2,-1/4,3/8)$.
At the saddle $z=2K^3/3$, so the complete relative coefficient is
\[
 h=i(r^2-r/2-1/12)+\tfrac32(2\alpha+\bar\alpha-n/12)
   =-7n/8+i(3/4-n^2/8).
\]

\lead{Integration of the harmonics.}
By \eqref{c:weight-ode}, $iR_m'=2e^{iK^3/3}\widehat{Q_m^3}(-K)$.
The leading term from the fundamental in \eqref{harm:stat} is
$3nd(K)/K=i d'(K)$. For the third harmonic we use
\[
 2\sqrt6\, B^3 e^{i\pi/4}(2K^3/81)^{-3in}=-i\sqrt3\,d(K/3)^3 .
\]
It follows that
\begin{align*}
 i\mathcal D_m'(K)
 &=3nh\,d(K)K^{-4}-i\sqrt3\,d(K/3)^3 K^{-1}e^{8iK^3/27}\\
 &\quad+\sum_{\ell=3,5} b_\ell K^{-4-3i\ell n}
                 e^{i(1-\ell^{-2})K^3/3}+\mathcal E_1(K),\\
 |b_\ell|&\lesssim |m|^3,\qquad
 \|\mathcal E_1\|_{L^1(P,2P)}\lesssim |m|^3P^{-6}.
\end{align*}
Here the $b_\ell$ absorb all constant phases. The error estimate
combines the smooth stationary errors with the bound for $\widehat H$.
For the first term use
$(3n-3i)(-3n/4-in^2/8)=3nh$ and $d'=-3in d/K$.
For the next term use $(8K^3/27)'=8K^2/9$.
Thus applying $i\partial_K$ to the leading expression in
\eqref{trans:finite-tail} recovers the two displayed leading terms
plus a term of the form of the $\ell=3$ summand. Each summand
has primitive from infinity $O(|m|^3K^{-6})$ by integration by
parts since the phase derivative is a positive multiple of $K^2$.
Sum the $L^1$ errors on doubling intervals and use
$\mathcal D_m(\infty)=0$ from \eqref{c:mass-majorant}. This proves
\eqref{trans:finite-tail} for large $K$. On the remaining bounded
interval use \eqref{c:mass-majorant} and $n\asymp m^2$.

\lead{The modulus.}
The two terms in brackets in \eqref{trans:finite-tail} have
respective moduli
\[
 n^{3/2}\sqrt{9/16+n^2/64},\qquad 9\sqrt3\,n^{3/2}/8 .
\]
Their difference in magnitude gives the lower bound for the
complex error by the reverse triangle inequality. For $m\ne0$,
\[
 |d+\mathcal D_m|-|d|
 =\re\left(\frac{\bar d}{\sqrt n}\mathcal D_m\right)
          +O(|\mathcal D_m|^2/\sqrt n).
\]
The error here is $O(n^{5/2}K^{-6})$. Since $8K^3=6\tau$,
the relative phase of $d(K/3)^3 e^{8iK^3/27}$ and $d(K)$ is
$\chi_m(\tau)$. This proves \eqref{trans:finite-modulus}.
Finally $\chi_m'=2/9-2n/\tau$ is eventually positive and
$\chi_m\to\infty$. At consecutive maxima and minima of its sine
the leading terms have opposite signs. The remainder is smaller
for large $\tau$, proving the assertion.
\end{proof}

As a check on both coefficients, divide \eqref{trans:finite-tail}
by $m^3$ and send $m\to0$ at fixed $K\ge1$. Since $n/m^2\to c_0^2$
and $d(K)/m\to c_0$, the two terms reproduce
\eqref{trans:complex}, with a uniform $O(K^{-6})$ remainder.
In the opposite order of limits the term $-2n\log(6\tau)$
in the relative phase is unbounded for every $m\ne0$.

\phantomsection\label{trans:ccv}
\lead{Comparison with the mKdV third harmonic.}
To compare with Correia, C\^ote and Vega \cite{CCVFourier}, take the
defocusing sign and zero integration constant
($\varepsilon=-1$, $\alpha=0$ in their notation). In their Fourier
convention at time one put
\[
 V(y)=\sqrt2\,3^{-1/3}Q_m(y/3^{1/3}),\qquad
 v(\xi)=e^{-i\xi^3}\int_\R e^{-iy\xi}V(y)\,dy .
\]
The Fourier integral is understood in tempered distributions.
Then $V''=yV/3+V^3$ and $v(\xi)=2\sqrt\pi\,R_m(-3^{1/3}\xi)$.
For $\xi>0$ write the fundamental and the oscillatory term as
$A_{\rm F}\xi^{ib}$ and $B_{\rm F}\xi^{-3+3ib}e^{-8i\xi^3/9}$,
respectively. Taking $K=3^{1/3}\xi$ and conjugating
\eqref{trans:finite-tail} gives
\[
 b=3n,\qquad A_{\rm F}=2\sqrt\pi\,\overline{C_m}\,24^{in},\qquad
 B_{\rm F}=-\frac{3i\sqrt3}{32\pi}\,3^{-3ib}A_{\rm F}^3 .
\]
Indeed $K^{-3}=\xi^{-3}/3$ and
$2\sqrt\pi\,\overline{d(K/3)}=A_{\rm F}(\xi/3)^{ib}$.

The ratio $|B_{\rm F}|/|A_{\rm F}|^3$ for $m\ne0$ is independent
of the origins of the logarithmic phases. Our value is
$3\sqrt3/(32\pi)$. Theorem~1, (7) and (10), of the
\href{https://arxiv.org/pdf/1807.02302v1\#page=3}{preprint
arXiv:1807.02302v1} of \cite{CCVFourier} and
\cite[p.~IV--3, (4)--(6)]{CoteSeminar} give $3/(16\pi\sqrt2)$.
This numerical comparison concerns those two texts only.
In \href{https://arxiv.org/pdf/1807.02302v1\#page=12}{(26) on
p.~12 of the preprint}, the curvature at $2/3$ is printed as
$-3/2$. The polynomial there satisfies
\[
 P(X)=X-X^2+X^3/4,\quad
 P(2/3+h)=8/27-h^2/2+h^3/4,\quad P''(2/3)=-1 .
\]
Thus the increasing change of variables
$P(\psi_2(\mu))=8/27-\mu^2$ in the proof of Lemma~12 on p.~14
has $\psi_2'(0)=\sqrt2$. Replacing the printed $2/\sqrt3$ by
$\sqrt2$ multiplies the stationary factor by $\sqrt{3/2}$,
exactly the ratio of the two moduli.

One can check this factor directly at the equal triple. In the
convolution for $v'$ the ODE gives the prefactor $3i/(4\pi^2)$
and the phase $\eta_1^3+\eta_2^3+(\xi-\eta_1-\eta_2)^3-\xi^3$.
At $\eta_1=\eta_2=\xi/3$ the Hessian is
$\xi\left(\begin{smallmatrix}4&2\\2&4\end{smallmatrix}\right)$.
The stationary factor $i\pi/(\sqrt3\,\xi)$ gives the coefficient identity
\[
 -\frac{8i}{3}B_{\rm F}
 =\frac{3i}{4\pi^2}\frac{i\pi}{\sqrt3}\,3^{-3ib}A_{\rm F}^3 .
\]
This agrees with the factor $1/\sqrt3$ and the cube at $\xi/3$ in
the same authors' work on self-similar dynamics \cite{CCVDynamics}
(\href{https://irma.math.unistra.fr/~cote/preprints/mkdv_critical_v9.pdf\#page=12}{Lemma~7,
(23) in the authors' version}). The distinction matters for the
derivative estimate. A change of the oscillatory coefficient gives
a derivative of order $\xi^{-1}$, which cannot be absorbed in the
$O(\xi^{-1-k})$ derivative remainder of (6) in the first preprint
for any $k>0$.

For a numerical check at $m=0.30$, fit $K^3\mathcal D_m(K)$ by
complex least squares to $d(K)$ and $d(K/3)^3e^{8iK^3/27}$.
At 64 points equally spaced in $8K^3/27$ over four cycles starting
at $K=12$ (both endpoints included), the modulus of the second
coefficient divided by $12\pi$ is approximately $0.0516904$, compared with
$3\sqrt3/(32\pi)\simeq0.0516871$. This checks the amplitude on a
finite interval.

\subsubsection{Zeros and the optimal phase error on moving intervals}

The oscillation in \eqref{trans:finite-modulus} persists in the
evolution. We quantify both the sign changes of the difference of
moduli and its mean square on intervals moving into the exterior.

\begin{corollary}\label{cor:moving}
Fix a solution under the hypotheses of Theorem~\ref{th:core} and
a branch $\s$ with $m=m_\s\ne0$. Let $T=T(t)\to\infty$ with
$T=o(t^{(1-6\nu)/7})$, and set $I_t=\{p>0:T\le tp^3\le2T\}$.
For all sufficiently large $t$ the function
\[
 p\longmapsto |a_\s(t,\s p)|-|\A_\s(\s p)|
\]
has at least $2T/(9\pi)-3$ distinct zeros in $I_t$. Moreover,
\begin{equation}\label{trans:finite-window}
 \begin{aligned}
 &\lim_{t\to\infty}t^{1/3}T^{5/3}
  \inf_{\vartheta}
 \|a_\s(t,\s p)-e^{i\vartheta(p)}\A_\s(\s p)\|_{L^2(I_t,dp)}^2\\
 &\hspace{32mm}=\frac78(1-2^{-5/3})\,n_m^3 .
 \end{aligned}
\end{equation}
The infimum is over all real measurable phases at each time.
\end{corollary}

\begin{proof}
Write $L=(3t/4)^{1/3}$, $K=Lp$. On $I_t$ we have
$K\asymp T^{1/3}$ and $p\asymp(T/t)^{1/3}\to0$. Hence
\eqref{harm:primitive}, \eqref{rad:root} and conjugation give
\[
 \left||a_\s(t,\s p)|-|\A_\s(\s p)|-M_m(K)\right|
 \lesssim \varepsilon\sqrt K\,t^{-1/6+\nu}
        + |m|^3L^{-1} + \varepsilon\sqrt p
 =o(T^{-1})
\]
uniformly, since $T^{7/6}t^{-1/6+\nu}\to0$.
Here the mass is fixed as $t$ increases.

On $[T,2T]$ the phase $\chi_m$ is increasing for $T$ large, with
\[
 \chi_m(2T)-\chi_m(T)=2T/9-2n\log2 .
\]
The phase interval contains at least
$(2T/9-2n\log2)/\pi-1$ points of $\pi/2+\pi\mathbb Z$.
At the corresponding extrema of $\sin\chi_m$ the values of
$M_m$ alternate in sign and have magnitude at least a positive
multiple of $n^{3/2}/T$ by \eqref{trans:finite-modulus}.
The uniform error preserves the signs for large $t$. The profiles
$a_\s(t,\cdot)$ and $\A_\s$ are continuous on the open half-axes
by the Fourier derivative bound \eqref{di:boot} and
Theorem~\ref{th:scattering}, respectively. The intermediate value
theorem gives a distinct zero between consecutive extrema. This
proves the count since $2n\log2<\pi$. In particular a single
solution has arbitrarily many such zeros at late times.

The infimum equals the squared $L^2$ norm of the difference of
moduli. Indeed the reverse triangle inequality is attained by
aligning the two complex numbers at each $p$ using measurable
arguments, with any phase at a zero of either factor.
Substitute $\tau=tp^3=T v$ and use
$dp=(T/t)^{1/3}v^{-2/3}\,dv/3$. By \eqref{trans:finite-modulus}
and the uniform error above, the normalized quantity in
\eqref{trans:finite-window} equals
\[
 \frac{n_m^3}{3}\int_1^2 v^{-8/3}
     \left[1+\frac{3\sqrt3}{2}\sin\chi_m(Tv)\right]^2\,dv+o(1).
\]
The phase derivative in $v$ is $2T/9-2n_m/v$ and the second
derivative is bounded. One integration by parts gives $O(T^{-1})$
for the two nonconstant harmonics of the square. Its mean is
$1+27/8=35/8$, and
$\int_1^2 v^{-8/3}\,dv=3(1-2^{-5/3})/5$ gives
\eqref{trans:finite-window}.
\end{proof}
\subsection{The best possible phase approximation}\label{sec:optimal-phase}

Write $m=m_\s$, $n=n_m$, $M_m(K)=|R_m(K)|-\sqrt n$ and
$D=\re\mathcal D^{(3)}$ off zero, extended by \eqref{d}.
For a lower bound on every fixed set of positive measure, we need
to show that the zero set of $M_m$ has measure zero.
Analyticity gives this for fixed $m\ne0$. To keep the bound
uniform as $m\to0$ we also need $M_m/|m|^3\to D$ in $L^2$,
which follows from Proposition~\ref{prop:fifth}. We then return
to the solutions in Proposition~\ref{prop:best-phase}.

\subsubsection{The exceptional frequencies at fixed mass}

\begin{proposition}\label{prop:entire}
For every sufficiently small real $m$, $R_m$ extends to an entire
function. For $m\ne0$ the zeros of $M_m$ on the real line are
isolated. In particular $\|M_m\|_{L^2(E)}>0$ for every measurable
set $E$ of positive measure.
\end{proposition}

\begin{proof}
We give a direct proof because the negative spatial tail of
$Q_m$ has no exponential decay. Put
\[
 z=\tfrac23Y^{3/2},\qquad c=(3/2)^{2/3},\qquad
 w(z)=Y^{1/4}Q_m(-Y),\qquad u=(w-iw')/2.
\]
By Section~\ref{sec:select}, $u$ is bounded on $z\ge1$ and
\[
 w=u+\bar u,\qquad
 u'=iu-\frac{2i}{3z}(u+\bar u)^3+\frac{5i}{72z^2}(u+\bar u).
\]
The part of $\widehat Q_m(-K)$ on $y\ge-cZ^{2/3}$ is entire
by the positive Airy tail, for any finite $Z\ge1$. Up to a constant
the remaining transform is the distributional limit as $\eta\downarrow0$ of
\[
 I_\eta(K)=\int_Z^\infty e^{-icKz^{2/3}}z^{-1/2}
                  e^{-\eta z}(u+\bar u)\,dz .
\]
Fix $|K|\le K_0$ real. For $U=u^a\bar u^b$, $d=a+b$ odd, differentiation
gives, with $E=e^{-icKz^{2/3}}$,
\[
 (EU)'=E\big[i\lambda U+z^{-1}P_{d+2}+z^{-2}P_d\big],\qquad
 \lambda=a-b-\tfrac23cKz^{-1/3}.
\]
The polynomials are homogeneous in $u,\bar u$ of the indicated
degrees, with sum of absolute coefficients bounded by $Cd$.
Since $|a-b|\ge1$, we can choose $Z=Z(K_0)$ so that
$|\lambda|\ge1/2$ throughout $|\zeta-x|\le x/2$, $x\ge Z$,
using the principal power at the complex argument $\zeta$.
Only the scalar coefficients will be continued into these disks.

In $\partial_K^k I_\eta$ the initial scalar factor is
$(-ic)^kz^\beta e^{-\eta z}$, $\beta=2k/3-1/2$.
Integrate by parts $N=\lceil2k/3\rceil+2$ times, at each step
solving the preceding identity for $EU$. More precisely, for a
scalar amplitude $f$ one step is
\[
 \int_Z^\infty fEU\,dz
 =\left[\frac{fEU}{i\lambda}\right]_Z^\infty
 -\int_Z^\infty E\left[
  \left(\frac f{i\lambda}\right)'U
   +\frac f{i\lambda}\big(z^{-1}P_{d+2}+z^{-2}P_d\big)\right]dz .
\]
The degree stays odd, so each new
monomial again has a nonzero integer frequency. At step $j$ all degrees
are odd and at most $1+2j$, and each scalar factor is
$z^{\beta-j}A(z)$. The sum of the supremum norms of the coefficients
$A$ on the union of disks
\[
 |\zeta-x|\le (1/2-j/(4N))x,\qquad x\ge Z,
\]
is at most $2c^k(CN)^j$. Indeed $|e^{-\eta\zeta}|\le1$
initially. Dividing by $i\lambda$ is bounded. Differentiating
$z^{\beta-j}$ costs at most $CN$ after removing the next power of
$z$, and $\zeta\partial_\zeta(A/(i\lambda))$ has the same cost
by Cauchy's estimate on the nested disks. The two polynomial
terms cost $Cd$ with a possible extra $z^{-1}$. This proves the
induction.

For $\eta>0$ the upper boundary terms vanish by exponential
decay. At $Z$ the successive boundary terms have size at most
$C(K_0)^{k+1}(CN)^j$, absorbing the bounded monomials and
$Z^{\beta-j}$ into the first factor. The final integrals have
power $\beta-N\le-5/2$. All coefficients converge pointwise as
$\eta\downarrow0$ since each is formed by finitely many differentiations
and products. The same estimates give uniform convergence on compact
real $K$ intervals for each derivative by domination. In particular
the transform is smooth and its tail derivatives satisfy
\[
 |\partial_K^k I_0(K)|
  \le C(K_0)^{k+1}(k+1)^{2k/3+3}.
\]
For instance, on $[-K_0,K_0]$ the Taylor remainder at zero through
order $k-1$ is bounded by $C(K_0)^{k+1}(k+1)^{2k/3+3}K_0^k/k!$,
whose $k$th root tends to zero. Thus the Taylor series has infinite
radius and recovers $I_0$ on this interval.
The integral over $y\ge-cZ^{2/3}$
already extends to the entire plane. The resulting extensions
agree on overlaps and multiplication by $e^{iK^3/3}$ proves the
first assertion. For real $K$ the entire function
$R_m(K)R_m(-K)-n_m$ equals $|R_m(K)|^2-n_m$. Its value at zero
is $m^2/(2\pi)-n_m>0$ for $m\ne0$ by \eqref{c:common-zero}
and $\log\cosh m<m^2/2$, the latter following by integration
of $\tanh x<x$ for $x>0$. Its zeros are therefore isolated.
\end{proof}

\subsubsection{A fifth-order bound on the whole line}

\begin{proposition}\label{prop:fifth}
For $0\le a<5/2$ and small real $m$,
\begin{equation}\label{trans:fifth-norm}
 \|\br K^a(\mathcal D_m-m^3\mathcal D^{(3)})\|_2
 +\|\br K^a(M_m-|m|^3D)\|_2\lesssim_a |m|^5 .
\end{equation}
\end{proposition}

\begin{proof}
Take $m\ne0$. For $0<|K|\le1$ the expansions
\eqref{trans:B3}, \eqref{trans:C} and the inequality
$|e^{ix}-1-ix|\le x^2/2$ give
\[
 |m^{-3}\mathcal D_m-\mathcal D^{(3)}|
       \lesssim m^2(1+\log^2|K|).
\]
In particular no smallness of $m^2|\log|K||$ is required. For
$K\ge1$ we prove the stronger pointwise bound
\begin{equation}\label{trans:fifth-tail}
 |m^{-3}\mathcal D_m(K)-\mathcal D^{(3)}(K)|
       \lesssim m^2 K^{-3}\log(2+K).
\end{equation}
This needs a comparison of remainders in Section~\ref{sec:tail}. A bound
on each remainder separately would lose $m^2$.

\lead{Spatial comparison.}
Put $\mu=m^2$, $n=n_m$ and, in the preceding spatial variables,
\[
 w_\mu=w/m,\qquad \mathfrak c_\mu=\frac{C_m}{m\sqrt2}
          e^{-i\pi/4-in\log12},
\]
\[
 u_\mu=\mathfrak c_\mu e^{iz}z^{-in},\qquad
 W_\mu=u_\mu+\bar u_\mu,\qquad e_\mu=w_\mu-W_\mu .
\]
In this comparison a subscript zero on a normalized quantity
denotes its value at $\mu=0$. In particular
$w_0=Y^{1/4}\Ai(-Y)$. The normalized quantities are independent
of the sign of $m$. Write $\ell(z)=\log(2+z)$ and
$\Delta f=f_\mu-f_0$. The bounds of Section~\ref{sec:tail}
give $|\partial_z^j e_\mu|\lesssim z^{-1}$ for $0\le j\le4$,
$z\ge1$. Here we extended the estimate on $Y\ge2$ across the
remaining bounded interval by the ODE and included $\mu=0$ by
taking the fixed-$z$ limit. We claim
\[
 |\partial_z^j\Delta e|\lesssim \mu\,\ell(z)/z
 \qquad(0\le j\le4).
\]
Indeed $\mathfrak c_\mu-\mathfrak c_0=O(\mu)$, $n=O(\mu)$ and the explicit
waves give $|\partial_z^j\Delta W|\lesssim\mu\ell(z)$ through
order four. By \eqref{c:airy-int} and the variation of constants
argument for \eqref{trans:B3}, the initial data of $w_\mu$ at $z=1$
differ from the Airy data by $O(\mu)$. Since
\[
 w_\mu''+w_\mu=\frac{4\mu}{3z}w_\mu^3
                           -\frac5{36z^2}w_\mu ,
\]
variation from $1$ using boundedness of $w_\mu$ and Gronwall
with the integrable coefficient $5/(36z^2)$ gives
$|\Delta w|+|\Delta w'|\lesssim\mu\ell(z)$.
The equation gives the same bound through order four.

Now $2\mu|\mathfrak c_\mu|^2=n$. The fundamental harmonic in
$4\mu W_\mu^3/(3z)$ is exactly $2n W_\mu/z$, while
$W_\mu''+W_\mu-2n W_\mu/z$ and its first two derivatives
are $O(\mu z^{-2})$. Also $w_\mu^3-W_\mu^3=O(z^{-1})$
through two derivatives. Subtraction therefore gives
\[
 (\Delta e)''+\Delta e
   =\frac{4\mu}{3z}(u_\mu^3+\bar u_\mu^3)
                   +O(\mu\ell(z)z^{-2})
\]
with the same bound on two derivatives of the last remainder.
Integrate from infinity, since $\Delta e,(\Delta e)'\to0$.
The sine and cosine kernels turn the cubics into frequencies
$\pm3\pm1$, all nonzero. One integration by parts on each costs
$C\mu/z$ since $|(z^{-1\pm3in})'|\lesssim z^{-2}$.
The remainder costs $C\mu\ell(z)/z$ by absolute integration.
This proves the claim for $j=0,1$, and the equation gives the rest.

\lead{The transformed remainder.}
With the cutoff of Section~\ref{sec:tail} define
\[
 H_\mu(Y)=\big(Q_m(-Y)/m\big)^3-\chi(Y)Y^{-3/4}W_\mu(z)^3 .
\]
Use $\Ai(-Y)$ at $\mu=0$ and take the cutoff term to be zero for
$Y\le1$. The preceding bounds and $dz/dY=\sqrt Y$ give
\[
 |\partial_Y^j\Delta H|\lesssim
       \mu\ell(Y)Y^{-9/4+j/2}\qquad(Y\ge2,\ 0\le j\le4).
\]
Indeed each term in $w_\mu^3-W_\mu^3$ contains $e_\mu$,
so the difference retains a factor $1/z$. On $Y\le2$ the
$H^4$ norm of $\Delta H$ is $O(\mu)$ by the Airy contraction
and the ODE. For the derivative bound on the decaying side one can
integrate the equation for $(Q_m/m-\Ai)''$ from positive infinity,
then differentiate the equation twice. All factors are bounded by
polynomial multiples of the decaying Airy envelope, with a factor
$\mu$ on a difference.
The dyadic Plancherel argument of \eqref{harm:Ht} now gives, for $P\ge2$,
\[
 \|\widehat{\Delta H}\|_{L^1(P,2P)}
 \lesssim\mu\sqrt P\left(P^{-4}
   +\sum_{N\ge1\ {\rm dyadic}}\ell(N)N^{-7/4}
                          \min(1,N^2/P^4)\right)
 \lesssim\mu\ell(P)P^{-3}.
\]
For the last step split at $N=P^2$.

\lead{Comparison of the leading harmonics.}
For $K>0$ put
\[
 P_\mu=m^{-3}\mathcal D_m,\qquad
 T_\mu=e^{iK^3/3}\widehat{(Q_m/m)^3}(-K),\qquad
 P_0=\mathcal D^{(3)},\qquad
 T_0=e^{iK^3/3}\widehat{\Ai^3}(-K).
\]
By \eqref{c:weight-ode}, \eqref{trans:B3} and the definition
of $\mathcal D^{(3)}$,
\[
 iP_\mu'=2T_\mu-\frac{3n}{m^2 K}\frac{d(K)}m,\qquad
 iP_0'=2T_0-\frac{3c_0^3}K,\qquad c_0=(2\pi)^{-1/2}.
\]
The subtractions are precisely the leading terms from the fundamental
harmonic in \eqref{harm:stat}. Indeed
$\sqrt2 \mathfrak c_\mu e^{i\pi/4}(2K^3/3)^{-in}=d(K)/m$
and $2|\mathfrak c_\mu|^2=n/m^2$.

Apply stationary phase to the difference of the cutoff expressions
in the definition of $H_\mu$. For each positive harmonic
$j=1,3$, use $Y=K^2v$ near $v=j^{-2}$. The prefactor is $K^{1/2}$
and the parameter is $K^3$. The difference of the amplitudes and
any fixed number of $v$ derivatives there cost $C\mu\ell(K)$.
This follows from $|z^{-ijn}-1|\le jn|\log z|$ and the factor
$n$ gained on differentiating that power. Thus the error after the
leading term is $O(\mu\ell(K)K^{-4})$. Off the saddle neighborhoods,
and everywhere for the negative harmonics, four integrations by parts
on $Y\sim N$ cost
\[
 C\mu\ell(N)N^{1/4}[N(K+\sqrt N)]^{-4},
\]
summable with bound $C\mu K^{-4}$. Here we used the same comparison
of powers with derivatives in $Y/N$.

Consequently, for large $K$,
\begin{align*}
 i(P_\mu-P_0)'&=e^{8iK^3/27}(G_\mu-G_0)+h,\\
 G_\mu(K)&=\frac{2\sqrt6}K \mathfrak c_\mu^3 e^{i\pi/4}
                      (2K^3/81)^{-3in},\\
 |\Delta G|+K|(\Delta G)'|&\lesssim\mu\ell(K)/K,\qquad
 \|h\|_{L^1(P,2P)}\lesssim\mu\ell(P)P^{-3}.
\end{align*}
The last bound includes the transformed remainder. Both $P_\mu$
and $P_0$ vanish at infinity by \eqref{c:mass-majorant} and its pointwise cubic
limit. Integrate from infinity, using one integration by parts
against the phase with derivative $8K^2/9$ and summing the bounds
on $h$ geometrically. This proves \eqref{trans:fifth-tail} for large
$K$. On the intervening compact interval use \eqref{trans:B3}
and \eqref{trans:C}.
Conjugation covers the negative half-line.

\lead{Taking moduli.}
For $v\ne0$ one has
\[
 \left||v+h|-|v|-\re(h\bar v/|v|)\right|
                   \lesssim |h|^2/|v|
\]
by Taylor expansion when $|h|\le|v|/2$ and the triangle
inequality otherwise. Write $B(K)=1+|\log|K||$ for $0<|K|\le1$
and $B(K)=|K|^{-3}$ for $|K|>1$. We have
\[
 |d|=\sqrt n\asymp|m|,\qquad
 \left|\frac d{|d|}-\sg m\right|\lesssim m^2(1+|\log|K||),\qquad
 |\mathcal D_m|\lesssim |m|^3 B(K)
\]
by the expansion of $C_m$ and \eqref{c:mass-majorant}. Use $v=d$, $h=\mathcal D_m$
and the complex estimates just proved. Since $\sg(m)m^3=|m|^3$,
\[
 |M_m-|m|^3D|\lesssim |m|^5 (1+|\log|K||)B(K).
\]
The same bound holds for $|\mathcal D_m-m^3\mathcal D^{(3)}|$.
Multiplying by $\br K^a$ and integrating the squares proves
\eqref{trans:fifth-norm}.
\end{proof}

\lead{The critical weight.}
The restriction $a<5/2$ in \eqref{trans:fifth-norm} is exact for
each difference at any fixed small $m\ne0$. Indeed,
$K^5\,dK=(3/16)\tau\,d\tau$ with $K=K(\tau)=(3\tau/4)^{1/3}$.
Put $n=n_m$ and $b_0=(2\pi)^{-3/2}$. For the modulus difference
$H=M_m-|m|^3 D$ one has, by \eqref{trans:complex} and
\eqref{trans:finite-modulus},
\[
 \int_T^{2T}\tau H(K(\tau))\,\frac{d\tau}{\tau}
   =\big(|m|^3 b_0-n^{3/2}\big)\log2+O_m(T^{-1}).
\]
The coefficient is positive by $\log\cosh m<m^2/2$. For the
complex difference $H=\mathcal D_m-m^3\mathcal D^{(3)}$ use
$[T,e^{2\pi/n}T]$. In \eqref{trans:finite-tail} the first term
after multiplication by $\tau$ is a constant times
$(6\tau)^{-in}$, whose integral in $d\tau/\tau$ on this
interval vanishes. Thus
\[
 \int_T^{e^{2\pi/n}T}\tau H(K(\tau))\,\frac{d\tau}{\tau}
    =m^3 b_0\,\frac{2\pi}{n}+O_m(T^{-1}).
\]
In both formulas one integration by parts controls all terms
of frequency $2/9$, including their logarithmic phases.
Indeed the oscillatory amplitudes after factoring out
$e^{\pm 2i\tau/9}$ and including the measure have size
$O_m(\tau^{-1})$ and derivative $O_m(\tau^{-2})$.
Cauchy--Schwarz on successive disjoint intervals gives a
positive lower bound depending on $m$ for the integral of
$|\tau H|^2$ in $d\tau/\tau$ on each interval, proving divergence.

\subsubsection{Optimal phases and simultaneous limits for solutions}

For a branch $\s$ set $L_t=(3t/4)^{1/3}$ and recall
$E_t^*(K)=E_\s(t,\s K/L_t)$ from Section~\ref{sec:transition-error}.
Under the same rescaling, the $H^1$ weight and the signed
difference of the moduli become
\[
 W_t(K)=\br{K/L_t},\qquad
 D_t(K)=|A_{\s,t}(K)|-|\A_\s(\s K/L_t)|.
\]
For a measurable set $E\subset\R$ define $E_t=\{\xi:\s L_t\xi\in E\}$
and let
\[
 \mathcal I_t(E)=\inf_\vartheta
 \|\br{\xi}(a_\s(t,\xi)-e^{i\vartheta(\xi)}\A_\s(\xi))\|_{L^2_\xi(E_t)}
\]
with arbitrary real measurable phases, allowed to depend on time.

\begin{proposition}\label{prop:best-phase}
Under the hypotheses of Theorem~\ref{th:core}, for $t\ge1$,
\begin{align}
 \|W_tD_t-M_m\|_{L^2_K}&\lesssim\varepsilon^3t^{-1/12+\nu}, \label{trans:mod-strong}\\
 t^{1/6}\mathcal I_t(E)
    &=(4/3)^{1/6}\|M_m\|_{L^2(E)}+O(\varepsilon^3t^{-1/12+\nu}).
       \label{trans:bestnorm}
\end{align}
The error is uniform over $E$. Both estimates also hold with the
weights omitted. For every fixed $E$ of positive measure there
is a $c_E>0$ such that
\begin{equation}\label{trans:all-masses}
 \|M_m\|_{L^2(E)}\ge c_E |m|^3 \qquad (0<|m|\le m_0),
\end{equation}
where $m_0>0$ is independent of $E$.
\end{proposition}

\begin{proof}
The reverse triangle inequality gives the pointwise minimum
$\big||a_\s|-|\A_\s|\big|$. It is attained by choosing
$e^{i\vartheta}=a_\s\overline{\A_\s}/(|a_\s||\A_\s|)$ where both
factors are nonzero and $1$ elsewhere. This choice is measurable,
preserves conjugation and admits a measurable argument. The change
$K=\s L_t\xi$ gives the exact equality
\[
 t^{1/6}\mathcal I_t(E)=(4/3)^{1/6}\|W_tD_t\|_{L^2(E)} .
\]

For $K>0$ set $V_t=\mathcal R_K(\A_\s(\s K/L_t))$ and extend by
conjugation. Then
\[
 W_t D_t=\mathfrak m(W_t V_t,W_t E_t^*),\qquad
 M_m=\mathfrak m(d,\mathcal D_m).
\]
By \eqref{c:strong-error} and the Lipschitz bound for $\mathfrak m$ in its second variable,
replacing $W_t E_t^*$ by $\mathcal D_m$ costs at most
$C\varepsilon^3t^{-1/12+\nu}$ in $L^2$. If $m=0$ this finishes the proof
of \eqref{trans:mod-strong}. Otherwise use \eqref{c:trace-rate} and
\eqref{c:rotation} with $\beta=1/2-6\nu$ and $p=|K|/L_t$
to obtain
\[
 |W_t V_t-d|\lesssim
      \varepsilon\left[p+p^\beta(1+\varepsilon^2|\log(8|K|^3)|)\right].
\]
Here $W_t-1\le p$, $|V_t|\lesssim\varepsilon$ and for $p\ge1$ the first
term alone suffices. Consequently \eqref{trans:mod-base} bounds the second replacement by
\[
 \|\mathfrak m(W_t V_t,\mathcal D_m)-M_m\|_2
 \lesssim |m|^2\|B(K)(W_t V_t-d)\|_2
 \lesssim |m|^2\varepsilon L_t^{-\beta}.
\]
Here $B$ is the function in the proof of Proposition~\ref{prop:fifth}.
Indeed $|\mathcal D_m|/|d|\lesssim |m|^2 B(K)$ and both
$|K|B(K)$ and $|K|^\beta(1+|\log|K||)B(K)$ are in $L^2$
uniformly for the stated $\nu$. This is sufficient since
$|m|\lesssim\varepsilon$ and $-\beta/3=-1/6+2\nu$.
For the unweighted estimate write
$D_t-M_m=W_t^{-1}(W_tD_t-M_m)+(W_t^{-1}-1)M_m$
and use $|M_m|\le|\mathcal D_m|$ to bound the extra term by
$C|m|^3/L_t$. The norm formula follows by restriction to $E$.

Finally $m\mapsto M_m/|m|^3$ is continuous into $L^2$ for small
$m\ne0$. Indeed $Q_m$ depends continuously on $m$ on compact
intervals by the Airy construction and ODE dependence. The uniform
spatial bound gives $L^2$ continuity of $Q_m^3$ by domination.
Integration of \eqref{c:weight-ode} from zero gives pointwise continuity of
$R_m$, and \eqref{c:mass-majorant} gives domination for the normalized discrepancy.
At $m=0$ the extension takes the value $D$ by
\eqref{trans:fifth-norm}. Its restriction to $E$ has strictly positive
norm by analyticity and $D(0)>0$. At every other mass the same
positivity follows from Proposition~\ref{prop:entire}. Take the
minimum of these norms on a fixed sufficiently small closed mass
interval to obtain \eqref{trans:all-masses}.
\end{proof}

\lead{Joint limit.}
Suppose $\varepsilon\le C|m|$ with $m\ne0$, as in the example after Proposition~\ref{prop:obstruction}.
Combining \eqref{c:strong-error}, \eqref{trans:fifth-norm} and \eqref{trans:mod-strong}
gives
\[
 \boxed{\quad
 \left\|\frac{W_t E_t^*}{m^3}-\mathcal D^{(3)}\right\|_2
 +\left\|\frac{W_tD_t}{|m|^3}-D\right\|_2
 \lesssim_C m^2+t^{-1/12+\nu}.\quad}
\]
In particular along any simultaneous limit $m\to0$, $t\to\infty$,
\[
 \frac{t^{1/6}}{|m|^3}\mathcal I_t(E)
 \longrightarrow (4/3)^{1/6}\|D\|_{L^2(E)} .
\]
For a fixed interval $I\subset[1,\infty)$ of positive length take
$E=\{K>0:4K^3/3\in I\}$. For each such $I$ the leading
coefficient in the optimum is positive. By \eqref{trans:bestnorm} and
\eqref{trans:all-masses} the lower bound holds for $t\ge T_{I,C}$
uniformly over $0<|m|\le m_0$ in this family.
A single point with $D(K)\ne0$ gives a
lower bound by \eqref{trans:simult} once the mass is sufficiently
small and $t$ sufficiently large, with thresholds depending on $K$.
For general data with a mass much smaller than $\varepsilon$, division of the time error by $|m|^3$ costs the
factor $(\varepsilon/|m|)^3$.

\lead{Why the pointwise mass threshold may depend on the interval.}
Fix any sufficiently small $m_0>0$. For each sufficiently large
$\tau$, there is some $m\in(0,m_0]$ with
$M_m((3\tau/4)^{1/3})=0$. Indeed, as $m$ varies between
$m_0/2$ and $m_0$, choose the argument of $C_m$ continuously
in $\chi_m$ from Section~\ref{sec:fixed-mass}. The absolute difference
of the endpoint phases is
\[
 2(n_{m_0}-n_{m_0/2})\log(6\tau)+O_{m_0}(1).
\]
It eventually exceeds $2\pi$. Thus the sine takes both values
$1$ and $-1$ in this mass interval. By \eqref{trans:finite-modulus}
the discrepancies at the two masses have opposite signs. Continuity
in mass now gives the zero. On an interval entirely beyond this
threshold every proposed single point fails for some mass in
$(0,m_0]$. The interval norm in \eqref{trans:all-masses} avoids this
dependence.
\clearpage
\appendix
\section{The total integral from the Airy operator}\label{sec:airy-integral}

The mass of each branch selects the coefficient of its Airy tail.
Indeed, with $\alpha=\tanh m_\s$, the total integral formula
\eqref{c:mass} gives precisely the matching at zero in \eqref{c:transform},
\[
 R_{m_\s}(0)=\frac{1}{\sqrt{2\pi}}\int_\R\mathfrak q_\alpha(y)\,dy
            =\frac{m_\s}{\sqrt{2\pi}}=A_{\s,t}(0).
\]
Here we prove the identity of Baik, Buckingham, DiFranco and
Its \cite{BBDI} for the small real solutions in
Lemma~\ref{lem:front-family}. Write
$\mathcal M(\alpha)=\int_\R\mathfrak q_\alpha(y)\,dy$.
For real $\alpha$ of sufficiently small modulus we use the Airy
resolvent of Tracy and Widom \cite{TW} to express the integral
from $s$ to infinity in terms of two scalar functions $F,G$.
The limit of $F/(1+G)$ at the negative endpoint determines
$\tanh\mathcal M(\alpha)$.

\subsection{Construction and the two scalar integrals}
Let $A=\Ai$ and let $\mathscr H$ be the operator on the line with kernel
$A(x+y)$. In the unitary Fourier convention
\[
 \widehat{\mathscr H f}(\xi)=e^{i\xi^3/3}\widehat f(-\xi).
\]
It is a self-adjoint unitary involution on $L^2$ and preserves
Schwartz space. By duality it acts on tempered distributions.
To construct a solution with leading term $\alpha A(s)$ at
positive infinity, we compress the Airy operator to a half-line.
This retains a uniform norm bound as the endpoint moves.
Write $H_s$ for the operator on $L^2(0,\infty)$ with kernel
$A(s+x+y)$, $a_s(x)=A(s+x)$, and put
\[
 B=\alpha H_s,\quad b=\alpha a_s,\quad K=B^2,\quad
 \mathcal R=(I-K)^{-1},\quad f=\mathcal R b,\quad g=B f,\quad q(s)=f(0).
\]
Extending the input by zero to $\R$ and evaluating
$\mathscr H$ of the extension at $x+s$ for $x>0$ gives $H_s$.
In particular $\|H_s\|\le1$.
Thus $\|\mathcal R\|\le(1-\alpha^2)^{-1}$.
On compact intervals of $s$, the operators with kernels
$A^{(j)}(s+x+y)$ are Hilbert--Schmidt for each $j$ by Airy decay. $H_s$ and its kernel derivatives
map $L^2$ to smooth functions decaying rapidly as $x\to+\infty$,
locally uniformly in $s$, by Cauchy--Schwarz on each row.
From $f=b+B g$ the same is true of $f,g$ and their $s$ derivatives.
This justifies all boundary evaluations, differentiations and
integrations below.

\lead{The differential identities.}
Use dots for $s$ derivatives, primes on $b,f,g$ for $x$
derivatives, and $X$ for multiplication by $x$. For $p=\mathcal R b'$
and $u=\langle b,f\rangle$, $v=\langle b,p\rangle$ one has
\[
 \dot K=-b\otimes b,\qquad
 [X,K]=b\otimes b'-b'\otimes b,\qquad
 \dot{\mathcal R}=-f\otimes f .
\]
The tensor $h\otimes k$ acts by $h\langle k,\cdot\rangle$ on
real functions. To see the first two identities, integrate in the
shared kernel variable $z\ge0$. The Airy equation gives
\begin{align*}
 \partial_s[b(x+z)b(y+z)]&=\partial_z[b(x+z)b(y+z)],\\
 (x-y)b(x+z)b(y+z)&=\partial_z[b'(x+z)b(y+z)-b(x+z)b'(y+z)] .
\end{align*}
Only the boundary at $z=0$ contributes. Differentiating the
inverse gives $\dot{\mathcal R}=\mathcal R\dot K\mathcal R$.
Since
$[X,\mathcal R]=\mathcal R[X,K]\mathcal R$ and $b''=(s+x)b$,
\begin{equation}\label{ai:tw}
 \dot f=p-uf,\qquad
 \dot p=(s+x)f+up-2vf,\qquad \dot u=2v-u^2 .
\end{equation}
Indeed $\mathcal R X b=Xf-v f+u p$, and
$\dot{\mathcal R}b'=-v f$. Also
$(\partial_x+\partial_y)K(x,y)=-b(x)b(y)$. Differentiation
of $f=b+K f$ and integration by parts give
\[
 f'=p-u f+q\,\mathcal R K(\cdot,0).
\]
Integrating $(bf)'$ now yields
\[
 -b(0)q=2v-u^2+q(q-b(0))
\]
since $\langle b,\mathcal R K(\cdot,0)\rangle=(Kf)(0)$.
Hence $\dot u=-q^2$. By \eqref{ai:tw},
$\ddot f=(s+x-2\dot u) f$, so $\ddot q=sq+2q^3$.
At $+\infty$,
\[
 |q(s)-\alpha A(s)|\le |\alpha|\|a_s\|_2\|g\|_2
 \lesssim_\alpha\|a_s\|_2^2=o(A(s)).
\]
Tail uniqueness proves $q(s)=\mathfrak q_\alpha(s)$. In particular the
improper integral exists by the tail estimate of Section~\ref{sec:select}.

\lead{A hyperbolic system.}
The equations $f=b+B g$, $g=Bf$ and integration by parts give
\[
 \dot f=f'+B\dot g,\qquad
 \dot g=-b q+B(\dot f-f')=-b q+K\dot g.
\]
Thus $\dot g=-q f$ and $\dot f=f'-q g$. With
$F(s)=\int_0^\infty f(x)\,dx$ and $G(s)=\int_0^\infty g(x)\,dx$,
\[
 \dot F=-q(1+G),\qquad \dot G=-q F.
\]
Both $F,G$ vanish at $+\infty$ by the preceding row estimates
and Airy decay. For $J(s)=\int_s^\infty q(u)\,du$ we thus have
\[
 \partial_s(1+G\pm F)=\mp q(1+G\pm F),\qquad
 1+G\pm F=e^{\pm J(s)} .
\]
Adding and subtracting gives
\begin{equation}\label{ai:hyp}
 F(s)=\sinh J(s),\qquad 1+G(s)=\cosh J(s).
\end{equation}

\subsection{The negative endpoint}
By \eqref{ai:hyp}, $F/(1+G)=\tanh J(s)$ and $1+G\ge1$. To
prove \eqref{c:mass} it therefore suffices to show that
$F-\alpha(1+G)\to0$ as $s\to-\infty$.
Let $h(z)=\int_z^\infty A(w)\,dw$ in this section only.
Integrating $f=b+B g$ and using $g=\alpha H_s f$ gives
\begin{equation}\label{ai:end}
 F-\alpha(1+G)=\alpha(h(s)-1)
    -\alpha^2\int_0^\infty f(x)\,[H_s(1-h(s+\cdot))](x)\,dx .
\end{equation}
The bounded function $1-h(s+\cdot)$ need not belong to $L^2$.
Here $H_s$ applied to it is the absolutely convergent kernel integral,
which decays at positive infinity for each fixed $s$.
Since $\int_\R A=1$, the scalar term tends to zero as $s\to-\infty$.
For the remaining pairing set $s=-S$, $S\to\infty$. The Airy
phase near the endpoint varies on the scale $S^{-1/2}$, since
for $0\le r\le R$,
\[
 \tfrac23(S-r/\sqrt S)^{3/2}=\tfrac23 S^{3/2}-r+O_R(S^{-3/2}).
\]
Accordingly define on the positive half-line
\[
 u_S(r)=\frac1{\sqrt S}f(r/\sqrt S),\qquad
 v_S(r)=[H_{-S}(1-h(-S+\cdot))](r/\sqrt S).
\]
The pairing in \eqref{ai:end} is exactly $\int_0^\infty u_S v_S\,dr$.

\lead{Weak convergence of $u_S$.}
Consider the full-line projection with kernel
\[
 P_S(r,w)=\frac1{\sqrt S}
  \int_{-S}^\infty A(z+r/\sqrt S)A(z+w/\sqrt S)\,dz.
\]
This is $\mathscr H {\bf1}_{[-S,\infty)}\mathscr H$ conjugated by unitary
dilation. Its compression to $r,w>0$ is the similarly dilated
$H_{-S}^2$. On compact sets of $r,w$ the kernels are uniformly
bounded by Cauchy--Schwarz and
$\int_{-S-O(1)}^\infty A^2\lesssim\sqrt S$. For $r\ne w$ the
Wronskian gives, with $z_r=-S+r/\sqrt S$,
\[
 P_S(r,w)=\frac{A(z_r)A'(z_w)-A'(z_r)A(z_w)}{r-w}
 \longrightarrow\frac{\sin(r-w)}{\pi(r-w)} .
\]
Indeed with $\theta(b)=2b^{3/2}/3+\pi/4$,
\begin{align*}
 A(-b)&=\pi^{-1/2} b^{-1/4}(\sin\theta(b)+O(b^{-3/2})),\\
 A'(-b)&=-\pi^{-1/2} b^{1/4}(\cos\theta(b)+O(b^{-3/2})),
\end{align*}
and $\theta(S-r/\sqrt S)=\theta(S)-r+o(1)$.
Testing on compactly supported functions and using density gives
weak operator convergence to the Fourier projection $P$ onto
$|\xi|\le1$. Since both full-line operators are orthogonal
projections, $\|P_S w\|^2=\langle P_S w,w\rangle\to\|P w\|^2$
for every fixed $w\in L^2$. The convergence is therefore strong.
Compressing afterwards preserves strong convergence. This order
matters because the compressed operators need not be projections.

The dilated resolvents converge strongly too, by the uniform geometric
bound on the Neumann series with ratio $\alpha^2<1$.
The scaled input $b(r/\sqrt S)/\sqrt S$ is bounded in $L^2(0,\infty)$
because its squared norm is $\alpha^2 S^{-1/2}\int_{-S}^\infty A^2$.
It tends to zero locally uniformly by the Airy asymptotics and
hence weakly in $L^2$. Move the self-adjoint dilated resolvent onto
a fixed test function. This proves $u_S\rightharpoonup0$.

\lead{Strong convergence of $v_S$.}
A weak limit of this second factor would not suffice.
On the line put
\[
 V_S(r)=\int_{-S}^\infty A(z+r/\sqrt S)(1-h(z))\,dz
                   -{\bf1}_{\{r<0\}} .
\]
This agrees with $v_S$ on $r>0$. We have
$h=\mathscr H{\bf1}_{(0,\infty)}$ and $\mathscr H 1=1$ in tempered distributions.
The former follows by truncating the half-line and using boundedness
of the Airy primitive, the latter by the Fourier multiplier.
Consequently $\mathscr H(1-h)={\bf1}_{(-\infty,0)}$ and
\begin{equation}\label{ai:norm}
 V_S(r)=-\mathscr H[{\bf1}_{(-\infty,-S)}(1-h)](r/\sqrt S),\qquad
 \|V_S\|_2^2=\sqrt S\int_S^\infty|1-h(-b)|^2\,db .
\end{equation}
For $z\ge-S$ the transformed term agrees with the ordinary
kernel integral by Airy decay on compact $r$ sets. The truncated
negative tail is in $L^2$. To evaluate it let
$a(b)=A(-b)$. From $a''=-ba$ two integrations by parts give
\[
 1-h(-b)=\int_b^\infty a(v)\,dv
 =\frac{a'(b)}b+\frac{a(b)}{b^2}
              -2\int_b^\infty\frac{a(v)}{v^3}\,dv
 =\frac{\cos\theta(b)}{\sqrt\pi\,b^{3/4}}+O(b^{-9/4}).
\]
The constant part of $\cos^2\theta$ in \eqref{ai:norm} gives
$1/\pi$. The oscillatory part tends to zero after integration by
parts with $\theta'(b)=\sqrt b$. Thus $\|V_S\|_2^2\to1/\pi$.

The smooth part $V_S+{\bf1}_{\{r<0\}}$ has value
$h(-S)-h(-S)^2/2\to1/2$ at zero. By integration by parts in $z$,
its derivative equals
\[
 \frac{h(-S)-1}{\sqrt S}A(-S+r/\sqrt S)-P_S(r,0).
\]
The first term tends to zero locally uniformly. Use the compact
bound on $P_S$ and the pointwise limit off the diagonal to obtain
local $L^2$ convergence of $V_S$ to
\[
 V(r)=\tfrac12-{\bf1}_{\{r<0\}}-\int_0^r\frac{\sin v}{\pi v}\,dv.
\]
The norm bound gives weak convergence on the full line. In
distributions $V'=\delta_0-\sin(r)/(\pi r)$, so
$\widehat V(\xi)={\bf1}_{\{|\xi|>1\}}/(i\xi\sqrt{2\pi})$
as an $L^2$ function. Its squared norm is exactly $1/\pi$.
Weak convergence and convergence of norms give strong convergence.
In particular $v_S$ converges strongly on the positive half-line.

\lead{Conclusion.}
Pairing $u_S\rightharpoonup0$ with the strongly convergent $v_S$
proves that the right side of \eqref{ai:end} tends to zero. By
\eqref{ai:hyp}, $\sinh\mathcal M(\alpha)=
\alpha\cosh\mathcal M(\alpha)$. This proves \eqref{c:mass},
including its sign, without using a connection phase or the inverse
scattering transform of the Gross--Pitaevskii field.
\clearpage
\medskip
\bibliographystyle{amsalpha}
{\raggedright\interlinepenalty=10000\relax\bibliography{references}}

@article{AlonsoGuil,
  author = {Mart{\'i}nez Alonso, L. and Guil Guerrero, F.},
  title = {Modified {Hamiltonian} systems and canonical transformations arising from the relationship between generalized {Zakharov--Shabat} and energy-dependent {Schr\"odinger} operators},
  journal = {J. Math. Phys.},
  volume = {22},
  year = {1981},
  pages = {2497--2503},
  doi = {10.1063/1.524811},
  note = {\doi{10.1063/1.524811}}
}

@article{Angulo,
  author = {Angulo Pava, J.},
  title = {On the {Cauchy} problem for a {Boussinesq}-type system},
  journal = {Adv. Differential Equations},
  volume = {4},
  year = {1999},
  pages = {457--492},
  doi = {10.57262/ade/1366031029},
  note = {\doi{10.57262/ade/1366031029}}
}

@article{ANHF,
  author = {Ablowitz, M. J. and Nixon, S. D. and Horikis, T. P. and Frantzeskakis, D. J.},
  title = {Perturbations of dark solitons},
  journal = {Proc. R. Soc. Lond. Ser. A},
  volume = {467},
  year = {2011},
  pages = {2597--2621},
  doi = {10.1098/rspa.2010.0663},
  note = {\doi{10.1098/rspa.2010.0663}}
}

@article{AS,
  author = {Ablowitz, M. J. and Segur, H.},
  title = {Asymptotic solutions of the {Korteweg--deVries} equation},
  journal = {Stud. Appl. Math.},
  volume = {57},
  year = {1977},
  pages = {13--44},
  doi = {10.1002/sapm197757113},
  note = {\doi{10.1002/sapm197757113}}
}

@article{BBDI,
  author = {Baik, J. and Buckingham, R. and DiFranco, J. and Its, A.},
  title = {Total integrals of global solutions to {Painlev\'e II}},
  journal = {Nonlinearity},
  volume = {22},
  year = {2009},
  pages = {1021--1061},
  doi = {10.1088/0951-7715/22/5/006},
  note = {\doi{10.1088/0951-7715/22/5/006}}
}

@misc{Ber,
  author = {Berthoumieu, J.},
  title = {Asymptotic stability of travelling waves for general nonlinear {Schr\"odinger} equations with non-zero condition at infinity},
  year = {2025},
  howpublished = {\arx{2504.03547}}
}

@misc{BerChain,
  author = {Berthoumieu, J.},
  title = {Construction of a multi-soliton-like solutions for non-integrable {Schr\"odinger} equations with non-trivial far field},
  year = {2026},
  howpublished = {\arx{2603.29906}}
}

@article{BC,
  author = {Burtsev, S. and Camassa, R.},
  title = {Nonadiabatic dynamics of dark solitons},
  journal = {J. Opt. Soc. Amer. B},
  volume = {14},
  year = {1997},
  pages = {1782--1787},
  doi = {10.1364/JOSAB.14.001782},
  note = {\doi{10.1364/JOSAB.14.001782}}
}

@article{BGS,
  author = {B\'ethuel, F. and Gravejat, P. and Smets, D.},
  title = {Asymptotic stability in the energy space for dark solitons of the {Gross--Pitaevskii} equation},
  journal = {Ann. Sci. \'Ec. Norm. Sup\'er. (4)},
  volume = {48},
  year = {2015},
  pages = {1327--1381},
  doi = {10.24033/asens.2271},
  note = {\doi{10.24033/asens.2271}}
}

@article{BGSS,
  author = {B{\'e}thuel, F. and Gravejat, P. and Saut, J.-C. and Smets, D.},
  title = {Orbital stability of the black soliton for the {Gross--Pitaevskii} equation},
  journal = {Indiana Univ. Math. J.},
  volume = {57},
  year = {2008},
  pages = {2611--2642},
  doi = {10.1512/iumj.2008.57.3632},
  note = {\doi{10.1512/iumj.2008.57.3632}}
}

@article{BuckmasterKoch,
  author = {Buckmaster, T. and Koch, H.},
  title = {The {Korteweg--de Vries} equation at {$H^{-1}$} regularity},
  journal = {Ann. Inst. H. Poincar\'e C Anal. Non Lin\'eaire},
  volume = {32},
  year = {2015},
  pages = {1071--1098},
  doi = {10.1016/j.anihpc.2014.05.004},
  note = {\doi{10.1016/j.anihpc.2014.05.004}}
}

@article{CalogeroDegasperis,
  author = {Calogero, F. and Degasperis, A.},
  title = {Elementary {B\"acklund} transformations, nonlinear superposition formulae and algebraic construction of solutions for the nonlinear evolution equations solvable by the {Zakharov--Shabat} spectral transform},
  journal = {Phys. D},
  volume = {14},
  year = {1984},
  pages = {103--116},
  doi = {10.1016/0167-2789(84)90007-1},
  note = {\doi{10.1016/0167-2789(84)90007-1}}
}

@article{CaudrelierDoyon,
  author = {Caudrelier, V. and Doyon, B.},
  title = {The quench map in an integrable classical field theory: nonlinear {Schr\"odinger} equation},
  journal = {J. Phys. A},
  volume = {49},
  year = {2016},
  pages = {445201},
  doi = {10.1088/1751-8113/49/44/445201},
  note = {\doi{10.1088/1751-8113/49/44/445201}}
}

@article{CCVDynamics,
  author = {Correia, S. and C{\^o}te, R. and Vega, L.},
  title = {Self-similar dynamics for the modified {Korteweg--de Vries} equation},
  journal = {Int. Math. Res. Not. IMRN},
  number = {13},
  year = {2021},
  pages = {9958--10013},
  doi = {10.1093/imrn/rnz383},
  note = {\doi{10.1093/imrn/rnz383}}
}

@article{CCVFourier,
  author = {Correia, S. and C{\^o}te, R. and Vega, L.},
  title = {Asymptotics in {Fourier} space of self-similar solutions to the modified {Korteweg--de Vries} equation},
  journal = {J. Math. Pures Appl. (9)},
  volume = {137},
  year = {2020},
  pages = {101--142},
  doi = {10.1016/j.matpur.2020.03.013},
  note = {\doi{10.1016/j.matpur.2020.03.013}}
}

@article{CoteSeminar,
  author = {C{\^o}te, R.},
  title = {Self-similar solutions and critical spaces for the modified {Korteweg--de Vries} equation},
  journal = {S\'eminaire Laurent Schwartz --- EDP et applications},
  year = {2018--2019},
  pages = {1--15},
  doi = {10.5802/slsedp.130},
  note = {Expos\'e IV, \doi{10.5802/slsedp.130}}
}

@misc{CG,
  author = {Collot, C. and Germain, P.},
  title = {Asymptotic stability of solitary waves for one-dimensional nonlinear {Schr\"odinger} equations},
  howpublished = {J. Eur. Math. Soc. (JEMS), published online 22 April},
  year = {2025},
  doi = {10.4171/JEMS/1642},
  note = {\doi{10.4171/JEMS/1642}}
}

@article{CJ,
  author = {Cuccagna, S. and Jenkins, R.},
  title = {On the asymptotic stability of {$N$}-soliton solutions of the defocusing nonlinear {Schr\"odinger} equation},
  journal = {Comm. Math. Phys.},
  volume = {343},
  year = {2016},
  pages = {921--969},
  doi = {10.1007/s00220-016-2617-8},
  note = {\doi{10.1007/s00220-016-2617-8}}
}

@article{CLAiry,
  author = {Charlier, C. and Lenells, J.},
  title = {{Airy} and {Painlev\'e} asymptotics for the {mKdV} equation},
  journal = {J. Lond. Math. Soc. (2)},
  volume = {101},
  year = {2020},
  pages = {194--225},
  doi = {10.1112/jlms.12265},
  note = {\doi{10.1112/jlms.12265}}
}

@article{CM,
  author = {Clarkson, P. A. and McLeod, J. B.},
  title = {A connection formula for the second {Painlev\'e} transcendent},
  journal = {Arch. Rational Mech. Anal.},
  volume = {103},
  year = {1988},
  pages = {97--138},
  doi = {10.1007/BF00251504},
  note = {\doi{10.1007/BF00251504}}
}

@misc{CWX,
  author = {Cui, H. and Wang, Y. and Xin, Z.},
  title = {Global well-posedness of the {Cauchy} problem for the modified {Whitham} equations},
  year = {2025},
  howpublished = {\arx{2505.09296}}
}

@article{DaiHu,
  author = {Dai, D. and Hu, W.},
  title = {Connection formulas for the {Ablowitz--Segur} solutions of the inhomogeneous {Painlev\'e II} equation},
  journal = {Nonlinearity},
  volume = {30},
  year = {2017},
  pages = {2982--3009},
  doi = {10.1088/1361-6544/aa72c1},
  note = {\doi{10.1088/1361-6544/aa72c1}}
}

@article{DeiftZhouPII,
  author = {Deift, P. A. and Zhou, X.},
  title = {Asymptotics for the {Painlev\'e II} equation},
  journal = {Comm. Pure Appl. Math.},
  volume = {48},
  year = {1995},
  pages = {277--337},
  doi = {10.1002/cpa.3160480304},
  note = {\doi{10.1002/cpa.3160480304}}
}

@article{DPMV,
  author = {Demontis, F. and Prinari, B. and van der Mee, C. and Vitale, F.},
  title = {The inverse scattering transform for the defocusing nonlinear {Schr\"odinger} equations with nonzero boundary conditions},
  journal = {Stud. Appl. Math.},
  volume = {131},
  year = {2013},
  pages = {1--40},
  doi = {10.1111/j.1467-9590.2012.00572.x},
  note = {\doi{10.1111/j.1467-9590.2012.00572.x}}
}

@article{DZ,
  author = {Deift, P. and Zhou, X.},
  title = {A steepest descent method for oscillatory {Riemann--Hilbert} problems. {Asymptotics} for the {MKdV} equation},
  journal = {Ann. of Math. (2)},
  volume = {137},
  year = {1993},
  pages = {295--368},
  doi = {10.2307/2946540},
  note = {\doi{10.2307/2946540}}
}

@article{FHMP,
  author = {Frayer, C. and Hryniv, R. O. and Mykytyuk, Ya. V. and Perry, P. A.},
  title = {Inverse scattering for {Schr\"odinger} operators with {Miura} potentials. {I}. {Unique} {Riccati} representatives and {ZS-AKNS} systems},
  journal = {Inverse Problems},
  volume = {25},
  year = {2009},
  pages = {115007},
  doi = {10.1088/0266-5611/25/11/115007},
  note = {\doi{10.1088/0266-5611/25/11/115007}}
}

@article{FLYZ,
  author = {Fan, E. and Li, G. and Yang, Y. and Zhang, L.},
  title = {{Painlev\'e XXXIV} asymptotics for the defocusing nonlinear {Schr\"odinger} equation with a finite-genus algebro-geometric background},
  journal = {Math. Ann.},
  volume = {394},
  year = {2026},
  pages = {Paper No.~44},
  doi = {10.1007/s00208-026-03322-x},
  note = {\doi{10.1007/s00208-026-03322-x}}
}

@article{GallayPelinovsky,
  author = {Gallay, T. and Pelinovsky, D.},
  title = {Orbital stability in the cubic defocusing {NLS} equation: {II}. {The} black soliton},
  journal = {J. Differential Equations},
  year = {2015},
  volume = {258},
  number = {10},
  pages = {3639--3660},
  doi = {10.1016/j.jde.2015.01.019},
  note = {\doi{10.1016/j.jde.2015.01.019}}
}

@article{GesztesyHolden,
  author = {Gesztesy, F. and Holden, H.},
  title = {The classical {Boussinesq} hierarchy revisited},
  journal = {Skr. K. Nor. Vidensk. Selsk.},
  number = {1},
  year = {2000},
  pages = {1--15},
  note = {\href{https://arxiv.org/pdf/solv-int/9812026}{Full text}}
}

@article{GPR,
  author = {Germain, P. and Pusateri, F. and Rousset, F.},
  title = {Asymptotic stability of solitons for {mKdV}},
  journal = {Adv. Math.},
  volume = {299},
  year = {2016},
  pages = {272--330},
  doi = {10.1016/j.aim.2016.04.023},
  note = {\doi{10.1016/j.aim.2016.04.023}}
}

@article{GS,
  author = {Gravejat, P. and Smets, D.},
  title = {Asymptotic stability of the black soliton for the {Gross--Pitaevskii} equation},
  journal = {Proc. Lond. Math. Soc. (3)},
  volume = {111},
  year = {2015},
  pages = {305--353},
  doi = {10.1112/plms/pdv025},
  note = {\doi{10.1112/plms/pdv025}}
}

@article{GZ,
  author = {G{\'e}rard, P. and Zhang, Z.},
  title = {Orbital stability of traveling waves for the one-dimensional {Gross--Pitaevskii} equation},
  journal = {J. Math. Pures Appl. (9)},
  volume = {91},
  year = {2009},
  pages = {178--210},
  doi = {10.1016/j.matpur.2008.09.009},
  note = {\doi{10.1016/j.matpur.2008.09.009}}
}

@article{HastingsMcLeod,
  author = {Hastings, S. P. and McLeod, J. B.},
  title = {A boundary value problem associated with the second {Painlev\'e} transcendent and the {Korteweg--de Vries} equation},
  journal = {Arch. Rational Mech. Anal.},
  volume = {73},
  year = {1980},
  pages = {31--51},
  doi = {10.1007/BF00283254},
  note = {\doi{10.1007/BF00283254}}
}

@article{HG,
  author = {Harrop-Griffiths, B.},
  title = {Long time behavior of solutions to the {mKdV}},
  journal = {Comm. Partial Differential Equations},
  volume = {41},
  year = {2016},
  pages = {282--317},
  doi = {10.1080/03605302.2015.1114495},
  note = {\doi{10.1080/03605302.2015.1114495}}
}

@misc{HM,
  author = {Holmer, J. and Malik, N.},
  title = {Direct virial estimates and asymptotic stability of gray solitons},
  year = {2026},
  howpublished = {\arx{2611.40174}}
}

@misc{HMAcoustic,
  author = {Holmer, J. and Malik, N.},
  title = {Effective dynamics of gray solitons in a slowly varying momentum field},
  year = {2026},
  howpublished = {\arx{2611.40193}}
}

@article{HN,
  author = {Hayashi, N. and Naumkin, P. I.},
  title = {On the modified {Korteweg--de Vries} equation},
  journal = {Math. Phys. Anal. Geom.},
  volume = {4},
  year = {2001},
  pages = {197--227},
  doi = {10.1023/A:1012953917956},
  note = {\doi{10.1023/A:1012953917956}}
}

@article{HN5,
  author = {Hayashi, N. and Naumkin, P. I.},
  title = {Large time asymptotics of solutions for the modified {KdV} equation with a fifth order dispersive term},
  journal = {SUT J. Math.},
  year = {2018},
  volume = {54},
  number = {1},
  pages = {7--78},
  doi = {10.55937/sut/1538397625},
  note = {\doi{10.55937/sut/1538397625}}
}

@article{HNBo,
  author = {Hayashi, N. and Naumkin, P. I.},
  title = {Asymptotics for the modified {Boussinesq} equation in one space dimension},
  journal = {Adv. Differential Equations},
  year = {2018},
  volume = {23},
  number = {3-4},
  pages = {239--294},
  doi = {10.57262/ade/1513652447},
  note = {\doi{10.57262/ade/1513652447}}
}

@article{HNSS,
  author = {Hayashi, N. and Naumkin, P. I. and S{\'a}nchez-Su{\'a}rez, I.},
  title = {Asymptotics for the modified {Witham} equation},
  journal = {Commun. Pure Appl. Anal.},
  year = {2018},
  volume = {17},
  number = {4},
  pages = {1407--1448},
  doi = {10.3934/cpaa.2018069},
  note = {\doi{10.3934/cpaa.2018069}}
}

@article{HrynivPronska,
  author = {Hryniv, R. and Pronska, N.},
  title = {Inverse spectral problems for energy-dependent {Sturm--Liouville} equations},
  journal = {Inverse Problems},
  volume = {28},
  year = {2012},
  pages = {085008},
  doi = {10.1088/0266-5611/28/8/085008},
  note = {\doi{10.1088/0266-5611/28/8/085008}}
}

@article{Ito1984,
  author = {Ito, M.},
  title = {Symmetries and conservation laws of the classical {Boussinesq} equation},
  journal = {Phys. Lett. A},
  volume = {104},
  year = {1984},
  pages = {248--250},
  doi = {10.1016/0375-9601(84)90061-6},
  note = {\doi{10.1016/0375-9601(84)90061-6}}
}

@article{JM1977,
  author = {Jaulent, M. and Miodek, I.},
  title = {Connection between {Zakharov--Shabat} and {Schr\"odinger}-type inverse-scattering transforms},
  journal = {Lett. Nuovo Cimento (2)},
  volume = {20},
  year = {1977},
  pages = {655--660},
  doi = {10.1007/BF02745257},
  note = {\doi{10.1007/BF02745257}}
}

@article{Kaup1975,
  author = {Kaup, D. J.},
  title = {A higher-order water-wave equation and the method for solving it},
  journal = {Progr. Theoret. Phys.},
  volume = {54},
  year = {1975},
  pages = {396--408},
  doi = {10.1143/PTP.54.396},
  note = {\doi{10.1143/PTP.54.396}}
}

@article{KM,
  author = {Kowalczyk, M. and Martel, Y.},
  title = {A new proof of a {Liouville} theorem for the one dimensional {Gross--Pitaevskii} equation},
  journal = {C. R. Math. Acad. Sci. Paris},
  volume = {363},
  year = {2025},
  pages = {1339--1350},
  doi = {10.5802/crmath.799},
  note = {\doi{10.5802/crmath.799}}
}

@article{Koch,
  author = {Koch, H. and Liao, X.},
  title = {Conserved energies for the one dimensional {Gross--Pitaevskii} equation},
  journal = {Adv. Math.},
  volume = {377},
  year = {2021},
  pages = {107467},
  doi = {10.1016/j.aim.2020.107467},
  note = {\doi{10.1016/j.aim.2020.107467}}
}

@article{KochLow,
  author = {Koch, H. and Liao, X.},
  title = {Conserved energies for the one dimensional {Gross--Pitaevskii} equation: {Low} regularity case},
  journal = {Adv. Math.},
  volume = {420},
  year = {2023},
  pages = {108996},
  doi = {10.1016/j.aim.2023.108996},
  note = {\doi{10.1016/j.aim.2023.108996}}
}

@article{KochTataru,
  author = {Koch, H. and Tataru, D.},
  title = {Multisolitons for the cubic {NLS} in 1-d and their stability},
  journal = {Publ. Math. Inst. Hautes \'Etudes Sci.},
  year = {2024},
  volume = {140},
  pages = {155--270},
  doi = {10.1007/s10240-024-00148-8},
  note = {\doi{10.1007/s10240-024-00148-8}}
}

@article{KochYu,
  author = {Koch, H. and Yu, D.},
  title = {Asymptotic stability of the sine-{Gordon} kinks under perturbations in weighted {Sobolev} norms},
  journal = {Comm. Partial Differential Equations},
  year = {2026},
  volume = {51},
  number = {2-3},
  pages = {131--192},
  doi = {10.1080/03605302.2026.2644414},
  note = {\doi{10.1080/03605302.2026.2644414}}
}

@article{Konopelchenko,
  author = {Konopelchenko, B. G.},
  title = {Elementary {B\"acklund} transformations, nonlinear superposition principle and solutions of the integrable equations},
  journal = {Phys. Lett. A},
  volume = {87},
  year = {1982},
  pages = {445--448},
  doi = {10.1016/0375-9601(82)90754-X},
  note = {\doi{10.1016/0375-9601(82)90754-X}}
}

@article{KP,
  author = {Kato, J. and Pusateri, F.},
  title = {A new proof of long-range scattering for critical nonlinear {Schr\"odinger} equations},
  journal = {Differential Integral Equations},
  volume = {24},
  year = {2011},
  pages = {923--940},
  doi = {10.57262/die/1356012893},
  note = {\doi{10.57262/die/1356012893}}
}

@article{KS,
  author = {Klein, C. and Saut, J.-C.},
  title = {On the {Kaup--Broer--Kupershmidt} systems},
  journal = {EMS Surv. Math. Sci.},
  volume = {12},
  year = {2025},
  pages = {215--242},
  doi = {10.4171/emss/98},
  note = {\doi{10.4171/emss/98}}
}

@article{Kupershmidt1985,
  author = {Kupershmidt, B. A.},
  title = {Mathematics of dispersive water waves},
  journal = {Comm. Math. Phys.},
  volume = {99},
  year = {1985},
  pages = {51--73},
  doi = {10.1007/BF01466593},
  note = {\doi{10.1007/BF01466593}}
}

@article{Lin,
  author = {Lin, Z.},
  title = {Stability and instability of traveling solitonic bubbles},
  journal = {Adv. Differential Equations},
  volume = {7},
  year = {2002},
  pages = {897--918},
  doi = {10.57262/ade/1356651683},
  note = {\doi{10.57262/ade/1356651683}}
}

@article{Liu,
  author = {Liu, J. and Xu, X.},
  title = {Partial mass dynamics of the defocusing nonlinear {Schr\"odinger} equation},
  journal = {Stud. Appl. Math.},
  volume = {156},
  year = {2026},
  pages = {e70183},
  doi = {10.1111/sapm.70183},
  note = {\doi{10.1111/sapm.70183}}
}

@phdthesis{Manas,
  author = {Ma{\~n}as Baena, M.},
  title = {Problemas de factorizaci{\'o}n y sistemas integrables},
  school = {Universidad Complutense de Madrid},
  year = {1991},
  note = {\href{https://hdl.handle.net/20.500.14352/38290}{UCM repository}, Section~VI.4, pp.~80--81}
}

@article{MerleVega,
  author = {Merle, F. and Vega, L.},
  title = {{$L^2$} stability of solitons for {KdV} equation},
  journal = {Int. Math. Res. Not.},
  number = {13},
  year = {2003},
  pages = {735--753},
  doi = {10.1155/S1073792803208060},
  note = {\doi{10.1155/S1073792803208060}}
}

@article{MiuraI,
  author = {Miura, R. M.},
  title = {{Korteweg--de Vries} equation and generalizations. {I}. {A} remarkable explicit nonlinear transformation},
  journal = {J. Math. Phys.},
  volume = {9},
  year = {1968},
  pages = {1202--1204},
  doi = {10.1063/1.1664700},
  note = {\doi{10.1063/1.1664700}}
}

@article{Miura,
  author = {Miura, R. M. and Gardner, C. S. and Kruskal, M. D.},
  title = {{Korteweg--de Vries} equation and generalizations. {II}. {Existence} of conservation laws and constants of motion},
  journal = {J. Math. Phys.},
  volume = {9},
  year = {1968},
  pages = {1204--1209},
  doi = {10.1063/1.1664701},
  note = {\doi{10.1063/1.1664701}}
}

@misc{MM,
  author = {Maul{\'e}n, C. and Mu{\~n}oz, C.},
  title = {On asymptotic stability of {abcd} solitary waves: the {Kaup--Broer--Kupershmidt} case},
  year = {2026},
  howpublished = {\arx{2612.15381}}
}

@article{NAF2024,
  author = {Nabelek, P. and Arlen, A. and Fromcke, T.},
  title = {On periodic and finite genus solutions to the integrable {Kaup--Broer} system for capillary waves},
  journal = {Appl. Numer. Math.},
  volume = {199},
  year = {2024},
  pages = {123--135},
  doi = {10.1016/j.apnum.2023.05.019},
  note = {\doi{10.1016/j.apnum.2023.05.019}}
}

@article{NP,
  author = {Naumkin, P. I. and Perez, J. J.},
  title = {Modified {KdV} equation with higher order dispersion terms},
  journal = {NoDEA Nonlinear Differential Equations Appl.},
  year = {2020},
  volume = {27},
  pages = {Paper No. 1},
  doi = {10.1007/s00030-019-0604-4},
  note = {\doi{10.1007/s00030-019-0604-4}}
}

@article{OPY,
  author = {Ossi, N. J. and Prinari, B. and Yang, J.},
  title = {Integrable perturbation theory for dark solitons of the defocusing nonlinear {Schr\"odinger} equation},
  journal = {J. Nonlinear Waves},
  volume = {2},
  year = {2026},
  pages = {e10},
  doi = {10.1017/jnw.2026.10035},
  note = {\doi{10.1017/jnw.2026.10035}}
}

@article{Pavlov,
  author = {Pavlov, M.},
  title = {Integrable systems and metrics of constant curvature},
  journal = {J. Nonlinear Math. Phys.},
  volume = {9},
  number = {S1},
  year = {2002},
  pages = {173--191},
  doi = {10.2991/jnmp.2002.9.s1.15},
  note = {\doi{10.2991/jnmp.2002.9.s1.15}}
}

@article{Sachs1988,
  author = {Sachs, R. L.},
  title = {On the integrable variant of the {Boussinesq} system: {Painlev\'e} property, rational solutions, a related many-body system, and equivalence with the {AKNS} hierarchy},
  journal = {Phys. D},
  volume = {30},
  year = {1988},
  pages = {1--27},
  doi = {10.1016/0167-2789(88)90095-4},
  note = {\doi{10.1016/0167-2789(88)90095-4}}
}

@article{SegurAblowitz,
  author = {Segur, H. and Ablowitz, M. J.},
  title = {Asymptotic solutions of nonlinear evolution equations and a {Painlev\'e} transcendent},
  journal = {Phys. D},
  volume = {3},
  year = {1981},
  pages = {165--184},
  doi = {10.1016/0167-2789(81)90124-X},
  note = {\doi{10.1016/0167-2789(81)90124-X}}
}

@article{Stewart,
  author = {Stewart, G.},
  title = {Asymptotics for small data solutions of the {Ablowitz--Ladik} equation},
  journal = {Discrete Contin. Dyn. Syst.},
  volume = {45},
  year = {2025},
  pages = {4755--4816},
  doi = {10.3934/dcds.2025075},
  note = {\doi{10.3934/dcds.2025075}}
}

@article{StewartC,
  author = {Stewart, G.},
  title = {Long time decay and asymptotics for the complex {mKdV} equation},
  journal = {SIAM J. Math. Anal.},
  volume = {57},
  year = {2025},
  pages = {825--885},
  doi = {10.1137/22M1528495},
  note = {\doi{10.1137/22M1528495}}
}

@article{Tsuchida2011,
  author = {Tsuchida, T.},
  title = {Systematic method of generating new integrable systems via inverse {Miura} maps},
  journal = {J. Math. Phys.},
  volume = {52},
  year = {2011},
  pages = {053503},
  doi = {10.1063/1.3563585},
  note = {\doi{10.1063/1.3563585}}
}

@misc{Tsuchida2013,
  author = {Tsuchida, T.},
  title = {Exact solutions of multicomponent nonlinear {Schr\"odinger} equations under general plane-wave boundary conditions},
  year = {2013},
  howpublished = {\arx{1308.6623v2}}
}

@article{Tsu,
  author = {Tsuzuki, T.},
  title = {Nonlinear waves in the {Pitaevskii--Gross} equation},
  journal = {J. Low Temp. Phys.},
  volume = {4},
  year = {1971},
  pages = {441--457},
  doi = {10.1007/BF00628744},
  note = {\doi{10.1007/BF00628744}}
}

@article{TW,
  author = {Tracy, C. A. and Widom, H.},
  title = {Level-spacing distributions and the {Airy} kernel},
  journal = {Comm. Math. Phys.},
  volume = {159},
  year = {1994},
  pages = {151--174},
  doi = {10.1007/bf02100489},
  note = {\doi{10.1007/bf02100489}}
}

@article{Vart0,
  author = {Vartanian, A. H.},
  title = {Large-time continuum asymptotics of dark solitons},
  journal = {Inverse Problems},
  volume = {16},
  year = {2000},
  pages = {L39--L46},
  doi = {10.1088/0266-5611/16/4/102},
  note = {\doi{10.1088/0266-5611/16/4/102}}
}

@incollection{VartI,
  author = {Vartanian, A. H.},
  title = {Long-time asymptotics of solutions to the {Cauchy} problem for the defocusing non-linear {Schr\"odinger} equation with finite-density initial data. {I}. {Solitonless} sector},
  volume = {326},
  year = {2003},
  pages = {91--185},
  doi = {10.1090/conm/326/05758},
  booktitle = {Recent developments in integrable systems and {Riemann--Hilbert} problems},
  series = {Contemp. Math.},
  publisher = {Amer. Math. Soc.},
  address = {Providence, RI},
  note = {\doi{10.1090/conm/326/05758}}
}

@article{VartII,
  author = {Vartanian, A. H.},
  title = {Long-time asymptotics of solutions to the {Cauchy} problem for the defocusing nonlinear {Schr\"odinger} equation with finite-density initial data. {II}. {Dark} solitons on continua},
  journal = {Math. Phys. Anal. Geom.},
  volume = {5},
  year = {2002},
  pages = {319--413},
  doi = {10.1023/A:1021179311172},
  note = {\doi{10.1023/A:1021179311172}}
}

@article{WA,
  author = {Walczak, P. B. and Anglin, J. R.},
  title = {Back-reaction of perturbation wave packets on gray solitons},
  journal = {Phys. Rev. A},
  volume = {86},
  year = {2012},
  pages = {013611},
  doi = {10.1103/PhysRevA.86.013611},
  note = {\doi{10.1103/PhysRevA.86.013611}}
}

@article{WFext,
  author = {Wang, Z. and Fan, E.},
  title = {Defocusing {NLS} equation with nonzero background: {Large}-time asymptotics in a solitonless region},
  journal = {J. Differential Equations},
  volume = {336},
  year = {2022},
  pages = {334--373},
  doi = {10.1016/j.jde.2022.07.024},
  note = {\doi{10.1016/j.jde.2022.07.024}}
}

@article{WFfront,
  author = {Wang, Z. and Fan, E.},
  title = {The defocusing nonlinear {Schr\"odinger} equation with a nonzero background: {Painlev\'e} asymptotics in two transition regions},
  journal = {Comm. Math. Phys.},
  volume = {402},
  year = {2023},
  pages = {2879--2930},
  doi = {10.1007/s00220-023-04787-6},
  note = {\doi{10.1007/s00220-023-04787-6}}
}

@phdthesis{Yordanov,
  author = {Yordanov, R. G.},
  title = {On the {Cauchy} problem for the linearized {GPKdV} and gauge transformations for a quadratic pencil and {AKNS} system},
  school = {Virginia Polytechnic Institute and State University},
  year = {1992},
  note = {\href{https://vtechworks.lib.vt.edu/bitstreams/0180b1ec-ebda-4bb5-b9d4-01ba411ff7ae/download\#page=51}{p.~44, Type~3 example}}
}

@article{ZGX,
  author = {Zheng, R. and Guo, B. and Xiao, Y.},
  title = {Asymptotic stability of solitary waves for the {Kaup--Boussinesq} system},
  journal = {J. Math. Phys.},
  year = {2026},
  volume = {67},
  number = {3},
  pages = {031509},
  doi = {10.1063/5.0262958},
  note = {\doi{10.1063/5.0262958}}
}

@article{ZS,
  author = {Zakharov, V. E. and Shabat, A. B.},
  title = {Interaction between solitons in a stable medium},
  journal = {Soviet Phys. JETP},
  volume = {37},
  year = {1973},
  pages = {823--828}
}

\end{document}